\documentclass{amsart}

\usepackage[T1]{fontenc}
\usepackage[utf8]{inputenc}
\usepackage[american]{babel}
\usepackage{lmodern}
\usepackage{amsmath,amssymb,amsthm,amsfonts}
\usepackage[a4paper, margin=2.5cm]{geometry}
\usepackage{array,booktabs,adjustbox}
\usepackage{enumitem}
\usepackage{fvextra}
\usepackage{listings}
\usepackage{longtable}
\usepackage{float}
\usepackage{placeins}
\usepackage{needspace}
\usepackage{mathrsfs}
\usepackage{pdflscape}
\usepackage{microtype}
\usepackage{xcolor}
\usepackage[sort,nocompress]{cite}
\usepackage[hidelinks]{hyperref}
\usepackage{orcidlink}

\newcommand{\nstem}{N_{\mathrm{stem}}}
\DeclareMathOperator{\cl}{cl}
\DeclareMathOperator{\Hom}{Hom}
\newtheorem{thm}{Theorem}[section]
\newtheorem{cor}[thm]{Corollary}
\newtheorem{lem}[thm]{Lemma}
\newtheorem{prop}[thm]{Proposition}
\theoremstyle{definition}
\newtheorem{defn}[thm]{Definition}
\theoremstyle{remark}
\newtheorem{rem}[thm]{Remark}
\newtheorem{ex}[thm]{Example}
\newcounter{setting}[subsection]
\renewcommand{\thesetting}{\thesubsection.\arabic{setting}}

\numberwithin{equation}{section}

\makeatletter
\g@addto@macro\normalsize{%
  \setlength{\abovedisplayskip}{3pt plus 2pt minus 1pt}%
  \setlength{\belowdisplayskip}{3pt plus 2pt minus 1pt}%
  \setlength{\abovedisplayshortskip}{0pt plus 1pt}%
  \setlength{\belowdisplayshortskip}{2pt plus 1pt minus 1pt}%
  \setlength{\jot}{2pt}%
}
\makeatother
\newcommand{\fulltablecaption}[2]{%
  \par\smallskip\refstepcounter{table}\label{#1}%
  \noindent\textbf{Table~\thetable.}\enspace #2\par\smallskip}

\title[Classification of finite $p$-groups of class three]
{Classification of Finite $p$-Groups of Class Three with Elementary Abelian Abelianization and Derived Subgroup of Order $p^2$}
\author[F. Johari]{Farangis Johari\textsuperscript{*}\,\orcidlink{0000-0002-2173-0323}}
\thanks{\textsuperscript{*}Corresponding author: Farangis Johari (\texttt{farangis.johari@ufabc.edu.br}).}
\address{Center for Mathematics, Computing and Cognition (CMCC), Universidade Federal do ABC (UFABC), Avenida dos Estados 5001, Santo Andr\'e, SP 09280-560, Brazil}
\email{farangis.johari@ufabc.edu.br}

\author[P. Niroomand]{Peyman Niroomand\,\orcidlink{0000-0001-6411-4574}}
\address{School of Mathematics and Computer Science, Damghan University, Damghan, Iran}
\email{niroomand@du.ac.ir}
\email{p\_niroomand@yahoo.com}

\author[M. Parvizi]{Mohsen Parvizi\,\orcidlink{0000-0002-8133-5245}}
\address{Department of Pure Mathematics, Ferdowsi University of Mashhad, Mashhad, Iran}
\email{parvizi@um.ac.ir}

\date{}

\begin{document}
\raggedbottom
\setlength{\emergencystretch}{1.5em}
\begin{abstract}
{Let $p\geq5$ be a prime. We classify, up to isomorphism, finite $p$-groups $G$ of nilpotency class three with an elementary abelian derived subgroup of order $p^2$ and elementary abelian abelianization. The classification is obtained by first determining all stem groups up to isomorphism and then showing that every group in the class can be described as a direct or central product of a stem group and an abelian group. As a consequence of this classification, explicit formulas for the number of isomorphism classes are obtained. Furthermore, we characterize the capable and noncapable groups and show that capability is equivalent to $c$-capability for every positive integer $c$. In addition, the epicenters, higher epicenters, and Schur multipliers of these groups are determined. {Finally, computations with GAP verify the classification and the relevant structural invariants for the $114$ groups of orders $p^4$ to $p^7$ with $p\in\{5,7\}$ in the SmallGroups library and check the predicted invariants for $192$ constructed stem groups with $p\in\{5,7,11,13\}$.}}
\end{abstract}
\maketitle
\enlargethispage{3pt}

\section{Introduction}

{
\textbf{Notation.} Throughout this paper, we use the following notation:
\begin{itemize}[leftmargin=2em,itemsep=0pt,topsep=3pt]
\item Unless otherwise stated, $p$ denotes a prime with $p\ge5$, and all $p$-groups under consideration are finite. Some preliminary results are stated for all odd primes.
\item We use the convention $[x,y]=x^{-1}y^{-1}xy$ and commutators nested to the left, so $[x,y,z]=[[x,y],z]$.
\item $\gamma_i(G)$ denotes the $i$th term of the lower central series, with $\gamma_1(G)=G$ and $\gamma_{i+1}(G)=[\gamma_i(G),G]$. In particular, $\gamma_2(G)=[G,G]$ is the derived subgroup.
\item $G^{\mathrm{ab}}=G/\gamma_2(G)$ denotes the abelianization of $G$.
\item $Z(G)$ denotes the center of $G$.
\item $Z_i(G)$ denotes the $i$th term of the upper central series, with $Z_0(G)=1$ and $Z_{i+1}(G)/Z_i(G)=Z(G/Z_i(G))$.
\item $Z^*(G)$ denotes the epicenter of $G$.
\item $Z_c^*(G)$ denotes the $c$th term of the upper epicentral series, for $c\ge1$, with $Z_1^*(G)=Z^*(G)$.
\item $\mathcal{M}(G)$ denotes the Schur multiplier of $G$.
\item $\cl(G)$ denotes the nilpotency class of $G$.
\item $\exp(G)$ denotes the exponent of $G$.
\item $G^p=\langle g^p:g\in G\rangle$ denotes the subgroup generated by the $p$th powers of elements of $G$.
\item $C_k$ denotes the cyclic group of order $k$, and $C_p^r$ the direct product of $r$ copies of $C_p$, with $C_p^0=1$.
\item $\mathbb F_p$ denotes the field of $p$ elements, and $\mathbb F_p^\times$ its multiplicative group.
\item For odd $p$ and $q\ge1$, $E_q^+$ and $E_q^-$ denote the extraspecial groups of order $p^{2q+1}$ and exponents $p$ and $p^2$, respectively.
\item $H\le G$ and $H\unlhd G$ mean that $H$ is a subgroup and a normal subgroup of $G$, respectively.
\item $|G:H|$ denotes the index of $H$ in $G$.
\item $\cong$ denotes isomorphism.
\item $\sim$ denotes isoclinism.
\item $H\times K$, $H\rtimes K$ and $H*K$ denote the direct, semidirect (with normal factor $H$) and central products, respectively.
\item $\Phi(G)$ denotes the Frattini subgroup of $G$.
\item $C_G(H)$ denotes the centralizer of $H$ in $G$.
\item $\operatorname{Aut}(G)$ denotes the automorphism group of $G$.
\item $x^y=y^{-1}xy$ denotes conjugation.
\item $\langle X\rangle$ denotes the subgroup generated by $X$.
\item $\langle X\mid R\rangle$ denotes a group presentation with generators $X$ and relations $R$.
\item $[H,K]=\langle[h,k]:h\in H,k\in K\rangle$ for subgroups $H,K$.
\item $G\wedge G$ denotes the nonabelian exterior square of $G$.
\item $Z^\wedge(G)=\{g\in G:g\wedge h=1\text{ for all }h\in G\}$ denotes the exterior center.
\item $\Omega_1(G)=\langle g\in G:g^p=1\rangle$. The equality with the set of elements of order dividing $p$ is used only when established for the group in question.
\item $\nu$ denotes the least positive quadratic nonresidue modulo $p$.
\item $T_j$ ($1\le j\le22$), with parameters where appropriate, denotes a stem group in our classification.
\item $\nstem(k)$ counts stem isomorphism classes of order $p^k$ in the class under consideration.
\item $N(n)$ counts all isomorphism classes of order $p^n$ in that class.
\end{itemize}

\textbf{Background.} We study the classification and capability of finite $p$-groups $G$ satisfying
\[
\cl(G)=3,\qquad G^{\mathrm{ab}}\text{ elementary abelian},\qquad |\gamma_2(G)|=p^2.
\]
For odd primes $p$, these hypotheses force $\gamma_2(G)\cong C_p\times C_p$, as shown in Proposition~\ref{lem:derived-elementary}(i). Our classification applies to $p\ge5$.

A group $G$ is called \emph{capable} if $G\cong E/Z(E)$ for some group $E$. Baer~\cite{baer1938} initiated the study of capability by characterizing capable abelian groups. Beyl, Felgner, and Schmid~\cite[Corollaries~2.2--2.3]{beyl1979} introduced the \emph{epicenter} $Z^*(G)$, the smallest central subgroup $N$ such that $G/N$ is capable; thus $G$ is capable if and only if $Z^*(G)=1$. For further results on group capability, see~\cite{ellis1998}. The nonabelian tensor and exterior products of groups were studied in~\cite{brown1987a,brown1987b}, and Ellis~\cite[Section~4, p.~254]{ellis1995} identified the epicenter with the exterior center $Z^\wedge(G)$. Hall's notion of isoclinism~\cite{hall1940,hekster1986} reduces structural questions to stem groups, namely groups $T$ with $Z(T)\le\gamma_2(T)$.

The capable extraspecial groups were determined in~\cite[Corollary~8.2]{beyl1979}; further structural and capability results for generalized extraspecial $p$-groups appear in~\cite{kaheni2014,niroomand2013,stancu2002}. For nilpotent groups of class two, Heineken~\cite{heineken1990} studied capability, and Heineken and Nikolova~\cite{heineken1996} established a criterion for {noncapability} of central products. The Schur multiplier also plays an important role in capability. In this connection, Niroomand and Johari~\cite{niroomand2022} considered the classification of finite $p$-groups by the order of their Schur multipliers, Shamsaki, Niroomand, and Johari~\cite{shamsaki2020} treated groups with derived subgroup of maximal order, and Chakaneh, Johari, Kayvanfar, and Kaheni~\cite{chakaneh2022} obtained a bound for the index of the center of capable groups with cyclic derived subgroup.

{The explicit presentations of groups of small orders are based on the classical work} of Bagnera, Bender, and H\"older, together with Girnat's presentations, for groups of orders $p^4$ and $p^5$~\cite{bagnera1898,bender1927,girnat2018,holder1893}. {The presentations for order $p^6$ follow} James's isoclinism families~\cite{james1980}, the classifications of Newman, O'Brien, and Vaughan-Lee~\cite{newman2004,newman2023}, and the corrections in~\cite{obrien2023}. {The computations also use the SmallGroups library}~\cite{besche2026} and the capability results of Hatui, Kakkar, and Yadav~\cite{hatui2019}.

O'Brien and Vaughan-Lee~\cite{ovl2005} classified groups of order $p^7$ for odd primes, using Lie rings for $p\ge7$ and the $p$-group generation algorithm for $p=3,5$. The stem groups of order $p^7$ in our classification are among the grandchildren of the elementary abelian group of order $p^5$ (group~\#42 in~\cite[Theorem~2]{ovl2005}). Their presentations~\cite{ovlnotes} are used in Section~\ref{sec:computations} to check our classification for $p=5,7$.

For a positive integer $c$, a group $G$ is called \emph{$c$-capable} if $G\cong H/Z_c(H)$ for some group $H$; see~\cite{burns1997,moghaddam1997}. Ordinary capability corresponds to $c=1$. Niroomand, Johari, and Parvizi~{\cite{niroomand2020}} studied bounds for $c$-nilpotent multipliers and related $c$-capability questions for finite $p$-groups. The $2$-capability of two-generator $2$-groups of class two was studied in~\cite{monfared2020}, and the corresponding problem for odd primes, together with the $2$-nilpotent multiplier, was considered in~\cite{johari2023}. A different generalization, $q$-capability, was investigated in~\cite{monfared2021}. These results motivate the study of higher capability within a uniform classification rather than at a single group order.

{
For $p\ge5$, the Lazard correspondence~\cite{cicalo2012lazard} relates the stem groups of exponent $p$ in our classification to the stem Lie algebras classified in~\cite{niroomand2019lie}. The stem groups of exponent $p^2$ correspond instead to Lie rings whose additive groups have exponent $p^2$, rather than to Lie algebras over $\mathbb F_p$. Our classification is obtained directly by group theoretic methods.
}

{By Theorem~A(a) of Parmeggiani and Stellmacher~\cite[p.~53]{parmeggiani1999}, the groups under consideration have breadth two. Although the isomorphism types of orders up to $p^7$ are covered by the existing {classifications of groups of small orders}, the present approach treats arbitrary orders under the stated hypotheses and determines their structural properties, Schur multipliers, and capability. The finite checks for $p=5,7$ do not restrict the scope of the theoretical results.}

{\textbf{Main aim.} The main aim of this paper is to classify, up to isomorphism, finite $p$-groups of nilpotency class three with elementary abelian derived subgroup of order $p^2$ and elementary abelian abelianization. We first classify the stem groups and obtain a complete list of pairwise nonisomorphic representatives. We then describe arbitrary groups in the class using direct and central products of these stem groups. This decomposition also yields explicit enumeration formulas according to order, exponent, and center.}

{Moreover, the classification allows us to distinguish capable groups from noncapable ones and to characterize unicentral groups. By constructing suitable finite $p$-groups, we establish that capability and $c$-capability coincide for every positive integer $c$. Consequently, the ordinary and higher epicenters coincide. Finally, we determine the structure of the Schur multipliers of all groups under consideration.}
}

\subsection{Main results}
{

{We begin with stem groups, which are the building blocks for the classification of arbitrary groups in this class. Their abelianizations are automatically elementary abelian under the remaining hypotheses (Lemma~\ref{lem:power-map}(iii)). The following theorem gives explicit presentations and central product descriptions of all such stem groups.

}\begin{thm}\label{thm:stem-class}
Let $p\geq5$ be a prime and let $T$ be a finite stem
$p$-group of nilpotency class three such that
$\gamma_2(T)\cong C_p\times C_p$ and $T^{\mathrm{ab}}$
is elementary abelian. Then $T$ is isomorphic to exactly
one of the following groups, where $q\geq1$ and $\nu$
is the smallest positive quadratic nonresidue modulo $p$.
All unlisted commutators among the generators are trivial.

\begin{enumerate}[label=\textup{(\arabic*)},leftmargin=2em,itemsep=7pt]

\item\label{type:T1}
\(\begin{aligned}[t]
&T_1=\langle a,b,c_0,z\mid [b, a]=c_0, \ [c_0, a]=z, a^p=z, \ b^p=c_0^p=z^p=1\rangle \cong\Phi_3(211)a.
\end{aligned}\)

\item\label{type:T2}
\(\begin{aligned}[t]
&T_2(1)=\langle a,b,c_0,z\mid [b, a]=c_0, \ [c_0, a]=z, b^p=z, \ a^p=c_0^p=z^p=1\rangle \cong\Phi_3(211)b_1.
\end{aligned}\)

\item\label{type:T3}
\(\begin{aligned}[t]
&T_3(\nu)=\langle a,b,c_0,z\mid [b, a]=c_0, \ [c_0, a]=z, b^p=z^\nu, \ a^p=c_0^p=z^p=1\rangle \cong\Phi_3(211)b_\nu.
\end{aligned}\)

\item\label{type:T4}
\(\begin{aligned}[t]
&T_4=\langle a,b,c_0,z\mid [b, a]=c_0, \ [c_0, a]=z, a^p=b^p=c_0^p=z^p=1\rangle \cong\Phi_3(1^4).
\end{aligned}\)

\item\label{type:T5}
\(\begin{aligned}[t]
&T_5=\langle a,b,c_0,z,d\mid [b, a]=c_0, \ [c_0, a]=[b, d]=z, a^p=z, \ b^p=c_0^p=z^p=d^p=1\rangle \cong\Phi_7(2111)a.
\end{aligned}\)

\item\label{type:T6}
\(\begin{aligned}[t]
&T_6(1)=\langle a,b,c_0,z,d\mid [b, a]=c_0, \ [c_0, a]=[b, d]=z, b^p=z, \ a^p=c_0^p=z^p=d^p=1\rangle\\
&\quad \cong\Phi_7(2111)b_1.
\end{aligned}\)

\item\label{type:T7}
\(\begin{aligned}[t]
&T_7(\nu)=\langle a,b,c_0,z,d\mid [b, a]=c_0, \ [c_0, a]=[b, d]=z, b^p=z^\nu, \ a^p=c_0^p=z^p=d^p=1\rangle\\
&\quad \cong\Phi_7(2111)b_\nu.
\end{aligned}\)

\item\label{type:T8}
\(\begin{aligned}[t]
&T_8=\langle a,b,c_0,z,d\mid [b, a]=c_0, \ [c_0, a]=[b, d]=z, a^p=b^p=c_0^p=z^p=d^p=1\rangle \cong\Phi_7(1^5).
\end{aligned}\)

\item\label{type:T9}
\(\begin{aligned}[t]
&T_9=\langle a,b,c_0,z,d\mid [b, a]=c_0, \ [c_0, a]=[b, d]=z, d^p=z, \ a^p=b^p=c_0^p=z^p=1\rangle \cong\Phi_7(2111)c.
\end{aligned}\)

\item\label{type:T10}
\(\begin{aligned}[t]
&T_{10}(q)=\langle a,b,c_0,z,x_1,y_1,\ldots,x_q,y_q\mid [b, a]=c_0, \ [c_0, a]=[x_i, y_i]=z, a^p=z,\\
&\quad \ b^p=c_0^p=z^p=x_i^p=y_i^p=1, 1\leq i\leq q\rangle \cong\Phi_3(211)a*E_q^+.
\end{aligned}\)

\item\label{type:T11}
\(\begin{aligned}[t]
&T_{11}(q)=\langle a,b,c_0,z,x_1,y_1,\ldots,x_q,y_q\mid [b, a]=c_0, \ [c_0, a]=[x_i, y_i]=z, x_1^p=z,\\
&\quad \ a^p=b^p=c_0^p=z^p=y_i^p=1, x_j^p=1, \ 1\leq i\leq q, \ 2\leq j\leq q\rangle \cong\Phi_3(1^4)*E_q^-.
\end{aligned}\)

\item\label{type:T12}
\(\begin{aligned}[t]
&T_{12}(q,1)=\langle a,b,c_0,z,x_1,y_1,\ldots,x_q,y_q\mid [b, a]=c_0, \ [c_0, a]=[x_i, y_i]=z, b^p=z,\\
&\quad \ a^p=c_0^p=z^p=x_i^p=y_i^p=1, 1\leq i\leq q\rangle \cong\Phi_3(211)b_1*E_q^+.
\end{aligned}\)

\item\label{type:T13}
\(\begin{aligned}[t]
&T_{13}(q,\nu)=\langle a,b,c_0,z,x_1,y_1,\ldots,x_q,y_q\mid [b, a]=c_0, \ [c_0, a]=[x_i, y_i]=z, b^p=z^\nu,\\
&\quad \ a^p=c_0^p=z^p=x_i^p=y_i^p=1, 1\leq i\leq q\rangle \cong\Phi_3(211)b_\nu*E_q^+.
\end{aligned}\)

\item\label{type:T14}
\(\begin{aligned}[t]
&T_{14}(q,1)=\langle a,b,c_0,z,x_1,y_1,\ldots,x_q,y_q\mid [b, a]=c_0, \ [c_0, a]=[x_i, y_i]=z, b^p=z, \ x_1^p=z,\\
&\quad \ a^p=c_0^p=z^p=y_i^p=1, x_j^p=1, \ 1\leq i\leq q, \ 2\leq j\leq q\rangle \cong\Phi_3(211)b_1*E_q^-.
\end{aligned}\)

\item\label{type:T15}
\(\begin{aligned}[t]
&T_{15}(q,\nu)=\langle a,b,c_0,z,x_1,y_1,\ldots,x_q,y_q\mid [b, a]=c_0, \ [c_0, a]=[x_i, y_i]=z, b^p=z^\nu, \ x_1^p=z,\\
&\quad \ a^p=c_0^p=z^p=y_i^p=1, x_j^p=1, \ 1\leq i\leq q, \ 2\leq j\leq q\rangle \cong\Phi_3(211)b_\nu*E_q^-.
\end{aligned}\)

\item\label{type:T16}
\(\begin{aligned}[t]
&T_{16}(q)=\langle a,b,c_0,z,x_1,y_1,\ldots,x_q,y_q\mid [b, a]=c_0, \ [c_0, a]=[x_i, y_i]=z,\\
&\quad a^p=b^p=c_0^p=z^p=x_i^p=y_i^p=1, 1\leq i\leq q\rangle \cong\Phi_3(1^4)*E_q^+.
\end{aligned}\)

\item\label{type:T17}
\(\begin{aligned}[t]
&T_{17}(q)=\langle a,b,c_0,z,d,x_1,y_1,\ldots,x_q,y_q\mid [b, a]=c_0, \ [c_0, a]=[b, d]=[x_i, y_i]=z, a^p=z,\\
&\quad \ b^p=c_0^p=z^p=d^p=x_i^p=y_i^p=1, 1\leq i\leq q\rangle \cong\Phi_7(2111)a*E_q^+.
\end{aligned}\)

\item\label{type:T18}
\(\begin{aligned}[t]
&T_{18}(q,1)=\langle a,b,c_0,z,d,x_1,y_1,\ldots,x_q,y_q\mid [b, a]=c_0, \ [c_0, a]=[b, d]=[x_i, y_i]=z, b^p=z,\\
&\quad \ a^p=c_0^p=z^p=d^p=x_i^p=y_i^p=1, 1\leq i\leq q\rangle \cong\Phi_7(2111)b_1*E_q^+.
\end{aligned}\)

\item\label{type:T19}
\(\begin{aligned}[t]
&T_{19}(q,\nu)=\langle a,b,c_0,z,d,x_1,y_1,\ldots,x_q,y_q\mid [b, a]=c_0, \ [c_0, a]=[b, d]=[x_i, y_i]=z, b^p=z^\nu,\\
&\quad \ a^p=c_0^p=z^p=d^p=x_i^p=y_i^p=1, 1\leq i\leq q\rangle \cong\Phi_7(2111)b_\nu*E_q^+.
\end{aligned}\)

\item\label{type:T20}
\(\begin{aligned}[t]
&T_{20}(q)=\langle a,b,c_0,z,d,x_1,y_1,\ldots,x_q,y_q\mid [b, a]=c_0, \ [c_0, a]=[b, d]=[x_i, y_i]=z,\\
&\quad a^p=b^p=c_0^p=z^p=d^p=x_i^p=y_i^p=1, 1\leq i\leq q\rangle \cong\Phi_7(1^5)*E_q^+.
\end{aligned}\)

\item\label{type:T21}
\(\begin{aligned}[t]
&T_{21}(q)=\langle a,b,c_0,z,d,x_1,y_1,\ldots,x_q,y_q\mid [b, a]=c_0, \ [c_0, a]=[b, d]=[x_i, y_i]=z, x_1^p=z,\\
&\quad \ a^p=b^p=c_0^p=z^p=d^p=y_i^p=1, x_j^p=1, \ 1\leq i\leq q, \ 2\leq j\leq q\rangle \cong\Phi_7(1^5)*E_q^-.
\end{aligned}\)

\item\label{type:T22}
\(\begin{aligned}[t]
&T_{22}(q)=\langle a,b,c_0,z,d,x_1,y_1,\ldots,x_q,y_q\mid [b, a]=c_0, \ [c_0, a]=[b, d]=[x_i, y_i]=z, d^p=z,\\
&\quad \ a^p=b^p=c_0^p=z^p=x_i^p=y_i^p=1, 1\leq i\leq q\rangle \cong\Phi_7(2111)c*E_q^+.
\end{aligned}\)

\end{enumerate}

In each central product, the centers of the two factors
are identified. The groups in the above list are pairwise
nonisomorphic as the type and the admissible parameter $q$
vary.
\end{thm}

{The explicit presentations in Theorem~\ref{thm:stem-class} determine the lower and upper central series, central quotients, and exponents of the stem groups.}

\begin{cor}\label{cor:stem-structural-properties}
Let $T$ be a group in Theorem~\ref{thm:stem-class}, with $|T|=p^n$. Then:
\begin{enumerate}[label=\textup{(\roman*)}]
\item\label{cor:stem-structural-derived-center} $\gamma_2(T)=\langle c_0,z\rangle\cong C_p\times C_p$ and $Z(T)=\gamma_3(T)=\langle z\rangle\cong C_p$.
\item\label{cor:stem-structural-central-quotient} $T/Z(T)\cong E_1^+\times C_p^{n-4}$.
\item\label{cor:stem-structural-second-center} $Z_2(T)/Z(T)=Z(T/Z(T))\cong C_p^{n-3}$; in particular, $|Z_2(T)|=p^{n-2}$.
\item\label{cor:stem-structural-exponent} $\exp(T)=p$ precisely for $T_4,T_8,T_{16}(q),T_{20}(q)$; in every other case $\exp(T)=p^2$.
{\item\label{cor:stem-structural-second-center-type} The isomorphism type of $Z_2(T)$ for each of the $22$ types is given in Table~\ref{tab:stem-classification}. Moreover, $T/Z_2(T)\cong C_p^2$, $T^{\mathrm{ab}}\cong C_p^{n-2}$, and $Z_3(T)=T$.}
\end{enumerate}
\end{cor}

{For arbitrary groups in the class, the elementary abelian hypothesis on the abelianization cannot be omitted (Example~\ref{ex:nonstem-ab}). Proposition~\ref{prop:general-quotient}(iii)--(iv) determines their central quotients and power relations. The following corollary refines the decomposition in Theorem~\ref{thm:decomp}. The two cases are distinguished by the exponent of the center. In the central product case, choosing a stem group of exponent $p$ makes the decomposition unique up to isomorphism.

}\begin{cor}\label{thm:nonstem-class}
Let $p\ge5$ be a prime and let $G$ be a finite $p$-group of order $p^n$ and nilpotency class three with elementary abelian abelianization and $\gamma_2(G)\cong C_p\times C_p$. Then exactly one of the following holds, where $T$ is a group in Theorem~\ref{thm:stem-class} and $A$ is elementary abelian.
\begin{enumerate}[label=(\roman*)]
\item If $\exp(Z(G))=p$, then $G\cong T\times A$ and $Z(G)\cong C_p\times A$.
\item If $\exp(Z(G))=p^2$, then $G\cong(T*C_{p^2})\times A$ and $Z(G)\cong C_{p^2}\times A$, where $Z(T)$ is identified with the subgroup of order $p$ in $C_{p^2}$ and $T$ is one of $T_4,T_8,T_{16}(q),T_{20}(q)$.
\end{enumerate}
{Moreover, the following hold.}
\begin{enumerate}
\item[{\textup{(a)}}] In~\textup{(i)}, the groups $T$ and $A$ are unique up to isomorphism. In~\textup{(ii)}, they are unique up to isomorphism when $T$ is required to have exponent $p$. Without this restriction, nonisomorphic stem groups may yield isomorphic central products with $C_{p^2}$ (see Remark~\ref{rem:normalization}). Conversely, every group of the indicated forms satisfies the hypotheses.
\item[{\textup{(b)}}] If $|Z(G)|=p^m$, then $|T|=p^{n-m+1}$, with $A\cong C_p^{m-1}$ in~(i) and $A\cong C_p^{m-2}$ in~(ii).
\item[{\textup{(c)}}] {For} any stem group $S$ in Theorem~\ref{thm:stem-class}, we have $S*C_{p^2}\cong T*C_{p^2}$, where $T$ is the stem group of exponent $p$ of the same order as $S$.
\end{enumerate}
\end{cor}

{To count the groups of order $p^n$, we first count the stem groups of each possible order $p^k$. Corollary~\ref{thm:nonstem-class} then gives two kinds of nonstem groups: direct products with a nontrivial elementary abelian group, and central products with $C_{p^2}$ followed by an elementary abelian direct factor. The latter construction requires a stem group of exponent $p$. These three disjoint collections give the following formulas.

}\begin{prop}\label{cor:count}
Let $p\ge 5$ be a prime and $n\ge4$. Denote by $N(n)$ the number of isomorphism classes of finite $p$-groups $G$ of order $p^n$ and nilpotency class three with elementary abelian abelianization and $\gamma_2(G)\cong C_p\times C_p$. Let $\nstem(k)$ be the number of isomorphism classes of stem groups of order $p^k$ in the same class. Then:
\begin{enumerate}[label=\textup{(\roman*)}]
\item\label{prop:count-stem} For each fixed integer $k\ge4$, the number of stem isomorphism classes of order $p^k$ is
\[
\nstem(k)=\begin{cases}
4,&k=4,\\
5,&k=5,\\
7,&k\ge6\text{ even},\\
6,&k\ge7\text{ odd}.
\end{cases}
\]
For even $k=2q+4\ge6$, the seven classes are represented by types $T_{10}$--$T_{16}$ in Theorem~\ref{thm:stem-class}, with $q=(k-4)/2$. For odd $k=2q+5\ge7$, the six classes are represented by types $T_{17}$--$T_{22}$, with $q=(k-5)/2$. At each order there is exactly one stem isomorphism class of exponent $p$: $T_4$ for $k=4$, $T_8$ for $k=5$, $T_{16}(q)$ for $k=2q+4$, and $T_{20}(q)$ for $k=2q+5$ ($q\ge1$). The remaining $\nstem(k)-1$ stem groups have exponent $p^2$.
\item\label{prop:count-all} The number of nonstem isomorphism classes of order $p^n$ is
\[
N(n)-\nstem(n)=\sum_{k=4}^{n-1}\nstem(k)+(n-4),
\]
where the sum counts the direct products in Corollary~\ref{thm:nonstem-class}\textup{(i)} with $A\ne1$, and $n-4$ counts the central product constructions in~\textup{(ii)}. An empty sum is taken to be zero. Including the stem groups, the total number of isomorphism classes is
\[
N(n)=\sum_{k=4}^n\nstem(k)+(n-4)=
\begin{cases}
4,&n=4,\\
\lfloor 15n/2\rfloor-27,&n\ge5.
\end{cases}
\]
In particular, $N(4)=4$, $N(5)=10$, $N(6)=18$, and $N(7)=25$.
\item\label{prop:count-exponent} Exactly $n-3$ isomorphism classes of groups have exponent $p$, namely the groups $T\times C_p^{n-k}$ with $|T|=p^k$ and $T$ one of the exponent-$p$ stem groups in~(i). The remaining $N(n)-(n-3)$ classes have exponent $p^2$. Exactly $n-4$ classes have centers of exponent $p^2$, namely the groups in case~(ii) of Corollary~\ref{thm:nonstem-class}.
\item\label{prop:count-center} For a prescribed center order $p^m$, where $1\le m\le n-3$, put $k=n-m+1$. There are $\nstem(k)$ classes with center $C_p^m$ and, if $m\ge2$, exactly one additional class with center $C_{p^2}\times C_p^{m-2}$. Exactly one class at each such center order has exponent $p$; the remaining $\nstem(k)-1$ classes for $m=1$, or $\nstem(k)$ classes for $m\ge2$, have exponent $p^2$. {Every group in the class has center of order $p^m$ with $1\le m\le n-3$.}
\end{enumerate}
All these counts are independent of $p\ge5$.
\end{prop}

{
{Although capability does not in general imply $c$-capability for $c>1$~\cite{burns1997}, explicit finite $p$-group constructions realize the capable groups in this class as quotients by $Z_c$ for every $c\ge1$.

}\begin{thm}\label{thm:ccap}
Let $p\ge5$ be a prime and let $G$ be a finite $p$-group of order $p^n$ and nilpotency class three with elementary abelian abelianization and $\gamma_2(G)\cong C_p\times C_p$. Then the following are equivalent:
\begin{enumerate}[label=\textup{(\roman*)}]
\item $G$ is capable;
\item $G$ is $c$-capable for some positive integer $c$;
\item $G$ is $c$-capable for every positive integer $c$;
\item $G\cong\Phi_3(1^4)\times C_p^{n-4}$ $(n\ge4)$ or $G\cong\Phi_7(1^5)\times C_p^{n-5}$ $(n\ge5)$.
\end{enumerate}
\end{thm}

{The characterization of capable groups in Theorem~\ref{thm:cap-all}, together with Theorem~\ref{thm:ccap}, determines the epicenter and every term of the upper epicentral series.

}\begin{cor}\label{cor:stem-summary}
Let $G$ satisfy the hypotheses of Theorem~\ref{thm:ccap}, and let $c\ge1$. Then:
\begin{enumerate}[label=\textup{(\roman*)}]
\item $Z_c^*(G)=Z^*(G)$, and
\[
Z^*(G)=\begin{cases}
1,&\text{if $G$ is capable},\\
\gamma_3(G)\cong C_p,&\text{otherwise}.
\end{cases}
\]
\item If $G=T$ is a stem group, then $Z(T)=\gamma_3(T)=\langle z\rangle\cong C_p$, and the epicenter is trivial precisely for $T\cong T_4$ or $T_8$.
\end{enumerate}
\end{cor}

{The structure of $G/Z^*(G)$ and the epicenter formula in Corollary~\ref{cor:stem-summary} determine the full abelian structure of the Schur multiplier.

}\begin{thm}\label{thm:schur-multiplier-all}
Let $p\ge5$ and let $G$ be a finite $p$-group of order $p^n$ and nilpotency class three such that $G^{\mathrm{ab}}$ is elementary abelian and $\gamma_2(G)\cong C_p\times C_p$. Then
\[
\mathcal{M}(G)\cong
\begin{cases}
C_p^{\binom{n-2}{2}+1},&\text{if $G$ is capable},\\
C_p^{\binom{n-2}{2}},&\text{otherwise}.
\end{cases}
\]
In particular, $\mathcal{M}(G)$ is elementary abelian, and the four equivalent conditions in Theorem~\ref{thm:ccap} are also equivalent to each of the following:
\begin{enumerate}[label=\textup{(\roman*)},start=5]
\item $|\mathcal{M}(G)|=p^{\binom{n-2}{2}+1}$;
\item $\mathcal{M}(G)\cong C_p^{\binom{n-2}{2}+1}$.
\end{enumerate}
\end{thm}

The orders, exponents, structures, centers, second centers, Schur multipliers, epicenters, and capability and $c$-capability of the $22$ stem types are summarized in Table~\ref{tab:stem-classification}. In the table, put $a_q=\binom{2q+2}{2}=(q+1)(2q+1)$ and $b_q=\binom{2q+3}{2}=(q+1)(2q+3)$.
}

\par\noindent\begin{minipage}{\linewidth}
\fulltablecaption{tab:stem-classification}{{Classification, structural invariants, Schur multipliers, and capability of stem groups}}
{\footnotesize\setlength{\tabcolsep}{2pt}\renewcommand{\arraystretch}{1.10}
\centering\adjustbox{max width=\linewidth}{%
\begin{tabular}{@{}lclcccccccc@{}}
\toprule
Type & Order & Structure & {$\exp(T)$} & $Z(T)$ & {$Z_2(T)$} & {$\mathcal{M}(T)$} & $Z^*(T)$ & $Z_c^*(T)$ & {Capable} & {$c$-capable} \\
\midrule
$T_1$ & $p^4$ & $\Phi_3(211)a$ & {$p^2$} & $\langle z\rangle$ & {$C_p^2$} & {$C_p$} & $\langle z\rangle$ & $\langle z\rangle$ & no & {no} \\
$T_2(1)$ & $p^4$ & $\Phi_3(211)b_{1}$ & {$p^2$} & $\langle z\rangle$ & {$C_p^2$} & {$C_p$} & $\langle z\rangle$ & $\langle z\rangle$ & no & {no} \\
$T_3(\nu)$ & $p^4$ & $\Phi_3(211)b_{\nu}$ & {$p^2$} & $\langle z\rangle$ & {$C_p^2$} & {$C_p$} & $\langle z\rangle$ & $\langle z\rangle$ & no & {no} \\
$T_4$ & $p^4$ & $\Phi_3(1^4)$ & {$p$} & $\langle z\rangle$ & {$C_p^2$} & {$C_p^2$} & $1$ & $1$ & yes & {yes} \\
\midrule
$T_5$ & $p^5$ & $\Phi_7(2111)a$ & {$p^2$} & $\langle z\rangle$ & {$C_p^3$} & {$C_p^3$} & $\langle z\rangle$ & $\langle z\rangle$ & no & {no} \\
$T_6(1)$ & $p^5$ & $\Phi_7(2111)b_{1}$ & {$p^2$} & $\langle z\rangle$ & {$C_p^3$} & {$C_p^3$} & $\langle z\rangle$ & $\langle z\rangle$ & no & {no} \\
$T_7(\nu)$ & $p^5$ & $\Phi_7(2111)b_{\nu}$ & {$p^2$} & $\langle z\rangle$ & {$C_p^3$} & {$C_p^3$} & $\langle z\rangle$ & $\langle z\rangle$ & no & {no} \\
$T_8$ & $p^5$ & $\Phi_7(1^5)$ & {$p$} & $\langle z\rangle$ & {$C_p^3$} & {$C_p^4$} & $1$ & $1$ & yes & {yes} \\
$T_9$ & $p^5$ & $\Phi_7(2111)c$ & {$p^2$} & $\langle z\rangle$ & {$C_{p^2}\times C_p$} & {$C_p^3$} & $\langle z\rangle$ & $\langle z\rangle$ & no & {no} \\
\midrule
$T_{10}(q)$ & $p^{2q+4}$ & $\Phi_3(211)a * E_q^+$ & {$p^2$} & $\langle z\rangle$ & {$E_q^+\times C_p$} & {$C_p^{a_q}$} & $\langle z\rangle$ & $\langle z\rangle$ & no & {no} \\
$T_{11}(q)$ & $p^{2q+4}$ & $\Phi_3(1^4) * E_q^-$ & {$p^2$} & $\langle z\rangle$ & {$E_q^-\times C_p$} & {$C_p^{a_q}$} & $\langle z\rangle$ & $\langle z\rangle$ & no & {no} \\
$T_{12}(q,1)$ & $p^{2q+4}$ & $\Phi_3(211)b_{1} * E_q^+$ & {$p^2$} & $\langle z\rangle$ & {$E_q^+\times C_p$} & {$C_p^{a_q}$} & $\langle z\rangle$ & $\langle z\rangle$ & no & {no} \\
$T_{13}(q,\nu)$ & $p^{2q+4}$ & $\Phi_3(211)b_{\nu} * E_q^+$ & {$p^2$} & $\langle z\rangle$ & {$E_q^+\times C_p$} & {$C_p^{a_q}$} & $\langle z\rangle$ & $\langle z\rangle$ & no & {no} \\
$T_{14}(q,1)$ & $p^{2q+4}$ & $\Phi_3(211)b_{1} * E_q^-$ & {$p^2$} & $\langle z\rangle$ & {$E_q^-\times C_p$} & {$C_p^{a_q}$} & $\langle z\rangle$ & $\langle z\rangle$ & no & {no} \\
$T_{15}(q,\nu)$ & $p^{2q+4}$ & $\Phi_3(211)b_{\nu} * E_q^-$ & {$p^2$} & $\langle z\rangle$ & {$E_q^-\times C_p$} & {$C_p^{a_q}$} & $\langle z\rangle$ & $\langle z\rangle$ & no & {no} \\
$T_{16}(q)$ & $p^{2q+4}$ & $\Phi_3(1^4) * E_q^+$ & {$p$} & $\langle z\rangle$ & {$E_q^+\times C_p$} & {$C_p^{a_q}$} & $\langle z\rangle$ & $\langle z\rangle$ & no & {no} \\
\midrule
$T_{17}(q)$ & $p^{2q+5}$ & $\Phi_7(2111)a * E_q^+$ & {$p^2$} & $\langle z\rangle$ & {$E_q^+\times C_p^2$} & {$C_p^{b_q}$} & $\langle z\rangle$ & $\langle z\rangle$ & no & {no} \\
$T_{18}(q,1)$ & $p^{2q+5}$ & $\Phi_7(2111)b_{1} * E_q^+$ & {$p^2$} & $\langle z\rangle$ & {$E_q^+\times C_p^2$} & {$C_p^{b_q}$} & $\langle z\rangle$ & $\langle z\rangle$ & no & {no} \\
$T_{19}(q,\nu)$ & $p^{2q+5}$ & $\Phi_7(2111)b_{\nu} * E_q^+$ & {$p^2$} & $\langle z\rangle$ & {$E_q^+\times C_p^2$} & {$C_p^{b_q}$} & $\langle z\rangle$ & $\langle z\rangle$ & no & {no} \\
$T_{20}(q)$ & $p^{2q+5}$ & $\Phi_7(1^5) * E_q^+$ & {$p$} & $\langle z\rangle$ & {$E_q^+\times C_p^2$} & {$C_p^{b_q}$} & $\langle z\rangle$ & $\langle z\rangle$ & no & {no} \\
$T_{21}(q)$ & $p^{2q+5}$ & $\Phi_7(1^5) * E_q^-$ & {$p^2$} & $\langle z\rangle$ & {$E_q^-\times C_p^2$} & {$C_p^{b_q}$} & $\langle z\rangle$ & $\langle z\rangle$ & no & {no} \\
$T_{22}(q)$ & $p^{2q+5}$ & $\Phi_7(2111)c * E_q^+$ & {$p^2$} & $\langle z\rangle$ & {$(E_q^+*C_{p^2})\times C_p$} & {$C_p^{b_q}$} & $\langle z\rangle$ & $\langle z\rangle$ & no & {no} \\
\bottomrule
\end{tabular}}\par\smallskip\noindent {The last column refers to $c$-capability for every $c\ge1$.}}
\end{minipage}\par\smallskip

\par\medskip\Needspace{4\baselineskip}
{\textbf{Organization of the paper.} After establishing the preliminary results in Section~\ref{sec:preliminaries}, we examine the relevant stem groups of small orders in Section~\ref{sec:families}. These results are then used in Section~\ref{sec:main-proofs} to establish the classification and enumeration of stem and nonstem groups. In Section~\ref{sec:capability}, we turn to capability, $c$-capability, epicenters, and Schur multipliers. Finally, Section~\ref{sec:computations} provides computational verification of the theoretical results, with the corresponding GAP programs collected in Appendix~\ref{app:gap}.}

}

\section{Preliminaries}\label{sec:preliminaries}

{The preliminary tools consist of commutator identities, structural decompositions of extraspecial and generalized extraspecial $p$-groups, properties of exterior squares, and reductions by isoclinism.}

By the Burnside basis theorem~\cite[Theorem~5.3.2]{robinson1996}, a finite $p$-group $G$ satisfies $\Phi(G)=G^p\gamma_2(G)$, and lifts of a basis of $G/\Phi(G)$ generate $G$. If $N\unlhd G$, then $\gamma_i(G/N)=\gamma_i(G)N/N$ for every $i\ge1$. With the commutator convention of Section~1, the identities
\[
[xy,z]=[x,z]^y[y,z],\qquad [x,yz]=[x,z][x,y]^z
\]
hold in every group (see~\cite[5.1.5]{robinson1996}). In particular, in a group of nilpotency class at most three, iteration gives, for $n\ge0$,
\[
[x^n,y]=[x,y]^n[x,y,x]^{\binom n2},\qquad
[x,y^n]=[x,y]^n[x,y,y]^{\binom n2}.
\]

Baer's characterization of capable nontrivial finite abelian $p$-groups is recalled below; see~\cite{baer1938} and~\cite[Corollary~7.4]{beyl1979}.

\begin{lem}\label{lem:baer}
Let $G \cong C_{p^{m_1}} \times \cdots \times C_{p^{m_k}}$, where $k\ge1$ and $m_1 \ge \cdots \ge m_k \ge 1$. Then $G$ is capable if and only if $k \ge 2$ and $m_1 = m_2$.
\end{lem}

An extraspecial $p$-group $E$ satisfies $Z(E)=\gamma_2(E)=\Phi(E)\cong C_p$. For odd $p$, their two types are distinguished by the exponent; see~\cite[Theorem~5.3.8 and Exercises~5.3.6--5.3.7, p.~146]{robinson1996}.

\begin{lem}\label{lem:extraspecial-pres}
Let $p$ be an odd prime and $q\ge1$. The extraspecial $p$-groups of order $p^{2q+1}$ have presentations
\begin{align*}
E_q^+ &\cong \langle x_1,y_1,\ldots,x_q,y_q,z \mid [x_i,y_i]=z,\ x_i^p=y_i^p=z^p=1\ (1\le i\le q)\rangle,\\
E_q^- &\cong \langle x_1,y_1,\ldots,x_q,y_q,z \mid [x_i,y_i]=z,\ x_1^p=z,\ \\[-2pt]
&\hspace{5.2em}x_j^p=1\ (2\le j\le q),\ y_i^p=z^p=1\ (1\le i\le q)\rangle,
\end{align*}
{where all unlisted commutators among the generators are trivial. In each group, $z$ is central of order $p$, and the images of $x_i,y_i$ ($1\le i\le q$) form a basis of $E_q^\pm/\langle z\rangle$ over $\mathbb F_p$. Thus $\exp(E_q^+)=p$ and $\exp(E_q^-)=p^2$; in the latter presentation $x_1^p=z$ is the only nontrivial generator power.}
\end{lem}

We use both the internal and external descriptions of central products.

\begin{defn}\label{def:central-prod}
A group $G$ is an internal \emph{central product} of subgroups $H$ and $K$, written $G=H*K$, if $G=HK$ and $[H,K]=1$. In this case $H$ and $K$ are normal in $G$ and $H\cap K\le Z(G)$, since every element of the intersection commutes with both factors.

For groups $H,K$ with central subgroups $D_H\le Z(H)$ and $D_K\le Z(K)$ and an isomorphism $\varphi:D_H\to D_K$, the corresponding external central product is
\[
H*K=(H\times K)/\{(d,\varphi(d)^{-1}):d\in D_H\}.
\]
The images of $H$ and $K$ embed in this quotient and intersect in the identified central subgroup. For finite groups, $|H*K|=|H||K|/|D_H|$. In the internal description the denominator is $|H\cap K|$. The central subgroups to be identified will be specified in each application.
\end{defn}

The notion of a generalized extraspecial group extends that of an extraspecial group; we use the definition in~\cite[Definition~3.1]{stancu2002}.

\begin{defn}\label{def:gen-extra}
A finite $p$-group $G$ is called \emph{generalized extraspecial} if $\Phi(G)=\gamma_2(G)\cong C_p$.
\end{defn}
Since conjugation on $\gamma_2(G)$ induces a homomorphism from a $p$-group into $\operatorname{Aut}(C_p)$, a group of order $p-1$, we have $\gamma_2(G)\le Z(G)$. Thus $\cl(G)=2$. $G^p\le\Phi(G)=\gamma_2(G)$, so $\exp(G)$ divides $p^2$.

Stancu's decomposition~\cite[Lemma~3.2]{stancu2002} yields the following normal forms.

\begin{cor}\label{cor:gen-extra-struct}
Let $p$ be an odd prime and let $G$ be a generalized
extraspecial $p$-group of order $p^n$. Then $G$ is
isomorphic to exactly one of the following groups.
\begin{itemize}
\item[$(i)$]
$E\times C_p^{n-2q-1},$
where $q\geq 1$, $n\geq 2q+1$,
$E\in\{E_q^+,E_q^-\}$, and $\exp(Z(G))=p$.
\item[$(ii)$]
$(E_q^+*K)\times C_p^{n-2q-2},$
where $q\geq 1$, $n\geq 2q+2$, $K\cong C_{p^2}$,
$\exp(Z(G))=p^2$, and, under the internal
identification,
$E_q^+\cap K=\gamma_2(E_q^+)=K^p.$
\end{itemize}
\end{cor}

\begin{proof}
By Stancu's decomposition
\cite[Lemma~3.2]{stancu2002}, a finite generalized
extraspecial $p$-group is a direct product of an
elementary abelian group and either an extraspecial
group or the central product of an extraspecial group
with a cyclic group of order $p^2$.

\medskip
\noindent
\textup{(i)} Suppose that $\exp(Z(G))=p$.
By the above decomposition and
Lemma~\ref{lem:extraspecial-pres}, we have
$G\cong E\times A,$
where $E\in\{E_q^+,E_q^-\}$ for some $q\geq 1$
and $A$ is elementary abelian.
Since $|E|=p^{2q+1}$ and $|G|=p^n$, it follows that
$n\geq 2q+1$ and
$A\cong C_p^{n-2q-1}.$
Moreover, $Z(E)\cong C_p$, so
$\exp(Z(E\times A))=p$.
\\
\medskip
\noindent
\textup{(ii)} Suppose that $\exp(Z(G))=p^2$.
By Stancu's decomposition and
Lemma~\ref{lem:extraspecial-pres}, we have
$G\cong(E*K)\times A,$
where $E\in\{E_q^+,E_q^-\}$ for some $q\geq 1$,
$K\cong C_{p^2}$, $A$ is elementary abelian, and
$E\cap K=\gamma_2(E)=K^p.$
If $E=E_q^-$, choose generators as in
Lemma~\ref{lem:extraspecial-pres}, with
$x_1^p=z$ and all other noncentral generators
having order $p$. Write $K=\langle k\rangle$,
where $k^p=z$. Replacing $x_1$ by $x_1k^{-1}$
preserves the commutator relations and gives
$(x_1k^{-1})^p=x_1^pk^{-p}=1.$
The new generators still generate the original product, since $x_1=(x_1k^{-1})k$, and satisfy the defining relations of $E_q^+*K$. They therefore induce an epimorphism from $E_q^+*K$ onto $E_q^-*K$. Both products have order $p^{2q+2}$ by Definition~\ref{def:central-prod}, so this is an isomorphism. Consequently,
$E_q^-*K\cong E_q^+*K.$
Thus $E$ may be chosen to be $E_q^+$.
By Definition~\ref{def:central-prod}, we have \[
|E_q^+*K|
=\frac{|E_q^+||K|}{|E_q^+\cap K|}
=p^{2q+2}.
\]
Hence $n\geq 2q+2$ and
$A\cong C_p^{n-2q-2}.$
Moreover, since $Z(E_q^+)=E_q^+\cap K$,
we have $Z(E_q^+*K)=K$, and therefore
$\exp(Z(G))=p^2$.

Finally, in both cases $|G:Z(G)|=p^{2q}$,
so $q$ is uniquely determined by $G$.
The two cases are distinguished by $\exp(Z(G))$,
while the two possibilities in part~(i) are
distinguished by $\exp(G)$.
\end{proof}

The capability of generalized extraspecial groups was studied by Niroomand and Parvizi~\cite{niroomand2013}. The following characterization follows from Kaheni, Hatamian, and Kayvanfar~\cite[Theorem~3.1]{kaheni2014}; the extraspecial case is due to Beyl, Felgner, and Schmid~\cite[Corollary~8.2]{beyl1979}.

\begin{lem}\label{lem:gen-extra-cap}
Let $G$ be a generalized extraspecial $p$-group of order $p^n$. Then $G$ is capable if and only if $G\cong E_1^+\times C_p^{n-3}$ for odd $p$, or $G\cong D_8\times C_2^{n-3}$ for $p=2$, where $D_8$ is the dihedral group of order $8$.
\end{lem}

By Ellis~\cite[Section~4, p.~254]{ellis1995}, the epicenter and the exterior center coincide:
\[
Z^*(G)=Z^\wedge(G).
\]
A group is called \emph{unicentral} if $Z^*(G)=Z(G)$. The nonabelian exterior square $G\wedge G$ is generated by symbols $g\wedge h$ ($g,h\in G$); for the defining relations, see~\cite{brown1987a,brown1987b,ellis1995}. The conjugation action of $G$ on $G\wedge G$ is given by $(g\wedge h)^k=g^k\wedge h^k$. We have the following central exact sequence~\cite[Section~2]{moravec2012}:
\[
1\longrightarrow \mathcal{M}(G)\longrightarrow G\wedge G\xrightarrow{\kappa}\gamma_2(G)\longrightarrow1,
\qquad \kappa(g\wedge h)=[g,h].
\]
For a free presentation $G=F/R$, the canonical model
\[
G\wedge G\cong\gamma_2(F)/[R,F]
\]
identifies $g\wedge h$ with the commutator of arbitrary lifts in $F/[R,F]$; see~\cite{blyth2010,brown1987a} and~\cite[Section~2]{moravec2012}. In particular, if $[g,h]=1$, the commutator of the lifts is central, so $g^n\wedge h=(g\wedge h)^n=g\wedge h^n$ for every $n\in\mathbb Z$. Also, $[g\wedge h,g'\wedge h']=[g,h]\wedge[g',h']$ in this model. These identities are useful for the exterior square checks in Appendix~\ref{app:gap}.

The following direct product property is related to~\cite[Proposition~3.2]{shahriari1987}. We give a direct proof.

\begin{prop}\label{prop:cap-direct-prod}
Let $G=H\times K$ be a finite group, and identify $H$ with its
natural image in $G$. Then
$Z^*(G)\cap\gamma_2(H)=Z^*(H)\cap\gamma_2(H).$
In particular, if $G$ is capable, then
$Z^*(H)\cap\gamma_2(H)=1$.
\end{prop}

\begin{proof}
Let $\pi:G\to H$ be the natural projection. For
$u\in Z^\wedge(G)\cap H$ and $h\in H$, we have
$u\wedge h=1$ in $G\wedge G$. Applying the induced
homomorphism
$\pi\wedge\pi:G\wedge G\to H\wedge H$ yields
$u\wedge h=1$ in $H\wedge H$. Thus $u\in Z^\wedge(H)$.
Since $Z^\wedge(G)=Z^*(G)$ and $Z^\wedge(H)=Z^*(H)$,
we obtain
\[
Z^*(G)\cap\gamma_2(H)
\le Z^*(H)\cap\gamma_2(H).
\]

{
Conversely, let $u\in Z^*(H)\cap\gamma_2(H)$ and let $\varphi:E\to G$ be any central extension with kernel $A$. Put $E_H=\varphi^{-1}(H)$ and $E_K=\varphi^{-1}(K)$, so $E=E_HE_K$. Choose a lift $\tilde u\in\gamma_2(E_H)$ of $u$. Since $u\in Z^*(H)$ and $E_H\to H$ is a central extension, $u$ has a central lift by the characterization of the epicenter~\cite{beyl1979}; since $A$ is central, $\tilde u\in Z(E_H)$ as well. For every $e\in E_K$, the map $x\mapsto[x,e]$ from $E_H$ to $A$ is a homomorphism, since $[E_H,E_K]\le A\le Z(E)$. It therefore vanishes on $\gamma_2(E_H)$, giving $[\tilde u,e]=1$. Thus $\tilde u\in Z(E)$, and $u\in\varphi(Z(E))$. As $\varphi$ was arbitrary, $u\in Z^*(G)\cap\gamma_2(H)$.
}
The final assertion follows from the equality.
\end{proof}

{The next corollary shows that overlapping derived subgroups of the two factors of a central product lie in its epicenter.}

\begin{cor}\label{lem:central-prod-epicenter}
Let $G$ be a finite $p$-group such that $G=HK$ and
$[H,K]=1$. Then
\[
\gamma_2(H)\cap\gamma_2(K)\leq Z^*(G).
\]
In particular, if $\gamma_2(H)\cap\gamma_2(K)\neq1$,
then $G$ is not capable.
\end{cor}

\begin{proof}
Put $N=Z^*(G)$ and write $\overline G=G/N$, $\overline H=HN/N$ and $\overline K=KN/N$. Then $\overline G=\overline H\,\overline K$ and $[\overline H,\overline K]=1$. Since $\overline G$ is capable, \cite[Proposition~1]{heineken1996} gives $\gamma_2(\overline H)\cap\gamma_2(\overline K)=1$. The image of $\gamma_2(H)\cap\gamma_2(K)$ lies in this intersection, so
$\gamma_2(H)\cap\gamma_2(K)\leq N=Z^*(G).$
The final assertion follows immediately.
\end{proof}

{The next lemma places the epicenter inside the derived subgroup when the abelianization is capable.}

\begin{lem}\label{lem:epi-in-derived}
Let $G$ be a group. If $G^{\mathrm{ab}}$ is capable, then
$Z^*(G)\leq\gamma_2(G)$.
\end{lem}

\begin{proof}
Since $\gamma_2(G)\unlhd G$ and
$G/\gamma_2(G)$ is capable, by the characterization
of the epicenter in \cite[Corollary~2.2]{beyl1979},
we have $Z^*(G)\leq\gamma_2(G)$
(see also~\cite[proof of Theorem~3.10]{parvizi2012}).
\end{proof}

Two groups $G$ and $H$ are \emph{isoclinic} (Hall~\cite{hall1940}), written $G\sim H$, if there are isomorphisms $\alpha:G/Z(G)\to H/Z(H)$ and $\beta:\gamma_2(G)\to\gamma_2(H)$ satisfying $\beta([g_1,g_2])=[h_1,h_2]$ whenever $\alpha(g_iZ(G))=h_iZ(H)$ for $i=1,2$. The following consequence of the existence theorem for stem groups~\cite{hall1940,hekster1986} will be used for finite $p$-groups.

\begin{cor}\label{cor:stem-exists}
Let $G$ be a finite $p$-group. Then there exists a finite
stem $p$-group $T$ such that $G\sim T$.
\end{cor}

\begin{proof}
By \cite[Theorem~6.3]{hekster1986}, applied with $n=1$,
there exists a finite stem group $T$ such that $G\sim T$.
Since 
$T/Z(T)\cong G/Z(G),$ $
\gamma_2(T)\cong\gamma_2(G),$
and $Z(T)\leq\gamma_2(T)$, both $T/Z(T)$ and $Z(T)$
are finite $p$-groups. Hence $T$ is a finite $p$-group.
\end{proof}

Isoclinic groups need not have the same element orders or be isomorphic.

A $p$-group of order $p^m$ ($m\ge3$) is of maximal class if its nilpotency class is $m-1$. The following properties are used in Section~\ref{sec:main-proofs}; see Blackburn~\cite[Section~2, Lemma~2.2]{blackburn1958} and~\cite{berkovich2008}.

\begin{lem}\label{lem:max-class}
Let $G$ be a $p$-group of maximal class of order $p^m$ with $m\ge3$. Then $|G^{\mathrm{ab}}|=p^2$, $|Z(G)|=p$, and $Z_i(G)=\gamma_{m-i}(G)$ for $1\le i\le m-1$. Every nonabelian quotient of $G$ is also of maximal class.
\end{lem}

For odd primes, an elementary abelian abelianization rules out a cyclic derived subgroup of order $p^2$ in groups of nilpotency class three.
\begin{prop}
\label{lem:derived-elementary}
\label{prop:stem-center}
Let $p$ be an odd prime and let $G$ be a finite $p$-group
of nilpotency class three such that $G^{\mathrm{ab}}$
is elementary abelian and $|\gamma_2(G)|=p^2$.
Then the following statements hold.
\begin{enumerate}[label=\textup{(\roman*)}]
\item $\gamma_2(G)\cong C_p\times C_p$.
\item If $G$ is a stem group, then
$Z(G)=\gamma_3(G)\cong C_p$.
\end{enumerate}
\end{prop}

\begin{proof}
\textup{(i)} 
Put $D=\gamma_2(G)$ and suppose that $D$
is cyclic. Since $\operatorname{cl}(G)=3$, we have
$|\gamma_3(G)|=p$. Let $C=C_G(D)$. The action of $G$
on $D$ by conjugation induces a nontrivial $p$-subgroup
of $\operatorname{Aut}(D)$, which has order $p(p-1)$.
Hence $|G:C|=p$.

For any $x\in G$ and $y\in C$, we have $x^p\in D$
because $G^{\mathrm{ab}}$ is elementary abelian.
Thus $[x^p,y]=1$. By the commutator identity for groups of class three,
\[
1=[x^p,y]
 =[x,y]^p[x,y,x]^{\binom{p}{2}}
 =[x,y]^p,
\]
since $[x,y,x]\in\gamma_3(G)$ and
$p\mid\binom{p}{2}$. As $D$ is cyclic of order $p^2$,
it follows that $[x,y]\in D^p$. Consequently,
$[G,C]\leq D^p$.

Since $D^p$ is normal in $G$ and $D^p\leq C$,
the subgroup $C/D^p$ is central in $G/D^p$.
$G/C$ is cyclic, and hence $G/D^p$ is abelian.
It follows that $D\leq D^p$, a contradiction.
Therefore $\gamma_2(G)\cong C_p\times C_p$.

\medskip
\noindent
\textup{(ii)} Since $G$ has nilpotency class three and
is a stem group, we have 
$1\neq\gamma_3(G)\leq Z(G)\leq\gamma_2(G).$
Moreover, $\gamma_3(G)=[\gamma_2(G),G]\neq1$ implies
that $\gamma_2(G)\nleq Z(G)$. Thus 
$1\neq\gamma_3(G)\leq Z(G)<\gamma_2(G).$
Since $|\gamma_2(G)|=p^2$, it follows that
$Z(G)=\gamma_3(G)\cong C_p$.
\end{proof}

The following lemma establishes centrality of $p$th powers and, for $p\ge5$, the homomorphism property of the $p$th power map.
\begin{lem}\label{lem:power-map}
Let $p$ be an odd prime and let $G$ be a finite
$p$-group with $\cl(G)\leq 3$ and
$\exp(\gamma_2(G))=p$. Then the following statements hold.
\begin{itemize}
\item[$(i)$] $x^p\in Z(G)$ for all $x\in G$.

\item[$(ii)$] If, moreover, $p\geq 5$, then the map
$x\mapsto x^p$ is a homomorphism from $G$ to $Z(G)$
whose kernel contains $\gamma_2(G)$.

\item[$(iii)$] If $G$ is a stem group, then
$G^p\leq Z(G)\leq\gamma_2(G)$ and $G^{\mathrm{ab}}$
is elementary abelian.
\end{itemize}
\end{lem}

\begin{proof}
\textup{(i)} Let $x,y\in G$. Since $\cl(G)\leq 3$,
the standard commutator identity
(see~\cite{hall1934,huppert1967}) gives
\[
[x^p,y]=[x,y]^p[x,y,x]^{\binom{p}{2}}.
\]
As $\exp(\gamma_2(G))=p$ and $p$ is odd, we have
$[x,y]^p=1$ and
$[x,y,x]^{\binom{p}{2}}=1$.
Hence $[x^p,y]=1$, and therefore $x^p\in Z(G)$.

\medskip
\noindent
\textup{(ii)} Suppose that $p\geq 5$. Since
$\cl(G)\leq 3<p$, the group $G$ is regular by
Hall's theorem~\cite{hall1934,huppert1967}
(see also~\cite[Theorem~2.14(i)]{williams2021}).
Thus, for any $x,y\in G$, 
$x^py^p=(xy)^pu$
for some $u\in\gamma_2(\langle x,y\rangle)^p$.
Since $\exp(\gamma_2(G))=p$, we have $u=1$,
and hence
$(xy)^p=x^py^p.$
By part~(i), the map $x\mapsto x^p$ is a
homomorphism from $G$ to $Z(G)$.
$\exp(\gamma_2(G))=p$ implies that
its kernel contains $\gamma_2(G)$.

\medskip
\noindent
\textup{(iii)} If $G$ is a stem group, then
by part~(i),
$G^p\leq Z(G)\leq\gamma_2(G).$
Consequently, $G^{\mathrm{ab}}$ is elementary abelian.
\end{proof}

{\noindent\textbf{Example (the prime $3$).} Let $V=\langle b,c,z\rangle\cong C_3^3$ and let $a$ generate a cyclic group of order $3$, acting by $b^a=bc$, $c^a=cz$, and $z^a=z$. The action is $I+N$ on the three-dimensional vector space, where $N^3=0$ and $N^2\ne0$; thus $(I+N)^3=I$. The semidirect product $G=V\rtimes\langle a\rangle$ has order $3^4$, with $\gamma_2(G)=\langle c,z\rangle\cong C_3^2$, $\gamma_3(G)=\langle z\rangle$ and $\gamma_4(G)=1$. In particular, $G^{\mathrm{ab}}\cong C_3^2$. Although $a^3=b^3=1$, we have
\[
(ba)^3=b\,b^{a^{-1}}b^{a^{-2}}=b(bc^2z)(bc)=z\ne1.
\]
Consequently the cubing map is not a homomorphism. This shows that the prime restriction in Lemma~\ref{lem:power-map}(ii) cannot simply be dropped; it does not assert that all the subsequent classification conclusions fail for $p=3$.}

The following proposition determines the central quotient, the order of isoclinic stem groups, and the possible exponents.

\begin{prop}
\label{thm:stem-quotient}
\label{prop:general-quotient}
Let $p$ be an odd prime and let $G$ be a finite $p$-group
of nilpotency class three such that $G^{\mathrm{ab}}$
is elementary abelian and
$\gamma_2(G)\cong C_p\times C_p$.
Write $|G|=p^n$, $|Z(G)|=p^m$, and $s=n-m+1$.
Then the following statements hold.
\begin{itemize}
\item[$(i)$]
$Z(G)\cap\gamma_2(G)=\gamma_3(G)\cong C_p$.
In particular, if $G$ is a stem group, then
$Z(G)=\gamma_3(G)$ and $s=n$.

\item[$(ii)$]
Every finite stem $p$-group isoclinic to $G$ has
order $p^s$.

\item[$(iii)$]
$G/Z(G)\cong E_1^+\times C_p^{s-4}$.

\item[$(iv)$]
$G^p\leq Z(G)\cap\gamma_2(G)=\gamma_3(G)$
and $\exp(G)\leq p^2$.
Moreover, if $\exp(G)=p^2$, then
$G^p=\gamma_3(G)\cong C_p$.

\item[$(v)$] $Z(G/\gamma_3(G))=Z_2(G)/\gamma_3(G)$,
$|G:Z_2(G)|=p^2$, and
$G/\gamma_3(G)\cong E_1^+\times C_p^{n-4}$.
\end{itemize}
\end{prop}
\begin{proof}
\textup{(i)} Since $\cl(G)=3$, we have
\[
1\neq\gamma_3(G)
\leq Z(G)\cap\gamma_2(G)
<\gamma_2(G).
\]
As $|\gamma_2(G)|=p^2$, it follows that
$Z(G)\cap\gamma_2(G)=\gamma_3(G)\cong C_p.$
If $G$ is a stem group, then $Z(G)\leq\gamma_2(G)$,
and hence $Z(G)=\gamma_3(G)$.
Thus $m=1$ and $s=n$.

\medskip
\noindent
\textup{(ii)} By Corollary~\ref{cor:stem-exists},
there exists a finite stem $p$-group isoclinic to $G$.
Let $T$ be any such group. By isoclinism,
$T/Z(T)\cong G/Z(G) $ and $
\gamma_2(T)\cong\gamma_2(G)\cong C_p\times C_p.$
Since $G/Z(G)$ has nilpotency class two, so does
$T/Z(T)$, and hence $\cl(T)=3$.
By Lemma~\ref{lem:power-map}(iii),
$T^{\mathrm{ab}}$ is elementary abelian.
It follows from Proposition~\ref{prop:stem-center}(ii)
that $Z(T)=\gamma_3(T)\cong C_p$.
Consequently,
$|T|=|T/Z(T)|\,|Z(T)|
=p^{n-m+1}=p^s.$

\medskip
\noindent
\textup{(iii)} Put $Q=G/Z(G)$. Since
$G^{\mathrm{ab}}$ is elementary abelian, we have
$\Phi(G)=\gamma_2(G)$. Thus, by part~(i),
\[
\Phi(Q)
=\frac{\Phi(G)Z(G)}{Z(G)}
=\frac{\gamma_2(G)Z(G)}{Z(G)}
=\gamma_2(Q)\cong C_p.
\]
Hence $Q$ is a generalized extraspecial $p$-group.
Since $Q$ is capable, Corollary~\ref{cor:gen-extra-struct}
and Lemma~\ref{lem:gen-extra-cap} yield
$Q\cong E_1^+\times C_p^{s-4},$
as $|Q|=p^{n-m}=p^{s-1}$.

\medskip
\noindent
\textup{(iv)} By Lemma~\ref{lem:power-map}(i),
$G^p\leq Z(G)$. Moreover, since $G^{\mathrm{ab}}$
is elementary abelian, $G^p\leq\gamma_2(G)$.
Hence, by part~(i),
\[
G^p\leq Z(G)\cap\gamma_2(G)
=\gamma_3(G)\cong C_p,
\]
which implies that $\exp(G)\leq p^2$.
If $\exp(G)=p^2$, then $G^p\neq1$, and therefore
$G^p=\gamma_3(G)\cong C_p$.

\medskip
\noindent
\textup{(v)} By part~(i), since every commutator lies in $\gamma_2(G)$, we have $[x,G]\le Z(G)$ if and only if $[x,G]\le\gamma_3(G)$. Thus $Z(G/\gamma_3(G))=Z_2(G)/\gamma_3(G)$. Part~(iii) gives $|G:Z_2(G)|=|G/Z(G):Z(G/Z(G))|=p^2$. Set $Q=G/\gamma_3(G)$. By part~(iv), $Q$ has exponent $p$, and its derived subgroup has order $p$. In particular, $\Phi(Q)=\gamma_2(Q)\cong C_p$, so Corollary~\ref{cor:gen-extra-struct} applies. Since $Q$ has exponent $p$ and $|Q:Z(Q)|=p^2$, its extraspecial factor must be $E_1^+$. As $|Q|=p^{n-1}$, we obtain $Q\cong E_1^+\times C_p^{n-4}$.
\end{proof}
The elementary abelian abelianization hypothesis cannot be omitted for {nonstem} groups, as the following example shows.

\begin{ex}\label{ex:nonstem-ab}
Consider the group
\[
G = \langle \alpha, \alpha_1, \alpha_2, \alpha_3 \mid [\alpha_i, \alpha] = \alpha_{i+1},\; \alpha^{p^3} = \alpha_1^p = \alpha_{i+1}^p = 1 \; (i = 1, 2) \rangle,
\]
where all other commutators of pairs of generators are trivial. Thus $G = M \rtimes \langle \alpha \rangle$, where $M = \langle \alpha_1, \alpha_2, \alpha_3 \rangle \cong C_p^3$ and $\langle \alpha \rangle \cong C_{p^3}$ acts on $M$ through the automorphism $\alpha_1 \mapsto \alpha_1 \alpha_2$, $\alpha_2 \mapsto \alpha_2 \alpha_3$, $\alpha_3 \mapsto \alpha_3$, which has order $p$ because $p \ge 3$. Hence $|G| = p^6$ (and $G$ lies in the isoclinism family $\Phi_3$). Here $\cl(G) = 3$ and $\gamma_2(G) = \langle \alpha_2, \alpha_3 \rangle \cong C_p\times C_p$. The element $\alpha^p$ is central but does not belong to $\gamma_2(G)$, so $G$ is not stem. Since $\gamma_2(G) \le M$ and $M \cap \langle \alpha \rangle = 1$, the element $\alpha \gamma_2(G)$ has order $p^3$ in $G^{\mathrm{ab}}$, so $G^{\mathrm{ab}}$ is not elementary abelian.
\end{ex}

The exponent of the center determines its structure in the following proposition.

\begin{prop}\label{prop:center-struct}
Let $p$ be an odd prime and let $G$ be a finite $p$-group
of nilpotency class three such that $G^{\mathrm{ab}}$
is elementary abelian, $\gamma_2(G)\cong C_p\times C_p$,
and $|Z(G)|=p^m$. Then exactly one of the following
holds.
\begin{itemize}
\item[$(i)$] If $\exp(Z(G))=p$, then
$Z(G)=\gamma_3(G)\times A,$
where $A\cong C_p^{m-1}$.
\item[$(ii)$] If $\exp(Z(G))=p^2$, then
$Z(G)=K\times A,$
where $m\geq 2$, $A\cong C_p^{m-2}$, $K\cong C_{p^2}$,
and
\[
K^p=K\cap\gamma_2(G)=\gamma_3(G)\cong C_p.
\]
\end{itemize}
\end{prop}

\begin{proof}
By parts~(i) and~(iv) of Proposition~\ref{prop:general-quotient}, we have
$Z(G)\cap\gamma_2(G)=\gamma_3(G)\cong C_p$
and $Z(G)^p\leq G^p\leq\gamma_3(G)$.
Consequently, $\exp(Z(G))\leq p^2$.

\medskip
\noindent
\textup{(i)} Suppose that $\exp(Z(G))=p$.
Then $Z(G)$ is elementary abelian of order $p^m$.
Since $\gamma_3(G)$ has order $p$, it admits a
complement $A$ in $Z(G)$. Hence
$Z(G)=\gamma_3(G)\times A,$
where $A\cong C_p^{m-1}$.

\medskip
\noindent
\textup{(ii)} Suppose that $\exp(Z(G))=p^2$.
Since $1\neq Z(G)^p\leq\gamma_3(G)$, we have
$Z(G)^p=\gamma_3(G)\cong C_p.$
By the fundamental theorem of finite abelian groups,
$Z(G)$ is a direct product of cyclic groups.
As $\exp(Z(G))=p^2$ and $|Z(G)^p|=p$, exactly one
cyclic factor has order $p^2$, while all the remaining
factors have order $p$. Consequently,
$Z(G)=K\times A,$
where $K\cong C_{p^2}$ and $A\cong C_p^{m-2}$.
Moreover,
$K^p=Z(G)^p=\gamma_3(G).$
Since
\[
\gamma_3(G)=K^p\leq K\cap\gamma_2(G)
\leq Z(G)\cap\gamma_2(G)=\gamma_3(G),
\]
it follows that
$K^p=K\cap\gamma_2(G)=\gamma_3(G)\cong C_p.$

\end{proof}

Proposition~\ref{prop:center-struct} yields the following decomposition into a stem subgroup and abelian factors.

\begin{thm}\label{thm:decomp}
Let $p$ be an odd prime, and let $G$ be a finite $p$-group
of nilpotency class three such that $G^{\mathrm{ab}}$ is
elementary abelian, $\gamma_2(G)\cong C_p\times C_p$,
and $|Z(G)|=p^m$. Then the following statements hold.
\begin{enumerate}[label=\textup{(\roman*)}]
\item If $Z(G)$ is elementary abelian, then
$G\cong T\times C_p^{m-1}$.

\item If $\exp(Z(G))=p^2$, then
$G\cong(T*K)\times C_p^{m-2}$, where $K\cong C_{p^2}$
and $T*K$ is a central product with
$T\cap K=Z(T)=K^p$.
\end{enumerate}
In both cases, $T$ can be chosen as a stem subgroup of $G$
with $\gamma_2(T)=\gamma_2(G)$ and
\[
Z(T)=\gamma_3(T)=\gamma_3(G)
=Z(G)\cap\gamma_2(G)\cong C_p.
\]
In case~(ii), we also have
$\gamma_2(G)\cap K=\gamma_3(G)$.
\end{thm}

\begin{proof}
Put $D=\gamma_2(G)$ and
$C=Z(G)\cap D=\gamma_3(G)\cong C_p$
by Proposition~\ref{prop:general-quotient}(i).
First, suppose that $B\leq Z(G)$ is elementary abelian
and $B\cap D=1$. Since $G/D$ is elementary abelian,
there exists a complement $P/D$ to $BD/D$ in $G/D$.
Thus $G=PB$ and $P\cap B\leq D\cap B=1$.
As $B$ is central, we obtain $G=P\times B$.
In particular, $\gamma_i(P)=\gamma_i(G)$ for all
$i\geq2$, and $Z(G)=Z(P)\times B$.

\textup{(i)} Suppose that $Z(G)$ is elementary abelian.
By Proposition~\ref{prop:center-struct}(i),
$Z(G)=C\times A$, where $A\cong C_p^{m-1}$.
Since $A\cap D=1$, the preceding argument gives
$G=T\times A$ with $\gamma_2(T)=D$ and
$Z(G)=Z(T)\times A$. As $C\leq D\leq T$, we have
$Z(T)=T\cap Z(G)=T\cap(C\times A)=C.$
Moreover, $\gamma_3(T)=\gamma_3(G)=C$.
Hence $Z(T)\leq\gamma_2(T)$, so $T$ is a stem group
and $G\cong T\times C_p^{m-1}$.

\textup{(ii)} Suppose that $\exp(Z(G))=p^2$.
By Proposition~\ref{prop:center-struct}(ii),
$Z(G)=K\times A$, where $K\cong C_{p^2}$,
$A\cong C_p^{m-2}$ and $K\cap D=K^p=C$.
In particular, $A\cap D=1$.

Since $Z(G)\cap D=C\leq K$ and $A\cap K=1$,
we have $A\cap KD=1$. Consequently,
$AD/D\cap KD/D=1$ in $G/D$.
Thus a complement $P/D$ to $AD/D$ in $G/D$
can be chosen to contain $KD/D$.
By the preceding argument, $G=P\times A$,
$\gamma_2(P)=D$ and $\gamma_3(P)=C$.
Since $K\leq P$ and $P\cap A=1$, we also have
$Z(P)=P\cap Z(G)=K$.

Now $KD/D$ is a subgroup of order $p$ in the
elementary abelian group $P/D$. Let $T/D$ be a
complement to $KD/D$ in $P/D$. Then $P=TK$ and
$T\cap K=D\cap K=C$. Since $K\leq Z(P)$,
we have $[T,K]=1$, and hence $P=T*K$.
Furthermore, the centrality of $K$ yields
$\gamma_i(T)=\gamma_i(P)$ for all $i\geq2$ and
$Z(T)=T\cap Z(P)=T\cap K=C.$
Therefore,
\[
\gamma_2(T)=\gamma_2(G),\qquad
Z(T)=\gamma_3(T)=\gamma_3(G)=K^p=C.
\]
Thus $T$ is a stem group and
$G\cong(T*K)\times C_p^{m-2}$.

\end{proof}

The following theorem reduces capability to that of an isoclinic stem factor.

\begin{thm}\label{thm:cap-reduction}
Let $p$ be an odd prime, and let $G$ be a finite $p$-group such that $\cl(G) = 3$, $G^{\mathrm{ab}}$ is elementary abelian, and $\gamma_2(G)\cong C_p\times C_p$. Then $G$ is capable if and only if $G \cong T \times A$, where $T$ is a capable stem $p$-group with $T \sim G$ and $Z(T) = \gamma_3(G) = Z(G) \cap \gamma_2(G) \cong C_p$, and $A$ is elementary abelian.
\end{thm}

\begin{proof}
Suppose that $G$ is capable. By~\cite[Proposition~1.2]{beyl1979}, $\exp(Z(G))$ divides $\exp(G^{\mathrm{ab}})=p$. Theorem~\ref{thm:decomp}(i) therefore gives an internal direct product $G=T\times A$, with the stated stem factor and center. Since $A$ is abelian, $T\sim G$. As $Z(T)\le\gamma_2(T)$, Proposition~\ref{prop:cap-direct-prod} gives $Z^*(T)=Z^*(G)\cap\gamma_2(T)=1$.

Conversely, suppose $G=T\times A$ with $T$ and $A$ as stated, identifying the factors with their natural images. The elementary abelian group $G^{\mathrm{ab}}$ has rank at least two, since $G$ is nonabelian. By Lemmas~\ref{lem:baer} and~\ref{lem:epi-in-derived}, $Z^*(G)\le\gamma_2(G)=\gamma_2(T)$. Hence Proposition~\ref{prop:cap-direct-prod} gives
$Z^*(G)=Z^*(T)\cap\gamma_2(T)=1.$
So, $G$ is capable.
\end{proof}

\section{Stem \texorpdfstring{$p$}{p}-groups in the isoclinism families \texorpdfstring{$\Phi_3$, $\Phi_7$, and $\Phi_{22}$}{Phi3, Phi7, and Phi22}}\label{sec:families}

We recall the presentations of the stem groups in James's families $\Phi_3$, $\Phi_7$, and $\Phi_{22}$~\cite[pp.~619--621, 632--633]{james1980}, determine their internal decompositions, and record the epicenters of the groups of orders $p^4$ and $p^5$. Throughout this section, $p\ge5$.

Table~\ref{tab:correspondences} relates James's labels~\cite{james1980} to the {classifications of groups of small orders} of Bagnera, Bender, and H\"older~\cite{bagnera1898,bender1927,holder1893} as represented by Girnat's presentations~\cite[Sections~6.4--6.5]{girnat2018}, and to the order-$p^6$ classification of Newman, O'Brien, and Vaughan-Lee~\cite{newman2004,newman2023}. The presentations in~\cite{newman2023} are listed for $p\ge7$ but also apply to $p=5$, apart from certain groups in $\Phi_{35},\ldots,\Phi_{39}$ (p.~2). The correction report~\cite{obrien2023}, which is not exhaustive, lists no errors in our three families for $p\ge5$. The generator changes are given below, and the SmallGroups identifications~\cite{besche2026} for $p=5,7$ are checked in Section~\ref{sec:computations}.

\par\noindent\begin{minipage}{\linewidth}
\noindent\textbf{Table description.} Correspondences for $p\ge5$ and $r\in\{1,\nu\}$. The order-$p^6$ labels of~\cite{newman2023} are listed for $p\ge7$. The order-$p^5$ correspondence depends on the square class of $-1$; the two square classes are labeled by the presentations in Theorem~\ref{thm:stem-class}. The row $G_{(22,4)}$ uses the power relation correction explained below. The SmallGroups identifiers for $p=5,7$ appear in Section~\ref{subsec:computational-identification}.\par\smallskip
\fulltablecaption{tab:correspondences}{Correspondence of James families and presentations~\cite{james1980,girnat2018,newman2023}}
{\small
\centering\adjustbox{max width=\linewidth}{%
\begin{tabular}{@{}lll@{}}
\toprule
Order & James~\cite{james1980} & Alternative label \\
\midrule
$p^4$ & $\Phi_3(1^4),\; \Phi_3(211)a,\; \Phi_3(211)b_1,\; \Phi_3(211)b_\nu$ & $G_7,\; G_8,\; G_9,\; G_{10}$~\cite[Sec.~6.4]{girnat2018} \\
\addlinespace[2pt]
$p^5$ & $\Phi_7(1^5),\; \Phi_7(2111)c,\; \Phi_7(2111)a$ & $G_{59},\; G_{60},\; G_{61}$~\cite[Theorem~6.5]{girnat2018} \\
 & $\Phi_7(2111)b_1,\; \Phi_7(2111)b_\nu$ & $G_{62},\;G_{63}$ (in either order; see below) \\
\addlinespace[2pt]
$p^6$ & $\Phi_{22}(1^6),\; \Phi_{22}(21^4)a,\; \Phi_{22}(21^4)b_r$ & $G_{(22,1)},\; G_{(22,2)},\; G_{(22,3r)}$~\cite[Table~1]{newman2023} \\
      & $\Phi_{22}(21^4)c,\; \Phi_{22}(21^4)d_r$ & $G_{(22,4)},\; G_{(22,5r)}$~\cite[Table~1]{newman2023} \\
\bottomrule
\end{tabular}}\par}
\end{minipage}\par\smallskip

In the following presentations, unlisted basic commutators are trivial. Power relations not specified either explicitly or through a collected power are also trivial. Following James~\cite{james1980}, for a commutator sequence $\alpha_{i+1},\ldots,\alpha_{i+p}$, we write
\[
\alpha_{i+1}^{(p)} = \alpha_{i+1}^p \alpha_{i+2}^{\binom{p}{2}} \cdots \alpha_{i+k}^{\binom{p}{k}} \cdots \alpha_{i+p}.
\]
Terms beyond the end of the commutator sequence are understood to be trivial. In the presentations of Theorem~\ref{thm:stem-class}, the generators $a,b,c_0,z$ correspond to $\alpha,\alpha_1,\alpha_2,\alpha_3$, respectively; the additional generator $d$ in the order-$p^5$ groups corresponds to $b$ or $b_1$ in James's notation. The stem $p$-groups of order $p^4$ in $\Phi_3$ are:
\begin{align*}
\Phi_3(211)a &= \langle \alpha, \alpha_1, \alpha_2, \alpha_3 \mid [\alpha_i, \alpha] = \alpha_{i+1},\; \alpha_3 = \alpha^p,\; \alpha_1^{(p)} = \alpha_{i+1}^p = 1 \; (i = 1, 2) \rangle, \\
\Phi_3(211)b_r &= \langle \alpha, \alpha_1, \alpha_2, \alpha_3 \mid [\alpha_i, \alpha] = \alpha_{i+1},\; \alpha_3^r = \alpha_1^{(p)},\; \alpha^p = \alpha_{i+1}^p = 1 \; (i = 1, 2) \rangle \\
&\qquad (r \in \{1, \nu\}), \\
\Phi_3(1^4) &= \langle \alpha, \alpha_1, \alpha_2, \alpha_3 \mid [\alpha_i, \alpha] = \alpha_{i+1},\; \alpha^p = \alpha_i^{(p)} = \alpha_3^p = 1 \; (i = 1, 2) \rangle.
\end{align*}
The stem $p$-groups of order $p^5$ in $\Phi_7$ are:
\begin{align*}
\Phi_7(2111)a &= \langle \alpha, \alpha_1, \alpha_2, \alpha_3, b \mid [\alpha_i, \alpha] = \alpha_{i+1},\; [\alpha_1, b] = \alpha_3 = \alpha^p, \\
&\qquad \alpha_1^{(p)} = \alpha_{i+1}^p = b^p = 1 \; (i = 1, 2) \rangle, \\
\Phi_7(2111)b_r &= \langle \alpha, \alpha_1, \alpha_2, \alpha_3, b \mid [\alpha_i, \alpha] = \alpha_{i+1},\; [\alpha_1, b]^r = \alpha_3^r = \alpha_1^{(p)}, \\
&\qquad \alpha^p = \alpha_{i+1}^p = b^p = 1 \; (i = 1, 2) \rangle \quad (r \in \{1, \nu\}), \\
\Phi_7(2111)c &= \langle \alpha, \alpha_1, \alpha_2, \alpha_3, b_1 \mid [\alpha_i, \alpha] = \alpha_{i+1},\; [\alpha_1, b_1] = \alpha_3 = b_1^p, \\
&\qquad \alpha^p = \alpha_1^{(p)} = \alpha_{i+1}^p = 1 \; (i = 1, 2) \rangle, \\
\Phi_7(1^5) &= \langle \alpha, \alpha_1, \alpha_2, \alpha_3, b \mid [\alpha_i, \alpha] = \alpha_{i+1},\; [\alpha_1, b] = \alpha_3, \\
&\qquad \alpha^p = \alpha_1^{(p)} = \alpha_{i+1}^p = b^p = 1 \; (i = 1, 2) \rangle.
\end{align*}
The stem $p$-groups of order $p^6$ in $\Phi_{22}$ are:
\begin{align*}
\Phi_{22}(21^4)a &= \langle \alpha, \alpha_1, \alpha_2, \alpha_3, b_1, b_2 \mid [\alpha_i, \alpha] = \alpha_{i+1},\; [b_1, b_2] = \alpha_3 = \alpha^p, \\
&\qquad \alpha_1^{(p)} = \alpha_{i+1}^p = b_i^p = 1 \; (i = 1, 2) \rangle, \\
\Phi_{22}(21^4)b_r &= \langle \alpha, \alpha_1, \alpha_2, \alpha_3, b_1, b_2 \mid [\alpha_i, \alpha] = \alpha_{i+1},\; [b_1, b_2]^r = \alpha_3^r = \alpha_1^{(p)}, \\
&\qquad \alpha^p = \alpha_{i+1}^p = b_i^p = 1 \; (i = 1, 2) \rangle \quad (r \in \{1, \nu\}), \\
\Phi_{22}(21^4)c &= \langle \alpha, \alpha_1, \alpha_2, \alpha_3, b_3, b_4 \mid [\alpha_i, \alpha] = \alpha_{i+1},\; [b_3, b_4] = \alpha_3 = b_3^p, \\
&\qquad \alpha^p = \alpha_1^{(p)} = \alpha_{i+1}^p = b_4^p = 1 \; (i = 1, 2) \rangle, \\
\Phi_{22}(21^4)d_r &= \langle \alpha, \alpha_1, \alpha_2, \alpha_3, b_3, b_4 \mid [\alpha_i, \alpha] = \alpha_{i+1},\; [b_3, b_4] = \alpha_3 = b_3^p, \\
&\qquad \alpha_1^{(p)} = \alpha_3^r,\; \alpha^p = \alpha_{i+1}^p = b_4^p = 1 \; (i = 1, 2) \rangle \quad (r \in \{1, \nu\}), \\
\Phi_{22}(1^6) &= \langle \alpha, \alpha_1, \alpha_2, \alpha_3, b_1, b_2 \mid [\alpha_i, \alpha] = \alpha_{i+1},\; [b_1, b_2] = \alpha_3, \\
&\qquad \alpha^p = \alpha_1^{(p)} = \alpha_{i+1}^p = b_i^p = 1 \; (i = 1, 2) \rangle.
\end{align*}
In James's notation, $E_1^+$, $E_1^+ \times C_p$, and $E_1^+ \times {C_p^2}$ correspond to $\Phi_2(1^3)$, $\Phi_2(1^4)$, and $\Phi_2(1^5)$, respectively~\cite{james1980}.

{We explain the changes of generators underlying Table~\ref{tab:correspondences}. \textup{(i) Groups of order $p^4$.} Write $w$ for the primitive root used by Girnat in Theorems~6.4 and~6.5 of~\cite{girnat2018}. For $G_7,G_8,G_9$, take $(\alpha,\alpha_1,\alpha_2,\alpha_3)=(g_1,g_2,g_3,g_4)$. For $G_{10}$ choose $s\in\mathbb F_p^\times$ with $s^2=w/\nu$, and set $\alpha=g_1^s$, $\alpha_1=g_2$, $\alpha_2=[\alpha_1,\alpha]$ and $\alpha_3=[\alpha_2,\alpha]=g_4^{s^2}$. Then $\alpha_1^p=g_4^w=\alpha_3^\nu$. The new generators generate the group, since their images modulo the derived subgroup form a basis. This proves the four correspondences of order $p^4$.

\textup{(ii) Groups of order $p^5$.} For $G_{59},\ldots,G_{63}$, the common commutators in Girnat's presentation are $[g_2,g_1]=g_4$ and $[g_4,g_2]=[g_3,g_1]=g_5^\lambda$, with $\lambda=1$ except for $G_{63}$, where $\lambda=w$. Take $\alpha=g_2^s$, $\alpha_1=g_1^t$, $\alpha_2=[\alpha_1,\alpha]$, $\alpha_3=[\alpha_2,\alpha]=g_5^{-\lambda s^2t}$ and $b=g_3^{s^2}$, for nonzero $s,t\in\mathbb F_p$. Then $[\alpha_1,b]=\alpha_3$, and all other basic commutators agree with the displayed James presentations. For $G_{59}$ take $s=t=1$; for $G_{60}$ and $G_{61}$ take $s=1$, $t=-1$. This gives $\Phi_7(1^5)$, $\Phi_7(2111)c$ and $\Phi_7(2111)a$, respectively. In the last two groups take $t=1$ and choose $s$ so that $s^2=-1/(\lambda r)$ with $r\in\{1,\nu\}$. Then $\alpha_1^p=\alpha_3^r$, with the other powers trivial. Consequently $G_{62}$ corresponds to $r=1$ and $G_{63}$ to $r=\nu$ when $p\equiv1\pmod4$, and the two labels are interchanged when $p\equiv3\pmod4$. All changes induce invertible changes on the elementary abelian abelianizations, so the new generators generate and the presentations give isomorphisms. The power calculations are valid because these groups have class three and $p\ge5$ (in particular the relevant binomial coefficients vanish modulo $p$).

\textup{(iii) Groups of order $p^6$.} For the presentations in Table~1, p.~13 of~\cite{newman2023}, denote their generators by $a_1,\ldots,a_6$. Take $(\alpha,\alpha_1,\alpha_2,\alpha_3)=(a_6,a_5,a_2,a_1)$. In $G_{(22,1)},G_{(22,2)},G_{(22,3r)}$ use $(b_1,b_2)=(a_3,a_4)$. {For $G_{(22,4)}$, take $(b_3,b_4)=(a_4,a_3^{-1})$. The cited table lists $a_4^p=a_1$ and $a_4^p=1$ in the same row, omitting $a_6^p$. We read the latter relation as $a_6^p=1$, consistently with James~\cite[Section~4.6(22), p.~632]{james1980}. For $G_{(22,5r)}$, take $(b_3,b_4)=(a_4^{r^{-1}},a_3^{-r})$, where $r^{-1}$ denotes an integer representative of the inverse of $r$ in $\mathbb F_p^\times$. Since $[a_3,a_4]=a_1$ and $a_4^p=a_5^p=a_1^r$, these generators satisfy $[b_3,b_4]=b_3^p=a_1$, $b_4^p=1$ and $\alpha_1^p=\alpha_3^r$.} The other four rows agree directly. The preceding substitutions generate the original groups and account for every listed relation.}

The following theorem describes the basic structure of these groups.

\begin{thm}\label{thm:small-stem-quotients}
Let $p \ge 5$ be a prime and let $G$ be one of the stem $p$-groups displayed above in $\Phi_3$, $\Phi_7$, or $\Phi_{22}$, of order $p^4$, $p^5$, or $p^6$, respectively. Then
\[
\gamma_2(G)\cong C_p\times C_p, \qquad Z(G) = \gamma_3(G) = \langle \alpha_3 \rangle \cong C_p,
\]
and
\[
G/Z(G) \cong
\begin{cases}
E_1^+, & G \in \Phi_3, \\
E_1^+ \times C_p, & G \in \Phi_7, \\
E_1^+ \times {C_p^2}, & G \in \Phi_{22}.
\end{cases}
\]
\end{thm}

\begin{proof}
By Table~4.1, p.~618, of~\cite{james1980}, the families
$\Phi_3$, $\Phi_7$, and $\Phi_{22}$ have nilpotency class three,
$\gamma_2(G)\cong C_p\times C_p$, and $\gamma_3(G)\cong C_p$.
In each displayed presentation, $[\alpha_2,\alpha]=\alpha_3$
and all other basic commutators involving a derived generator are trivial. Hence
$\gamma_3(G)=\langle\alpha_3\rangle$.
By Lemma~\ref{lem:power-map}(iii) and
Proposition~\ref{prop:stem-center}(ii),
$Z(G)=\gamma_3(G)=\langle\alpha_3\rangle\cong C_p$.
{The central quotients are also given in Table~4.1 of~\cite{james1980}. In the displayed presentations, factoring out $\langle\alpha_3\rangle$ leaves $[\alpha_1,\alpha]=\alpha_2$ as the sole nontrivial basic commutator, with all generator powers trivial. The additional generators, when present, are central in the quotient. Since the original orders are $p^4$, $p^5$, and $p^6$, respectively, the quotients have orders $p^3$, $p^4$, and $p^5$. The resulting presentations and orders give the following isomorphisms.}

\textup{(i)} If $G\in\Phi_3$, then
$G/Z(G)\cong\Phi_2(1^3)\cong E_1^+$.

\textup{(ii)} If $G\in\Phi_7$, then
$G/Z(G)\cong\Phi_2(1^4)\cong E_1^+\times C_p$.

\textup{(iii)} If $G\in\Phi_{22}$, then
$G/Z(G)\cong\Phi_2(1^5)\cong E_1^+\times C_p^2$.
\end{proof}

\begin{rem}\label{rem:phi3-power}
{In $\Phi_3(1^4)$, since $p$ is odd and $\alpha_3^p=1$, we have $\alpha_2^{(p)}=\alpha_2^p\alpha_3^{\binom{p}{2}}=\alpha_2^p$, so $\alpha_2^{(p)}=1$ reduces to $\alpha_2^p=1$. For $p\ge5$, both $\binom p2$ and $\binom p3$ are divisible by $p$; thus in all the displayed presentations $\alpha_1^{(p)}=\alpha_1^p\alpha_2^{\binom p2}\alpha_3^{\binom p3}=\alpha_1^p$. This is why the collected powers can be replaced by ordinary powers throughout this section.}
\end{rem}

Using Remark~\ref{rem:phi3-power} and Girnat's classification~\cite[Theorem~6.4]{girnat2018}, we obtain the following representatives.

\begin{prop}\label{prop:phi3-pres}
Let $p \ge 5$ and let $G \in \Phi_3$ be a $p$-group of order $p^4$. Then $G$ is isomorphic to exactly one of the following four groups:
\begin{enumerate}[label=(\roman*)]
\item $\Phi_3(211)a = \langle \alpha, \alpha_1, \alpha_2, \alpha_3 \mid [\alpha_i, \alpha] = \alpha_{i+1},\; \alpha_3 = \alpha^p,\; \alpha_1^p = \alpha_{i+1}^p = 1 \; (i = 1, 2) \rangle$;
\item $\Phi_3(211)b_r = \langle \alpha, \alpha_1, \alpha_2, \alpha_3 \mid [\alpha_i, \alpha] = \alpha_{i+1},\; \alpha_3^r = \alpha_1^p,\; \alpha^p = \alpha_{i+1}^p = 1 \; (i = 1, 2) \rangle$, where $r \in \{1, \nu\}$;
\item $\Phi_3(1^4) = \langle \alpha, \alpha_1, \alpha_2, \alpha_3 \mid [\alpha_i, \alpha] = \alpha_{i+1},\; \alpha^p = \alpha_i^p = \alpha_3^p = 1 \; (i = 1, 2) \rangle$.
\end{enumerate}
{All unlisted basic commutators are trivial.}
\end{prop}

\begin{proof}
{By James~\cite[Section~4.4(3), p.~619]{james1980} and Girnat~\cite[Theorem~6.4, p.~114]{girnat2018}, the four displayed types are complete and pairwise nonisomorphic; their explicit correspondence was established above.} Since $p \ge 5$ divides both $\binom{p}{2}$ and $\binom{p}{3}$ and $\alpha_2^p = \alpha_3^p = 1$, the collected power simplifies to
\[
\alpha_1^{(p)} = \alpha_1^p \alpha_2^{\binom{p}{2}} \alpha_3^{\binom{p}{3}} = \alpha_1^p.
\]
Combined with Remark~\ref{rem:phi3-power}, this yields the simplified presentations~(i)--(iii).
\end{proof}

The presentations also give the following decompositions for $\Phi_7$.

\begin{cor}\label{cor:phi7-struct}
Let $p \ge 5$ and let $G \in \Phi_7$ be a $p$-group of order $p^5$. Then $G$ is isomorphic to one of the following:
\begin{enumerate}[label=(\roman*)]
\item $\Phi_7(2111)a = N_1 \rtimes \langle b \rangle$, where $N_1 = \langle \alpha, \alpha_1, \alpha_2, \alpha_3 \rangle \cong \Phi_3(211)a$, $\langle b \rangle \cong C_p$, and $[N_1, \langle b \rangle] = Z(N_1) = Z(G) = \gamma_3(G) = \gamma_3(N_1) \cong C_p$;
\item $\Phi_7(2111)b_r = N_2 \rtimes \langle b \rangle$ ($r \in \{1, \nu\}$), where $N_2 = \langle \alpha, \alpha_1, \alpha_2, \alpha_3 \rangle \cong \Phi_3(211)b_r$, $\langle b \rangle \cong C_p$, and $[N_2, \langle b \rangle] = Z(N_2) = Z(G) = \gamma_3(G) = \gamma_3(N_2) \cong C_p$;
\item $\Phi_7(2111)c = N_3 \langle b_1 \rangle$, where $N_3 = \langle \alpha, \alpha_1, \alpha_2, \alpha_3 \rangle \cong \Phi_3(1^4)$, $\langle b_1 \rangle \cong C_{p^2}$, and $[N_3, \langle b_1 \rangle] = N_3 \cap \langle b_1 \rangle = Z(N_3) = Z(G) = \gamma_3(G) = \gamma_3(N_3) \cong C_p$;
\item $\Phi_7(1^5) = N_3 \rtimes \langle b \rangle$, where $N_3 = \langle \alpha, \alpha_1, \alpha_2, \alpha_3 \rangle \cong \Phi_3(1^4)$, $\langle b \rangle \cong C_p$, and $[N_3, \langle b \rangle] = Z(N_3) = Z(G) = \gamma_3(G) = \gamma_3(N_3) \cong C_p$.
\end{enumerate}
\end{cor}

\begin{proof}
Put $N=\langle\alpha,\alpha_1,\alpha_2,\alpha_3\rangle$.
The defining relations give $G=NH$ for the indicated extra cyclic factor $H$, with $[N,H]\le Z(N)$. Thus $N\unlhd G$. The same relations show that $N$ is a
quotient of the corresponding group in Proposition~\ref{prop:phi3-pres},
using Remark~\ref{rem:phi3-power}. The collected normal forms
in~\cite[Section~4.5(7), p.~621]{james1980} give $|N|=p^4$,
so this quotient is an isomorphism. By
Theorem~\ref{thm:small-stem-quotients},
$Z(N)=\gamma_3(N)=Z(G)=\gamma_3(G)=\langle\alpha_3\rangle\cong C_p$.
All mixed basic commutators belong to $\langle\alpha_3\rangle$.

\textup{(i)} Let $G=\Phi_7(2111)a$. Since
$\alpha^p=\alpha_3$ and $\alpha_1^p=1$, we have
$N=N_1\cong\Phi_3(211)a$. $G=N_1\langle b\rangle$
and $|\langle b\rangle|=p$. Since
$|N_1\cap\langle b\rangle|=p^4p/p^5=1$, it follows that
$G=N_1\rtimes\langle b\rangle$.
The relation $[\alpha_1,b]=\alpha_3$ gives
$[N_1,\langle b\rangle]=\langle\alpha_3\rangle$.

\textup{(ii)} Let $G=\Phi_7(2111)b_r$.
Since $\alpha_1^p=\alpha_3^r$ and $\alpha^p=1$,
we have $N=N_2\cong\Phi_3(211)b_r$.
As in part~(i), $|\langle b\rangle|=p$ and
$N_2\cap\langle b\rangle=1$, so
$G=N_2\rtimes\langle b\rangle$.
$[\alpha_1,b]=\alpha_3$ gives
$[N_2,\langle b\rangle]=\langle\alpha_3\rangle$.

\textup{(iii)} Let $G=\Phi_7(2111)c$. In this case,
$N=N_3\cong\Phi_3(1^4)$ and $G=N_3\langle b_1\rangle$.
Since $b_1^p=\alpha_3$, we have
$\langle b_1\rangle\cong C_{p^2}$ and
$|N_3\cap\langle b_1\rangle|=p^4p^2/p^5=p$.
Consequently,
$N_3\cap\langle b_1\rangle
=\langle b_1^p\rangle=\langle\alpha_3\rangle$.
Furthermore, $[\alpha_1,b_1]=\alpha_3$ gives
$[N_3,\langle b_1\rangle]=\langle\alpha_3\rangle$.
This product is not a central product.

\textup{(iv)} Let $G=\Phi_7(1^5)$.
Then $N=N_3\cong\Phi_3(1^4)$ and
$\langle b\rangle\cong C_p$. As in part~(i),
$N_3\cap\langle b\rangle=1$, and hence
$G=N_3\rtimes\langle b\rangle$.
Finally, $[\alpha_1,b]=\alpha_3$ gives
$[N_3,\langle b\rangle]=\langle\alpha_3\rangle$.
\end{proof}

For $\Phi_{22}$, the corresponding decompositions are central products.

\begin{cor}\label{cor:phi22-struct}
Let $p \ge 5$ and let $G \in \Phi_{22}$ be a $p$-group of order $p^6$. Writing $N = \langle \alpha, \alpha_1, \alpha_2, \alpha_3 \rangle$, $G$ is a central product $N * H$ with $N \cap H = Z(N) = Z(G) = \gamma_3(G) = \gamma_3(N) \cong C_p$, isomorphic to one of the following:
\begin{enumerate}[label=(\roman*)]
\item $\Phi_{22}(21^4)a = N * \langle b_1, b_2 \rangle$, with $N \cong \Phi_3(211)a$ and $\langle b_1, b_2 \rangle \cong E_1^+$;
\item $\Phi_{22}(21^4)b_r = N * \langle b_1, b_2 \rangle$ ($r \in \{1, \nu\}$), with $N \cong \Phi_3(211)b_r$ and $\langle b_1, b_2 \rangle \cong E_1^+$;
\item $\Phi_{22}(21^4)c = N * \langle b_3, b_4 \rangle$, with $N \cong \Phi_3(1^4)$ and $\langle b_3, b_4 \rangle \cong E_1^-$;
\item $\Phi_{22}(21^4)d_r = N * \langle b_3, b_4 \rangle$ ($r \in \{1, \nu\}$), with $N \cong \Phi_3(211)b_r$ and $\langle b_3, b_4 \rangle \cong E_1^-$;
\item $\Phi_{22}(1^6) = N * \langle b_1, b_2 \rangle$, with $N \cong \Phi_3(1^4)$ and $\langle b_1, b_2 \rangle \cong E_1^+$.
\end{enumerate}
\end{cor}

\begin{proof}
Put $N=\langle\alpha,\alpha_1,\alpha_2,\alpha_3\rangle$,
and let $H$ be the subgroup generated by the extra
pair $b_1,b_2$ or $b_3,b_4$, according to the
presentation of $G$.
The defining relations give $G=NH$ and $[N,H]=1$.
By the collected normal forms in
\cite[Section~4.6(22), pp.~632--633]{james1980},
we have $|N|=p^4$ and $|H|=p^3$.
Thus $|N\cap H|=|N||H|/|G|=p$.
Since $\alpha_3\in N\cap H$, it follows that
$N\cap H=\langle\alpha_3\rangle$ and $G=N*H$.
By Remark~\ref{rem:phi3-power}, the presentations of $N$
are the corresponding ones in Proposition~\ref{prop:phi3-pres};
the order equalities ensure that the induced epimorphisms onto
$N$ and $H$ are isomorphisms. In particular,
Theorem~\ref{thm:small-stem-quotients} gives
$Z(N)=\gamma_3(N)=Z(G)=\gamma_3(G)
=\langle\alpha_3\rangle\cong C_p$.

\textup{(i)} Let $G=\Phi_{22}(21^4)a$.
Since $\alpha^p=\alpha_3$ and $\alpha_1^p=1$,
Proposition~\ref{prop:phi3-pres} gives
$N\cong\Phi_3(211)a$.
Furthermore, $[b_1,b_2]=\alpha_3$ and
$b_1^p=b_2^p=1$, so
$H=\langle b_1,b_2\rangle\cong E_1^+$
by Lemma~\ref{lem:extraspecial-pres}.
Hence $G=N*\langle b_1,b_2\rangle$.

\textup{(ii)} Let $G=\Phi_{22}(21^4)b_r$.
Since $\alpha_1^p=\alpha_3^r$ and $\alpha^p=1$,
we have $N\cong\Phi_3(211)b_r$.
The relations $[b_1,b_2]=\alpha_3$ and
$b_1^p=b_2^p=1$ give
$H=\langle b_1,b_2\rangle\cong E_1^+$.
Thus $G=N*\langle b_1,b_2\rangle$.

\textup{(iii)} Let $G=\Phi_{22}(21^4)c$.
Since $\alpha^p=\alpha_1^p=1$, we have
$N\cong\Phi_3(1^4)$.
Moreover, $[b_3,b_4]=\alpha_3=b_3^p$ and
$b_4^p=1$, so
$H=\langle b_3,b_4\rangle\cong E_1^-$
by Lemma~\ref{lem:extraspecial-pres}.
Hence $G=N*\langle b_3,b_4\rangle$.

\textup{(iv)} Let $G=\Phi_{22}(21^4)d_r$.
Since $\alpha_1^p=\alpha_3^r$ and $\alpha^p=1$,
we have $N\cong\Phi_3(211)b_r$.
As in part~(iii), the relations
$[b_3,b_4]=\alpha_3=b_3^p$ and $b_4^p=1$
give $H=\langle b_3,b_4\rangle\cong E_1^-$.
Thus $G=N*\langle b_3,b_4\rangle$.

\textup{(v)} Let $G=\Phi_{22}(1^6)$.
Since $\alpha^p=\alpha_1^p=1$, we have
$N\cong\Phi_3(1^4)$.
Furthermore, $[b_1,b_2]=\alpha_3$ and
$b_1^p=b_2^p=1$, so
$H=\langle b_1,b_2\rangle\cong E_1^+$.
Hence $G=N*\langle b_1,b_2\rangle$.
\end{proof}

The multiplier orders in Hatui, Kakkar, and Yadav~\cite[Theorem~2.15, Table~1, p.~653]{hatui2019} determine the epicenters of the four groups in $\Phi_3$ directly.

\begin{prop}\label{prop:phi3-cap}
Let $p\geq5$ be a prime and let $G$ be a group of order
$p^4$ in the isoclinism family $\Phi_3$. Then
$Z(G)=\gamma_3(G)=\langle\alpha_3\rangle\cong C_p$
and $Z^*(G)=Z^\wedge(G)$. Moreover, the following
statements hold.
\begin{enumerate}[label=\textup{(\roman*)},ref=\thethm(\roman*)]
\item\label{prop:phi3-cap:a} If $G\cong\Phi_3(211)a$, then $Z^*(G)=Z(G)$.
\item\label{prop:phi3-cap:b1} If $G\cong\Phi_3(211)b_1$, then $Z^*(G)=Z(G)$.
\item\label{prop:phi3-cap:bnu} If $G\cong\Phi_3(211)b_\nu$, then $Z^*(G)=Z(G)$.
\item\label{prop:phi3-cap:exp-p} If $G\cong\Phi_3(1^4)$, then $Z^*(G)=1$.
\end{enumerate}
In particular, $G$ is capable if and only if $G\cong\Phi_3(1^4)$.
\end{prop}

\begin{proof}
By Theorem~\ref{thm:small-stem-quotients},
$N=Z(G)=\gamma_3(G)=\langle\alpha_3\rangle\cong C_p$
and $G/N\cong E_1^+$. Since $E_1^+$ is capable by
Lemma~\ref{lem:gen-extra-cap}, we have $Z^*(G)\leq N$.

For a central subgroup $N$ of $G$, the natural epimorphism
\[
G\wedge G\longrightarrow (G/N)\wedge(G/N)
\]
is injective if and only if $N\leq Z^\wedge(G)$.
Indeed, using the free presentation model of the exterior square recalled in Section~\ref{sec:preliminaries}, if $G=F/R$ and $S$ is the preimage
of $N$ in $F$, the map is $\gamma_2(F)/[R,F]\to
\gamma_2(F)/[S,F]$, whose kernel is generated by the images
of $[s,f]$ ($s\in S$, $f\in F$), corresponding to $n\wedge g$
for $n\in N$ and $g\in G$. Since $|N|=p$ and
$Z^\wedge(G)=Z^*(G)$, it follows that $Z^*(G)=N$ if the
epimorphism is an isomorphism, and $Z^*(G)=1$ otherwise.
By \cite[Theorem~2.15, Table~1, p.~653]{hatui2019},
$|(G/N)\wedge(G/N)|=p^3$.

{\textup{(i)--(iii)} For $G$ isomorphic to any of $\Phi_3(211)a$, $\Phi_3(211)b_1$, or $\Phi_3(211)b_\nu$, \cite[Table~1, p.~653]{hatui2019} gives $\mathcal{M}(G)\cong C_p$. Hence $|G\wedge G|=|\mathcal{M}(G)|\,|\gamma_2(G)|=p^3$. The natural epimorphism is therefore an isomorphism, and $Z^*(G)=Z(G)$.

}\textup{(iv)} Let $G=\Phi_3(1^4)$. By \cite[Table~1, p.~653]{hatui2019}, $\mathcal{M}(G)\cong C_p^2$. Hence
$|G\wedge G|=|\mathcal{M}(G)|\,|\gamma_2(G)|=p^4.$
Since $|(G/N)\wedge(G/N)|=p^3$, the natural epimorphism is not injective. Thus $Z^*(G)=1$.

The final assertion follows from parts~(i)--(iv).
\end{proof}

For $\Phi_7$, the multiplier orders are given in~\cite[Lemma~5.11, p.~678]{hatui2019}, and the resulting epicenters are listed in~\cite[Table~3, p.~683]{hatui2019}. The capability of the exponent-$p$ groups in $\Phi_3$ and $\Phi_7$ is also established independently by Theorem~\ref{prop:ccap-construction} with $c=1$ and $m=0$.

\begin{prop}\label{prop:phi7-cap}
Let $p\geq5$ be a prime and let $G$ be a group of order
$p^5$ in the isoclinism family $\Phi_7$. Then
$Z(G)=\gamma_3(G)=\langle\alpha_3\rangle\cong C_p$
and $Z^*(G)=Z^\wedge(G)$. Moreover, the following
statements hold.
\begin{enumerate}[label=\textup{(\roman*)},ref=\thethm(\roman*)]
\item\label{prop:phi7-cap:a} If $G\cong\Phi_7(2111)a$, then $Z^*(G)=Z(G)$.
\item\label{prop:phi7-cap:b1} If $G\cong\Phi_7(2111)b_1$, then $Z^*(G)=Z(G)$.
\item\label{prop:phi7-cap:bnu} If $G\cong\Phi_7(2111)b_\nu$, then $Z^*(G)=Z(G)$.
\item\label{prop:phi7-cap:c} If $G\cong\Phi_7(2111)c$, then $Z^*(G)=Z(G)$.
\item\label{prop:phi7-cap:exp-p} If $G\cong\Phi_7(1^5)$, then $Z^*(G)=1$.
\end{enumerate}
In particular, $G$ is capable if and only if $G\cong\Phi_7(1^5)$.
\end{prop}

\begin{proof}
By Theorem~\ref{thm:small-stem-quotients},
$N=Z(G)=\gamma_3(G)=\langle\alpha_3\rangle\cong C_p$
and $G/N\cong E_1^+\times C_p$.
By Lemma~\ref{lem:gen-extra-cap}, $G/N$ is capable,
so $Z^*(G)\leq N$.

Since $\mathcal{M}(E_1^+)\cong C_p^2$ by~\cite[Table~1, p.~653]{hatui2019}, and $\mathcal{M}(C_p)=1$,
the direct product formula for the Schur multiplier
\cite[Theorem~2.1]{hatui2019} gives
\[
\begin{aligned}
\mathcal{M}(G/N)
&\cong \mathcal{M}(E_1^+)\times \mathcal{M}(C_p)
\times((C_p\times C_p)\otimes C_p)\\
&\cong C_p^4.
\end{aligned}
\]
Since $\gamma_2(G/N)\cong C_p$, we have
$|(G/N)\wedge(G/N)|=p^5$.
By the criterion in the proof of
Proposition~\ref{prop:phi3-cap},
$Z^*(G)=Z(G)$ if $|G\wedge G|=p^5$,
and $Z^*(G)=1$ otherwise.

{\textup{(i)--(iv)} For $G$ isomorphic to any of $\Phi_7(2111)a$, $\Phi_7(2111)b_1$, $\Phi_7(2111)b_\nu$, or $\Phi_7(2111)c$, \cite[Lemma~5.11, p.~678]{hatui2019} gives $\mathcal{M}(G)\cong C_p^3$. Hence $|G\wedge G|=|\mathcal{M}(G)|\,|\gamma_2(G)|=p^5$. The natural epimorphism is therefore an isomorphism, and $Z^*(G)=Z(G)$.

}\textup{(v)} Let $G=\Phi_7(1^5)$. By \cite[Lemma~5.11, p.~678]{hatui2019}, $\mathcal{M}(G)\cong C_p^4$. Hence
$|G\wedge G|=|\mathcal{M}(G)|\,|\gamma_2(G)|=p^6.$
Since $|(G/N)\wedge(G/N)|=p^5$, the natural epimorphism is not injective. Thus $Z^*(G)=1$.

The final assertion follows from parts~(i)--(v).
\end{proof}

\section{Classification of the groups}\label{sec:main-proofs}

{{The classification and enumeration follow from the stem presentations and the unique normalized decompositions of arbitrary groups in the class.}}

\subsection{Classification of stem groups}\label{subsec:stem-classification}

The central quotient of a stem group, determined in Proposition~\ref{thm:stem-quotient}(iii), reduces the classification to groups containing a subgroup of maximal class of order $p^4$. The following five reduction lemmas extend the structural approach of {\cite{niroomand2019lie}} to finite $p$-groups, taking into account the additional possibilities arising from elements of order $p^2$. Their corollaries identify the resulting presentations. For $\mathbb F_p$-vector spaces $V$ and $Z$, let $\Hom_{\mathbb F_p}(V,Z)$ denote the vector space of linear maps from $V$ to $Z$.

\refstepcounter{setting}\label{set:common}\noindent{\textbf{Setting~\thesetting\ (common hypotheses).}} In the following five reduction lemmas {and in Lemma~\ref{lem:abelian-kernel}}, let $p$ be an odd prime
and let $T$ be a finite stem $p$-group of nilpotency
class three and order $p^n$, where $n\geq5$, such that
$T^{\mathrm{ab}}$ is elementary abelian and
$\gamma_2(T)\cong C_p\times C_p$.
Suppose that $T=NH$, where $N$ is a maximal-class
subgroup of order $p^4$ and $H$ is a subgroup of $T$
such that
\[
[N,H]\leq Z(T)=Z(N)\cong C_p.
\]

{The first lemma records the structure of $N$ used in every reduction lemma, together with the calculation showing that an abelian subgroup $H$ with $N\cap H\leq Z$ embeds modulo $N\cap H$ in $\mathbb F_p$.}

\begin{lem}\label{lem:abelian-kernel}
{
Under the common hypotheses of the reduction lemmas (Setting~\ref{set:common}), put $Z=Z(T)=Z(N)$ and $D=\gamma_2(N)$. Then the following hold.
\begin{enumerate}[label=\textup{(\roman*)}]
\item $D=\gamma_2(T)\cong C_p\times C_p$ and $[D,H]=1$.
\item $N=\langle\alpha,\alpha_1\rangle$ for some $\alpha,\alpha_1\in N$ such that $\alpha_2=[\alpha_1,\alpha]$ and $z=[\alpha_2,\alpha]$ satisfy $Z=\langle z\rangle$, $D=\langle\alpha_2,z\rangle$, $[\alpha_1,\alpha_2]=1$ and $\alpha_2^p=z^p=1$.
\item Suppose that $H$ is abelian and $N\cap H\leq Z$. Let $\alpha,\alpha_1$ be any generators of $N$ with the properties in \textup{(ii)}, and define $\lambda,\mu\colon H\to\mathbb F_p$ by $[\alpha,h]=z^{\lambda(h)}$ and $[\alpha_1,h]=z^{\mu(h)}$. Then $\lambda$ and $\mu$ are homomorphisms, $\ker \mu=N\cap H$, and $H/(N\cap H)$ embeds in $(\mathbb F_p,+)$.
\end{enumerate}
}
\end{lem}

\begin{proof}
{(i) and (ii).} Put $Z=Z(T)=Z(N)$ and $D=\gamma_2(N)$.
By Lemma~\ref{lem:max-class}, $\gamma_3(N)=Z$ and $|N^{\mathrm{ab}}|=p^2$, so $|D|=p^2$. Since $D\leq\gamma_2(T)$ and $|\gamma_2(T)|=p^2$, we have $D=\gamma_2(T)\cong C_p\times C_p$.
Since $N^{\mathrm{ab}}$ is not cyclic {(a finite $p$-group with cyclic abelianization is cyclic, whereas $N$ is nonabelian)}, it is elementary abelian.

The conjugation action of $N$ on $D$ induces a nontrivial
$p$-subgroup of $\operatorname{GL}(2,p)$. Since
$|\operatorname{GL}(2,p)|=p(p-1)^2(p+1)$, we have
$|N:C_N(D)|=p$. $D\leq C_N(D)$ because $D$ is abelian.
Choose $\alpha\in N\setminus C_N(D)$ and
$\alpha_1\in C_N(D)\setminus D$. Their images form a basis of
$N/D$: the subgroup $C_N(D)/D$ is one-dimensional and the image of $\alpha$ lies outside it. Here $N^p\le D$ because $N/D$ is elementary abelian, so $\Phi(N)=N^pD=D$. Burnside's basis theorem gives $N=\langle\alpha,\alpha_1\rangle$.

Put $\alpha_2=[\alpha_1,\alpha]$. Its image generates $D/Z$,
since $N/Z$ is generated by the images of $\alpha$ and $\alpha_1$
and has class two. As $\alpha_1$ centralizes $D$ and
$\gamma_3(N)=Z$, the element $z=[\alpha_2,\alpha]$ generates $Z$.
Thus
\[
[\alpha_1,\alpha]=\alpha_2,\qquad
[\alpha_2,\alpha]=z,\qquad
[\alpha_1,\alpha_2]=1,\qquad
\alpha_2^p=z^p=1,
\]
where $D=\langle\alpha_2,z\rangle$ and
$Z=\langle z\rangle$.

Since $[N,H]\leq Z$, conjugation by any element of
$H$ fixes every commutator of elements of $N$.
{Indeed, for $x,y\in N$ and $h\in H$, we have
$x^h=x[x,h]$ and $y^h=y[y,h]$. Since $[x,h]$ and $[y,h]$ lie in $Z$,
\[
[x,y]^h=[x^h,y^h]=[x[x,h],y[y,h]]=[x,y].
\]}
Thus $[D,H]=1$. The argument also applies with any subgroup in place of $H$ whose commutators with $N$ lie in $Z$.

{(iii) Let $\alpha,\alpha_1$ be generators of $N$ with the properties in (ii), and let $H$ be abelian with $N\cap H\leq Z$.} For $h\in H$, write
$[\alpha,h]=z^{{\lambda}(h)}$ and
$[\alpha_1,h]=z^{{\mu}(h)}$, where
${\lambda}(h),{\mu}(h)\in\mathbb F_p$.
The centrality of these commutators implies that
${\lambda},{\mu}:H\to\mathbb F_p$ are homomorphisms.

If $h\in\ker {\mu}$, put $u=h\alpha_2^{{\lambda}(h)}$
{(using any integer representative of ${\lambda}(h)$, since $\alpha_2^p=1$). As $[\alpha,\alpha_2]=z^{-1}$ and the relevant commutators are central,}
{
\[
[\alpha,u]=[\alpha,h][\alpha,\alpha_2]^{{\lambda}(h)}
=z^{{\lambda}(h)}z^{-{\lambda}(h)}=1,\qquad [\alpha_1,u]=[\alpha_1,h][\alpha_1,\alpha_2]^{{\lambda}(h)}=1.
\]}
Since $N=\langle\alpha,\alpha_1\rangle$, we have
$[u,N]=1$. $H$ is abelian and
$[D,H]=1$, so $[u,H]=1$.
Consequently, {since $T=NH$,} $u\in Z(T)=Z\leq N$ and hence
{$h=u\alpha_2^{-{\lambda}(h)}\in N\cap H$, since $\alpha_2\in N$.} The reverse inclusion follows from
$N\cap H\leq Z$. Therefore,
\begin{equation}\label{eq:reduction-abelian-kernel}
\ker {\mu}=N\cap H,\qquad
H/(N\cap H)\hookrightarrow (\mathbb F_p,+).
\end{equation}
\end{proof}

{The first reduction lemma treats an elementary abelian subgroup $H$ with $N\cap H=1$.}

\begin{lem}\label{lem:reduction}
Under the common hypotheses of the reduction lemmas {(Setting~\ref{set:common})}, if $H$ is a nontrivial
elementary abelian $p$-group with $N\cap H=1$, then
\[
T=N\rtimes H,\qquad H\cong C_p,\qquad
[N,H]=Z(T),\qquad |T|=p^5.
\]
Moreover, for $p\geq5$, $T$ is isomorphic to one of
$\Phi_7(2111)a$, $\Phi_7(2111)b_r$ $(r\in\{1,\nu\})$,
or $\Phi_7(1^5)$, namely $T_5,T_6(1),T_7(\nu),T_8$ in Theorem~\ref{thm:stem-class}.
\end{lem}

\begin{proof}
{Let $Z$, $D$, $\alpha$, $\alpha_1$, $\alpha_2$, $z$ be as in Lemma~\ref{lem:abelian-kernel}\textup{(i)} and \textup{(ii)}, and let $\lambda$ and $\mu$ be the homomorphisms of Lemma~\ref{lem:abelian-kernel}\textup{(iii)}.}

Under the hypotheses of the lemma, $N\cap H=1$
and $H\neq1$, so {by \eqref{eq:reduction-abelian-kernel} {(Lemma~\ref{lem:abelian-kernel}\textup{(iii)})}, $H$ embeds in $(\mathbb F_p,+)$ and must be isomorphic to $C_p$.}

Since $[N,H]\leq Z\leq N$ and $T=NH$, we have $N\unlhd T$. Thus $T=N\rtimes H$ and $|T|=p^5$. The injectivity of ${\mu}$ also gives
$[N,H]=Z${, since a nonidentity $h\in H$ has ${\mu}(h)\ne0$ and hence $[\alpha_1,h]=z^{{\mu}(h)}$ generates $Z$}.

Now suppose that $p\geq5$. {Since $N$ has order $p^4$ and nilpotency class three, it belongs to the isoclinism family $\Phi_3$ by the classification of groups of order $p^4$~\cite{girnat2018,james1980}.} By
Proposition~\ref{prop:phi3-pres}, we may choose the
{generators $\alpha,\alpha_1,\alpha_2,\alpha_3$} of $N$ in one of the three displayed
presentation types, with $\alpha_3=z$.
With this choice of generators, define ${\lambda},{\mu}$ as above.
Write $H=\langle h\rangle$. {Since ${\mu}$ is injective by \eqref{eq:reduction-abelian-kernel} {(Lemma~\ref{lem:abelian-kernel}\textup{(iii)})} and $h\ne1$, we have ${\mu}(h)\ne0$. Choose an integer representative $t$ of ${\mu}(h)^{-1}\in\mathbb F_p^\times$ and set $h_0=h^t\alpha_2^{t{\lambda}(h)}$. Using centrality and $[D,H]=1$, we obtain
\[
\begin{gathered}
[\alpha,h_0]=z^{t{\lambda}(h)}z^{-t{\lambda}(h)}=1,\qquad [\alpha_1,h_0]=z^{t{\mu}(h)}=z,\\
[\alpha_2,h_0]=1,\qquad h_0^p=h^{tp}\alpha_2^{pt{\lambda}(h)}=1.
\end{gathered}
\]}

Since $[\alpha_2,h]=1$ and both $\alpha_2$ and $h$ have order dividing $p$, the stated power relation $h_0^p=1$ follows. {The coset} $h_0N=h^tN$ generates $T/N$, {so $h_0\notin N$ and, since $h_0^p=1$, we have $|\langle h_0\rangle|=p$. Thus} $N\cap\langle h_0\rangle=1$ and $T=N\rtimes\langle h_0\rangle$.

{Together with the relations of $N$ from Proposition~\ref{prop:phi3-pres}, these relations show that the generators $\alpha,\alpha_1,\alpha_2,\alpha_3,h_0$ satisfy the defining relations of $\Phi_7(2111)a$, $\Phi_7(2111)b_r$ ($r\in\{1,\nu\}$), or $\Phi_7(1^5)$ in Section~\ref{sec:families} (simplified via Remark~\ref{rem:phi3-power}; see also Corollary~\ref{cor:phi7-struct}).}
Since all these groups have order $p^5$, the
corresponding epimorphisms are isomorphisms. {Sending the generators $a,b,c_0,d,z$ in the presentations of Theorem~\ref{thm:stem-class} to $\alpha,\alpha_1,\alpha_2,h_0,\alpha_3$, respectively, identifies these four groups with $T_5,T_6(1),T_7(\nu),T_8$, in the stated order.}
\end{proof}

{We begin with the case where the factor $H$ is extraspecial.}

\begin{lem}\label{lem:reduction-extraspecial}
Under the common hypotheses of the reduction lemmas {(Setting~\ref{set:common})}, if $H$ is extraspecial
of order $p^{2q+1}$, where $q\geq1$, and
$N\cap H=Z(N)=\gamma_2(H)$, then $n=2q+4$.
Moreover, there exists a stem subgroup of maximal class
$N_1\leq T$ of order $p^4$ such that
\[
T=N_1*H,\qquad
N_1\cap H=\gamma_2(H)=Z(T)\cong C_p.
\]
In particular, $T$ is not capable.
\end{lem}

\begin{proof}
Put $Z=Z(T)=Z(N)=Z(H)$.
Since $N\cap H=Z$, we have
$|T|=|N||H|/|Z|=p^{2q+4}$, so $n=2q+4$.

{Since $T=NH$, $[N,H]\leq Z$, and $\gamma_2(H)=Z$, we have $[T,H]\leq Z$.}
The commutator map induces a nondegenerate alternating
bilinear form on $V=H/Z$ with values in $Z$.
{Here $\dim_{\mathbb F_p}V=2q$ and $Z\cong C_p$ is viewed as a one-dimensional $\mathbb F_p$-vector space.}
Since $[T,H]\leq Z$, the map
\[
\theta:T\longrightarrow
\operatorname{Hom}_{\mathbb F_p}(V,Z),\qquad
\theta(g)(hZ)=[g,h],
\]
is well defined because changing the representative $h$ by an element of $Z$ does not change $[g,h]${: for $z\in Z$, we have $[g,hz]=[g,h]$ since $z\in Z(T)$}. Centrality of $[T,H]$ gives
\[
[g,h_1h_2]=[g,h_1][g,h_2],\qquad
[g_1g_2,h]=[g_1,h][g_2,h].
\]
Thus $\theta(g)$ is linear over $\mathbb F_p$ for each $g\in T$, and $\theta$ is a homomorphism with kernel $C_T(H)$. {By nondegeneracy of the commutator form, the restriction of $\theta$ to $H$ induces an injective linear map
\[
H/Z\longrightarrow
\operatorname{Hom}_{\mathbb F_p}(V,Z).
\]
Both spaces have dimension $2q$ over $\mathbb F_p$, so this map is an isomorphism.}
Thus $\theta(T)=\theta(H)$.

For each $g\in T$ there exists $h\in H$ with $\theta(g)=\theta(h)$, so $gh^{-1}\in\ker\theta=C_T(H)$.

Putting $N_1=C_T(H)$, we obtain
\[
T=N_1H,\qquad [N_1,H]=1,\qquad
N_1\cap H=Z(H)=Z.
\]
Consequently, $T=N_1*H$ and
$|N_1|=|T||Z|/|H|=p^4$.

Since $\cl(H)=2$ and $[N_1,H]=1$, we have
$\gamma_3(N_1)=\gamma_3(T)=Z${$\neq1$, where $\gamma_3(T)=Z$ follows from $\gamma_3(N)=Z$, $\gamma_3(N)\leq\gamma_3(T)\leq Z(T)$. $\gamma_4(N_1)\leq\gamma_4(T)=1$, so $\cl(N_1)=3$}.
Hence{, since $|N_1|=p^4$,} $N_1$ has maximal class. Moreover,
\[
\gamma_2(T)=\gamma_2(N_1)\gamma_2(H)
=\gamma_2(N_1),
\]
since $\gamma_2(H)=Z=\gamma_3(N_1)${$\leq\gamma_2(N_1)$}.
Since $T=N_1H$ and $[N_1,H]=1$, an element of $N_1$ centralizes $N_1$ if and only if it centralizes $T$. Thus $Z(N_1)=N_1\cap Z(T)=Z$. As $Z=\gamma_3(N_1)\le\gamma_2(N_1)$, the group $N_1$ is stem.

Finally, $\gamma_2(N_1)\cap\gamma_2(H)=Z\neq1$.
By Corollary~\ref{lem:central-prod-epicenter},
{$1\neq Z\leq Z^*(T)$, and hence} $T$ is not capable.
\end{proof}

{For $p\ge5$, the next corollary identifies $T$ among the groups of Theorem~\ref{thm:stem-class}.}

\begin{cor}\label{cor:reduction-extraspecial-types}
{
Under the hypotheses of Lemma~\ref{lem:reduction-extraspecial}, suppose in addition that $p\ge5$. Then $T$ is isomorphic to one of the following seven groups in Theorem~\ref{thm:stem-class}:
\begin{align*}
T_{10}(q)&\cong \Phi_3(211)a * E_q^+, & T_{11}(q)&\cong \Phi_3(1^4) * E_q^-,\\
T_{12}(q,1)&\cong \Phi_3(211)b_1 * E_q^+, & T_{13}(q,\nu)&\cong \Phi_3(211)b_\nu * E_q^+,\\
T_{14}(q,1)&\cong \Phi_3(211)b_1 * E_q^-, & T_{15}(q,\nu)&\cong \Phi_3(211)b_\nu * E_q^-,\\
T_{16}(q)&\cong \Phi_3(1^4) * E_q^+,
\end{align*}
where in each central product the centers of order $p$ are identified, and the isomorphism type does not depend on the choice of identification.}
\end{cor}

\begin{proof}

\emph{Step 1. General central product constructions.}
The stem groups of types $T_1$--$T_9$ exist by the classifications of groups of orders $p^4$ and $p^5$ (Proposition~\ref{prop:phi3-pres}, Corollary~\ref{cor:phi7-struct}, and~\cite[Theorems~6.4--6.5]{girnat2018}), and satisfy the hypotheses of Theorem~\ref{thm:stem-class} by Theorem~\ref{thm:small-stem-quotients} and Lemma~\ref{lem:power-map}(iii). Let $J$ be one of these stem groups and let $E\in\{E_q^+,E_q^-\}$ be extraspecial of order $p^{2q+1}$ ($q\ge1$). Choose generators $z_J$ of $Z(J)\cong C_p$ and $z_E$ of $Z(E)\cong C_p$. Form the external central product $P=J*E=(J\times E)/K$, where $K=\langle(z_J,z_E^{-1})\rangle$, as in Definition~\ref{def:central-prod}, and write $Z=\langle z\rangle$ for their common central image. Both factors embed in $P$, intersect in $Z$, and centralize each other.

\begin{enumerate}[label=\textup{(\alph*)},leftmargin=2em]
\item \emph{Independence of the central identification.} For each $s\in\mathbb F_p^\times$, using an integer representative of $s$, the substitution $x_i\mapsto x_i^s$, $y_i\mapsto y_i$, $z\mapsto z^s$ in either $E_q^+$ or $E_q^-$ preserves the defining relations in Lemma~\ref{lem:extraspecial-pres}. In particular, $[x_i^s,y_i]=[x_i,y_i]^s=z^s$ by centrality, and $(x_1^s)^p=(x_1^p)^s=z^s$ in $E_q^-$. All trivial power and commutator relations are also preserved. Since $s$ is prime to $p$, taking the $s$th power of a generator of a cyclic $p$-group does not change the subgroup it generates. Thus the images generate $E$, and the substitution defines an automorphism of $E$ inducing the prescribed automorphism of $Z(E)$.

If $\varphi,\psi:Z(J)\to Z(E)$ are two identifications, choose such an automorphism $\sigma$ of $E$ with $\sigma|_{Z(E)}=\psi\circ\varphi^{-1}$. Then $\operatorname{id}_J\times\sigma$ sends $(d,\varphi(d)^{-1})$ to $(d,\psi(d)^{-1})$ for every $d\in Z(J)$. Hence it maps the defining diagonal subgroup for $\varphi$ onto that for $\psi$ and induces an isomorphism of the corresponding external central products.

\item \emph{Normal form and presentation.} By Definition~\ref{def:central-prod},
\[
P/Z\cong (J/Z(J))\times(E/Z(E)),\qquad |P|=|J||E|/p.
\]
Choose fixed representatives $j$ and $e$ for the cosets in the two central quotients. Every element of $P$ can be written as $jez^i$ ($0\le i<p$). Equality of two such expressions first forces equality of the two chosen cosets in the displayed quotient and hence of their fixed representatives, and then equality of the central powers since $z$ has order $p$. Thus the normal form is unique.

Adjoin the presentations of $J$ and $E$ from Proposition~\ref{prop:phi3-pres}, Corollary~\ref{cor:phi7-struct}, and Lemma~\ref{lem:extraspecial-pres}, impose trivial mixed commutators between their generators, and identify $z_J=z_E=z$. These relations hold in $P$, giving an epimorphism from the group so presented onto $P$. In the presented group, the mixed commutator relations allow every word to be collected into a word in the first factor followed by one in the second; the factor relations and the central identification then reduce it to the form $jez^i$ above. Consequently its order is at most $|J||E|/p=|P|$, so the epimorphism is an isomorphism. This proves that the joined relations give a presentation of $P$.

\item \emph{Stem structure.} Since $[J,E]=1$, induction on $i\ge2$ gives $\gamma_i(P)=\gamma_i(J)\gamma_i(E)$. As $\gamma_2(E)=Z=\gamma_3(J)$ and $\cl(E)=2$, we obtain
\[
\gamma_3(P)=\gamma_3(J)=Z,\qquad \gamma_4(P)=1,\qquad \gamma_2(P)=\gamma_2(J)\gamma_2(E)=\gamma_2(J)\cong C_p\times C_p.
\]
For $j\in J$, $e\in E$, the element $je$ commutes with every element of $J$ if and only if $j\in Z(J)$, and with every element of $E$ if and only if $e\in Z(E)$, because the mixed commutators are trivial. Since $P=JE$, it follows that $Z(P)=Z(J)Z(E)=Z$. Thus $P$ has nilpotency class three and $Z(P)=Z\le\gamma_2(P)$, so $P$ is stem. Lemma~\ref{lem:power-map}(iii) applies and gives $P^p\le Z\le\gamma_2(P)$; hence $P^{\mathrm{ab}}$ is elementary abelian.
\end{enumerate}

\emph{Step 2. Identification by cases.}
By Lemma~\ref{lem:reduction-extraspecial}, $T=N_1*H$, where $N_1$ is a stem subgroup of maximal class of order $p^4$ and $H\in\{E_q^+,E_q^-\}$ has order $p^{2q+1}$. The classification of groups of order $p^4$ places $N_1$ in $\Phi_3$. By Proposition~\ref{prop:phi3-pres}, it is isomorphic to one of the four groups listed there, so there are eight choices of factor types. Using the generator correspondence $a=\alpha$, $b=\alpha_1$, $c_0=\alpha_2$, $z=\alpha_3$ for $N_1$, and the generators $x_1,y_1,\ldots,x_q,y_q,z$ of Lemma~\ref{lem:extraspecial-pres} for $H$, with the centers identified as in Step~1(a), all eight products have order $p^{2q+4}$ and share the relations
\[
[b,a]=c_0,\qquad [c_0,a]=[x_i,y_i]=z\quad(1\le i\le q),
\]
with all other basic commutators trivial and $c_0^p=z^p=1$. By Step~1(b), the remaining generator power relations complete their presentations. These identify the products as follows.

\begin{enumerate}[label=\textup{(\arabic*)},leftmargin=2em]
\item If $N_1\cong\Phi_3(211)a$ and $H\cong E_q^+$, the only nontrivial generator $p$th power is $a^p=z$, which gives precisely the presentation of $T_{10}(q)$.
\item If $N_1\cong\Phi_3(1^4)$ and $H\cong E_q^-$, the only nontrivial generator $p$th power is $x_1^p=z$, which gives the presentation of $T_{11}(q)$.
\item If $N_1\cong\Phi_3(211)a$ and $H\cong E_q^-$, the nontrivial generator $p$th powers are $a^p=z$ and $x_1^p=z$. Set
$A=ax_1^{-1},\qquad Y_1=y_1c_0^{-1}.$
Since $a=Ax_1$ and $y_1=Y_1c_0$, the elements $A,b,c_0,z,x_1,Y_1,x_2,y_2,\ldots,x_q,y_q$ generate $T$. As $[a,x_1]=[y_1,c_0]=1$, we have
\[
A^p=a^px_1^{-p}=zz^{-1}=1,\qquad Y_1^p=y_1^pc_0^{-p}=1.
\]
The mixed commutators between the original factors are trivial. In particular, $x_1$ commutes with $b,c_0$, and $[b,a]=c_0$ commutes with $x_1$. Hence
\begin{gather*}
[b,A]=[b,a][b,x_1^{-1}]=c_0,\qquad [c_0,A]=[c_0,a][c_0,x_1^{-1}]=z,\\
[x_1,Y_1]=[x_1,y_1][x_1,c_0^{-1}]=z=x_1^p.
\end{gather*}
$[a,c_0]=z^{-1}$ and $[x_1,y_1]=z$ are central. Since the original factors commute, we obtain
\[
[A,Y_1]=[a,c_0^{-1}][x_1^{-1},y_1]=zz^{-1}=1.
\]
The relations $[A,x_1]=[b,Y_1]=[c_0,Y_1]=1$ follow from $[a,x_1]=[b,y_1]=[b,c_0]=[c_0,y_1]=1$. For $i\ge2$, both $A$ and $Y_1$ commute with $x_i,y_i$, since each of their constituent old generators does. The remaining commutator relations involve only unchanged generators or the central element $z$; all unchanged generators also retain their power relations. Thus the only nontrivial generator $p$th power in the new presentation is $x_1^p=z$.

Consequently the new generators satisfy every defining relation of $T_{11}(q)$. The resulting epimorphism $T_{11}(q)\to\Phi_3(211)a*E_q^-$ is an isomorphism, since Step~1(b) and case~(2) give order $p^{2q+4}$ for both groups. Therefore
\[
\Phi_3(211)a*E_q^-\cong\Phi_3(1^4)*E_q^-\cong T_{11}(q).
\]
\item If $N_1\cong\Phi_3(211)b_r$ ($r\in\{1,\nu\}$) and $H\cong E_q^+$, the only nontrivial generator $p$th power is $b^p=z^r$, giving $T_{12}(q,1)$ for $r=1$ and $T_{13}(q,\nu)$ for $r=\nu$.
\item If $N_1\cong\Phi_3(211)b_r$ ($r\in\{1,\nu\}$) and $H\cong E_q^-$, the nontrivial generator $p$th powers are $b^p=z^r$ and $x_1^p=z$, giving $T_{14}(q,1)$ for $r=1$ and $T_{15}(q,\nu)$ for $r=\nu$.
\item If $N_1\cong\Phi_3(1^4)$ and $H\cong E_q^+$, all generator $p$th powers are trivial, giving $T_{16}(q)$.
\end{enumerate}

These cases account for all eight choices of factor types, with cases~(2) and~(3) giving the same representative. Thus the seven groups in the statement exhaust the possibilities for $T$. Their pairwise nonisomorphism is established separately in Proposition~\ref{prop:stem-type-isomorphism}.
\end{proof}

{Next we consider the case $H\cong C_{p^2}$.}

\begin{lem}\label{lem:reduction-cyclic}
Under the common hypotheses of the reduction lemmas {(Setting~\ref{set:common})}, if $H\cong C_{p^2}$
with $N\cap H=Z(N)$, then
\[
|T|=p^5,\qquad [N,H]=Z(T).
\]
Moreover, for $p\geq5$,
$T\cong\Phi_7(2111)c\cong T_9$.
\end{lem}

\begin{proof}
{
Put $Z=Z(T)=Z(N)=\langle z\rangle$ and $D=\gamma_2(N)$. Choose generators $\alpha,\alpha_1,\alpha_2,z$ of $N$ as in {Lemma~\ref{lem:abelian-kernel}\textup{(ii)}}, so that $N=\langle\alpha,\alpha_1\rangle$, $D=\langle\alpha_2,z\rangle\cong C_p^2$, and
\[
[\alpha_1,\alpha]=\alpha_2,\quad [\alpha_2,\alpha]=z,\quad
[\alpha_1,\alpha_2]=1,\qquad \alpha_2^p=z^p=1.
\]
Since $N\cap H=Z$, we have $|T|=|N||H|/|Z|=p^4p^2/p=p^5$.

\emph{Step 1. Choice of the central generator.} Write $H=\langle h\rangle$. Since $H\cong C_{p^2}$ has a unique subgroup of order $p$, namely $\langle h^p\rangle$, and $N\cap H=Z=\langle z\rangle$, we have $\langle h^p\rangle=\langle z\rangle$. Write $h^p=z^k$ with $k\not\equiv0\pmod p$. Choosing an integer $s$ with $ks\equiv1\pmod p$ gives $(h^s)^p=z$; since $p\nmid s$, the element $h^s$ still generates $H$. Thus we may assume $h^p=z$.

Write $[\alpha,h]=z^{{\lambda}}$ and $[\alpha_1,h]=z^{{\mu}}$ with ${\lambda},{\mu}\in\mathbb F_p$. As in {Lemma~\ref{lem:abelian-kernel}\textup{(i)}}, centrality of $[N,H]$ gives $[D,H]=1$, in particular $[\alpha_2,h]=1$. If ${\mu}=0$, put $u=h\alpha_2^{{\lambda}}$, using an integer representative of ${\lambda}$. The calculation underlying \eqref{eq:reduction-abelian-kernel} {(Lemma~\ref{lem:abelian-kernel}\textup{(iii)})} gives
\[
[\alpha,u]=[\alpha,h][\alpha,\alpha_2]^{{\lambda}}=z^{{\lambda}}z^{-{\lambda}}=1,\qquad [\alpha_1,u]=[\alpha_1,h][\alpha_1,\alpha_2]^{{\lambda}}=z^{{\mu}}=1.
\]
Hence $[u,N]=1$ since $N=\langle\alpha,\alpha_1\rangle$, and $[u,H]=1$ since $H$ is abelian and $[D,H]=1$. As $T=NH$, we obtain $u\in Z(T)=Z\le N$, and therefore $h=u\alpha_2^{-{\lambda}}\in N\cap H=\langle h^p\rangle$, contrary to $|h|=p^2$. Thus ${\mu}\ne0$, and $Z=\langle[\alpha_1,h]\rangle\le[N,H]\le Z$, proving $[N,H]=Z$.

\emph{Step 2. Normalization of the mixed commutators.} Put $h_0=h\alpha_2^{{\lambda}}$. Using $[\alpha,\alpha_2]=z^{-1}$, $[\alpha_1,\alpha_2]=1$, $[h,\alpha_2]=1$, and the centrality of the relevant commutators, we obtain
\[
\begin{gathered}
[\alpha,h_0]=[\alpha,h][\alpha,\alpha_2]^{{\lambda}}=z^{{\lambda}}z^{-{\lambda}}=1,\qquad [\alpha_1,h_0]=[\alpha_1,h][\alpha_1,\alpha_2]^{{\lambda}}=z^{{\mu}},\\
[\alpha_2,h_0]=[\alpha_2,h][\alpha_2,\alpha_2^{{\lambda}}]=1,\qquad h_0^p=h^p\alpha_2^{{\lambda}p}=z.
\end{gathered}
\]
In particular, $h_0$ has order $p^2$. Let $t={\mu}^{-1}\in\mathbb F_p^\times$, choosing an integer representative prime to $p$, and set
\[
\beta=\alpha_1^t,\qquad \eta=h_0^t,\qquad \zeta=z^t,\qquad
\widetilde{\alpha}_2=[\beta,\alpha].
\]
Since $[\alpha_1,\alpha_2]=1$, the commutator identity for a power of the first argument gives
$\widetilde{\alpha}_2=[\alpha_1^t,\alpha]=[\alpha_1,\alpha]^t=\alpha_2^t.$
As $[\alpha_2,\alpha]=z$ and $[\alpha_1,h_0]=z^{{\mu}}$ are central, we have
\[
\begin{gathered}
[\widetilde{\alpha}_2,\alpha]=[\alpha_2^t,\alpha]=z^t=\zeta,\qquad [\beta,\eta]=[\alpha_1^t,h_0^t]=[\alpha_1,h_0]^{t^2}=z^{{\mu}t^2}=z^t=\zeta,\\
\eta^p=(h_0^t)^p=(h_0^p)^t=z^t=\zeta,
\end{gathered}
\]
where ${\mu}t\equiv1\pmod p$ implies ${\mu}t^2\equiv t\pmod p$. Furthermore, the relations established above give
\[
[\alpha,\eta]=[\widetilde{\alpha}_2,\eta]=[\widetilde{\alpha}_2,\beta]=1,
\qquad \widetilde{\alpha}_2^p=1.
\]
Since $t$ is prime to $p$, $\beta$ generates $\langle\alpha_1\rangle$ and $\eta$ generates $\langle h_0\rangle$. As $h_0=h\alpha_2^{{\lambda}}$ with $\alpha_2\in N$, and $N$ is normal in $T$ by $[N,H]\le Z\le N$, we have $T=N\langle h\rangle=N\langle h_0\rangle$. Since $N=\langle\alpha,\alpha_1\rangle=\langle\alpha,\beta\rangle$, it follows that $T=\langle\alpha,\beta,\eta\rangle$, with $\widetilde{\alpha}_2=[\beta,\alpha]$ and $\zeta=\eta^p$.

\emph{Step 3. Absorption of the power relations.} Since $N$ has class three and $\exp(\gamma_2(N))=p$, Lemma~\ref{lem:power-map}(i) gives $\alpha^p,\beta^p\in Z(N)=\langle\zeta\rangle$. Write $\alpha^p=\zeta^e$ and $\beta^p=\zeta^f$, choosing integer representatives of $e,f\in\mathbb F_p$, and put
\[
\alpha_0=\alpha\eta^{-e},\qquad \beta_0=\beta\eta^{-f},\qquad c_0=[\beta_0,\alpha_0].
\]
Since $[\alpha,\eta]=1$, we obtain
$\alpha_0^p=\alpha^p\eta^{-ep}=\zeta^e\zeta^{-e}=1.$
As $[\beta,\eta]=\zeta$ is central of order $p$, the subgroup $\langle\beta,\eta\rangle$ has class two. The power identity for groups of class two, together with $[\eta^{-f},\beta]=\zeta^f$, gives
\[
\begin{aligned}
\beta_0^p&=(\beta\eta^{-f})^p
=\beta^p\eta^{-fp}[\eta^{-f},\beta]^{\binom p2}\\
&=\zeta^f\zeta^{-f}\zeta^{f\binom p2}=1,
\end{aligned}
\]
since $p$ is odd and hence $p\mid\binom p2$.

To compute $c_0$, use the identities $[xy,w]=[x,w]^y[y,w]$ and $[x,yw]=[x,w][x,y]^w$. Since $[\widetilde{\alpha}_2,\eta]=1$ and $\zeta$ is central,
\[
\begin{aligned}
[\beta,\alpha\eta^{-e}]
&=[\beta,\eta^{-e}][\beta,\alpha]^{\eta^{-e}}\\
&=\zeta^{-e}\widetilde{\alpha}_2.
\end{aligned}
\]
Also $[\eta^{-f},\alpha\eta^{-e}]=1$ because $[\alpha,\eta]=1$. Consequently,
\[
\begin{aligned}
c_0&=[\beta\eta^{-f},\alpha\eta^{-e}]\\
&=[\beta,\alpha\eta^{-e}]^{\eta^{-f}}[\eta^{-f},\alpha\eta^{-e}]\\
&=(\zeta^{-e}\widetilde{\alpha}_2)^{\eta^{-f}}
=\widetilde{\alpha}_2\zeta^{-e}.
\end{aligned}
\]
In particular, this calculation uses commutation of $\widetilde{\alpha}_2$ with $\eta$, not centrality of $\widetilde{\alpha}_2$. The remaining nontrivial commutators and the power of $c_0$ are therefore
\[
\begin{gathered}
[c_0,\alpha_0]=[\widetilde{\alpha}_2\zeta^{-e},\alpha\eta^{-e}]
=[\widetilde{\alpha}_2,\alpha]=\zeta,\qquad [\beta_0,\eta]=[\beta\eta^{-f},\eta]=[\beta,\eta]=\zeta,\\
c_0^p=\widetilde{\alpha}_2^p\zeta^{-ep}=1.
\end{gathered}
\]
Moreover,
\[
\begin{gathered}
[\alpha_0,\eta]=[\alpha\eta^{-e},\eta]=1,\qquad [c_0,\beta_0]=[\widetilde{\alpha}_2\zeta^{-e},\beta\eta^{-f}]=1,\\
[c_0,\eta]=[\widetilde{\alpha}_2,\eta]=1,
\end{gathered}
\]
and $\zeta$ is central with $\zeta^p=1$. Thus the nontrivial defining commutators and power relations are
\[
[\beta_0,\alpha_0]=c_0,\qquad [c_0,\alpha_0]=[\beta_0,\eta]=\zeta,\qquad \eta^p=\zeta,\qquad \alpha_0^p=\beta_0^p=c_0^p=\zeta^p=1,
\]
with all other basic commutators trivial. The inverse substitutions
\[
\alpha=\alpha_0\eta^e,\qquad \beta=\beta_0\eta^f,\qquad
\widetilde{\alpha}_2=c_0\zeta^e
\]
show that $\alpha_0,\beta_0,c_0,\eta,\zeta$ generate $T$. For $p\ge5$, these are precisely the defining relations of $\Phi_7(2111)c$ in Section~\ref{sec:families} (simplified via Remark~\ref{rem:phi3-power}; see also Corollary~\ref{cor:phi7-struct}(iii)). Thus there is an epimorphism from that group onto $T$. Both groups have order $p^5$, so the epimorphism is an isomorphism and $T\cong\Phi_7(2111)c\cong T_9$. More explicitly, the isomorphism from $T_9$ to $T$ sends the generators $a,b,c_0,d,z$ in the presentation of $T_9$ in Theorem~\ref{thm:stem-class} to $\alpha_0,\beta_0,c_0,\eta,\zeta$, respectively, where the image of the presentation generator $c_0$ is the element $[\beta_0,\alpha_0]$ constructed above.
}
\end{proof}

{We now consider $H=E\times L$, where $E$ is extraspecial and $L$ is elementary abelian.}

\begin{lem}\label{lem:reduction-gen-extra-elementary}
Under the common hypotheses of the reduction lemmas {(Setting~\ref{set:common})}, suppose that
$H=E\times L$, where $E$ is extraspecial of order
$p^{2q+1}$ with $q\geq1$, $L$ is a nontrivial
elementary abelian $p$-group, and
$N\cap H=\gamma_2(H)=Z(N)$.
Then $L\cong C_p$, $n=2q+5$, and there exists a
stem subgroup of maximal class $N_1\leq T$ of order
$p^4$ such that
\[
T=(N_1\rtimes L)*E,
\]
where $[N_1,L]=Z(N_1)=\gamma_2(E)=Z(T)$.
In particular, $T$ is not capable.
\end{lem}

\begin{proof}
Put $Z=Z(T)=Z(N)=\gamma_2(E)$ {(since $H=E\times L$ with $L$ abelian, $\gamma_2(H)=\gamma_2(E)$)}.
First, consider more generally a decomposition $H=EB$, where $E$ is extraspecial, $B$ is abelian, $[E,B]=1$, $E\cap B\leq Z$, and $\gamma_2(E)=N\cap H=Z$. Since $E\leq H$ and $Z\leq E$, we have $N\cap E=Z$. Moreover, $[N,B]\leq Z$ and $[E,B]=1$, so $[NE,B]\leq Z$. Since $[N,E]\leq Z\leq N$, $NE$ is a subgroup.

Since $N\cap E=Z$, the subgroup $M=NE$ has order
$p^{2q+4}$. Moreover, since $\gamma_2(N)=\gamma_2(T)$ {(as in {Lemma~\ref{lem:abelian-kernel}\textup{(i)}})} and
$N\leq M\leq T$, we have $\gamma_2(M)=\gamma_2(N)=\gamma_2(T)$
and $\gamma_3(M)=Z$.

{Since $[M,E]=[NE,E]\leq Z$, the} centralizer construction in the proof of Lemma~\ref{lem:reduction-extraspecial} applies to $M$: the map $g\mapsto(eZ\mapsto[g,e])$ from $M$ to $\Hom_{\mathbb F_p}(E/Z,Z)$ has kernel $C_M(E)$, and its restriction to $E$ is surjective by nondegeneracy. This construction does not require $M$ to be stem. Putting $N_1=C_M(E)$ gives
\[
M=N_1*E,\qquad N_1\cap E=Z,\qquad |N_1|=p^4.
\]
Since $[N_1,E]=1$ and $\cl(E)=2$, we have
$\gamma_3(N_1)=\gamma_3(M)=Z$ {$\neq1$, and $\gamma_4(N_1)\leq\gamma_4(T)=1$, so $\cl(N_1)=3$}. Since $\gamma_2(E)=Z\leq\gamma_2(N_1)$, the central product also gives $\gamma_2(N_1)=\gamma_2(M)$. Hence $N_1$ has maximal class, and
Lemma~\ref{lem:max-class} gives
$Z(N_1)=\gamma_3(N_1)=Z$.
Thus $N_1$ is stem.

Now put $J=N_1B$. Since $[N_1,B]\leq[NE,B]\leq Z\leq N_1$, the product $J$ is a subgroup of $T$. Furthermore, $T=NH=NEB=N_1EB=JE$ and $[J,E]=1$. As $J\leq C_T(E)$, we have $J\cap E\leq Z(E)=Z$, and the reverse inclusion follows from $Z\leq N_1$. Thus $T=J*E$.

Since $Z\leq J$ and $[J,E]=1$, every element of $Z(J)$ is central in $T$. Conversely, $Z(T)=Z\leq J$, so $Z(T)\leq Z(J)$. Hence $Z(J)=Z(T)$. $\gamma_3(J)=\gamma_3(T)=Z=\gamma_2(E)\leq\gamma_2(J)$. Hence $\gamma_2(T)=\gamma_2(J)\gamma_2(E)=\gamma_2(J)$. Consequently,

\begin{equation}\label{eq:reduction-residual-stem}
Z(J)=Z(T)=Z,\qquad
\gamma_3(J)=\gamma_3(T)=Z,\qquad
\gamma_2(J)=\gamma_2(T).
\end{equation}

Thus $J$ is a stem group of nilpotency class three with $\gamma_2(J)\cong C_p\times C_p$. By Lemma~\ref{lem:power-map}(i), $J^p\leq Z(J)=Z\leq\gamma_2(J)$, so $J^{\mathrm{ab}}$ is elementary abelian.

Since $N\cap H=Z\leq E$, we have $NE\cap H=E$: if $ne\in H$ with $n\in N$ and $e\in E$, then $n\in N\cap H=Z\leq E$, whence $ne\in E$. The reverse inclusion is immediate. Since $N_1\leq NE$,
$N_1\cap H=N_1\cap E=Z.$
In particular, $N_1\cap B=Z\cap B$.

Under the hypotheses of the lemma, $B=L$.
Since $E\cap L=1$, we have $N_1\cap L=1$.
$[N_1,L]\leq Z=Z(J)=Z(N_1)$.
Since $L\ne1$ and $N_1\cap L=1$, the order of $J$ is at least $p^5$. Together with \eqref{eq:reduction-residual-stem} and the elementary abelian abelianization of $J$, this verifies all the common hypotheses for $J=N_1L$. By Lemma~\ref{lem:reduction}, we obtain
\[
J=N_1\rtimes L,\qquad L\cong C_p,\qquad
[N_1,L]=Z,\qquad |J|=p^5.
\]
Therefore $T=(N_1\rtimes L)*E$ and {$|T|=|J||E|/|Z|=p^5p^{2q+1}/p=p^{2q+5}$, so} $n=2q+5$.

Finally, $\gamma_2(J)\cap\gamma_2(E)=Z\neq1$,
so $T$ is not capable by
Corollary~\ref{lem:central-prod-epicenter}.
\end{proof}

{For $p\ge5$, the next corollary identifies $T$ in this case.}

\begin{cor}\label{cor:reduction-gen-extra-elementary-types}
{
Under the hypotheses of Lemma~\ref{lem:reduction-gen-extra-elementary}, suppose in addition that $p\ge5$. Then $T$ is isomorphic to one of the following five groups in Theorem~\ref{thm:stem-class}:
\begin{align*}
T_{17}(q)&\cong \Phi_7(2111)a * E_q^+, & T_{18}(q,1)&\cong \Phi_7(2111)b_1 * E_q^+,\\
T_{19}(q,\nu)&\cong \Phi_7(2111)b_\nu * E_q^+, & T_{20}(q)&\cong \Phi_7(1^5) * E_q^+,\\
T_{21}(q)&\cong \Phi_7(1^5) * E_q^-.
\end{align*}
In each central product the centers of order $p$ are identified, and the isomorphism type is independent of the choice of identification.}
\end{cor}

\begin{proof}

By Lemma~\ref{lem:reduction-gen-extra-elementary}, $T=J*E$, where $J=N_1\rtimes L$ is a stem group of order $p^5$ and $E\in\{E_q^+,E_q^-\}$ is extraspecial of order $p^{2q+1}$, with $q\ge1$ and $J\cap E=Z(J)=Z(E)=Z(T)\cong C_p$. By Lemma~\ref{lem:reduction}, $J$ is isomorphic to one of
\[
\begin{aligned}
J_a&=\Phi_7(2111)a\cong T_5, & J_{b,1}&=\Phi_7(2111)b_1\cong T_6(1),\\
J_{b,\nu}&=\Phi_7(2111)b_\nu\cong T_7(\nu), & J_0&=\Phi_7(1^5)\cong T_8.
\end{aligned}
\]
The general central product construction in Corollary~\ref{cor:reduction-extraspecial-types}, Step~1, gives independence of the central identification, the joined presentation, and the stem structure of each product, with order
$|J*E|=|J||E|/p=p^{2q+5}.$

Use the presentations of Section~\ref{sec:families}, simplified by Remark~\ref{rem:phi3-power} (see also Corollary~\ref{cor:phi7-struct}), and those of Lemma~\ref{lem:extraspecial-pres}. Rename the generators $\alpha,\alpha_1,\alpha_2,\alpha_3$ and the additional generator of $J$ as $a,b,c_0,z,d$, respectively, and identify $z$ with the central generator of $E$. All eight choices of factors have the common relations
\[
[b,a]=c_0,\qquad [c_0,a]=[b,d]=[x_i,y_i]=z\quad(1\le i\le q),
\]
with every other basic commutator trivial, and
\[
c_0^p=z^p=d^p=y_i^p=1\ (1\le i\le q),\qquad x_j^p=1\ (2\le j\le q).
\]
The remaining powers are $a^p=z^{e_a}$, $b^p=z^{e_b}$ and $x_1^p=z^{e_x}$, where $(e_a,e_b)$ takes the values $(1,0),(0,1),(0,\nu),(0,0)$ for the four choices of $J$, respectively, and $e_x=0$ or $1$ according as $E=E_q^+$ or $E_q^-$. We identify the resulting presentations as follows.

\begin{enumerate}[label=\textup{(\arabic*)},leftmargin=2em]
\item In $J_a*E_q^+$, the only nontrivial generator $p$th power is $a^p=z$, giving $T_{17}(q)$.
\item In $J_{b,r}*E_q^+$, where $r\in\{1,\nu\}$, the only nontrivial generator $p$th power is $b^p=z^r$, giving $T_{18}(q,1)$ for $r=1$ and $T_{19}(q,\nu)$ for $r=\nu$.
\item In $J_0*E_q^+$, all generator $p$th powers are trivial, giving $T_{20}(q)$.
\item In $J_0*E_q^-$, the only nontrivial generator $p$th power is $x_1^p=z$, giving $T_{21}(q)$.
\item In $J_a*E_q^-$, we have $a^p=x_1^p=z$ and $b^p=1$. Set
$A=ax_1^{-1},\qquad Y_1=y_1c_0^{-1}.$
The inverse expressions $a=Ax_1$ and $y_1=Y_1c_0$ show that the new elements together with the unchanged generators generate the original product. Since $[a,x_1]=[y_1,c_0]=1$, we have
\[
A^p=a^px_1^{-p}=1,\qquad Y_1^p=y_1^pc_0^{-p}=1.
\]
The mixed commutators between the original factors are trivial. Using the commutator identities and the fact that $x_1$ centralizes $c_0$, we obtain
\begin{gather*}
[b,A]=[b,x_1^{-1}][b,a]^{x_1^{-1}}=c_0,\qquad [c_0,A]=[c_0,x_1^{-1}][c_0,a]^{x_1^{-1}}=z,\\
[x_1,Y_1]=[x_1,c_0^{-1}][x_1,y_1]^{c_0^{-1}}=z=x_1^p.
\end{gather*}
All commutators among $a,x_1^{-1},y_1,c_0^{-1}$ are central. As $[a,c_0]=z^{-1}$, the mixed commutator of the two new generators is
\begin{align*}
[A,Y_1]&=[a,y_1][a,c_0^{-1}][x_1^{-1},y_1][x_1^{-1},c_0^{-1}]\\
&=[c_0,a][x_1,y_1]^{-1}=zz^{-1}=1.
\end{align*}
Also $[A,x_1]=[b,Y_1]=[c_0,Y_1]=1$. Since $d$ commutes with $a,c_0,x_1,y_1$, it commutes with $A,Y_1$, and $[b,d]=z$ is unchanged. For $i\ge2$, both new generators commute with $x_i,y_i$, since their constituent old generators do. They also commute with $z$. All relations involving only unchanged generators remain valid, including their power relations. Thus the new generators satisfy precisely the presentation of $T_{21}(q)$, giving an epimorphism onto $J_a*E_q^-$. Both groups have order $p^{2q+5}$ by the central product construction and case~(4). Consequently,
$J_a*E_q^-\cong J_0*E_q^-\cong T_{21}(q).$
\item In $J_{b,r}*E_q^-$, where $r\in\{1,\nu\}$, we have $b^p=z^r$, $x_1^p=z$ and $a^p=1$. Set
$B=bx_1^{-r},\qquad Y_1=y_1d^r.$
Since $b=Bx_1^r$ and $y_1=Y_1d^{-r}$, the new elements and the unchanged generators generate the original product. As $[b,x_1]=[y_1,d]=1$, we obtain
\[
B^p=b^px_1^{-rp}=z^rz^{-r}=1,\qquad Y_1^p=y_1^pd^{rp}=1.
\]
All commutators among $b,x_1^{-r},y_1,d^r$ are central. In particular, $[b,y_1]=[x_1,d]=1$ and $[b,d]=[x_1,y_1]=z$, so
\begin{align*}
[B,Y_1]&=[b,y_1][b,d^r][x_1^{-r},y_1][x_1^{-r},d^r]\\
&=[b,d]^r[x_1,y_1]^{-r}=z^rz^{-r}=1.
\end{align*}
Using the original mixed commutator relations and $[b,a]=c_0$, we also have
\begin{gather*}
[B,a]=[b,a]^{x_1^{-r}}[x_1^{-r},a]=c_0,\qquad [B,d]=[b,d]^{x_1^{-r}}[x_1^{-r},d]=z,\\
[x_1,Y_1]=[x_1,d^r][x_1,y_1]^{d^r}=z=x_1^p.
\end{gather*}
Here $x_1$ commutes with $c_0$, so the conjugation in the first equality leaves $c_0$ fixed; no centrality of $c_0$ in the whole group is required. The unchanged relation $[c_0,a]=z$ also holds. The trivial commutator relations involving the changed generators are
\[
[B,x_1]=[B,c_0]=[a,Y_1]=[c_0,Y_1]=[d,Y_1]=1,
\]
which follow from the original relations. For $i\ge2$, both $B,Y_1$ commute with $x_i,y_i$, and both commute with $z$. All relations involving only unchanged generators, including their power relations, are preserved. The new generators therefore satisfy the defining relations of $T_{21}(q)$, inducing an epimorphism from $T_{21}(q)$ onto $J_{b,r}*E_q^-$. The equality of their orders $p^{2q+5}$ makes it an isomorphism. Hence
\[
J_{b,r}*E_q^-\cong J_0*E_q^-\cong T_{21}(q)\qquad(r\in\{1,\nu\}).
\]
\end{enumerate}
These cases exhaust the eight choices of factors and give the five groups in the statement. Their pairwise nonisomorphism is established in Proposition~\ref{prop:stem-type-isomorphism}.
\end{proof}

{The last reduction lemma treats $H=(E*K)\times L$ with $E$ extraspecial and $K\cong C_{p^2}$.}

\begin{lem}\label{lem:reduction-gen-extra-cyclic}
Under the common hypotheses of the reduction lemmas {(Setting~\ref{set:common})}, suppose that
\[
H=(E*K)\times L,
\]
where $E$ is extraspecial of order $p^{2q+1}$
with $q\geq1$, $K\cong C_{p^2}$, $L$ is elementary
abelian, and
\[
E\cap K=K^p=\gamma_2(E)
=N\cap H=Z(N).
\]
Then $L=1$, $n=2q+5$, and there exists a
stem subgroup of maximal class $N_1\leq T$ of order
$p^4$ such that
\[
T=J*E,\qquad J=N_1K,
\]
where $|J|=p^5$ and
\[
N_1\cap K=[N_1,K]=K^p
=Z(N_1)=Z(T).
\]
Moreover, $T$ is not capable, and for $p\geq5$,
$J\cong\Phi_7(2111)c$.
\end{lem}

\begin{proof}

Put $Z=Z(T)=Z(N)=\gamma_2(E)$ and $B=KL$. Since $H=(E*K)\times L$, the subgroups $K$ and $L$ commute and intersect trivially. Thus $B=K\times L$ is abelian, $H=EB$, and $[E,B]=1$. If $e=kl\in E\cap B$, with $k\in K$ and $l\in L$, then $l=k^{-1}e\in(E*K)\cap L=1$. Hence $e=k\in E\cap K=Z$. Conversely, $Z=K^p\leq E\cap K\leq E\cap B$. Therefore
\[
E\cap B=E\cap K=K^p=Z=\gamma_2(E)=N\cap H,
\]
where the last equality is a hypothesis of the lemma.

The general construction for $H=EB$ in the proof of Lemma~\ref{lem:reduction-gen-extra-elementary} therefore applies. It gives a stem subgroup of maximal class $N_1=C_{NE}(E)$ of order $p^4$ and a subgroup $J=N_1B$ such that $T=J*E$, $J\cap E=Z$, and $J^{\mathrm{ab}}$ is elementary abelian. By \eqref{eq:reduction-residual-stem} and the same construction,
\[
Z(J)=\gamma_3(J)=Z(N_1)=Z,\qquad
\gamma_2(J)=\gamma_2(T)\cong C_p\times C_p,
\]
and $N_1\cap B=Z\cap B=Z$, since $Z=K^p\leq B$. Moreover,
$[N_1,B]\leq[NE,B]\leq Z$. Since $|B|\geq |K|=p^2$, we have
\[
|J|=\frac{|N_1||B|}{|N_1\cap B|}\geq\frac{p^4p^2}{p}=p^5.
\]
Thus $J$ is stem of class three and $J=N_1B$ satisfies all the common hypotheses of the reduction lemmas.

Since $B$ is abelian and $N_1\cap B=Z$, the calculation in \eqref{eq:reduction-abelian-kernel} {(Lemma~\ref{lem:abelian-kernel}\textup{(iii)})}, applied to $J=N_1B$, yields
$B/Z\hookrightarrow(\mathbb F_p,+).$
On the other hand, identifying $Z=K^p$ with $K^p\times 1$ in $B=K\times L$, we have
\[
B/Z\cong (K\times L)/(K^p\times 1)
\cong (K/K^p)\times L\cong C_p\times L.
\]
Consequently, $p|L|=|B/Z|\leq p$, so $L=1$.

It follows that $B=K\cong C_{p^2}$, $J=N_1K$, and $N_1\cap K=K^p=Z(N_1)=Z$. Applying Lemma~\ref{lem:reduction-cyclic} to $J=N_1K$ gives $|J|=p^5$, $[N_1,K]=Z(J)=Z$, and, for $p\geq5$, $J\cong\Phi_7(2111)c$. Since $T=J*E$ and $J\cap E=Z$, Definition~\ref{def:central-prod} gives
\[
|T|=\frac{|J||E|}{|J\cap E|}
=\frac{p^5p^{2q+1}}{p}=p^{2q+5}.
\]
Hence $n=2q+5$.

Finally, $\gamma_2(E)=Z=\gamma_3(J)\leq\gamma_2(J)$, so $\gamma_2(J)\cap\gamma_2(E)=Z\ne1$. Therefore $T$ is not capable by Corollary~\ref{lem:central-prod-epicenter}.
\end{proof}

{For $p\ge5$, the next corollary identifies $T$ in this case.}

\begin{cor}\label{cor:reduction-gen-extra-cyclic-types}
Under the hypotheses of Lemma~\ref{lem:reduction-gen-extra-cyclic}, suppose in addition that $p\ge5$. {Then
\[
T\cong T_{22}(q)\cong \Phi_7(2111)c * E_q^+.
\]
The centers of order $p$ of the two factors are identified, and the isomorphism type is independent of the choice of identification.}
\end{cor}
\begin{proof}

By Lemma~\ref{lem:reduction-gen-extra-cyclic}, $T=J*E$, where $J=N_1K$ is a stem group of order $p^5$ with $J\cong J_c=\Phi_7(2111)c\cong T_9$, and $E\in\{E_q^+,E_q^-\}$ has order $p^{2q+1}$, with $q\ge1$ and $J\cap E=Z(J)=Z(E)=Z(T)\cong C_p$. By the general construction in Corollary~\ref{cor:reduction-extraspecial-types}, Step~1, the central identification does not affect the isomorphism type, and the joined presentations define stem groups of order
\[
|J_c*E_q^\pm|=\frac{|J_c||E_q^\pm|}{p}=p^{2q+5}.
\]

Using the presentation of $\Phi_7(2111)c$ in Section~\ref{sec:families}, simplified by Remark~\ref{rem:phi3-power}, rename $\alpha,\alpha_1,\alpha_2,\alpha_3,b_1$ as $a,b,c_0,z,d$, respectively. Adjoin the extraspecial generators from Lemma~\ref{lem:extraspecial-pres} and identify the central generators as in Corollary~\ref{cor:reduction-extraspecial-types}, Step~1(b). Both products have generators $a,b,c_0,z,d,x_1,y_1,\ldots,x_q,y_q$ and common relations
\[
[b,a]=c_0,\qquad [c_0,a]=[b,d]=[x_i,y_i]=z\quad(1\le i\le q),
\]
with all other basic commutators trivial, and
\[
a^p=b^p=c_0^p=z^p=1,\quad d^p=z,\quad y_i^p=1\ (1\le i\le q),\quad x_j^p=1\ (2\le j\le q).
\]
The only remaining relation is $x_1^p=1$ for $E_q^+$ and $x_1^p=z$ for $E_q^-$. In the former case the presentation is precisely that of $T_{22}(q)$ in Theorem~\ref{thm:stem-class}.

In the latter case, work in $P=J_c*E_q^-$ and put
$X_1=x_1d^{-1},\qquad B=by_1^{-1}.$
The inverse substitutions $x_1=X_1d$ and $b=By_1$ show that replacing $x_1,b$ by $X_1,B$ gives a generating set of $P$. Since $[x_1,d]=[b,y_1]=1$ and $x_1^p=d^p=z$, we have
\[
X_1^p=(x_1d^{-1})^p=x_1^pd^{-p}=zz^{-1}=1,\qquad B^p=(by_1^{-1})^p=b^py_1^{-p}=1.
\]
All remaining generator powers, including $d^p=z$, are unchanged.

The subgroup generated by $b,y_1,x_1,d$ has derived subgroup contained in $\langle z\rangle$, since all pairwise commutators of these generators lie in that central subgroup. Hence commutators within this subgroup are multiplicative in both arguments. In particular, $[b,d^{-1}]=z^{-1}$ and $[y_1^{-1},x_1]=[y_1,x_1]^{-1}=z$. We obtain
\[
\begin{aligned}
[B,X_1]&=[by_1^{-1},x_1d^{-1}]\\
&=[b,x_1][b,d^{-1}][y_1^{-1},x_1][y_1^{-1},d^{-1}]\\
&=z^{-1}z=1.
\end{aligned}
\]
Using the general commutator identities and the trivial mixed commutators between the original factors, we also obtain
\begin{gather*}
[B,a]=[b,a]^{y_1^{-1}}[y_1^{-1},a]=c_0,\qquad [B,d]=[b,d]^{y_1^{-1}}[y_1^{-1},d]=z,\\
[X_1,y_1]=[x_1,y_1]^{d^{-1}}[d^{-1},y_1]=z.
\end{gather*}
In the first calculation, $[b,a]^{y_1^{-1}}=c_0$ since $[c_0,y_1]=1$. The remaining commutators involving the changed generators are trivial:
\[
\begin{aligned}
[B,y_1]&=[by_1^{-1},y_1]=1, & [B,c_0]&=[by_1^{-1},c_0]=1,\\
[X_1,a]&=[x_1d^{-1},a]=1, & [X_1,c_0]&=[x_1d^{-1},c_0]=1,\\
[X_1,d]&=[x_1d^{-1},d]=1.
\end{aligned}
\]
For $i\ge2$, the elements $b,y_1,x_1,d$ commute with $x_i,y_i$, so $B$ and $X_1$ do also. The element $z$ remains central, and all relations among unchanged generators, in particular $[c_0,a]=z$ and $[x_i,y_i]=z$ for $2\le i\le q$, remain valid.

Thus the assignment $b\mapsto B$, $x_1\mapsto X_1$, fixing all the other named generators, respects every defining relation of $T_{22}(q)$ in $P$. It induces an epimorphism $T_{22}(q)\to P$ by the universal property of presentations and the inverse substitutions. The source is isomorphic to $J_c*E_q^+$ by the preceding case, so both groups have order $p^{2q+5}$. The epimorphism is therefore an isomorphism. Consequently,
$J_c*E_q^-\cong J_c*E_q^+\cong T_{22}(q),$
and the two possibilities for $E$ exhaust the claim.
\end{proof}

{
{Orders and exponents of characteristic subgroups distinguish the $17$ structural families; square classes distinguish the representatives within each of the five parameterized families.}

\begin{lem}\label{lem:stem-structural-families}
Let $p\ge5$. Group the $22$ presentations in Theorem~\ref{thm:stem-class} into $17$ structural families by treating each of the five square class pairs
\[
\{T_2(1),T_3(\nu)\},\quad
\{T_6(1),T_7(\nu)\},\quad
\{T_{12}(q,1),T_{13}(q,\nu)\},\quad
\{T_{14}(q,1),T_{15}(q,\nu)\},\quad
\{T_{18}(q,1),T_{19}(q,\nu)\}
\]
as a single family (with $q\ge1$ fixed in the last three). Then:
\begin{enumerate}[label=\textup{(\roman*)}]
\item\label{prop:stem-type-orders} Representatives from distinct order branches $p^4,p^5,p^{2q+4},p^{2q+5}$ ($q\ge1$) are nonisomorphic, and within each of the last two branches the group order uniquely determines $q$.
\item\label{prop:stem-type-invariants} At any fixed order, representatives from distinct structural families are nonisomorphic.
\end{enumerate}
\end{lem}

\begin{proof}
\textup{(i)} The groups in the first two branches have orders $p^4$ and $p^5$ by Proposition~\ref{prop:phi3-pres} and Corollary~\ref{cor:phi7-struct}, while those in the last two branches are the central products constructed in Corollaries~\ref{cor:reduction-extraspecial-types}, \ref{cor:reduction-gen-extra-elementary-types}, and~\ref{cor:reduction-gen-extra-cyclic-types}, of orders $p^{2q+4}$ and $p^{2q+5}$ with $q\ge1$. Since $p^{2q+4}$ is an even power of $p$ greater than $p^4$ and $p^{2q+5}$ is an odd power of $p$ greater than $p^5$, the four order branches are mutually disjoint, and the group order determines $q$ within each of the last two branches.

\textup{(ii)} For any group $T$ in Theorem~\ref{thm:stem-class}, we have $\gamma_2(T)=\langle c_0,z\rangle\cong C_p\times C_p$ and $Z(T)=\gamma_3(T)=\langle z\rangle\cong C_p$ by the defining relations and the preceding constructions: the small groups have the stated center and derived subgroup by Theorem~\ref{thm:small-stem-quotients}, and the larger groups by the central product construction in Corollary~\ref{cor:reduction-extraspecial-types}. Consider the subgroups
\[
V=Z_2(T),\qquad C=C_T(\gamma_2(T)),\qquad Z(C),\qquad U=C_T(V).
\]
Because $Z_2(T)$ and $\gamma_2(T)$ are characteristic in $T$, and the centralizer and center of a characteristic subgroup are again characteristic, all four subgroups are characteristic in $T$. Moreover, since $p\ge5$ and $\cl(T)=3$, Lemma~\ref{lem:power-map}(ii) shows that the $p$th power map $x\mapsto x^p$ is a homomorphism on $T$ (and hence on every subgroup of $T$). Consequently, the exponent of any nontrivial subgroup generated by a subset of the generators in Theorem~\ref{thm:stem-class} equals $p^2$ if at least one of those generators has order $p^2$, and $p$ otherwise. The collected expressions used below are unique. Indeed, order the generators as $a,b,d,x_1,y_1,\ldots,x_q,y_q,c_0,z$, omitting the generators that do not occur. The commutator of any two generators lies in the subgroup generated by generators later than both, and each generator's $p$th power is trivial or a power of $z$ (with $z^p=1$). The subgroups generated by successive tails of this ordering form a normal series with cyclic factors of order at most $p$: conjugation by each generator preserves every tail, by the commutator relations. Conjugation by its inverse also preserves the tail, since its $p$th power is central. Each generator's $p$th power lies in the next tail. Consequently the corresponding monomials span. Moving $c_0,z$ to the positions used below preserves this spanning property, since $c_0$ commutes with $d,x_i,y_i$ and $z$ is central. Their number equals the known group order by (i) {of this lemma}, proving uniqueness. 

\emph{Case 1: $|T|=p^4$.} Every element of $T$ has a unique collected expression
\[
g=a^ib^jc_0^kz^\ell,\qquad 0\le i,j,k,\ell<p.
\]
Using $[b,a]=c_0$, $[c_0,a]=z$, and the centrality of $z$, we obtain
\[
[g,a]\equiv c_0^j\pmod{\langle z\rangle},\qquad
[g,b]\equiv c_0^{-i}\pmod{\langle z\rangle},\qquad
[c_0,g]=z^i.
\]
By definition, $g\in V=Z_2(T)$ if and only if $[g,a],[g,b]\in Z(T)=\langle z\rangle$, which holds if and only if $i=j=0$. Similarly, since $\gamma_2(T)=\langle c_0,z\rangle$ and $z$ is central, $g\in C=C_T(\gamma_2(T))$ if and only if $[c_0,g]=1$, which holds if and only if $i=0$. In particular, $C=\langle b,c_0,z\rangle$ is abelian (since $[b,c_0]=1$), so $Z(C)=C$. Reading the $p$th powers of $a,b,c_0,z$ from Theorem~\ref{thm:stem-class}\ref{type:T1}--\ref{type:T4} yields
\[
V=\langle c_0,z\rangle,\qquad C=Z(C)=\langle b,c_0,z\rangle,
\]
and the invariant tuples
\[
\begin{array}{c@{\quad}|@{\quad}ccc}
\toprule
\text{Family} & \exp(T) & \exp(V) & \exp(Z(C)) \\
\midrule
T_1 & p^2 & p & p \\
T_2(1),\;T_3(\nu) & p^2 & p & p^2 \\
T_4 & p & p & p \\
\bottomrule
\end{array}
\]
These tuples are pairwise distinct, separating the three structural families of order $p^4$.

\emph{Case 2: $|T|=p^5$.} Every element of $T$ has a unique collected expression
\[
g=a^ib^jc_0^kz^\ell d^h,\qquad 0\le i,j,k,\ell,h<p.
\]
The additional basic commutator $[b,d]=z$ is central, while $d$ commutes with $a,c_0,z$. Therefore $[g,a]\equiv c_0^j\pmod{\langle z\rangle}$, $[g,b]\equiv c_0^{-i}\pmod{\langle z\rangle}$, $[c_0,g]=z^i$, and $[g,d]=z^j$. As in Case~1, $g\in V$ if and only if $i=j=0$, and $g\in C$ if and only if $i=0$. For $g$ to belong to $U=C_T(V)$, it must commute with $c_0,d,z$; the relations $[c_0,g]=z^i$ and $[g,d]=z^j$ force $i=j=0$, and conversely $c_0,d,z$ commute with one another. Hence
\[
V=\langle c_0,z,d\rangle,\qquad C=\langle b,c_0,z,d\rangle,\qquad U=\langle c_0,d,z\rangle.
\]
Reading the $p$th powers from Theorem~\ref{thm:stem-class}\ref{type:T5}--\ref{type:T9} gives
\[
\begin{array}{c@{\quad}|@{\quad}cccc}
\toprule
\text{Family} & \exp(T) & \exp(V) & \exp(C) & \exp(U) \\
\midrule
T_5 & p^2 & p & p & p \\
T_6(1),\;T_7(\nu) & p^2 & p & p^2 & p \\
T_8 & p & p & p & p \\
T_9 & p^2 & p^2 & p^2 & p^2 \\
\bottomrule
\end{array}
\]
These tuples are pairwise distinct, separating the four structural families of order $p^5$.

\emph{Case 3: $|T|=p^{2q+4}$ ($q\ge1$).} Every element of $T$ has a unique collected expression
\[
g=a^ib^jc_0^kz^\ell\prod_{t=1}^q x_t^{u_t}y_t^{v_t},\qquad 0\le i,j,k,\ell,u_t,v_t<p.
\]
Since $[x_t,y_t]=z$ is central and all other commutators involving $x_t,y_t$ are trivial, we again have $[g,a]\equiv c_0^j\pmod{\langle z\rangle}$, $[g,b]\equiv c_0^{-i}\pmod{\langle z\rangle}$, and $[c_0,g]=z^i$. Hence $g\in V$ if and only if $i=j=0$, and $g\in C$ if and only if $i=0$. For an element $g\in C$ (so $i=0$), we compute
\[
[g,x_t]=[y_t^{v_t},x_t]=z^{-v_t},\qquad [g,y_t]=[x_t^{u_t},y_t]=z^{u_t}\qquad(1\le t\le q),
\]
so centrality of $g$ in $C$ forces $u_t=v_t=0$ for all $1\le t\le q$. Conversely, $b,c_0,z$ centralize $C$. Thus
\[
V=\langle c_0,z,x_t,y_t\rangle,\qquad C=\langle b,c_0,z,x_t,y_t\rangle,\qquad Z(C)=\langle b,c_0,z\rangle.
\]
Reading the $p$th powers from Theorem~\ref{thm:stem-class}\ref{type:T10}--\ref{type:T16} yields
\[
\begin{array}{c@{\quad}|@{\quad}ccc}
\toprule
\text{Family} & \exp(T) & \exp(V) & \exp(Z(C)) \\
\midrule
T_{10}(q) & p^2 & p & p \\
T_{11}(q) & p^2 & p^2 & p \\
T_{12}(q,1),\;T_{13}(q,\nu) & p^2 & p & p^2 \\
T_{14}(q,1),\;T_{15}(q,\nu) & p^2 & p^2 & p^2 \\
T_{16}(q) & p & p & p \\
\bottomrule
\end{array}
\]
These triples are pairwise distinct, separating the five structural families of order $p^{2q+4}$.

\emph{Case 4: $|T|=p^{2q+5}$ ($q\ge1$).} Every element of $T$ has a unique collected expression
\[
g=a^ib^jc_0^kz^\ell d^h\prod_{t=1}^q x_t^{u_t}y_t^{v_t},\qquad 0\le i,j,k,\ell,h,u_t,v_t<p.
\]
The additional commutator $[b,d]=z$ is central, so the calculation of $V=Z_2(T)$ modulo $Z(T)$ still gives $i=j=0$, and the calculation of $C=C_T(\gamma_2(T))$ still gives $i=0$. To belong to $U=C_T(V)$, an element $g$ must commute with $c_0,d,x_t,y_t$. The relations
\[
[c_0,g]=z^i,\qquad [g,d]=z^j,\qquad [g,x_t]=z^{-v_t},\qquad [g,y_t]=z^{u_t}\qquad(1\le t\le q)
\]
force $i=j=u_t=v_t=0$ for every $1\le t\le q$. Conversely, $c_0,d,z$ centralize $V$. Hence
\[
V=\langle c_0,z,d,x_t,y_t\rangle,\qquad C=\langle b,c_0,z,d,x_t,y_t\rangle,\qquad U=\langle c_0,d,z\rangle.
\]
Reading the $p$th powers from Theorem~\ref{thm:stem-class}\ref{type:T17}--\ref{type:T22} yields
\[
\begin{array}{c@{\quad}|@{\quad}cccc}
\toprule
\text{Family} & \exp(T) & \exp(V) & \exp(C) & \exp(U) \\
\midrule
T_{17}(q) & p^2 & p & p & p \\
T_{18}(q,1),\;T_{19}(q,\nu) & p^2 & p & p^2 & p \\
T_{20}(q) & p & p & p & p \\
T_{21}(q) & p^2 & p^2 & p^2 & p \\
T_{22}(q) & p^2 & p^2 & p^2 & p^2 \\
\bottomrule
\end{array}
\]
These quadruples are pairwise distinct, separating the five structural families of order $p^{2q+5}$.
\end{proof}

{The next lemma shows that, in each of the five split families, the parameter matters only through its square class.}

\begin{lem}\label{lem:stem-square-classes}
Let $p\ge5$. In any of the five parameterized families
\[
\{T_2(1),T_3(\nu)\},\quad
\{T_6(1),T_7(\nu)\},\quad
\{T_{12}(q,1),T_{13}(q,\nu)\},\quad
\{T_{14}(q,1),T_{15}(q,\nu)\},\quad
\{T_{18}(q,1),T_{19}(q,\nu)\}
\]
(with $q\ge1$ fixed in the last three), replace the coefficient $1$ or $\nu$ in the relation $b^p=z^r$ by an arbitrary nonzero residue $r\in\mathbb F_p^\times$, and denote the resulting presentation by $T(r)$. Then:
\begin{enumerate}[label=\textup{(\roman*)}]
\item For every $r\in\mathbb F_p^\times$, the group $T(r)$ exists and has the same order as $T(1)$.
\item\label{prop:stem-type-square} For $r,s\in\mathbb F_p^\times$, we have $T(r)\cong T(s)$ if and only if $s/r\in(\mathbb F_p^\times)^2$. In particular, $T(1)\not\cong T(\nu)$ in each of the five families. If the order parameter is allowed to vary within a family, equality of that parameter is also necessary for isomorphism, by~(i).
\end{enumerate}
\end{lem}

\begin{proof}

\emph{Step 1. Existence and sufficiency for orders $p^{2q+4}$.} Consider the three coefficient families represented by $\{T_2(1),T_3(\nu)\}$, $\{T_{12}(q,1),T_{13}(q,\nu)\}$, and $\{T_{14}(q,1),T_{15}(q,\nu)\}$. For the small order family $\{T_2(1),T_3(\nu)\}$, set $q=0$ in the formulas below and omit all extraspecial generators $x_i,y_i$ and their relations. Fix the order $p^{2q+4}$. For any $r\in\mathbb F_p^\times$, let $s\in\{1,\nu\}$ be the representative of the square class of $r$, and choose $\mu\in\mathbb F_p^\times$ such that $s=r\mu^2$. Choose a positive integer representative $1\leq\mu<p$ for the powers in the following substitution. The group $T(s)$ is already known to exist (by Proposition~\ref{prop:phi3-pres} for $q=0$ and Corollary~\ref{cor:reduction-extraspecial-types} for $q\ge1$) and has order $p^{2q+4}$. In $T(s)$, define
\[
A=a^\mu,\qquad C_0=[b,A],\qquad Z_0=z^{\mu^2},\qquad X_i=x_i^{\mu^2}\quad(1\le i\le q).
\]
Using the commutator identity for groups of class three $[b,a^\mu]=[b,a]^\mu[b,a,a]^{\binom\mu 2}=c_0^\mu z^{\binom\mu 2}$ and the centrality of $z$, we obtain $C_0\equiv c_0^\mu\pmod{\langle z\rangle}$ and
\[
[C_0,A]=[c_0^\mu z^{\binom\mu 2},a^\mu]=[c_0,a]^{\mu^2}=z^{\mu^2}=Z_0.
\]
Similarly, since $[x_i,y_i]=z$ is central, $[X_i,y_i]=[x_i^{\mu^2},y_i]=[x_i,y_i]^{\mu^2}=Z_0$ for $1\le i\le q$, and
$b^p=z^s=z^{r\mu^2}=Z_0^r.$
Moreover, $A^p=(a^p)^\mu=1$, $C_0^p=(c_0^\mu z^{\binom\mu 2})^p=1$, $Z_0^p=(z^p)^{\mu^2}=1$, and $y_i^p=1$; in the $E_q^-$ family $\{T_{14}(q,1),T_{15}(q,\nu)\}$ we have $X_1^p=(x_1^p)^{\mu^2}=z^{\mu^2}=Z_0$ and $X_j^p=1$ for $2\le j\le q$, whereas $X_i^p=1$ for all $1\le i\le q$ in the $E_q^+$ families. Since $C_0\in\gamma_2(T(s))$ and the two original factors $\langle a,b,c_0,z\rangle$ and $\langle x_i,y_i,z\rangle$ commute, all other basic commutators among $A,b,C_0,Z_0,X_i,y_i$ are trivial. Since $p\nmid\mu$, taking the $\mu$th or $\mu^2$th power of an element preserves its cyclic subgroup. Thus $\langle A\rangle=\langle a\rangle$, $\langle Z_0\rangle=\langle z\rangle$, and $\langle X_i\rangle=\langle x_i\rangle$, including when $x_1$ has order $p^2$. Also $C_0z^{-\binom\mu 2}=c_0^\mu$ generates $\langle c_0\rangle$. Hence the new generators together with $b,y_i$ generate $T(s)$. Thus the presentation $T(r)$ maps surjectively onto $T(s)$.

Before the order of $T(r)$ is established, the monomials $a^ib^jc_0^kz^\ell\prod_{t=1}^q x_t^{u_t}y_t^{v_t}$ ($0\le i,j,k,\ell,u_t,v_t<p$) form a spanning set rather than a known normal form: in $T(r)$, commuting $a$ past $b$ introduces $c_0$, commuting $c_0$ past $a$ introduces only powers of the central element $z$, reordering the extraspecial generators $x_t,y_t$ introduces only powers of $z$, and every generator $p$th power reduces to a power of $z$ (or to $1$). The successive tail subgroup argument in Lemma~\ref{lem:stem-structural-families}, with $z$ placed last, applies to these relations without assuming finiteness or the exact order. Each factor is cyclic of order at most $p$. Hence every word collects into such a monomial, giving $|T(r)|\le p^{2q+4}=|T(s)|$. The epimorphism $T(r)\twoheadrightarrow T(s)$ is therefore an isomorphism, proving existence and the exact order $p^{2q+4}$ for every $r\in\mathbb F_p^\times$. Repeating the exact same substitution for arbitrary $r,s\in\mathbb F_p^\times$ with $s/r=\mu^2\in(\mathbb F_p^\times)^2$ then yields an epimorphism $T(r)\twoheadrightarrow T(s)$ between groups of equal order $p^{2q+4}$, hence an isomorphism $T(r)\cong T(s)$.

\emph{Step 2. Existence and sufficiency for orders $p^{2q+5}$.} Now consider the two coefficient families represented by $\{T_6(1),T_7(\nu)\}$ and $\{T_{18}(q,1),T_{19}(q,\nu)\}$, setting $q=0$ and omitting $x_i,y_i$ for order $p^5$. Fix the order $p^{2q+5}$. For $r\in\mathbb F_p^\times$, choose $s\in\{1,\nu\}$ in the square class of $r$ and $\mu\in\mathbb F_p^\times$ with $s=r\mu^2$. Use the same convention for the integer representative of $\mu$. In the known group $T(s)$ of order $p^{2q+5}$ (from Corollary~\ref{cor:phi7-struct} for $q=0$ and Corollary~\ref{cor:reduction-gen-extra-elementary-types} for $q\ge1$), define $A,C_0,Z_0,X_i$ as in Step~1 and set
$D_0=d^{\mu^2}.$
Because $[b,d]=z$ is central, we have $[b,D_0]=[b,d^{\mu^2}]=[b,d]^{\mu^2}=z^{\mu^2}=Z_0$. Furthermore, $D_0^p=(d^p)^{\mu^2}=1$, and $D_0$ commutes with $A,C_0,X_i,y_i$ since $d$ commutes with $a,c_0,x_i,y_i$. Together with the relations verified in Step~1, these are precisely the defining relations of $T(r)$. Since $\langle D_0\rangle=\langle d\rangle$, the new elements generate $T(s)$, inducing an epimorphism $T(r)\twoheadrightarrow T(s)$.

Relative to the collection argument in Step~1, the additional generator $d$ has trivial $p$th power and its only nontrivial basic commutator $[b,d]=z$ is central, so every element of $T(r)$ collects into $a^ib^jc_0^kz^\ell d^h\prod_{t=1}^q x_t^{u_t}y_t^{v_t}$ with exponents in $\{0,\ldots,p-1\}$. Hence $|T(r)|\le p^{2q+5}=|T(s)|$, so the epimorphism is an isomorphism. This proves existence and the exact order $p^{2q+5}$ for every $r\in\mathbb F_p^\times$ (completing~(i)), and the same substitution for arbitrary $r,s\in\mathbb F_p^\times$ with $s/r=\mu^2\in(\mathbb F_p^\times)^2$ gives $T(r)\cong T(s)$, proving sufficiency in~(ii).

\emph{Step 3. Necessity for orders $p^{2q+4}$.} Consider $\{T_2(1),T_3(\nu)\}$ ($q=0$), $\{T_{12}(q,1),T_{13}(q,\nu)\}$, or $\{T_{14}(q,1),T_{15}(q,\nu)\}$, and suppose $\psi:T(r)\to T(s)$ is an isomorphism for $r,s\in\mathbb F_p^\times$. Write $a_r,b_r,c_{0,r},z_r$ for the generators of $T(r)$ and $a,b,c_0,z$ for those of $T(s)$, so that $b_r^p=z_r^r$ and $b^p=z^s$. The characteristic subgroup computations of Lemma~\ref{lem:stem-structural-families} apply to every nonzero coefficient: the preceding existence argument gives the same order and stem structure, and the commutator relations are unchanged. By Cases~1 and~3 of that proof, in $T(s)$ we have $Z(C)=\langle b,c_0,z\rangle=\langle b\rangle\gamma_2(T(s))$ and $T(s)/C=\langle aC\rangle\cong C_p$, so the characteristic quotients $Z(C)/\gamma_2(T(s))$ and $T(s)/C$ are cyclic of order $p$, generated by the images of $b$ and $a$, respectively (with the analogous descriptions in $T(r)$). Since $\psi$ preserves the characteristic subgroups $Z(C)$, $\gamma_2$, and $C$, it induces isomorphisms between the corresponding quotients. Choose integer representatives $1\leq\lambda,\mu<p$ of the resulting nonzero coefficients, so that
\[
\psi(b_r)=b^\lambda v\quad(v\in\gamma_2(T(s))),\qquad \psi(a_r)=a^\mu w\quad(w\in C).
\]
Because $Z(C)$ is abelian and $\exp(\gamma_2(T(s)))=p$, we obtain
\[
\psi(b_r^p)=(b^\lambda v)^p=b^{\lambda p}v^p=b^{\lambda p}=z^{s\lambda}.
\]
We have $[b,w]=1$ since $b\in Z(C)$, $[v,w]=1$ since $w\in C=C_{T(s)}(\gamma_2(T(s)))$, and $[v,a^\mu]\in\langle z\rangle$ since $[\gamma_2(T(s)),T(s)]=\langle z\rangle$. Expanding the commutator modulo $\langle z\rangle$ therefore gives
\[
\psi(c_{0,r})=[\psi(b_r),\psi(a_r)]=[b^\lambda v,a^\mu w]\equiv [b^\lambda,a^\mu]\equiv c_0^{\lambda\mu}\pmod{\langle z\rangle}.
\]
Write $\psi(c_{0,r})=c_0^{\lambda\mu}z^t$ for some integer $t$. Since $w\in C$ centralizes $c_0$ and $[c_0,a]=z$ is central, commuting once more with $\psi(a_r)=a^\mu w$ yields
\[
\psi(z_r)=[\psi(c_{0,r}),\psi(a_r)]=[c_0^{\lambda\mu}z^t,a^\mu w]=[c_0^{\lambda\mu},a^\mu]=z^{\lambda\mu^2}.
\]
Applying $\psi$ to the relation $b_r^p=z_r^r$ now gives $z^{s\lambda}=z^{r\lambda\mu^2}$. Since $|z|=p$ and $\lambda\in\mathbb F_p^\times$, we obtain $s\equiv r\mu^2\pmod p$, so $s/r=\mu^2\in(\mathbb F_p^\times)^2$.

\emph{Step 4. Necessity for orders $p^{2q+5}$.} Finally, consider $\{T_6(1),T_7(\nu)\}$ ($q=0$) or $\{T_{18}(q,1),T_{19}(q,\nu)\}$, and suppose $\psi:T(r)\to T(s)$ is an isomorphism for $r,s\in\mathbb F_p^\times$. Retain the notation of Step~3. Cases~2 and~4 of Lemma~\ref{lem:stem-structural-families} give $C=\langle b\rangle V$ and $T(s)/C=\langle aC\rangle\cong C_p$, so the characteristic quotients $C/V$ and $T(s)/C$ are cyclic of order $p$, generated by the images of $b$ and $a$, respectively. The induced isomorphisms on these characteristic quotients yield $\lambda,\mu\in\mathbb F_p^\times$ such that
\[
\psi(a_r)=a^\mu w\quad(w\in C),\qquad \psi(b_r)=b^\lambda v\quad(v\in V).
\]
The same characteristic subgroup computations apply for arbitrary nonzero coefficients, as in Step~3. Since all generators of $V$ have trivial $p$th powers, $\exp(V)=p$ in both families by Lemma~\ref{lem:power-map}(ii). $[b,v]\in Z(T(s))$ has order dividing $p$, and $p\mid\binom p2$ because $p\ge5$. The power formula for groups of class two therefore gives
\[
\psi(b_r^p)=(b^\lambda v)^p=b^{\lambda p}v^p[v,b^\lambda]^{\binom p2}=b^{\lambda p}=z^{s\lambda}.
\]
Modulo $Z(T(s))=\langle z\rangle$, the only nontrivial basic commutator among the generators of $T(s)$ is $[b,a]\langle z\rangle=c_0\langle z\rangle$; in particular, $C/\langle z\rangle$ is abelian and $V/\langle z\rangle=Z(T(s)/\langle z\rangle)$ is central in $T(s)/\langle z\rangle$. Consequently, $[b,w],[v,a],[v,w]\in\langle z\rangle$, which gives
\[
\psi(c_{0,r})=[\psi(b_r),\psi(a_r)]=[b^\lambda v,a^\mu w]\equiv [b^\lambda,a^\mu]\equiv c_0^{\lambda\mu}\pmod{\langle z\rangle}.
\]
Again, since $w\in C=C_{T(s)}(\gamma_2(T(s)))$ centralizes $c_0$ and $[c_0,a]=z$ is central, we obtain
\[
\psi(z_r)=[\psi(c_{0,r}),\psi(a_r)]=[c_0^{\lambda\mu},a^\mu]=z^{\lambda\mu^2}.
\]
Applying $\psi$ to $b_r^p=z_r^r$ yields $z^{s\lambda}=z^{r\lambda\mu^2}$, whence $s/r=\mu^2\in(\mathbb F_p^\times)^2$. Since $\nu$ is a quadratic nonresidue modulo $p$, we have $\nu/1=\nu\notin(\mathbb F_p^\times)^2$, so $T(1)\not\cong T(\nu)$ in every family.
\end{proof}

{We now count the stem types and show that they are pairwise nonisomorphic.}

\begin{prop}\label{prop:stem-type-isomorphism}
Let $p\ge5$. The $22$ presentations listed in Theorem~\ref{thm:stem-class} fall into $17$ structural families ($3,4,5,5$ in the four order branches $p^4,p^5,p^{2q+4},p^{2q+5}$, respectively), five of which split into two square class types indexed by $r\in\{1,\nu\}$. The groups in Theorem~\ref{thm:stem-class} are pairwise nonisomorphic as the type and admissible order parameter $q\ge1$ vary.
\end{prop}

\begin{proof}
Counting the rows of Theorem~\ref{thm:stem-class} gives $4,5,7,6$ types in the four order branches, hence $22$ types across $17$ structural families. By Lemma~\ref{lem:stem-structural-families}, two groups from different order branches, with different parameters $q$, or from different structural families cannot be isomorphic. Within each of the five parameterized families, the two listed types correspond to $r=1$ and $r=\nu$, which are nonisomorphic by Lemma~\ref{lem:stem-square-classes}(ii). The same lemma shows that arbitrary nonzero coefficients give no further types. The small order distinctions agree with James and Girnat (see Section~\ref{sec:families} and~\cite[Theorems~6.4--6.5]{girnat2018}).
\end{proof}
}

\begin{proof}[Proof of Theorem~\ref{thm:stem-class}]

\emph{Step 1. Reduction to a subgroup of maximal class.}
Set $Z=Z(T)$ and $|T|=p^n$. By Lemma~\ref{lem:power-map}(iii), Proposition~\ref{prop:stem-center}(ii), and parts~(iii) and~(iv) of Proposition~\ref{thm:stem-quotient}, $T^{\mathrm{ab}}$ is elementary abelian and
\[
Z=\gamma_3(T)\cong C_p,\qquad T/Z\cong E_1^+\times C_p^{n-4},\qquad T^p\le Z.
\]
In particular, $n\ge4$. Let $N$ and $H$ be the preimages in $T$ of the two direct factors of $T/Z$, under a fixed isomorphism with $E_1^+\times C_p^{n-4}$. Since $(N/Z)(H/Z)=T/Z$, $(N/Z)\cap(H/Z)=1$, and $[N/Z,H/Z]=1$, we obtain
\[
T=NH,\qquad N\cap H=Z,\qquad |N|=|E_1^+|\,|Z|=p^4,\qquad [N,H]\le Z.
\]
Also $\gamma_2(H)\le Z$ and $H^p\le Z$. Since $[N,H]\le Z$, $\gamma_2(H)\le Z$, and $Z\le\gamma_2(T)$, it follows that $\gamma_2(T)=\gamma_2(N)Z$. Conjugation by elements of $H$ fixes every commutator of elements of $N$, so $[\gamma_2(N),H]=1$. Hence
\[
Z=\gamma_3(T)=[\gamma_2(N)Z,NH]=[\gamma_2(N),N]=\gamma_3(N).
\]
Since $\gamma_4(N)\le\gamma_4(T)=1$ and $Z\ne1$, we have $\cl(N)=3$. {The subgroup} $\gamma_2(N/Z)=\gamma_2(N)/Z$ has order $p$ because $N/Z\cong E_1^+$. Thus $|\gamma_2(N)|=p^2$, and $\gamma_2(N)=\gamma_2(T)\cong C_p\times C_p$. Consequently $N$ has maximal class, and Lemma~\ref{lem:max-class} gives $Z(N)=\gamma_3(N)=Z$.

\emph{Step 2. Exhaustion of the possible structures of $H$.}

\textup{(i)} If $H=Z$, then $T=N$ has order $p^4$ and class three. By the classification of groups of order $p^4$ (Section~\ref{sec:families} and Proposition~\ref{prop:phi3-pres}), $T$ is isomorphic to one of $T_1,T_2(1),T_3(\nu),T_4$.

Suppose henceforth that $H>Z$. Then $|T|>|N|=p^4$, so $n\ge5$, and the decomposition $T=NH$ satisfies the common hypotheses of the reduction lemmas {(Setting~\ref{set:common})}.

If $H$ is abelian, then $H^p\le Z$ implies $\exp(H)\le p^2$. Hence $H\cong C_{p^2}^{u}\times C_p^v$ for integers $u,v\ge0$. Since $|H^p|=p^u\le p$, we have $u\in\{0,1\}$.

\textup{(ii)} If $u=0$, choose a complement $L$ to $Z$ in the elementary abelian group $H$. Then $H=Z\times L$ with $L\ne1$, and
\[
T=NL,\qquad N\cap L=(N\cap H)\cap L=Z\cap L=1,\qquad [N,L]\le Z.
\]
Lemma~\ref{lem:reduction} gives $L\cong C_p$ and identifies $T$ with one of $T_5,T_6(1),T_7(\nu),T_8$.

\textup{(iii)} If $u=1$, write $H=\langle y\rangle\times L$, where $|y|=p^2$ and $L$ is elementary abelian. Since $1\ne H^p=\langle y^p\rangle\le Z$ and $|Z|=p$, we have $\langle y^p\rangle=Z$. By~\eqref{eq:reduction-abelian-kernel} {(Lemma~\ref{lem:abelian-kernel}\textup{(iii)})}, $H/Z\hookrightarrow(\mathbb F_p,+)$. On the other hand,
$H/Z\cong(\langle y\rangle/\langle y^p\rangle)\times L\cong C_p\times L.$
Thus $p|L|\le p$, so $L=1$. Lemma~\ref{lem:reduction-cyclic} now gives $T\cong T_9$.

If $H$ is {nonabelian}, then $1\ne\gamma_2(H)\le Z$ implies $\gamma_2(H)=Z$. Since $H^p\le Z$, Burnside's basis theorem gives $\Phi(H)=H^p\gamma_2(H)=Z$. Thus $H$ is generalized extraspecial by Definition~\ref{def:gen-extra}. Transporting the decompositions of Corollary~\ref{cor:gen-extra-struct} to subgroups of $H$ yields the following three cases, with $q\ge1$.

\textup{(iv)} If $H$ is extraspecial of order $p^{2q+1}$, then $N\cap H=Z=\gamma_2(H)$. Lemma~\ref{lem:reduction-extraspecial} gives $T=N_1*H$ and $n=2q+4$, and Corollary~\ref{cor:reduction-extraspecial-types} identifies $T$ with one of $T_{10}(q),T_{11}(q),T_{12}(q,1),T_{13}(q,\nu),T_{14}(q,1),T_{15}(q,\nu),T_{16}(q)$.

\textup{(v)} If $H=E\times L$, where $E$ is extraspecial of order $p^{2q+1}$ and $L\ne1$ is elementary abelian, then $\gamma_2(H)=\gamma_2(E)=Z=N\cap H$. Lemma~\ref{lem:reduction-gen-extra-elementary} gives $L\cong C_p$, $T=(N_1\rtimes L)*E$, and $n=2q+5$. Corollary~\ref{cor:reduction-gen-extra-elementary-types} identifies $T$ with one of $T_{17}(q),T_{18}(q,1),T_{19}(q,\nu),T_{20}(q),T_{21}(q)$.

\textup{(vi)} If $H=(E*K)\times L$, where $E\cong E_q^+$, $K\cong C_{p^2}$, $L$ is elementary abelian, and $E\cap K=\gamma_2(E)=K^p$, then $\gamma_2(H)=\gamma_2(E)=K^p=Z=N\cap H$. Lemma~\ref{lem:reduction-gen-extra-cyclic} gives $L=1$, $T=J*E$ with $J=N_1K$ of order $p^5$, and $n=2q+5$. By Corollary~\ref{cor:reduction-gen-extra-cyclic-types}, $T\cong T_{22}(q)$.

These six cases exhaust the possibilities for $H$.

\emph{Step 3. Existence and uniqueness.}
Conversely, the groups $T_1,\ldots,T_9$ exist and satisfy the hypotheses by Proposition~\ref{prop:phi3-pres}, Corollary~\ref{cor:phi7-struct}, Theorem~\ref{thm:small-stem-quotients}, and Lemma~\ref{lem:power-map}(iii). The remaining presentations are realized by the central product constructions in Corollaries~\ref{cor:reduction-extraspecial-types}, \ref{cor:reduction-gen-extra-elementary-types}, and~\ref{cor:reduction-gen-extra-cyclic-types}; the general construction in the proof of Corollary~\ref{cor:reduction-extraspecial-types} also verifies the required stem structure, nilpotency class, derived subgroup, and abelianization. By Proposition~\ref{prop:stem-type-isomorphism}, whose proof uses Lemmas~\ref{lem:stem-structural-families} and~\ref{lem:stem-square-classes}, the representatives are pairwise nonisomorphic as the type and admissible parameter $q$ vary. Hence the classification is complete and unique.
\end{proof}

\begin{proof}[Proof of Corollary~\ref{cor:stem-structural-properties}]

\textup{(i)} By Theorem~\ref{thm:stem-class}, $T$ is a stem $p$-group of class three with elementary abelian abelianization and derived subgroup of order $p^2$. In each presentation, $[b,a]=c_0$ and $[c_0,a]=z$, and all other basic commutators belong to $\langle z\rangle$. The subgroup $D=\langle c_0,z\rangle$ is normal, since $[c_0,g]\in\langle z\rangle$ and $[z,g]=1$ for every generator $g$ of $T$. As $T/D$ is abelian, $\gamma_2(T)\leq D$; the reverse inclusion follows from the two displayed commutators. Thus $\gamma_2(T)=D$. Similarly, $[D,T]\leq\langle z\rangle$ and $[c_0,a]=z$ give $\gamma_3(T)=\langle z\rangle$. Since $c_0^p=z^p=1$, $[c_0,z]=1$, and $|D|=p^2$, we obtain $D\cong C_p\times C_p$. Since $\gamma_3(T)\ne1$, the element $z$ has order $p$. Proposition~\ref{prop:stem-center}(ii) yields $Z(T)=\gamma_3(T)=\langle z\rangle$.

\textup{(ii)} Since $T$ is stem and $|T|=p^n$, Proposition~\ref{prop:general-quotient}(i) gives $s=n$, and part~(iii) of that proposition yields $T/Z(T)\cong E_1^+\times C_p^{n-4}$.

\textup{(iii)} By part~(ii) and $Z(E_1^+)\cong C_p$,
\[
Z_2(T)/Z(T)=Z(T/Z(T))\cong Z(E_1^+)\times C_p^{n-4}\cong C_p^{n-3}.
\]
Since $|Z(T)|=p$, it follows that $|Z_2(T)|=p^{n-2}$.

\textup{(iv)} By Lemma~\ref{lem:power-map}(ii), the $p$th power map is a homomorphism on $T$. In the presentations of $T_4,T_8,T_{16}(q),T_{20}(q)$, every generator has trivial $p$th power, so every element has order dividing $p$. As these groups are nontrivial, their exponent is $p$. In each of the remaining presentations, some generator $g$ satisfies $g^p=z$ or $g^p=z^\nu$. Since $|z|=p$ and $\nu\ne0$ in $\mathbb F_p$, we have $g^p\ne1$. The bound $\exp(T)\leq p^2$ from Proposition~\ref{prop:general-quotient}(iv) therefore gives $\exp(T)=p^2$ in every remaining case.

\textup{(v)} Let $S$ be the subgroup generated by all generators of $T$ other than $a,b$, namely $c_0,z$ and, whenever present, $d,x_1,y_1,\ldots,x_q,y_q$. The defining commutators give $[S,T]\leq\langle z\rangle=Z(T)\leq S$. Indeed, the images of the generators of $S$ in $T/Z(T)$ commute with every generator of that quotient. Hence $S\unlhd T$ and $S\leq Z_2(T)$. Since $[b,a]=c_0\in S$ and $a^p,b^p\in\langle z\rangle\leq S$, the quotient $T/S$ is elementary abelian and generated by $aS,bS$. Thus $|T:S|\leq p^2$, whereas part~(iii) gives $|T:Z_2(T)|=p^2$. Consequently,
$S=Z_2(T),\qquad T/Z_2(T)\cong C_p^2.$
{The group} $T^{\mathrm{ab}}$ is elementary abelian of order $|T|/|\gamma_2(T)|=p^{n-2}$, so $T^{\mathrm{ab}}\cong C_p^{n-2}$; and $\cl(T)=3$ gives $Z_3(T)=T$.

\textup{(v.1)} If $|T|=p^4$, then $S=\langle c_0,z\rangle=\gamma_2(T)\cong C_p^2$ by part~(i).

\textup{(v.2)} If $|T|=p^5$, then $S=\langle c_0,z,d\rangle$ is abelian and has order $p^3$. For $T_5,T_6(1),T_7(\nu),T_8$, all three generators have trivial $p$th powers, whence $S\cong C_p^3$. For $T_9$, the relation $d^p=z$ gives $|d|=p^2$ and $S=\langle d,c_0\rangle$. The unique subgroup of order $p$ of $\langle d\rangle$ is $\langle z\rangle$, and $\langle c_0\rangle\cap\langle z\rangle=1$ by part~(i). Since $|c_0|=p$, it follows that $\langle d\rangle\cap\langle c_0\rangle=1$. As $[d,c_0]=1$, we have $S=\langle d\rangle\times\langle c_0\rangle\cong C_{p^2}\times C_p$.

\textup{(v.3)} If $|T|=p^{2q+4}$ with $q\geq1$, put $E=\langle x_1,y_1,\ldots,x_q,y_q,z\rangle$. By the central product constructions in Corollary~\ref{cor:reduction-extraspecial-types}, this is an embedded extraspecial factor, isomorphic to $E_q^+$ for $T_{10}(q),T_{12}(q,1),T_{13}(q,\nu),T_{16}(q)$ and to $E_q^-$ for $T_{11}(q),T_{14}(q,1),T_{15}(q,\nu)$. The generator $c_0$ centralizes $E$ and satisfies $c_0^p=1$. By the presentations in Lemma~\ref{lem:extraspecial-pres}, multiplication induces an epimorphism $E_q^\pm\times C_p\twoheadrightarrow S$, sending the extraspecial generators to $x_i,y_i,z$ and the cyclic generator to $c_0$. Its domain has order $p^{2q+1}p=p^{2q+2}=|S|$ by part~(iii). Thus $S\cong E_q^\pm\times C_p$, with the sign as indicated above.

\textup{(v.4)} If $|T|=p^{2q+5}$ with $q\geq1$, put $E=\langle x_1,y_1,\ldots,x_q,y_q,z\rangle$. For $T_{17}(q),\ldots,T_{21}(q)$, this is the embedded extraspecial factor in Corollary~\ref{cor:reduction-gen-extra-elementary-types}, of plus type for $T_{17}(q),T_{18}(q,1),T_{19}(q,\nu),T_{20}(q)$ and minus type for $T_{21}(q)$. The elements $c_0,d$ commute with each other, centralize $E$, and have trivial $p$th powers. Multiplication therefore induces an epimorphism $E_q^\pm\times C_p^2\twoheadrightarrow S$, sending the cyclic generators to $c_0,d$. Both groups have order $p^{2q+3}$, so $S\cong E_q^\pm\times C_p^2$.

For $T=T_{22}(q)$, Corollary~\ref{cor:reduction-gen-extra-cyclic-types} gives the embedded factor $E\cong E_q^+$. Here $d$ centralizes $E$, $d^p=z$, and $c_0$ centralizes both $E$ and $d$ with $c_0^p=1$. Let $C_{p^2}=\langle k\rangle$ and $C_p=\langle u\rangle$. Form $(E_q^+*C_{p^2})\times C_p$ by identifying the central generator $z_0$ of $E_q^+$ with $k^p$ as in Definition~\ref{def:central-prod}. Sending the extraspecial generators to $x_i,y_i,z$, and $k,u$ to $d,c_0$, respectively, preserves all defining relations, including $k^p=z_0$, since $d^p=z$. Thus it induces an epimorphism $(E_q^+*C_{p^2})\times C_p\twoheadrightarrow S$. The domain has order $(p^{2q+1}p^2/p)p=p^{2q+3}=|S|$, so this epimorphism is an isomorphism.

The second center types are those in Table~\ref{tab:stem-classification}.
\end{proof}

The classification for $q=1$ recovers the stem groups in James's family $\Phi_{22}$. The changes of generators above also help explain why an additional normalization is needed for arbitrary groups.

\begin{rem}\label{rem:phi22-and-uniqueness}
For $q = 1$, the seven groups of types $T_{10}$--$T_{16}$ of Theorem~\ref{thm:stem-class} are precisely the seven stem groups of order $p^6$ in $\Phi_{22}$ listed in Corollary~\ref{cor:phi22-struct}. Note also that in Corollary~\ref{thm:nonstem-class}(ii) the stem factor $T$ is not unique unless it is normalized: as in the generator substitutions in Corollaries~\ref{cor:reduction-extraspecial-types} and~\ref{cor:reduction-gen-extra-elementary-types}, adjoining a central element of order $p^2$ can absorb a $p$th power relation of $T$. The precise statement is Proposition~\ref{prop:absorb} below.
\end{rem}

\subsection{Classification of arbitrary groups}\label{subsec:arbitrary-classification}

{The structural decomposition in Section~\ref{sec:preliminaries} reduces the general classification to direct and central products of stem groups with abelian factors. Uniqueness in the central product case requires a stem factor of exponent $p$.}

The exponent-$p$ groups in Corollary~\ref{cor:stem-structural-properties}(iv) provide the normalized stem factors. {These factors arise from central products involving stem groups of exponent $p^2$.} For a finite $p$-group $P$, write $\Omega_1(P)=\langle x\in P:x^p=1\rangle$.

\begin{prop}\label{prop:absorb}
Let $p\ge5$, let $T$ be a stem group as in Theorem~\ref{thm:stem-class} with $Z(T)=\langle z\rangle$, and let $K=\langle k\rangle\cong C_{p^2}$. Form $P=T*K$ by identifying $k^p$ with $z$. Then $T_0=\Omega_1(P)$ is a characteristic stem subgroup of $P$ of exponent $p$ such that
\[
P=T_0*K,\qquad |T_0|=|T|,\qquad
Z(T_0)=T_0\cap K=\gamma_3(T_0)=\langle z\rangle,
\]
and $\gamma_2(T_0)=\gamma_2(T)$. Consequently, $T_0$ is isomorphic to $T_4$, $T_8$, $T_{16}(q)$ or $T_{20}(q)$ according as $|T|=p^4$, $p^5$, $p^{2q+4}$ or $p^{2q+5}$.
\end{prop}

\begin{proof}
Since $K$ is central, $\gamma_i(P)=\gamma_i(T)$ for $i\ge2$, and $Z(P)=Z(T)K=K$. By Lemma~\ref{lem:power-map}, $T^p\le\langle z\rangle$. Thus $(tk^i)^p=t^pk^{ip}\in\langle z\rangle$ for every $t\in T$ and $i\in\mathbb Z$. Since $k^p=z$, the $p$th power map
$f:P\longrightarrow\langle z\rangle,\qquad x\longmapsto x^p,$
is surjective and, by the same lemma, is a homomorphism. The subgroup $\Omega_1(P)$ equals $\ker f$ in this case (cf.~\cite{hall1934} on regular $p$-groups). Hence $T_0=\ker f$ is characteristic and has index $p$ in $P$. Since $|P|=p|T|$, we obtain $|T_0|=|T|$. Moreover,
$T_0\cap K=\{k^i:k^{ip}=1\}=\langle k^p\rangle=\langle z\rangle.$
The product $T_0K$ therefore has order $|P|$, and $[T_0,K]=1$. Consequently $P=T_0*K$.

As $K$ is central, $\gamma_i(T_0)=\gamma_i(P)=\gamma_i(T)$ for $i\ge2$. In particular, $\cl(T_0)=3$ and $\gamma_2(T_0)\cong C_p\times C_p$. Also, an element of $Z(T_0)$ commutes with both $T_0$ and $K$, so
\[
Z(T_0)=T_0\cap Z(P)=T_0\cap K=\langle z\rangle=\gamma_3(T_0).
\]
It follows that $T_0$ is stem. By definition every element of $T_0$ has order dividing $p$, and $T_0$ is nontrivial, so its exponent is $p$. Theorem~\ref{thm:stem-class} now identifies $T_0$: the only stem groups of exponent $p$ in Theorem~\ref{thm:stem-class} are $T_4$, $T_8$, $T_{16}(q)$ and $T_{20}(q)$, one at each order.
\end{proof}

We use the structural decomposition and Proposition~\ref{prop:absorb} to prove Corollary~\ref{thm:nonstem-class}. We establish uniqueness in both cases.

\begin{proof}[Proof of Corollary~\ref{thm:nonstem-class}]
\emph{Step 1. Structural decomposition.} Let $G$ satisfy the hypotheses, with $|G|=p^n$ and $|Z(G)|=p^m$. By Proposition~\ref{prop:general-quotient}(iv), $\exp(Z(G))\le p^2$. By Theorem~\ref{thm:decomp}, there exists a stem subgroup $T\le G$ with $\gamma_2(T)=\gamma_2(G)$ and $Z(T)=\gamma_3(T)\cong C_p$ such that
\[
G\cong\begin{cases}
T\times C_p^{m-1},&\exp(Z(G))=p,\\
(T*C_{p^2})\times C_p^{m-2},&\exp(Z(G))=p^2.
\end{cases}
\]
Indeed, $T\le G$ and $T\cap\gamma_2(G)=\gamma_2(T)$ because $\gamma_2(T)=\gamma_2(G)$. Thus the restriction of the natural map $G\to G^{\mathrm{ab}}$ to $T$ induces an embedding of $T^{\mathrm{ab}}$ into $G^{\mathrm{ab}}$, so $T^{\mathrm{ab}}$ is elementary abelian. As $\cl(T)=3$ and $\gamma_2(T)\cong C_p\times C_p$, Theorem~\ref{thm:stem-class} applies. In both decompositions $|G|=|T|p^{m-1}$, so $|T|=p^{n-m+1}$. In the second case Proposition~\ref{prop:absorb} permits us to replace $T$ by the stem group of exponent $p$ of the same order, giving the two asserted forms and the stated ranks of $A$. Since $Z(G)$ is nontrivial, these cases exhaust its possible exponents.

\emph{Step 2. The converse.} Let $T$ be any stem group in Theorem~\ref{thm:stem-class} and let $A$ be elementary abelian. For $G=T\times A$, we have $\gamma_i(G)\cong\gamma_i(T)$ for $i\ge2$ and $G^{\mathrm{ab}}\cong(T^{\mathrm{ab}})\times A$. Thus $G$ has class three, elementary abelian abelianization and derived subgroup isomorphic to $C_p\times C_p$. {Here} $Z(G)=Z(T)\times A\cong C_p\times A$.

For the second construction let $K=\langle k\rangle\cong C_{p^2}$ and form $P=T*K$ by identifying $k^p$ with a generator $z$ of $Z(T)$. Since $K$ is central, $\gamma_i(P)=\gamma_i(T)$ for $i\ge2$. In particular, $\cl(P)=3$ and $\gamma_2(P)\cong C_p\times C_p$. In $P^{\mathrm{ab}}$ the images of $T$ and $K$ commute and have trivial intersection. Indeed, writing $D=\gamma_2(P)=\gamma_2(T)$, we have $D\le T$ and $T\cap K=Z(T)\le D$. Therefore $T\cap KD=(T\cap K)D=D$, and the respective images $T/D$ and $KD/D$ intersect trivially. Moreover, $K\cap D=Z(T)$, so $KD/D\cong K/Z(T)$. Hence
\[
P^{\mathrm{ab}}\cong(T^{\mathrm{ab}})\times(K/\langle k^p\rangle)
\cong(T^{\mathrm{ab}})\times C_p.
\]
It follows that $G=P\times A$ satisfies all the hypotheses. Since $Z(P)=Z(T)K=K$, we have $Z(G)\cong C_{p^2}\times A$. The centers in the two constructions have exponents $p$ and $p^2$, respectively, so the two types cannot be isomorphic. This proves the assertions about the centers and the converse in both cases.

\emph{Step 3. Uniqueness in the direct product case.} Each stem group $T$ in Theorem~\ref{thm:stem-class} is directly indecomposable. Indeed, if $T=X\times Y$ with $X,Y\ne1$, then $|Z(T)|=|Z(X)||Z(Y)|\ge p^2$, contradicting $|Z(T)|=p$. If $T\times A\cong S\times B$ with $T,S$ stem and $A,B$ elementary abelian, the Krull--Remak--Schmidt theorem~\cite[Theorem~3.3.8]{robinson1996} gives $T\cong S$ and $A\cong B$: there is exactly one nonabelian directly indecomposable factor and all the other factors are cyclic of order $p$. This proves uniqueness in~(i).

\emph{Step 4. Uniqueness after normalization.} Proposition~\ref{prop:absorb} shows that the stem factor in $(T*C_{p^2})\times A$ may be chosen of exponent $p$ (for example, $\Phi_3(211)a*C_{p^2}\cong\Phi_3(1^4)*C_{p^2}$). For a normalized decomposition $G=(T*K)\times A$, write $g=tk^ia$ with $t\in T$, $a\in A$ and $i\in\mathbb Z$. Since $K$ and $A$ centralize $T$ and $\exp(T)=p$, we have $g^p=k^{ip}$. Thus $g^p=1$ if and only if $p\mid i$. This condition does not depend on the choice of expression $tk^ia$, since two such exponents of $k$ differ by a multiple of $p$ (the intersection $T\cap K$ is $\langle k^p\rangle$). As $\langle k^p\rangle\le T$, it follows that
$\Omega_1(G)=\{g\in G:g^p=1\}=T\times A.$
This subgroup is characteristic. Therefore an isomorphism between two normalized products $(T*K)\times A$ and $(S*K_S)\times B$ induces an isomorphism $T\times A\cong S\times B$. By Step~3, $T\cong S$ and $A\cong B$.

\emph{Step 5. Independence of the central identification.} Conversely, suppose $\alpha:T\to S$ is an isomorphism and $A\cong B$. Write $Z(T)=\langle z\rangle$, $Z(S)=\langle w\rangle$, $K=\langle k\rangle$ and $K_S=\langle k_S\rangle$, with $k^p=z$ and $(k_S)^p=w$. Then $\alpha(z)=w^r$ for some integer $r$ not divisible by $p$. The isomorphism $\beta:K\to K_S$ given by $\beta(k)=(k_S)^r$ satisfies $\beta(k^p)=w^r=\alpha(z)$. Consequently $\alpha\times\beta$ maps the diagonal subgroup defining the first central product onto that defining the second, and induces $T*K\cong S*K_S$. Taking direct products with $A\cong B$ gives the required isomorphism. This proves uniqueness in~(ii), including independence from the choice of central identification. The last assertion of the corollary is Proposition~\ref{prop:absorb}.
\end{proof}

The following remark explains why the normalization in Proposition~\ref{prop:absorb} is needed.

\begin{rem}\label{rem:normalization}
In the direct product case, uniqueness is a consequence of Krull--Remak--Schmidt. In the central product case, uniqueness holds after normalizing the stem factor to exponent $p$. Before normalization, different stem groups can give isomorphic central products; for instance, $\Phi_3(211)a\not\cong\Phi_3(1^4)$, but their central products with $C_{p^2}$ are isomorphic. For $P=T*C_{p^2}$ the normalized stem factor is the characteristic subgroup $\Omega_1(P)$ by Proposition~\ref{prop:absorb}. For $G=P\times A$ it is $\Omega_1(G)=\Omega_1(P)\times A$ that is characteristic; the original stem factor of exponent $p^2$ must not be identified with $\Omega_1(P)$.
\end{rem}

\begingroup
\subsection{Enumeration of isomorphism types}\label{subsec:enumeration}

{The unique stem representatives and the two disjoint decompositions in Corollary~\ref{thm:nonstem-class} give counts without repetition, refined by the exponents of the groups and their centers.}

\begin{proof}[Proof of Proposition~\ref{cor:count}]

\textup{(i)} By Theorem~\ref{thm:stem-class} and Proposition~\ref{prop:stem-type-isomorphism}, every stem $p$-group of nilpotency class three with elementary abelian abelianization and derived subgroup isomorphic to $C_p\times C_p$ is isomorphic to a unique representative among the $22$ types in Theorem~\ref{thm:stem-class} (with $q\ge 1$ in the last two order branches). Their orders, determined in Lemma~\ref{lem:stem-structural-families}(i), give four disjoint cases:
\begin{enumerate}[label=\textup{(i.\arabic*)},leftmargin=3em]
\item For $k=4$, only types~\ref{type:T1}--\ref{type:T4} have order $p^4$, namely $T_1,T_2(1),T_3(\nu),T_4$, so $\nstem(4)=4$.
\item For $k=5$, only types~\ref{type:T5}--\ref{type:T9} have order $p^5$, namely $T_5,T_6(1),T_7(\nu),T_8,T_9$, so $\nstem(5)=5$.
\item For an even integer $k\ge 6$, write $k=2q+4$ with $q=(k-4)/2\ge 1$. Only types~\ref{type:T10}--\ref{type:T16} have order $p^{2q+4}$, namely
\[
T_{10}(q),\ T_{11}(q),\ T_{12}(q,1),\ T_{13}(q,\nu),\ T_{14}(q,1),\ T_{15}(q,\nu),\ T_{16}(q),
\]
so $\nstem(k)=7$.
\item For an odd integer $k\ge 7$, write $k=2q+5$ with $q=(k-5)/2\ge 1$. Only types~\ref{type:T17}--\ref{type:T22} have order $p^{2q+5}$, namely
\[
T_{17}(q),\ T_{18}(q,1),\ T_{19}(q,\nu),\ T_{20}(q),\ T_{21}(q),\ T_{22}(q),
\]
so $\nstem(k)=6$.
\end{enumerate}
By Corollary~\ref{cor:stem-structural-properties}(iv), in each of these four cases there is a unique stem representative of exponent $p${ (}namely $T_4$ for $k=4$, $T_8$ for $k=5$, $T_{16}(q)$ for $k=2q+4$, and $T_{20}(q)$ for $k=2q+5${), }while the remaining $\nstem(k)-1$ representatives have exponent $p^2$.

\textup{(ii)} Let $G$ be a group of order $p^n$ ($n\ge 4$) satisfying the hypotheses. By Proposition~\ref{prop:general-quotient}(iv), $\exp(Z(G))\in\{p,p^2\}$, so Corollary~\ref{thm:nonstem-class} partitions the isomorphism classes of such groups into two disjoint cases:

\textup{(ii.1)} Suppose that $\exp(Z(G))=p$. By Corollary~\ref{thm:nonstem-class}(i), $G\cong T\times A$, where $T$ is a stem group in Theorem~\ref{thm:stem-class} and $A$ is elementary abelian. Writing $|T|=p^k$ and $A\cong C_p^r$ ($r\ge 0$), the order relation $p^n=|T|\,|A|=p^{k+r}$ gives $r=n-k$; since $r\ge 0$ and $|T|\ge p^4$, we have $4\le k\le n$. Conversely, for every $k\in\{4,\ldots,n\}$ and each of the $\nstem(k)$ stem types $T$ of order $p^k$, the group $T\times C_p^{n-k}$ satisfies the hypotheses and has center $C_p\times C_p^{n-k}\cong C_p^{n-k+1}$ of exponent $p$. By the uniqueness of the pair $(T,A)$ in Corollary~\ref{thm:nonstem-class}(i), distinct choices of $k$ and $T$ yield pairwise nonisomorphic groups. For $k=n$, the factor $A$ is trivial, so these are precisely the $\nstem(n)$ stem classes. For $4\le k\le n-1$, the center has order at least $p^2$, whereas its intersection with the derived subgroup has order $p$; hence these groups are nonstem. Thus the nonstem direct products contribute $\sum_{k=4}^{n-1}\nstem(k)$ classes, and the entire case contributes $\sum_{k=4}^n\nstem(k)$ classes.

\textup{(ii.2)} Suppose that $\exp(Z(G))=p^2$. By Corollary~\ref{thm:nonstem-class}(ii), $G\cong(T*C_{p^2})\times A$, where $T$ is one of the exponent-$p$ stem groups $T_4,T_8,T_{16}(q),T_{20}(q)$ and $A$ is elementary abelian. Writing $|T|=p^k$ and $A\cong C_p^r$ ($r\ge 0$), Definition~\ref{def:central-prod} gives $|T*C_{p^2}|=|T|p^2/p=p^{k+1}$, so $p^n=p^{k+1+r}$ and $r=n-k-1$. Since $r\ge 0$ and $k\ge 4$, this requires $4\le k\le n-1$; in particular, no such groups exist when $n=4$. For each $k\in\{4,\ldots,n-1\}$, part~(i) supplies a unique stem type $T$ of order $p^k$ and exponent $p$, and $(T*C_{p^2})\times C_p^{n-k-1}$ satisfies the hypotheses with center $C_{p^2}\times C_p^{n-k-1}$ of exponent $p^2$. By the uniqueness in Corollary~\ref{thm:nonstem-class}, distinct values of $k$ give nonisomorphic groups, so this case contributes $n-4$ isomorphism classes for every $n\ge 4$.

Every group in case~(ii.2) is nonstem, since its center has exponent $p^2$ while its derived subgroup is elementary abelian. These groups cannot be isomorphic to any group in case~(ii.1), because the exponents of their centers differ. Consequently, the number of nonstem classes is
\[
\sum_{k=4}^{n-1}\nstem(k)+(n-4).
\]
Adding the $\nstem(n)$ stem classes gives
\[
N(n)=\sum_{k=4}^n\nstem(k)+(n-4).
\]
For $n=4$, this yields $N(4)=\nstem(4)+0=4$. Now assume $n\ge 5$ and put $h=n-5\ge 0$. Among the $h$ consecutive integers $6,7,\ldots,n$, there are $\lceil h/2\rceil$ even integers and $\lfloor h/2\rfloor$ odd integers. Since $\nstem(4)+\nstem(5)=4+5=9$ and $h=\lceil h/2\rceil+\lfloor h/2\rfloor$, part~(i) gives
\[
\begin{aligned}
N(n)&=9+7\lceil h/2\rceil+6\lfloor h/2\rfloor+(n-4)\\
&=9+6h+\lceil h/2\rceil+(h+1)=10+7h+\lceil h/2\rceil.
\end{aligned}
\]
For even $n=2j\ge6$ we have $h=2j-5$ and $\lceil h/2\rceil=j-2$; for odd $n=2j+1\ge5$ we have $h=2j-4$ and $\lceil h/2\rceil=j-2$. Thus
\[
N(n)=\begin{cases}
15j-27,&n=2j,\\
15j-20,&n=2j+1.
\end{cases}
\]
Both expressions equal $\lfloor15n/2\rfloor-27$. Thus $N(n)=\lfloor 15n/2\rfloor-27$ for all $n\ge 5$. Evaluating at $n=4,5,6,7$ yields $N(4)=4$, $N(5)=10$, $N(6)=18$, and $N(7)=25$.

\textup{(iii)} For any group $T\times C_p^{n-k}$ in case~(ii.1), we have $\exp(T\times C_p^{n-k})=\exp(T)$ because $T\neq 1$. By part~(i) and uniqueness in Corollary~\ref{thm:nonstem-class}, for each $k\in\{4,\ldots,n\}$ there is a unique stem group $T$ of order $p^k$ and exponent $p$, yielding a unique group $T\times C_p^{n-k}$ of exponent $p$; as $k$ varies from $4$ to $n$, these give $n-3$ pairwise nonisomorphic groups of exponent $p$. Every remaining group in case~(ii.1) has a stem factor $T$ with $\exp(T)=p^2$, hence has exponent $p^2$. Every group in case~(ii.2) contains a cyclic subgroup of order $p^2$ and satisfies $\exp(G)\le p^2$ by Proposition~\ref{prop:general-quotient}(iv), so it also has exponent $p^2$. Hence the remaining $N(n)-(n-3)$ groups have exponent $p^2$. As shown in~(ii.2), the groups whose centers have exponent $p^2$ are precisely the $n-4$ groups in case~(ii) of Corollary~\ref{thm:nonstem-class}.

\textup{(iv)} Let $|Z(G)|=p^m$. Since $G$ is a nontrivial finite $p$-group and $|G:Z_2(G)|=p^2$ with $Z(G)<Z_2(G)$ (Proposition~\ref{prop:general-quotient}(v)), we have $1\le m\le n-3$; put $k=n-m+1$, so $4\le k\le n$. Conversely, for any $m\in\{1,\ldots,n-3\}$:
\begin{itemize}[leftmargin=2em]
\item In case~(ii.1), $G\cong T\times C_p^{n-k}$ has center $Z(G)\cong C_p\times C_p^{n-k}\cong C_p^m$ of order $p^m$ and exponent $p$. As $T$ ranges over the $\nstem(k)$ stem types of order $p^k$, uniqueness in Corollary~\ref{thm:nonstem-class} yields exactly $\nstem(k)$ isomorphism classes with center $C_p^m$. By part~(i), one of these has exponent $p$ and $\nstem(k)-1$ have exponent $p^2$.
\item In case~(ii.2), $G\cong(T*C_{p^2})\times C_p^{n-k-1}$ has center $Z(G)\cong C_{p^2}\times C_p^{n-k-1}\cong C_{p^2}\times C_p^{m-2}$ of order $p^m$ and exponent $p^2$. Here $n-k-1=m-2\ge 0$ holds if and only if $m\ge 2$ (equivalently, $k\le n-1$). Thus no such class exists for $m=1$, whereas for $m\ge 2$ the unique stem group $T$ of order $p^k$ and exponent $p$ gives a single isomorphism class with center $C_{p^2}\times C_p^{m-2}$, which has exponent $p^2$.
\end{itemize}
Combining the two cases for each $m\in\{1,\ldots,n-3\}$, there is always exactly one class of exponent $p$, while the number of classes of exponent $p^2$ is $\nstem(k)-1$ for $m=1$ and $(\nstem(k)-1)+1=\nstem(k)$ for $m\ge 2$. Finally, all formulas in parts~(i)--(iv) depend only on $n$, $k$, and $m$, and are independent of $p\ge 5$.
\end{proof}

\endgroup

\section{\texorpdfstring{Capability, $c$-capability, and Schur multipliers}{Capability, c-capability, and Schur multipliers}}\label{sec:capability}

{The classification determines the capable groups and their epicenters. Explicit upper central quotients then yield the higher capability results and, together with the epicenter calculation, the Schur multipliers.}

\subsection{Capability and epicenter}\label{subsec:capability}

{The capability of the stem groups of orders $p^4$ and $p^5$ was determined in Propositions~\ref{prop:phi3-cap} and~\ref{prop:phi7-cap}. {
The corresponding capable Lie algebras $L_{4,3}$ and $L_{5,5}$ are related to $T_4$ and $T_8$ via the Lazard correspondence~\cite{cicalo2012lazard,niroomand2019lie}.
}}

{The next proposition shows that every stem group of order at least $p^6$ is noncapable and unicentral.}

\begin{prop}\label{prop:large-stem-noncap}
Let $p\ge5$ be a prime, and let $T$ be a finite stem $p$-group of nilpotency class three with elementary abelian abelianization, $\gamma_2(T)\cong C_p\times C_p$, and $|T|\ge p^6$. Then $T$ is {noncapable} and unicentral; more precisely,
\[
Z^*(T)=Z^\wedge(T)=Z(T)=\gamma_3(T)\cong C_p.
\]
\end{prop}

\begin{proof}
By Theorem~\ref{thm:stem-class}, $T$ belongs to one of the families $T_{10}$--$T_{22}$. Each is a central product $J*E$ of a stem group $J$ of order $p^4$ or $p^5$ and an extraspecial group $E$, {in which $Z(J)$ and $Z(E)=\gamma_2(E)$ are identified with $Z(T)\cong C_p$. Since $J$ is stem, $\gamma_2(E)=Z(T)=Z(J)\le\gamma_2(J)$, so}
$\gamma_2(J)\cap\gamma_2(E)=Z(T)\cong C_p.$
Corollary~\ref{lem:central-prod-epicenter} yields $Z(T)\le Z^*(T)$. Since $Z^*(T)\le Z(T)$ {by the definition of the epicenter}, we obtain $Z^*(T)=Z(T)=\gamma_3(T)$ by Proposition~\ref{prop:stem-center}(ii). In particular, $T$ is {noncapable} and unicentral. The equality with $Z^\wedge(T)$ follows from the characterization of the epicenter in Section~\ref{sec:preliminaries}.
\end{proof}

Together with Propositions~\ref{prop:phi3-cap} and~\ref{prop:phi7-cap}, the preceding proposition completes the capability classification of stem groups.

\begin{thm}\label{thm:cap-stem}
Let $p\ge 5$ be a prime and let $T$ be a finite stem $p$-group of nilpotency class three with $\gamma_2(T)\cong C_p\times C_p$. Then $T$ is capable if and only if
\[
T\cong T_4=\Phi_3(1^4)\qquad\text{or}\qquad T\cong T_8=\Phi_7(1^5).
\]
\end{thm}

\begin{proof}[Proof of Theorem~\ref{thm:cap-stem}]
By Lemma~\ref{lem:power-map}(iii), $T^{\mathrm{ab}}$ is elementary abelian, since $T$ is stem and $\exp(\gamma_2(T))=p$. Thus Theorem~\ref{thm:stem-class} applies. The stem groups of orders $p^4$ and $p^5$ are precisely those in $\Phi_3$ and $\Phi_7$, respectively, while all remaining types have order at least $p^6$. Propositions~\ref{prop:phi3-cap}, \ref{prop:phi7-cap}, and~\ref{prop:large-stem-noncap} therefore give exactly the two capable groups $\Phi_3(1^4)$ and $\Phi_7(1^5)$.
\end{proof}

To pass from stem groups to arbitrary groups, we use the capability reduction of Section~\ref{sec:preliminaries}. The restriction on the epicenter also gives its exact value in the {noncapable} case.

\begin{thm}\label{thm:cap-all}
Let $p\ge 5$ be a prime and let $G$ be a finite $p$-group of order $p^n$ and nilpotency class three with elementary abelian abelianization and $\gamma_2(G)\cong C_p\times C_p$. Then
\[
Z^*(G)=
\begin{cases}
1,& G\cong \Phi_3(1^4)\times C_p^{n-4},\quad n\ge4,\\
1,& G\cong \Phi_7(1^5)\times C_p^{n-5},\quad n\ge5,\\
\gamma_3(G),&\text{otherwise}.
\end{cases}
\]
In particular, $G$ is capable precisely in the first two cases. Up to isomorphism, there is exactly one capable group of order $p^4$ and exactly two capable groups of order $p^n$ for every $n\ge5$ in this class.
{Furthermore, $G$ is unicentral if and only if $G\cong T_i$ for some $i\in\{1,\ldots,22\}\setminus\{4,8\}$, with the admissible parameters of Theorem~\ref{thm:stem-class}.}
\end{thm}

\begin{proof}[Proof of Theorem~\ref{thm:cap-all}]
\textup{(i) The capable groups.} By Theorem~\ref{thm:cap-reduction}, a group $G$ satisfying the hypotheses is capable if and only if $G\cong T\times A$, where $T$ is a capable stem $p$-group {with $T\sim G$}, and $A$ is elementary abelian. {Isoclinism preserves the central quotient and the derived subgroup up to isomorphism. Since $G/Z(G)$ has class two, so does $T/Z(T)$; hence $\cl(T)=3$, and $\gamma_2(T)\cong\gamma_2(G)\cong C_p\times C_p$.} Theorem~\ref{thm:cap-stem} gives $T\cong\Phi_3(1^4)$ or $T\cong\Phi_7(1^5)$. Comparing orders, the two possibilities are
\[
G\cong\Phi_3(1^4)\times C_p^{n-4}\quad(n\ge4),\qquad
G\cong\Phi_7(1^5)\times C_p^{n-5}\quad(n\ge5).
\]
Conversely, Corollary~\ref{thm:nonstem-class} and Theorem~\ref{thm:cap-reduction} show that both displayed families satisfy the hypotheses and are capable.

\textup{(ii) The epicenter.} Since $G^{\mathrm{ab}}$ is elementary abelian of rank at least two, it is capable by Lemma~\ref{lem:baer}. Lemma~\ref{lem:epi-in-derived} and Proposition~\ref{prop:general-quotient}(i) give
$Z^*(G)\le Z(G)\cap\gamma_2(G)=\gamma_3(G)\cong C_p.$
Thus $Z^*(G)=1$ in the two capable cases and $Z^*(G)=\gamma_3(G)$ otherwise.

\textup{(iii) The unicentral groups.} Since $\gamma_3(G)\ne1$ lies in $Z(G)$, a capable group in the class cannot be unicentral. For a {noncapable} group, $Z^*(G)=\gamma_3(G)$, so $Z^*(G)=Z(G)$ if and only if $Z(G)=\gamma_3(G)$. By Proposition~\ref{prop:stem-center}(ii) and the equality $Z(G)\cap\gamma_2(G)=\gamma_3(G)$ above, this condition is equivalent to $G$ being stem. Theorems~\ref{thm:stem-class} and~\ref{thm:cap-stem} now give exactly the asserted families.

\textup{(iv) The number of capable groups.} By Theorem~\ref{thm:small-stem-quotients}, the two families have central quotients of orders $p^3$ and $p^4$, respectively, since an abelian direct factor does not change the central quotient. They are therefore nonisomorphic. The first family occurs at every order $p^n$ with $n\ge4$, and the second at every order with $n\ge5$. This gives exactly one capable type for $n=4$ and exactly two for each $n\ge5$.
\end{proof}

The classification also determines the possible indices of the center of a capable group.

\begin{cor}\label{cor:central-quotient}
Let $p\ge 5$ be a prime and let $G$ be a finite capable $p$-group of order $p^n$ and nilpotency class three with elementary abelian abelianization and $\gamma_2(G)\cong C_p\times C_p$. Then
\[
|G/Z(G)|=
\begin{cases}
p^3,& G\cong \Phi_3(1^4)\times C_p^{n-4},\quad n\ge4,\\
p^4,& G\cong \Phi_7(1^5)\times C_p^{n-5},\quad n\ge5.
\end{cases}
\]
The condition $|G/Z(G)|\in\{p^3,p^4\}$ alone does not imply capability, even among stem groups in this class.
\end{cor}

\begin{proof}[Proof of Corollary~\ref{cor:central-quotient}]
\textup{(i)} By Theorem~\ref{thm:cap-all}, write $G=T\times A$ up to isomorphism, with $T\cong\Phi_3(1^4)$ or $\Phi_7(1^5)$ and $A$ elementary abelian. Since $Z(G)=Z(T)\times A$, we have $G/Z(G)\cong T/Z(T)$. Theorem~\ref{thm:small-stem-quotients} gives the asserted indices $p^3$ and $p^4$, respectively. 

\textup{(ii)} The converse fails: $\Phi_3(211)a$ and $\Phi_7(2111)a$ have central quotient orders $p^3$ and $p^4$, respectively, but neither is capable by Propositions~\ref{prop:phi3-cap} and~\ref{prop:phi7-cap}.
\end{proof}

\subsection{\texorpdfstring{$c$-capability}{c-capability}}\label{sec:ccap}

{Explicit finite $p$-group witnesses establish the equivalence of capability and $c$-capability in this class for every positive integer $c$. The witnesses have nilpotency class $c+3$ (Proposition~\ref{prop:ccap-groups}); when $c+3\ge p$, they lie outside the class range of the usual Lazard correspondence. Thus the corresponding Lie algebra results in~\cite[Theorems~3.12 and~4.2]{parvizi2019ccap} do not by themselves provide these witnesses.

}Recall that, for $c\ge1$, a group $G$ is $c$-capable if $G\cong H/Z_c(H)$ for some group $H$~\cite{burns1997,moghaddam1997}. {Every $c$-capable group is capable, but the converse fails in general~\cite{burns1997}.} By Theorem~\ref{thm:cap-all}, it remains to realize $\Phi_3(1^4)\times C_p^m$ and $\Phi_7(1^5)\times C_p^m$ as such quotients for every $c\ge1$ and $m\ge0$.

{
Fix a prime $p\ge5$ and integers $c\ge1$, $m\ge0$, and $k\ge1$ with $p^k\ge c+3$. Put $\ell=c+3$. The notation $\Gamma_m$ and $\Delta_m$ suppresses the fixed parameters $p,c,k$. Consider the following two presentations:
\[
\begin{aligned}
&\Gamma_m=\langle a,r_i,s_{j,t}\mid a^{p^k}=r_i^p=s_{j,t}^p=1,\\
&\qquad [r_i,a]=r_{i+1},\quad [s_{j,t},a]=s_{j,t+1}\rangle,\\[3pt]
&\Delta_m=\langle a,d,r_i,s_{j,t}\mid a^{p^k}=d^{p^k}=r_i^p=s_{j,t}^p=1,\\
&\qquad [r_i,a]=r_{i+1},\quad [s_{j,t},a]=s_{j,t+1},\\
&\qquad [r_i,d]=r_{i+2},\quad [s_{j,t},d]=s_{j,t+2}\rangle,
\end{aligned}
\]
where $0\le i<\ell$, $1\le j\le m$, and $0\le t\le c$. We put $r_i=1$ for $i\ge\ell$ and $s_{j,t}=1$ for $t\ge c+1$. All unlisted basic commutators are trivial; in particular, the generators $r_i,s_{j,t}$ commute with one another, and $[a,d]=1$ in $\Delta_m$.

\smallskip
\noindent\textit{Construction of the groups.} The choice of these relations is motivated by the two capable stem types $T_4$ and $T_8$. Their presentations contain the commutator chain $[b,a]=c_0$, $[c_0,a]=z$, and, for $T_8$, the additional relation $[b,d]=z$. {The first chain is extended by $c$ positions; each of the $m$ shorter chains contributes one generator to the $c$th central quotient.} The additional generator $d$ acts by a shift of two positions. This is the group theoretic analog of the filiform constructions in~\cite[Corollary~3.10 and Proposition~3.11]{parvizi2019ccap}. The module realization uses the standard description of cyclic $p$-group modules over $\mathbb F_p$ (see~\cite[Section~6.1]{webb2016}) {and} establishes the consistency of both presentations for arbitrary $c$.

Put
\[
R=\mathbb F_p[\xi]/(\xi^\ell),\qquad \mathcal N=R/\xi^{c+1}R,\qquad W=R\oplus \mathcal N^m.
\]
Here $W$ is written additively, and $\xi$ denotes the residue class of the indeterminate. Write $r_0=(1,0,\ldots,0)$ for the generator of the summand $R$, and $s_{j,0}$ for the generator of the $j$th summand $\mathcal N$. Set $r_i=\xi^ir_0$ ($0\le i<\ell$) and $s_{j,t}=\xi^ts_{j,0}$ ($1\le j\le m$, $0\le t\le c$). In additive notation, multiplication by $\xi$ shifts each chain by one position, whereas multiplication by $\xi^2$ shifts it by two positions. Let $B=\langle a\rangle\times\langle d\rangle\cong C_{p^k}\times C_{p^k}$ be an abstract group, whose action on $W$ need not be faithful. Consider the actions
\[
w^a=(1+\xi)w,\qquad w^d=(1+\xi^2)w\qquad(w\in W).
\]
For the first action, the identification $\mathbb F_p[C_{p^k}]\cong\mathbb F_p[X]/(X^{p^k})$, with $a$ corresponding to $1+X$, realizes $R$ and $\mathcal N$ as quotients of the regular module. For the second, the group algebra of $B$ is $\mathbb F_p[X,Y]/(X^{p^k},Y^{p^k})$, where $a$ and $d$ correspond to $1+X$ and $1+Y$. The substitution $X\mapsto\xi$, $Y\mapsto\xi^2$ gives the indicated action on each summand. Equivalently, $\Gamma_m$ and $\Delta_m$ are quotients of the regular wreath products $C_p^{m+1}\wr C_{p^k}$ and $C_p^{m+1}\wr B$, respectively: the quotient map on the base is the direct sum of the corresponding regular module quotient maps, and the acting factor is unchanged. The next proposition identifies the displayed presentations with these semidirect products and establishes their basic structural properties.

\begin{prop}\label{prop:ccap-groups}
With the notation above, the following hold.
\begin{enumerate}[label=\textup{(\roman*)}]
\item The actions define finite semidirect products $\Gamma_m=W\rtimes\langle a\rangle$ and $\Delta_m=W\rtimes B$, of orders
\[
|\Gamma_m|=p^{\ell+m(c+1)+k},\qquad |\Delta_m|=p^{\ell+m(c+1)+2k}.
\]
\item The displayed presentations define precisely these semidirect products. In particular, every element has a unique expression $wh$, where $w\in W$ and $h\in B_H$, with $B_H=\langle a\rangle$ for $\Gamma_m$ and $B_H=B$ for $\Delta_m$.
\item For $H\in\{\Gamma_m,\Delta_m\}$, write $B_H=\langle a\rangle$ or $B$, respectively, and let $\rho(h)$ be the unit of $R$ describing the action of $h\in B_H$. For $x,w\in W$ and $h,h'\in B_H$, in additive notation,
\[
[x,wh']=(\rho(h')-1)x,\qquad
[h,wh']=-\rho(h')(\rho(h)-1)w.
\]
In particular, $\gamma_j(H)=\xi^{j-1}W$ for $j\ge2$, and $\cl(H)=\ell$. Equivalently,
\[
\gamma_j(H)=\langle r_i:j-1\le i<\ell\rangle\,\langle s_{u,t}:1\le u\le m,\ j-1\le t\le c\rangle,
\]
where an empty range contributes no generators.
\item The derived subgroup and the abelianizations are
\[
\begin{gathered}
\gamma_2(H)\cong C_p^{c+2+mc},\qquad \Gamma_m^{\mathrm{ab}}\cong C_{p^k}\times C_p^{m+1},\\
\Delta_m^{\mathrm{ab}}\cong C_{p^k}^{2}\times C_p^{m+1}.
\end{gathered}
\]
\end{enumerate}
\end{prop}

\begin{proof}
\emph{(i) Existence and orders.} Multiplication by $1+\xi$ and $1+\xi^2$ defines commuting $R$-module automorphisms of $W$, since both are units of $R$. In characteristic $p$,
\[
(1+\xi)^{p^k}=1+\xi^{p^k}=1,\qquad
(1+\xi^2)^{p^k}=1+\xi^{2p^k}=1.
\]
Thus they define the indicated right action of $B$, and its restriction to $\langle a\rangle$. Faithfulness is not required. The vector space dimensions of $R$ and $\mathcal N$ are $\ell$ and $c+1$, respectively, so the two semidirect products have the stated orders. In particular $W\cap B_H=1$, and every element of $H$ has a unique expression $wh$ with $w\in W$ and $h\in B_H$.

\emph{(ii) Presentations.} The indicated elements $r_i,s_{j,t}$ form an $\mathbb F_p$-basis of $W$. The power and trivial commutator relations describe the cyclic factor $\langle a\rangle$ and the elementary abelian group $W$; the corresponding relations for $d$ add the second commuting cyclic factor for $\Delta_m$. The displayed commutator relations are equivalent to $r_i^a=r_ir_{i+1}$, $s_{j,t}^a=s_{j,t}s_{j,t+1}$, and, for $\Delta_m$, $r_i^d=r_ir_{i+2}$ and $s_{j,t}^d=s_{j,t}s_{j,t+2}$. These follow from multiplication by $1+\xi$ and $1+\xi^2$, respectively. Conversely, the conjugation relations show that conjugation by each acting generator preserves the subgroup generated by the basis elements. The induced transformations are invertible on the elementary abelian group defined by the power and trivial commutator relations, so the inverse conjugations also preserve that subgroup. Consequently these relations collect every word into a product of basis elements of $W$, each with exponent in $\{0,\ldots,p-1\}$, followed by a power of $a$ and, for $\Delta_m$, a power of $d$, each with exponent in $\{0,\ldots,p^k-1\}$. Thus the presented groups have order at most that of the corresponding semidirect products, onto which they map. The maps are therefore isomorphisms. These are the presentations used in the computational check of Appendix~\ref{app:gap}, Program~3.

\emph{(iii) Commutators and nilpotency class.} All commutators of elements of $W$ are trivial. With the convention $[x,y]=x^{-1}y^{-1}xy$, if $x\in W$ and $g=wh\in H$, then
$[x,g]=[x,h]=\bigl(\rho(h)-1\bigr)x\in\xi W,$
in additive notation. In particular, $[x,a]=\xi x$ and, in $\Delta_m$, $[x,d]=\xi^2x$. For any $R$-submodule $X\le W$, every iterated commutator $[x,g_1,\ldots,g_j]$ with $x\in X$ belongs to $\xi^jX$, and $[x,a,\ldots,a]=\xi^jx$ when $a$ occurs $j$ times.

For $h\in B_H$ and $g=wh'\in H$, the abelian property of $B_H$ and the commutator identity $[h,wh']=[h,h'][h,w]^{h'}$ give
$[h,g]=[h,w]^{h'}=-\rho(h')\bigl(\rho(h)-1\bigr)w.$
Here $[h,w]=[w,h]^{-1}$, which accounts for the minus sign. Since $H/W$ is abelian, these relations yield $\gamma_2(H)\le\xi W$; the reverse inclusion follows from $[W,a]=\xi W$. Inductively, $\gamma_j(H)=\xi^{j-1}W$ for $j\ge2$. As $\xi^{\ell-1}r_0\ne0$ but $\xi^\ell W=0$, both groups have nilpotency class $\ell$. The basis of $\xi^{j-1}W$ gives the indicated generating set for $\gamma_j(H)$; in particular, $\gamma_{c+3}(H)=\langle r_{c+2}\rangle$ and $\gamma_{c+4}(H)=1$.

\textup{(iv)} Since $\gamma_2(H)=\xi W$, the derived subgroup is elementary abelian of rank $(\ell-1)+mc=c+2+mc$. The action of $B_H$ on $W/\xi W$ is trivial, and the quotient $H/\xi W$ is therefore the direct product $(W/\xi W)\times B_H$. The first factor is elementary abelian of rank $m+1$, proving the two abelianization formulas.
\end{proof}

To determine the upper central series of these groups, we use the usual characterization by commutators nested to the left:
\begin{equation}\label{eq:zc-commutators}
Z_i(H)=\{x\in H:[x,g_1,\ldots,g_i]=1\text{ for all }g_1,\ldots,g_i\in H\}\qquad(i\ge1).
\end{equation}
The following lemma expresses each term of the series in terms of the two factors of $H$.

\begin{lem}\label{lem:ccap-upper}
Let $H\in\{\Gamma_m,\Delta_m\}$ be as in Proposition~\ref{prop:ccap-groups}. For $i\ge1$, put
\[
W_i=\{w\in W:\xi^iw=0\},\qquad B_i=\{h\in B_H:\rho(h)-1\in\xi^{\max\{\ell-i+1,0\}}R\}.
\]
Then $Z_i(H)=W_iB_i$, where
\[
W_i=\xi^{\max\{\ell-i,0\}}R\oplus(\xi^{\max\{c+1-i,0\}}\mathcal N)^m.
\]
More explicitly, in terms of the displayed presentations,
\[
\begin{aligned}
W_i={}&\langle r_j:\max\{\ell-i,0\}\le j<\ell\rangle\\
&\cdot\langle s_{u,t}:1\le u\le m,\ \max\{c+1-i,0\}\le t\le c\rangle.
\end{aligned}
\]
Put $t_i=\max\{\ell-i+1,0\}$, and define
\[
u_i=\min\{u\ge0:p^u\ge t_i\},\qquad v_i=\min\{v\ge0:2p^v\ge t_i\},
\]
where $u,v$ are integers. Then
\[
Z_i(\Gamma_m)=W_i\langle a^{p^{u_i}}\rangle,\qquad Z_i(\Delta_m)=W_i\langle a^{p^{u_i}},d^{p^{v_i}}\rangle.
\]
The conventions include $i\ge\ell$, when $W_i=W$ and $u_i=v_i=0$.
\end{lem}

\begin{proof}
Fix $i\ge1$. \textup{(i) Determination of $W_i$.} By Proposition~\ref{prop:ccap-groups} and~\eqref{eq:zc-commutators}, $w\in Z_i(H)\cap W$ if and only if $\xi^iw=0$: necessity follows by taking $i$ copies of $a$, and sufficiency follows from the general iterated commutator rule. {For $s\ge0$ and $S=\mathbb F_p[\xi]/(\xi^e)$, multiplication by $\xi^s$ sends the basis monomial $\xi^u$ to zero exactly when $u+s\ge e$. Hence
$\operatorname{Ann}_S(\xi^s)=\xi^{\max\{e-s,0\}}S.$
Applying this with $(e,s)=(\ell,i)$ and $(c+1,i)$ to the respective summands gives the asserted expression for $W_i$. In particular, $W_i$ is an $R$-submodule.}

\textup{(ii) Determination of $B_i$.} For $t=\max\{\ell-i+1,0\}>0$, $B_i$ is the kernel of the homomorphism $B_H\to(R/\xi^tR)^\times$ induced by $\rho$; if $t=0$, then $B_i=B_H$.

For $h\in B_i$, put $t=\max\{\ell-i+1,0\}$. {For arbitrary $g_j=w_jh_j\in H$ with $w_j\in W$ and $h_j\in B_H$, {induction on $i\ge1$ using Proposition~\ref{prop:ccap-groups}(iii)} gives
\[
[h,g_1,\ldots,g_i]=-\rho(h_1)(\rho(h)-1)\prod_{j=2}^{i}(\rho(h_j)-1)w_1.
\]
{For $i=1$ this is the commutator formula of that proposition, with the empty product equal to $1$. If the formula holds for $i$, its right side belongs to $W$, and commuting with $g_{i+1}=w_{i+1}h_{i+1}$ multiplies it by $\rho(h_{i+1})-1$. This proves the formula for $i+1$.} Since $\rho(h)-1\in\xi^tR$ and $\rho(h_j)-1\in\xi R$ for every $j$, the displayed commutator belongs to $\xi^{t+i-1}W=0$, as $t+i-1\ge\ell$.} Thus $B_i\le Z_i(H)$ and $W_iB_i\le Z_i(H)$.

\textup{(iii) Determination of $Z_i(H)$.} Conversely, suppose $wh\in Z_i(H)$, where $w\in W$ and $h\in B_H$. As $[w,r_0]=1$, we have $[wh,r_0]=[h,r_0]=-(\rho(h)-1)r_0$. Commuting a further $i-1$ times with $a$ gives
\[
0=[wh,r_0,a,\ldots,a]=-\xi^{i-1}(\rho(h)-1)r_0.
\]
The summand $Rr_0$ is free of rank one over $R$. {Hence $\xi^{i-1}(\rho(h)-1)=0$ in $R$, and the annihilator formula above gives $\rho(h)-1\in\xi^{\max\{\ell-i+1,0\}}R$. Thus $h\in B_i$.} It follows that $w=(wh)h^{-1}\in Z_i(H)\cap W=W_i$. Therefore $Z_i(H)=W_iB_i$. {Since $W_i\cap B_i\le W\cap B_H=1$, each element of $Z_i(H)$ has a unique such expression and $|Z_i(H)|=|W_i||B_i|$.}

\textup{(iv) Explicit generators of $Z_i(H)$.} The expression for $W_i$ in terms of the generators follows from the bases of the two truncated modules. To identify $B_i$, write $h=a^s$ or $h=a^sd^t$, with $0\le s,t<p^k$ (take $t=0$ for $\Gamma_m$). If $t_i=0$, then $B_i=B_H$, so suppose $1\le t_i\le\ell$. For a nonzero integer $s=p^\alpha s_0$ with $p\nmid s_0$, the first nonzero term of $(1+\xi)^s-1$ in the polynomial ring has degree $p^\alpha$ and coefficient $s_0$ modulo $p$. Indeed,
$(1+\xi)^s=(1+\xi^{p^\alpha})^{s_0}.$
Similarly, for $t=p^\beta t_0\ne0$ with $p\nmid t_0$, the first nonzero term of $(1+\xi^2)^t-1$ has degree $2p^\beta$ and coefficient $t_0$ modulo $p$. If an exponent is zero, its corresponding difference is zero. Because $p$ is odd, the two finite initial degrees $p^\alpha$ and $2p^\beta$ are distinct. In the product of these two units, minus $1$, the smaller initial degree therefore cannot cancel; the product of their two differences has strictly larger degree. Reduction modulo $\xi^{t_i}$ consequently gives
\[
\rho(a^sd^t)\equiv1\pmod{\xi^{t_i}R}
\quad\text{if and only if}\quad
p^{u_i}\mid s\ \text{and}\ p^{v_i}\mid t.
\]
This also holds when one exponent is zero, or when its initial degree is at least $\ell$, in which case the corresponding term already vanishes in $R$. Since $p^k\ge\ell$, both $u_i$ and $v_i$ are at most $k$. The asserted descriptions of $B_i$ and hence of $Z_i(H)$ follow. In particular, taking $i=1$ or $2$ gives the center and the second center directly from the same formula.

\end{proof}
}

Applying the preceding lemma with $i=c$ gives the two quotients needed to establish $c$-capability.

\begin{thm}\label{prop:ccap-construction}
Let $\Gamma_m$ and $\Delta_m$ be the groups in Proposition~\ref{prop:ccap-groups}, and let $W_c=\xi^3R\oplus(\xi\mathcal N)^m$ as in Lemma~\ref{lem:ccap-upper}. Then:
\begin{enumerate}[label=\textup{(\roman*)}]
\item For $H\in\{\Gamma_m,\Delta_m\}$, we have $Z_c(H)=W_cB_H^p$. In particular,
\[
|Z_c(\Gamma_m)|=p^{c(m+1)+k-1},\qquad
|Z_c(\Delta_m)|=p^{c(m+1)+2(k-1)}.
\]
\item The corresponding quotients are
\[
\Gamma_m/Z_c(\Gamma_m)\cong\Phi_3(1^4)\times C_p^m,\qquad
\Delta_m/Z_c(\Delta_m)\cong\Phi_7(1^5)\times C_p^m.
\]
\end{enumerate}
\end{thm}

\begin{proof}
{
\textup{(i.1) Calculation of $Z_c(H)$.} Taking $i=c$ in Lemma~\ref{lem:ccap-upper} {with $\ell=c+3$ gives $\max\{\ell-c,0\}=3$, $\max\{c+1-c,0\}=1$, and $t_c=\max\{\ell-c+1,0\}=4$}. Hence
\[
W_c=\xi^3R\oplus(\xi\mathcal N)^m
=\langle r_3,\ldots,r_{c+2},s_{j,t}:1\le j\le m,\ 1\le t\le c\rangle.
\]
{Since $p\ge5$, we have $1=p^0<4\le p$ and $2=2p^0<4\le2p$, so $u_c=v_c=1$ (only $u_c$ is needed for $\Gamma_m$). As $p^k\ge c+3\ge4$, we have $k\ge1$. The formulas for $B_c$ therefore give $\langle a^p\rangle$ for $\Gamma_m$ and $\langle a^p,d^p\rangle$ for $\Delta_m$, which are precisely $B_H^p$, including the case $k=1$.} Thus $B_c=B_H^p$ and $Z_c(H)=W_cB_H^p$.

\textup{(i.2) Orders of the central subgroups.} By the bases of the summands,
\[
\dim_{\mathbb F_p}W_c=(\ell-3)+m((c+1)-1)=c(m+1).
\]
Also $W_c\cap B_H^p=1$. Since $|B_H^p|=p^{k-1}$ or $p^{2(k-1)}$, respectively, the asserted orders follow.
}

\textup{(ii.1) The semidirect product decomposition.} By (i), $Z_c(H)=W_cB_H^p$. If $w\in W$ and $h\in B_H$ have the same image modulo $Z_c(H)$, then $wh^{-1}\in W_cB_H^p$. Uniqueness of the normal form in the semidirect product gives $w\in W_c$ and $h\in B_H^p$. Thus the images of $W$ and $B_H$ intersect trivially and generate $H/Z_c(H)$. {Since $W_c$ is an $R$-submodule, the action of $B_H$ descends to $W/W_c$. For $h\in B_H^p$, we have
\[
(\rho(h)-1)W\subseteq\xi^4W\subseteq\xi^3R\oplus(\xi\mathcal N)^m=W_c.
\]
Thus the action factors through $B_H/B_H^p$.}
Hence
$H/Z_c(H)\cong(W/W_c)\rtimes(B_H/B_H^p).$

\textup{(ii.2) The quotient of $\Gamma_m$.} The quotient $W/W_c$ is elementary abelian with basis $b,c_0,z,\bar s_{1,0},\ldots,\bar s_{m,0}$, the respective images of $r_0,r_1,r_2,s_{1,0},\ldots,s_{m,0}$. Write $\bar a$ and, where present, $\bar d$ for the images of $a$ and $d$, both of order $p$. Their actions on this basis, in multiplicative notation, are
\[
\begin{aligned}
b^{\bar a}&=bc_0,&c_0^{\bar a}&=c_0z,&z^{\bar a}&=z,&\bar s_{j,0}^{\bar a}&=\bar s_{j,0},\\
b^{\bar d}&=bz,&c_0^{\bar d}&=c_0,&z^{\bar d}&=z,&\bar s_{j,0}^{\bar d}&=\bar s_{j,0}
\end{aligned}
\]
(the second row applies only to $\Delta_m$). Thus $[b,\bar a]=c_0$, $[c_0,\bar a]=z$, and in the second group $[b,\bar d]=z$; all other basic commutators of the displayed generators are trivial, and all displayed generators have order $p$.

The summand generated by the $\bar s_{j,0}$ is fixed pointwise, and the summand generated by $b,c_0,z$ is invariant under both actions (under the action of $\bar a$ alone for $\Gamma_m$). Hence in either case the quotient splits as the direct product of $C_p^m$ and the semidirect product of $\langle b,c_0,z\rangle$ by the image of $B_H$.

For $\Gamma_m$ this latter factor has order $p^4$. Its relations $[b,\bar a]=c_0$, $[c_0,\bar a]=z$, together with the trivial unlisted commutators and $p$th powers, are precisely those of $T_4$ in Theorem~\ref{thm:stem-class}. By Proposition~\ref{prop:phi3-pres}, $|T_4|=p^4$, so the epimorphism from $T_4$ onto this factor is an isomorphism. Therefore $\Gamma_m/Z_c(\Gamma_m)\cong T_4\times C_p^m\cong\Phi_3(1^4)\times C_p^m$.

\textup{(ii.3) The quotient of $\Delta_m$.} In this case the semidirect factor has order $p^5$, since $B_H/B_H^p$ has rank two. Its additional nontrivial basic commutator is $[b,\bar d]=z$; all other new commutators and $p$th powers are trivial. These are exactly the relations of $T_8$ in Theorem~\ref{thm:stem-class}. By Corollary~\ref{cor:phi7-struct}(iv), $|T_8|=p^5$, so the epimorphism from $T_8$ onto this factor is an isomorphism. Consequently $\Delta_m/Z_c(\Delta_m)\cong T_8\times C_p^m\cong\Phi_7(1^5)\times C_p^m$.

\end{proof}

The two quotients above give the converse to the general implication from $c$-capability to capability in our class.

\begin{proof}[Proof of Theorem~\ref{thm:ccap}]
\textup{(ii)$\Rightarrow$(i)} If $G\cong H/Z_c(H)$ for some $c\ge1$, then
$Z(H/Z_{c-1}(H))=Z_c(H)/Z_{c-1}(H).$
Hence $G\cong (H/Z_{c-1}(H))/Z(H/Z_{c-1}(H))$, so $G$ is capable.

\textup{(iii)$\Rightarrow$(ii)} This is immediate.

\textup{(i) if and only if (iv).} This follows from Theorem~\ref{thm:cap-all}.

\textup{(iv)$\Rightarrow$(iii)} Fix any $c\ge1$ and any integer $k\ge1$ with $p^k\ge c+3$. For the first family use $\Gamma_{n-4}$ and for the second use $\Delta_{n-5}$. Theorem~\ref{prop:ccap-construction} identifies their quotients by the $c$th term of the upper central series with $G$. {Their orders are given by Proposition~\ref{prop:ccap-groups}(i), {
with the minimum within this construction attained at $k=\lceil\log_p(c+3)\rceil$ (Remark~\ref{rem:ccap}).
}}
\end{proof}

{
\begin{rem}\label{rem:ccap}
(a) The orders in Proposition~\ref{prop:ccap-groups}(i) increase strictly with $k$, so the smallest witness orders within this {construction with common parameters} occur at $k=\lceil\log_p(c+3)\rceil$. No minimality among all possible witnesses is asserted. For $c=1$ and $m=0$, this gives $k=1$ and $\Gamma_0=(\mathbb F_p[\xi]/(\xi^4))\rtimes C_p$ of order $p^5$, with center $\xi^3R$ of order $p$ and $\Gamma_0/Z(\Gamma_0)\cong\Phi_3(1^4)$.

(b) The witness orders and quotient isomorphism types were checked computationally for $p\in\{5,7\}$ and the values of $c,m$ listed in Section~\ref{subsec:computational-ccap}, using the minimal admissible $k$ in (a). The table also records the available SmallGroups identifiers.
\end{rem}
}

{
\begin{prop}\label{prop:ccap-small-quotients}
Let $p\ge5$ be a prime, $c\ge1$, and $m\ge0$. Then $E_1^+\times C_p^m$ is $c$-capable (see also~\cite{niroomand2020}).
\end{prop}

\begin{proof}
Put $\widehat\Gamma_m=\Gamma_m/\langle r_{c+2}\rangle$ and $\widehat R=R/\xi^{c+2}R$. Since $\langle r_{c+2}\rangle$ is central and lies in $W$, the quotient is the semidirect product $(\widehat R\oplus\mathcal N^m)\rtimes\langle\bar a\rangle$, where $|\bar a|=p^k$ and the action is multiplication by $1+\xi$. The annihilator calculation and the acting factor calculation in Lemma~\ref{lem:ccap-upper} apply with $\ell=c+2$: the respective conditions on a module element $w$ and an acting element $\bar a^s$ are $\xi^cw=0$ and $(1+\xi)^s-1\in\xi^3\widehat R$. Since $p\ge5$, the latter is equivalent to $p\mid s$, by the initial degree calculation in that lemma. Hence
\[
Z_c(\widehat\Gamma_m)=\bigl(\xi^2\widehat R\oplus(\xi\mathcal N)^m\bigr)\langle\bar a^p\rangle.
\]
As in Theorem~\ref{prop:ccap-construction}(ii), the resulting quotient is the semidirect product of $(\widehat R/\xi^2\widehat R)\oplus(\mathcal N/\xi\mathcal N)^m$ by $\langle\bar a\rangle/\langle\bar a^p\rangle$. The short summands are fixed by the action and give a central direct factor $C_p^m$. The remaining factor has order $p^3$, with generators given by the images of $r_0,r_1,a$, all of order $p$, and its only nontrivial basic commutator is $[r_0,a]=r_1$. Lemma~\ref{lem:extraspecial-pres} therefore identifies this factor with $E_1^+$. Thus $\widehat\Gamma_m/Z_c(\widehat\Gamma_m)\cong E_1^+\times C_p^m$.
\end{proof}
}

{
The equality of the ordinary and higher epicenters for nilpotent Lie algebras with two-dimensional derived subalgebra was established in~\cite[Corollary~4.4]{parvizi2019ccap}. {The group theoretic counterpart uses the upper epicentral series of Burns and Ellis~\cite{burns1997}.}
} For a free presentation $X=F/R$, its $c$th term $Z_c^*(X)$ is the image of $Z_c(F/[R,{}_cF])$ in $X$, where $[R,{}_cF]$ is generated by the commutators nested to the left $[r,f_1,\ldots,f_c]$ with $r\in R$ and $f_i\in F$. The upper epicentral series criterion gives $Z_c^*(X)=1$ if and only if $X$ is $c$-capable, and $Z_1^*(X)=Z^*(X)$. {Two consequences of this description are as follows.}

First, $Z^*(X)\le Z_c^*(X)$: if $u\in F$ represents an element of $Z^*(X)$, then $[u,F]\le[R,F]$, so $[u,{}_cF]\le[R,{}_cF]$. Second, for any normal subgroup $S$ of $F$ containing $R$, the natural epimorphism $F/[R,{}_cF]\to F/[S,{}_cF]$ maps the $c$th upper central subgroup into the corresponding upper central subgroup. Therefore the induced epimorphism $F/R\to F/S$ sends $Z_c^*(F/R)$ into $Z_c^*(F/S)$. In particular, if $X/N$ is $c$-capable for a normal subgroup $N$ of $X$, then $Z_c^*(X)\le N$. Centrality of $N$ is not required for this implication.

{

\begin{proof}[Proof of Corollary~\ref{cor:stem-summary}]
\textup{(i)} Fix $c\ge1$ and write $|G|=p^n$. By Proposition~\ref{prop:general-quotient}(v), $G/\gamma_3(G)\cong E_1^+\times C_p^{n-4}$, which is $c$-capable by Proposition~\ref{prop:ccap-small-quotients}. The quotient property above gives
\[
Z^*(G)\le Z_c^*(G)\le\gamma_3(G)\cong C_p.
\]
If $G$ is not capable, Theorem~\ref{thm:cap-all} gives $Z^*(G)=\gamma_3(G)$, so both inclusions are equalities. If $G$ is capable, Theorem~\ref{thm:ccap} gives $c$-capability for every $c\ge1$, and hence $Z_c^*(G)=1=Z^*(G)$.

\textup{(ii)} By Corollary~\ref{cor:stem-structural-properties}(i), $Z(T)=\gamma_3(T)=\langle z\rangle\cong C_p$. Theorem~\ref{thm:cap-stem} shows that $T$ is capable precisely when $T\cong T_4$ or $T_8$. Part~(i) therefore determines both epicenters for every stem group.
\end{proof}
}

\subsection{Schur multipliers}\label{subsec:schur-multipliers}

{
The epicenter calculation in Theorem~\ref{thm:cap-all} and the structure of the quotient by $\gamma_3(G)$ in Proposition~\ref{prop:general-quotient}(v) allow us to determine the entire Schur multiplier, including its isomorphism type. {The multiplier calculations in~\cite{hatui2019} for groups of small orders and the formula for direct products suffice for this determination.}

\begin{proof}[Proof of Theorem~\ref{thm:schur-multiplier-all}]
For any integer $r\ge0$, the direct product formula for Schur multipliers~\cite[Theorem~2.1]{hatui2019} gives
\[
\mathcal{M}(H\times C_p^r)\cong \mathcal{M}(H)\times C_p^{\binom r2}\times(H^{\mathrm{ab}}\otimes C_p^r).
\]
Here $\mathcal{M}(C_p^r)\cong C_p^{\binom r2}$ follows from the same formula by induction, since the Schur multiplier of a cyclic group is trivial. If $H^{\mathrm{ab}}\cong C_p^d$, the tensor factor is $C_p^{dr}$.

\textup{(i)} Suppose that $G$ is not capable. By Theorem~\ref{thm:cap-all}, $Z^*(G)=\gamma_3(G)\cong C_p$. Thus Proposition~\ref{prop:general-quotient}(v) gives
$G/Z^*(G)\cong E_1^+\times C_p^{n-4}.$
By~\cite[Theorem~4.2]{beyl1979} (see also~\cite[Theorems~2.6--2.7]{hatui2019}), the natural map $\mathcal{M}(G)\to \mathcal{M}(G/Z^*(G))$ is injective and, since $Z^*(G)\le\gamma_2(G)$,
\[
|\mathcal{M}(G)|=\frac{|\mathcal{M}(G/Z^*(G))|}{|Z^*(G)|}
=\frac{|\mathcal{M}(G/Z^*(G))|}{p}.
\]
Since $\mathcal{M}(E_1^+)\cong C_p^2$ by~\cite[Theorem~2.15, Table~1]{hatui2019} and $(E_1^+)^{\mathrm{ab}}\cong C_p^2$, the direct product formula gives
\[
\begin{aligned}
\mathcal{M}(G/Z^*(G))&\cong \mathcal{M}(E_1^+)\times \mathcal{M}(C_p^{n-4})
\times \bigl((E_1^+)^{\mathrm{ab}}\otimes C_p^{n-4}\bigr)\\
&\cong C_p^{2+\binom{n-4}{2}+2(n-4)}
\cong C_p^{\binom{n-2}{2}+1}.
\end{aligned}
\]
Hence $|\mathcal{M}(G)|=p^{\binom{n-2}{2}}$. As $\mathcal{M}(G)$ embeds in the elementary abelian group $\mathcal{M}(G/Z^*(G))$, it follows that
\[
\mathcal{M}(G)\cong C_p^{\binom{n-2}{2}}.
\]

\textup{(ii)} Suppose that $G$ is capable. Theorem~\ref{thm:cap-all} gives the following two cases.

\textup{(ii.1)} If $G\cong T_4\times C_p^{n-4}$, then $\mathcal{M}(T_4)\cong C_p^2$ by~\cite[Theorem~2.15, Table~1, p.~653]{hatui2019}, and $T_4^{\mathrm{ab}}\cong C_p^2$. Hence
\[
\mathcal{M}(G)\cong C_p^{2+\binom{n-4}{2}+2(n-4)}\cong C_p^{\binom{n-2}{2}+1}.
\]

\textup{(ii.2)} If $G\cong T_8\times C_p^{n-5}$ with $n\ge5$, then $\mathcal{M}(T_8)\cong C_p^4$ by~\cite[Lemma~5.11, p.~678]{hatui2019}, and $T_8^{\mathrm{ab}}\cong C_p^3$. Thus
\[
\mathcal{M}(G)\cong C_p^{4+\binom{n-5}{2}+3(n-5)}\cong C_p^{\binom{n-2}{2}+1}.
\]
{If condition~(i) of Theorem~\ref{thm:ccap} holds, then $G$ is capable, and part~(ii) above gives~(vi). {Since $|C_p^{r}|=p^{r}$ for every $r\ge0$, condition~(vi) implies~(v).} Conversely, if~(v) holds, then $|\mathcal{M}(G)|=p^{\binom{n-2}{2}+1}\ne p^{\binom{n-2}{2}}$, so part~(i) above excludes {noncapability}. Hence condition~(i) of Theorem~\ref{thm:ccap} holds. Thus~(v) and~(vi) are each equivalent to conditions~(i)--(iv) of Theorem~\ref{thm:ccap}.}
\end{proof}

{For stem groups of orders $p^4$, $p^5$, $p^{2q+4}$ and $p^{2q+5}$, the multiplier ranks are respectively $1$ or $2$, $3$ or $4$, $a_q=\binom{2q+2}{2}$ and $b_q=\binom{2q+3}{2}$, with the larger ranks at the two small orders attained only by $T_4$ and $T_8$. These ranks, together with Theorem~\ref{thm:stem-class}, Corollaries~\ref{cor:stem-structural-properties} and~\ref{cor:stem-summary}, and Theorem~\ref{thm:ccap}, give Table~\ref{tab:stem-classification}.}
}

The following remark explains the scope and interpretation of the computational tables.

\begin{rem}
The entries in Section~\ref{sec:computations} are finite checks at the specified
primes and orders. A SmallGroups identification obtained by a complete
isomorphism test is distinguished from an identification based on
characteristic invariants or reduction to smaller stem groups (entries marked $\dagger$ in the identification table of Section~\ref{subsec:computational-identification}).
{These finite computations corroborate the classification in Theorem~\ref{thm:stem-class}; the proofs of the general results do not depend on GAP or on the range of the computations.}
\end{rem}

\FloatBarrier
\Needspace{5\baselineskip}

\section{Computational verification}\label{sec:computations}
The computational verification has two complementary parts. The first is an independent census of the $114$ groups of orders $p^4$ to $p^7$ with $p\in\{5,7\}$ in the SmallGroups library, together with identification of their isomorphism types and computation of their structural invariants. The second checks the predicted invariants of $192$ stem groups constructed from the classified presentations for $p\in\{5,7,11,13\}$ and $q=1,2,3$ where applicable. Additional tests concern the higher capability witnesses and the central product descriptions. These finite checks supplement, rather than replace, the theoretical proofs.

Computations were performed in GAP~4.16.1~\cite{gap}, with SmallGroups~1.7.0~\cite{besche2002,besche2026}, HAP~1.78~\cite{hap}, ANUPQ~3.3.3~\cite{anupq}, and Polycyclic~2.18~\cite{polycyclic2026}. The programs are listed in Appendix~\ref{app:gap}.

\subsection{Classification and enumeration}\label{subsec:computational-counts}\label{subsec:computational-identification}\label{subsec:computational-ovl}
{Independent enumeration and construction of the classified groups give a bijective correspondence in all eight prime and order combinations. The counts in Table~\ref{tab:gap-survey} agree with Proposition~\ref{cor:count}.}

\begingroup
\setlength{\intextsep}{3pt}
\enlargethispage{\baselineskip}
\begin{table}[H]
\centering\footnotesize
\setlength{\tabcolsep}{3pt}\renewcommand{\arraystretch}{0.90}
\caption{Classification counts, exponents, and capability for $p=5,7$.}\label{tab:gap-survey}
\begin{adjustbox}{max width=\linewidth}
\begin{tabular}{@{}cccccccccc@{}}
\toprule
$p$ & $n$ & Groups & Stem & {Nonstem} & $\exp(G)=p$ & $\exp(G)=p^2$ & $\exp(Z(G))=p^2$ & Capable & \shortstack{Not\\capable} \\
\midrule
5 & 4 & 4 & 4 & 0 & 1 & 3 & 0 & 1 & 3 \\
5 & 5 & 10 & 5 & 5 & 2 & 8 & 1 & 2 & 8 \\
5 & 6 & 18 & 7 & 11 & 3 & 15 & 2 & 2 & 16 \\
5 & 7 & 25 & 6 & 19 & 4 & 21 & 3 & 2 & 23 \\
\midrule
7 & 4 & 4 & 4 & 0 & 1 & 3 & 0 & 1 & 3 \\
7 & 5 & 10 & 5 & 5 & 2 & 8 & 1 & 2 & 8 \\
7 & 6 & 18 & 7 & 11 & 3 & 15 & 2 & 2 & 16 \\
7 & 7 & 25 & 6 & 19 & 4 & 21 & 3 & 2 & 23 \\
\midrule
\multicolumn{2}{c}{Total} & 114 & 44 & 70 & 20 & 94 & 12 & 14 & 100 \\
\bottomrule
\end{tabular}
\end{adjustbox}
\end{table}
\endgroup

{Table~\ref{tab:gap-list} records the SmallGroups indices $j$ at order $p^n$ in the columns $p=5$ and $p=7$, and the labels of~\cite[Section~59.2]{ovlnotes} in the Notes column. Of the $114$ identifications, $95$ were verified by direct {isomorphism tests of the full groups} and $19$ by internal decompositions and {isomorphism tests of smaller stem factors} (marked $\dagger$). The latter are {nonstem} groups of order $7^7$. The comparison with~\cite{ovlnotes,ovl2005} confirmed all $50$ decompositions and all $1{,}250$ candidate checks; direct library tests in that comparison were completed for $p=5$. The six stem identifications for $7^7$ were verified separately in Section~\ref{subsec:computational-stem77}.}

The counts in Table~\ref{tab:gap-survey} are the same for both primes. In particular, for each prime there are $22$ stem groups and $35$ nonstem groups in the specified range of orders. Among these $57$ groups, seven are capable and ten have exponent $p$. The remaining three groups of exponent $p$ are therefore noncapable. This illustrates that exponent $p$ alone does not characterize capability outside the stem case.

The enumeration in Table~\ref{tab:gap-list} also distinguishes the existence of a group with the prescribed invariants from the identification of its isomorphism type. The latter uses the indicated isomorphism tests or the decomposition into smaller factors, rather than relying on equality of the listed invariants alone.

\clearpage

\begin{table}[H]
\centering\footnotesize
\setlength{\tabcolsep}{2.1pt}\renewcommand{\arraystretch}{1.00}
\caption{Isomorphism types and invariants for $p=5,7$.}\label{tab:gap-list}
\begin{adjustbox}{max width=\linewidth}
\begin{tabular}{@{}c l l c c c c c c l r r c c c c@{}}
\toprule
$n$ & $G$ & James's $T$ & Stem & {Capable} & $\exp(Z(G))=p^2$ & $\exp(G)$ & $|Z(G)|$ & $|Z^*(G)|$ & Notes & $p=5$ & $p=7$ & {$\mathcal{M}(G)$} & {$|\mathcal{M}(G)|$} & {$Z_2(G)$} & {$|Z_2(G)|$} \\
\midrule
4 & $T_1$ & $\Phi_3(211)a$ & yes & no & no & $p^2$ & $p$ & $p$ & --- & 8 & 8 & {$C_p^{1}$} & {$p^{1}$} & {$A_0$} & {$p^{2}$} \\
4 & $T_2(1)$ & $\Phi_3(211)b_1$ & yes & no & no & $p^2$ & $p$ & $p$ & --- & 9 & 9 & {$C_p^{1}$} & {$p^{1}$} & {$A_0$} & {$p^{2}$} \\
4 & $T_3(\nu)$ & $\Phi_3(211)b_\nu$ & yes & no & no & $p^2$ & $p$ & $p$ & --- & 10 & 10 & {$C_p^{1}$} & {$p^{1}$} & {$A_0$} & {$p^{2}$} \\
4 & $T_4$ & $\Phi_3(1^4)$ & yes & yes & no & $p$ & $p$ & $1$ & --- & 7 & 7 & {$C_p^{2}$} & {$p^{2}$} & {$A_0$} & {$p^{2}$} \\
\midrule
5 & $T_1 \times C_p$ & $\Phi_3(211)a$ & no & no & no & $p^2$ & $p^2$ & $p$ & --- & 62 & 69 & {$C_p^{3}$} & {$p^{3}$} & {$A_0$} & {$p^{3}$} \\
5 & $T_2(1) \times C_p$ & $\Phi_3(211)b_1$ & no & no & no & $p^2$ & $p^2$ & $p$ & --- & 63 & 71 & {$C_p^{3}$} & {$p^{3}$} & {$A_0$} & {$p^{3}$} \\
5 & $T_3(\nu) \times C_p$ & $\Phi_3(211)b_\nu$ & no & no & no & $p^2$ & $p^2$ & $p$ & --- & 64 & 70 & {$C_p^{3}$} & {$p^{3}$} & {$A_0$} & {$p^{3}$} \\
5 & $T_4 \times C_p$ & $\Phi_3(1^4)$ & no & yes & no & $p$ & $p^2$ & $1$ & --- & 61 & 67 & {$C_p^{4}$} & {$p^{4}$} & {$A_0$} & {$p^{3}$} \\
5 & $T_5$ & $\Phi_7(2111)a$ & yes & no & no & $p^2$ & $p$ & $p$ & --- & 67 & 74 & {$C_p^{3}$} & {$p^{3}$} & {$A_0$} & {$p^{3}$} \\
5 & $T_6(1)$ & $\Phi_7(2111)b_1$ & yes & no & no & $p^2$ & $p$ & $p$ & --- & 68 & 76 & {$C_p^{3}$} & {$p^{3}$} & {$A_0$} & {$p^{3}$} \\
5 & $T_7(\nu)$ & $\Phi_7(2111)b_\nu$ & yes & no & no & $p^2$ & $p$ & $p$ & --- & 69 & 75 & {$C_p^{3}$} & {$p^{3}$} & {$A_0$} & {$p^{3}$} \\
5 & $T_8$ & $\Phi_7(1^5)$ & yes & yes & no & $p$ & $p$ & $1$ & --- & 66 & 72 & {$C_p^{4}$} & {$p^{4}$} & {$A_0$} & {$p^{3}$} \\
5 & $T_9$ & $\Phi_7(2111)c$ & yes & no & no & $p^2$ & $p$ & $p$ & --- & 70 & 73 & {$C_p^{3}$} & {$p^{3}$} & {$A_1$} & {$p^{3}$} \\
5 & $T_4 * C_{p^2}$ & $\Phi_3(1^4)$ & no & no & yes & $p^2$ & $p^2$ & $p$ & --- & 65 & 68 & {$C_p^{3}$} & {$p^{3}$} & {$A_1$} & {$p^{3}$} \\
\midrule
6 & $T_1 \times C_p^{2}$ & $\Phi_3(211)a$ & no & no & no & $p^2$ & $p^3$ & $p$ & --- & 69 & 69 & {$C_p^{6}$} & {$p^{6}$} & {$A_0$} & {$p^{4}$} \\
6 & $T_2(1) \times C_p^{2}$ & $\Phi_3(211)b_1$ & no & no & no & $p^2$ & $p^3$ & $p$ & --- & 66 & 66 & {$C_p^{6}$} & {$p^{6}$} & {$A_0$} & {$p^{4}$} \\
6 & $T_3(\nu) \times C_p^{2}$ & $\Phi_3(211)b_\nu$ & no & no & no & $p^2$ & $p^3$ & $p$ & --- & 67 & 67 & {$C_p^{6}$} & {$p^{6}$} & {$A_0$} & {$p^{4}$} \\
6 & $T_4 \times C_p^{2}$ & $\Phi_3(1^4)$ & no & yes & no & $p$ & $p^3$ & $1$ & --- & 65 & 65 & {$C_p^{7}$} & {$p^{7}$} & {$A_0$} & {$p^{4}$} \\
6 & $T_5 \times C_p$ & $\Phi_7(2111)a$ & no & no & no & $p^2$ & $p^2$ & $p$ & --- & 166 & 176 & {$C_p^{6}$} & {$p^{6}$} & {$A_0$} & {$p^{4}$} \\
6 & $T_6(1) \times C_p$ & $\Phi_7(2111)b_1$ & no & no & no & $p^2$ & $p^2$ & $p$ & --- & 168 & 178 & {$C_p^{6}$} & {$p^{6}$} & {$A_0$} & {$p^{4}$} \\
6 & $T_7(\nu) \times C_p$ & $\Phi_7(2111)b_\nu$ & no & no & no & $p^2$ & $p^2$ & $p$ & --- & 169 & 179 & {$C_p^{6}$} & {$p^{6}$} & {$A_0$} & {$p^{4}$} \\
6 & $T_8 \times C_p$ & $\Phi_7(1^5)$ & no & yes & no & $p$ & $p^2$ & $1$ & --- & 165 & 175 & {$C_p^{7}$} & {$p^{7}$} & {$A_0$} & {$p^{4}$} \\
6 & $T_9 \times C_p$ & $\Phi_7(2111)c$ & no & no & no & $p^2$ & $p^2$ & $p$ & --- & 171 & 181 & {$C_p^{6}$} & {$p^{6}$} & {$A_1$} & {$p^{4}$} \\
6 & $T_{10}(1)$ & $\Phi_{22}(21^4)a$ & yes & no & no & $p^2$ & $p$ & $p$ & --- & 549 & 693 & {$C_p^{6}$} & {$p^{6}$} & {$B_+$} & {$p^{4}$} \\
6 & $T_{11}(1)$ & $\Phi_{22}(21^4)c$ & yes & no & no & $p^2$ & $p$ & $p$ & --- & 552 & 696 & {$C_p^{6}$} & {$p^{6}$} & {$B_-$} & {$p^{4}$} \\
6 & $T_{12}(1,1)$ & $\Phi_{22}(21^4)b_1$ & yes & no & no & $p^2$ & $p$ & $p$ & --- & 550 & 694 & {$C_p^{6}$} & {$p^{6}$} & {$B_+$} & {$p^{4}$} \\
6 & $T_{13}(1,\nu)$ & $\Phi_{22}(21^4)b_\nu$ & yes & no & no & $p^2$ & $p$ & $p$ & --- & 551 & 695 & {$C_p^{6}$} & {$p^{6}$} & {$B_+$} & {$p^{4}$} \\
6 & $T_{14}(1,1)$ & $\Phi_{22}(21^4)d_1$ & yes & no & no & $p^2$ & $p$ & $p$ & --- & 553 & 697 & {$C_p^{6}$} & {$p^{6}$} & {$B_-$} & {$p^{4}$} \\
6 & $T_{15}(1,\nu)$ & $\Phi_{22}(21^4)d_\nu$ & yes & no & no & $p^2$ & $p$ & $p$ & --- & 554 & 698 & {$C_p^{6}$} & {$p^{6}$} & {$B_-$} & {$p^{4}$} \\
6 & $T_{16}(1)$ & $\Phi_{22}(1^6)$ & yes & no & no & $p$ & $p$ & $p$ & --- & 548 & 692 & {$C_p^{6}$} & {$p^{6}$} & {$B_+$} & {$p^{4}$} \\
6 & $(T_4 * C_{p^2}) \times C_p$ & $\Phi_3(1^4)$ & no & no & yes & $p^2$ & $p^3$ & $p$ & --- & 47 & 47 & {$C_p^{6}$} & {$p^{6}$} & {$A_1$} & {$p^{4}$} \\
6 & $T_8 * C_{p^2}$ & $\Phi_7(1^5)$ & no & no & yes & $p^2$ & $p^2$ & $p$ & --- & 160 & 170 & {$C_p^{6}$} & {$p^{6}$} & {$A_1$} & {$p^{4}$} \\
\midrule
7 & $T_1 \times C_p^{3}$ & $\Phi_3(211)a$ & no & no & no & $p^2$ & $p^4$ & $p$ & (7.169) & 34264 & 113114$^{\dagger}$ & {$C_p^{10}$} & {$p^{10}$} & {$A_0$} & {$p^{5}$} \\
7 & $T_2(1) \times C_p^{3}$ & $\Phi_3(211)b_1$ & no & no & no & $p^2$ & $p^4$ & $p$ & (7.170) & 34265 & 113115$^{\dagger}$ & {$C_p^{10}$} & {$p^{10}$} & {$A_0$} & {$p^{5}$} \\
7 & $T_3(\nu) \times C_p^{3}$ & $\Phi_3(211)b_\nu$ & no & no & no & $p^2$ & $p^4$ & $p$ & (7.171) & 34266 & 113116$^{\dagger}$ & {$C_p^{10}$} & {$p^{10}$} & {$A_0$} & {$p^{5}$} \\
7 & $T_4 \times C_p^{3}$ & $\Phi_3(1^4)$ & no & yes & no & $p$ & $p^4$ & $1$ & (7.168) & 34263 & 113113$^{\dagger}$ & {$C_p^{11}$} & {$p^{11}$} & {$A_0$} & {$p^{5}$} \\
7 & $T_5 \times C_p^{2}$ & $\Phi_7(2111)a$ & no & no & no & $p^2$ & $p^3$ & $p$ & (7.174) & 34269 & 113119$^{\dagger}$ & {$C_p^{10}$} & {$p^{10}$} & {$A_0$} & {$p^{5}$} \\
7 & $T_6(1) \times C_p^{2}$ & $\Phi_7(2111)b_1$ & no & no & no & $p^2$ & $p^3$ & $p$ & (7.175) & 34270 & 113120$^{\dagger}$ & {$C_p^{10}$} & {$p^{10}$} & {$A_0$} & {$p^{5}$} \\
7 & $T_7(\nu) \times C_p^{2}$ & $\Phi_7(2111)b_\nu$ & no & no & no & $p^2$ & $p^3$ & $p$ & (7.176) & 34271 & 113121$^{\dagger}$ & {$C_p^{10}$} & {$p^{10}$} & {$A_0$} & {$p^{5}$} \\
7 & $T_8 \times C_p^{2}$ & $\Phi_7(1^5)$ & no & yes & no & $p$ & $p^3$ & $1$ & (7.173) & 34268 & 113118$^{\dagger}$ & {$C_p^{11}$} & {$p^{11}$} & {$A_0$} & {$p^{5}$} \\
7 & $T_9 \times C_p^{2}$ & $\Phi_7(2111)c$ & no & no & no & $p^2$ & $p^3$ & $p$ & (7.177) & 34272 & 113122$^{\dagger}$ & {$C_p^{10}$} & {$p^{10}$} & {$A_1$} & {$p^{5}$} \\
7 & $T_{10}(1) \times C_p$ & $\Phi_{22}(21^4)a$ & no & no & no & $p^2$ & $p^2$ & $p$ & (7.180) & 34275 & 113125$^{\dagger}$ & {$C_p^{10}$} & {$p^{10}$} & {$B_+$} & {$p^{5}$} \\
7 & $T_{11}(1) \times C_p$ & $\Phi_{22}(21^4)c$ & no & no & no & $p^2$ & $p^2$ & $p$ & (7.183) & 34278 & 113128$^{\dagger}$ & {$C_p^{10}$} & {$p^{10}$} & {$B_-$} & {$p^{5}$} \\
7 & $T_{12}(1,1) \times C_p$ & $\Phi_{22}(21^4)b_1$ & no & no & no & $p^2$ & $p^2$ & $p$ & (7.181) & 34276 & 113126$^{\dagger}$ & {$C_p^{10}$} & {$p^{10}$} & {$B_+$} & {$p^{5}$} \\
7 & $T_{13}(1,\nu) \times C_p$ & $\Phi_{22}(21^4)b_\nu$ & no & no & no & $p^2$ & $p^2$ & $p$ & (7.182) & 34277 & 113127$^{\dagger}$ & {$C_p^{10}$} & {$p^{10}$} & {$B_+$} & {$p^{5}$} \\
7 & $T_{14}(1,1) \times C_p$ & $\Phi_{22}(21^4)d_1$ & no & no & no & $p^2$ & $p^2$ & $p$ & (7.184) & 34279 & 113129$^{\dagger}$ & {$C_p^{10}$} & {$p^{10}$} & {$B_-$} & {$p^{5}$} \\
7 & $T_{15}(1,\nu) \times C_p$ & $\Phi_{22}(21^4)d_\nu$ & no & no & no & $p^2$ & $p^2$ & $p$ & (7.185) & 34280 & 113130$^{\dagger}$ & {$C_p^{10}$} & {$p^{10}$} & {$B_-$} & {$p^{5}$} \\
7 & $T_{16}(1) \times C_p$ & $\Phi_{22}(1^6)$ & no & no & no & $p$ & $p^2$ & $p$ & (7.179) & 34274 & 113124$^{\dagger}$ & {$C_p^{10}$} & {$p^{10}$} & {$B_+$} & {$p^{5}$} \\
7 & $T_{17}(1)$ & --- & yes & no & no & $p^2$ & $p$ & $p$ & (7.192) & 34287 & {113137} & {$C_p^{10}$} & {$p^{10}$} & {$B_+$} & {$p^{5}$} \\
7 & $T_{18}(1,1)$ & --- & yes & no & no & $p^2$ & $p$ & $p$ & (7.189) & 34284 & {113134} & {$C_p^{10}$} & {$p^{10}$} & {$B_+$} & {$p^{5}$} \\
7 & $T_{19}(1,\nu)$ & --- & yes & no & no & $p^2$ & $p$ & $p$ & (7.190) & 34285 & {113135} & {$C_p^{10}$} & {$p^{10}$} & {$B_+$} & {$p^{5}$} \\
7 & $T_{20}(1)$ & --- & yes & no & no & $p$ & $p$ & $p$ & (7.191) & 34286 & {113136} & {$C_p^{10}$} & {$p^{10}$} & {$B_+$} & {$p^{5}$} \\
7 & $T_{21}(1)$ & --- & yes & no & no & $p^2$ & $p$ & $p$ & (7.188) & 34283 & {113133} & {$C_p^{10}$} & {$p^{10}$} & {$B_-$} & {$p^{5}$} \\
7 & $T_{22}(1)$ & --- & yes & no & no & $p^2$ & $p$ & $p$ & (7.187) & 34282 & {113132} & {$C_p^{10}$} & {$p^{10}$} & {$B_0$} & {$p^{5}$} \\
7 & $(T_4 * C_{p^2}) \times C_p^{2}$ & $\Phi_3(1^4)$ & no & no & yes & $p^2$ & $p^4$ & $p$ & (7.172) & 34267 & 113117$^{\dagger}$ & {$C_p^{10}$} & {$p^{10}$} & {$A_1$} & {$p^{5}$} \\
7 & $(T_8 * C_{p^2}) \times C_p$ & $\Phi_7(1^5)$ & no & no & yes & $p^2$ & $p^3$ & $p$ & (7.178) & 34273 & 113123$^{\dagger}$ & {$C_p^{10}$} & {$p^{10}$} & {$A_1$} & {$p^{5}$} \\
7 & $T_{16}(1) * C_{p^2}$ & $\Phi_{22}(1^6)$ & no & no & yes & $p^2$ & $p^2$ & $p$ & (7.186) & 34281 & 113131$^{\dagger}$ & {$C_p^{10}$} & {$p^{10}$} & {$B_0$} & {$p^{5}$} \\
\bottomrule
\end{tabular}
\end{adjustbox}
\end{table}

\subsection{Capability and epicenters}\label{subsec:computational-exterior}
{{The epicenters were computed using HAP, and the Schur multipliers using Polycyclic as described in Appendix~\ref{app:gap}. The stem status, exponents, center orders, epicenters, and capability agree} with the theoretical values for all $114$ groups. The exterior square checks for the four types of order $p^4$ and the multiplier computations for the five stem types of order $p^5$ agree with Propositions~\ref{prop:phi3-cap} and~\ref{prop:phi7-cap} at both primes.}

\Needspace{7\baselineskip}
\subsection{Higher capability}\label{subsec:computational-ccap}
{{The $c$th term of the upper central series of each witness was computed to form the corresponding quotient. All $38$ witness cases ($26$ for $p=5$ and $12$ for $p=7$) satisfy} the quotient isomorphisms and order formulas of Proposition~\ref{prop:ccap-groups} and Theorem~\ref{prop:ccap-construction}. Table~\ref{tab:gap-ccap} records the results for $H$ and $H/Z_c(H)$. The ID columns give the SmallGroups indices at the indicated orders, and the Notes labels refer to quotients of order $p^7$. A dash denotes an unavailable identifier or an inapplicable Notes label.}

\begin{table}[H]
\centering\small
\setlength{\tabcolsep}{3pt}\renewcommand{\arraystretch}{1.00}
\caption{Higher capability witnesses for Theorem~\ref{thm:ccap}.}\label{tab:gap-ccap}
\begin{adjustbox}{max width=\linewidth}
\begin{tabular}{@{}c c c l c c c r r l c@{}}
\toprule
$p$ & $c$ & $k$ & $H$ & $|H|$ & $|Z_c(H)|$ & $|H/Z_c(H)|$ & ID of $H$ & ID of $H/Z_c(H)$ & Notes & Iso. \\
\midrule
5 & 1 & 1 & $\Gamma_0$ & $5^{5}$ & $5^{1}$ & $5^{4}$ & 30 & 7 & --- & yes \\
5 & 1 & 1 & $\Delta_0$ & $5^{6}$ & $5^{1}$ & $5^{5}$ & 603 & 66 & --- & yes \\
5 & 1 & 1 & $\Gamma_1$ & $5^{7}$ & $5^{2}$ & $5^{5}$ & 22488 & 61 & --- & yes \\
5 & 1 & 1 & $\Delta_1$ & $5^{8}$ & $5^{2}$ & $5^{6}$ & --- & 165 & --- & yes \\
5 & 1 & 1 & $\Gamma_2$ & $5^{9}$ & $5^{3}$ & $5^{6}$ & --- & 65 & --- & yes \\
5 & 1 & 1 & $\Delta_2$ & $5^{10}$ & $5^{3}$ & $5^{7}$ & --- & 34268 & (7.173), \#42 & yes \\
\addlinespace[2pt]
5 & 2 & 1 & $\Gamma_0$ & $5^{6}$ & $5^{2}$ & $5^{4}$ & 631 & 7 & --- & yes \\
5 & 2 & 1 & $\Delta_0$ & $5^{7}$ & $5^{2}$ & $5^{5}$ & 23436 & 66 & --- & yes \\
5 & 2 & 1 & $\Gamma_1$ & $5^{9}$ & $5^{4}$ & $5^{5}$ & --- & 61 & --- & yes \\
5 & 2 & 1 & $\Delta_1$ & $5^{10}$ & $5^{4}$ & $5^{6}$ & --- & 165 & --- & yes \\
5 & 2 & 1 & $\Gamma_2$ & $5^{12}$ & $5^{6}$ & $5^{6}$ & --- & 65 & --- & yes \\
5 & 2 & 1 & $\Delta_2$ & $5^{13}$ & $5^{6}$ & $5^{7}$ & --- & 34268 & (7.173), \#42 & yes \\
\addlinespace[2pt]
5 & 3 & 2 & $\Gamma_0$ & $5^{8}$ & $5^{4}$ & $5^{4}$ & --- & 7 & --- & yes \\
5 & 3 & 2 & $\Delta_0$ & $5^{10}$ & $5^{5}$ & $5^{5}$ & --- & 66 & --- & yes \\
5 & 3 & 2 & $\Gamma_1$ & $5^{12}$ & $5^{7}$ & $5^{5}$ & --- & 61 & --- & yes \\
5 & 3 & 2 & $\Delta_1$ & $5^{14}$ & $5^{8}$ & $5^{6}$ & --- & 165 & --- & yes \\
5 & 3 & 2 & $\Gamma_2$ & $5^{16}$ & $5^{10}$ & $5^{6}$ & --- & 65 & --- & yes \\
5 & 3 & 2 & $\Delta_2$ & $5^{18}$ & $5^{11}$ & $5^{7}$ & --- & 34268 & (7.173), \#42 & yes \\
\addlinespace[2pt]
5 & 4 & 2 & $\Gamma_0$ & $5^{9}$ & $5^{5}$ & $5^{4}$ & --- & 7 & --- & yes \\
5 & 4 & 2 & $\Delta_0$ & $5^{11}$ & $5^{6}$ & $5^{5}$ & --- & 66 & --- & yes \\
5 & 4 & 2 & $\Gamma_1$ & $5^{14}$ & $5^{9}$ & $5^{5}$ & --- & 61 & --- & yes \\
5 & 4 & 2 & $\Delta_1$ & $5^{16}$ & $5^{10}$ & $5^{6}$ & --- & 165 & --- & yes \\
\addlinespace[2pt]
5 & 5 & 2 & $\Gamma_0$ & $5^{10}$ & $5^{6}$ & $5^{4}$ & --- & 7 & --- & yes \\
5 & 5 & 2 & $\Delta_0$ & $5^{12}$ & $5^{7}$ & $5^{5}$ & --- & 66 & --- & yes \\
5 & 5 & 2 & $\Gamma_1$ & $5^{16}$ & $5^{11}$ & $5^{5}$ & --- & 61 & --- & yes \\
5 & 5 & 2 & $\Delta_1$ & $5^{18}$ & $5^{12}$ & $5^{6}$ & --- & 165 & --- & yes \\
\midrule
7 & 1 & 1 & $\Gamma_0$ & $7^{5}$ & $7^{1}$ & $7^{4}$ & 32 & 7 & --- & yes \\
7 & 1 & 1 & $\Delta_0$ & $7^{6}$ & $7^{1}$ & $7^{5}$ & 763 & 72 & --- & yes \\
7 & 1 & 1 & $\Gamma_1$ & $7^{7}$ & $7^{2}$ & $7^{5}$ & 76604 & 67 & --- & yes \\
7 & 1 & 1 & $\Delta_1$ & $7^{8}$ & $7^{2}$ & $7^{6}$ & --- & 175 & --- & yes \\
\addlinespace[2pt]
7 & 2 & 1 & $\Gamma_0$ & $7^{6}$ & $7^{2}$ & $7^{4}$ & 794 & 7 & --- & yes \\
7 & 2 & 1 & $\Delta_0$ & $7^{7}$ & $7^{2}$ & $7^{5}$ & 78333 & 72 & --- & yes \\
7 & 2 & 1 & $\Gamma_1$ & $7^{9}$ & $7^{4}$ & $7^{5}$ & --- & 67 & --- & yes \\
7 & 2 & 1 & $\Delta_1$ & $7^{10}$ & $7^{4}$ & $7^{6}$ & --- & 175 & --- & yes \\
\addlinespace[2pt]
7 & 3 & 1 & $\Gamma_0$ & $7^{7}$ & $7^{3}$ & $7^{4}$ & 2393 & 7 & --- & yes \\
7 & 3 & 1 & $\Delta_0$ & $7^{8}$ & $7^{3}$ & $7^{5}$ & --- & 72 & --- & yes \\
\addlinespace[2pt]
7 & 5 & 2 & $\Gamma_0$ & $7^{10}$ & $7^{6}$ & $7^{4}$ & --- & 7 & --- & yes \\
7 & 5 & 2 & $\Delta_0$ & $7^{12}$ & $7^{7}$ & $7^{5}$ & --- & 72 & --- & yes \\
\bottomrule
\end{tabular}
\end{adjustbox}
\end{table}

\subsection{Schur multipliers and second centers}\label{subsec:computational-mg-z2}
{{The elementary divisors of the Schur multipliers and the isomorphism types of the second centers were computed} for the $114$ library groups in Table~\ref{tab:gap-list}. All {direct isomorphism tests of the second centers} passed. {The results for all $114$ groups, including the final $25$ cases of order $7^7$, agree} with Theorem~\ref{thm:schur-multiplier-all} and the predicted second centers; see Table~\ref{tab:gap-mg-z2}.}

\begin{table}[H]
\centering\footnotesize
\setlength{\tabcolsep}{3pt}\renewcommand{\arraystretch}{1.05}
\caption{Program~5: Schur multipliers and second centers.}\label{tab:gap-mg-z2}
\begin{adjustbox}{max width=\linewidth}
\begin{tabular}{@{}cccrrrccccc@{}}
\toprule
$p$ & $n$ & Completed/total & $r(f)$ & {$|\mathcal{M}(G)|(f)$} & $|Z_2(G)|$ & $A_0$ & $A_1$ & $B_+$ & $B_-$ & $B_0$ \\
\midrule
5 & 4 & $4/4$ & $1(3), 2(1)$ & {$5^{1}(3), 5^{2}(1)$} & $25$ & 4 & 0 & 0 & 0 & 0 \\
5 & 5 & $10/10$ & $3(8), 4(2)$ & {$5^{3}(8), 5^{4}(2)$} & $125$ & 8 & 2 & 0 & 0 & 0 \\
5 & 6 & $18/18$ & $6(16), 7(2)$ & {$5^{6}(16), 5^{7}(2)$} & $625$ & 8 & 3 & 4 & 3 & 0 \\
5 & 7 & $25/25$ & $10(23), 11(2)$ & {$5^{10}(23), 5^{11}(2)$} & $3125$ & 8 & 3 & 8 & 4 & 2 \\
\midrule
7 & 4 & $4/4$ & $1(3), 2(1)$ & {$7^{1}(3), 7^{2}(1)$} & $49$ & 4 & 0 & 0 & 0 & 0 \\
7 & 5 & $10/10$ & $3(8), 4(2)$ & {$7^{3}(8), 7^{4}(2)$} & $343$ & 8 & 2 & 0 & 0 & 0 \\
7 & 6 & $18/18$ & $6(16), 7(2)$ & {$7^{6}(16), 7^{7}(2)$} & $2401$ & 8 & 3 & 4 & 3 & 0 \\
{7} & {7} & {$25/25$} & {$10(23), 11(2)$} & {$7^{10}(23), 7^{11}(2)$} & {$16807$} & {8} & {3} & {8} & {4} & {2} \\
\midrule
\multicolumn{2}{c}{Total} & {$114/114$} & {---} & {---} & {---} & {56} & {16} & {24} & {14} & {4} \\
\bottomrule
\end{tabular}
\end{adjustbox}
\end{table}
In Table~\ref{tab:gap-mg-z2}, $r(f)$ denotes $f$ groups with $\mathcal{M}(G)\cong C_p^r$. The last five columns count the second center types
\[
\begin{aligned}
A_0&=C_p^{n-2},& A_1&=C_{p^2}\times C_p^{n-4},\\
B_+&=E_1^+\times C_p^{n-5},&B_-&=E_1^-\times C_p^{n-5},\\
B_0&=(E_1^+*C_{p^2})\times C_p^{n-6}.
\end{aligned}
\]
{The types are used only for nonnegative elementary abelian ranks. Catalog identifiers for the $25$ second centers of order $7^5$ were unavailable, but their direct isomorphism tests passed. All $44$ stem cases shared with Program~6 agree in the computed invariants.}

\subsection{Verification of the $22$ stem types}\label{subsec:computational-stem}

{All $4(9+13\cdot3)=192$ stem groups constructed in the stated parameter range satisfy the predicted invariants. Second center structures are certified by the defining relations, generation and equality of orders. {The multiplier $\mathcal{M}(T)$ is computed with the Polycyclic package and the epicenter $Z^*(T)$ with the function \texttt{EpiCentre} of the HAP package, as in Section~\ref{subsec:computational-exterior}.} Table~\ref{tab:gap-stem-mz2} summarizes the results, suppressing parameter values in the type column and reporting the number of successful cases out of those tested. These checks concern the constructed presentations, not an independent census at the larger orders or primes.}

\begin{table}[H]
\centering\footnotesize
\setlength{\tabcolsep}{3pt}\renewcommand{\arraystretch}{1.05}
\caption{Program~6: stem multipliers, second centers, and epicenters.}\label{tab:gap-stem-mz2}
\begin{adjustbox}{max width=\linewidth}
\begin{tabular}{@{}lccccccc@{}}
\toprule
Type & $|T|$ & $Z_2(T)$ & $|Z_2(T)|$ & $\mathcal{M}(T)$ & $|\mathcal{M}(T)|$ & $|Z^*(T)|$ & Passed \\
\midrule
$T_1,T_2,T_3$ & $p^4$ & $C_p^2$ & $p^2$ & $C_p$ & $p$ & $p$ & 12/12 \\
$T_4$ & $p^4$ & $C_p^2$ & $p^2$ & $C_p^2$ & $p^2$ & $1$ & 4/4 \\
$T_5,T_6,T_7$ & $p^5$ & $C_p^3$ & $p^3$ & $C_p^3$ & $p^3$ & $p$ & 12/12 \\
$T_8$ & $p^5$ & $C_p^3$ & $p^3$ & $C_p^4$ & $p^4$ & $1$ & 4/4 \\
$T_9$ & $p^5$ & $C_{p^2}\times C_p$ & $p^3$ & $C_p^3$ & $p^3$ & $p$ & 4/4 \\
$T_{10},T_{12},T_{13},T_{16}$ & $p^{2q+4}$ & $E_q^+\times C_p$ & $p^{2q+2}$ & $C_p^{a_q}$ & $p^{a_q}$ & $p$ & 48/48 \\
$T_{11},T_{14},T_{15}$ & $p^{2q+4}$ & $E_q^-\times C_p$ & $p^{2q+2}$ & $C_p^{a_q}$ & $p^{a_q}$ & $p$ & 36/36 \\
$T_{17},T_{18},T_{19},T_{20}$ & $p^{2q+5}$ & $E_q^+\times C_p^2$ & $p^{2q+3}$ & $C_p^{b_q}$ & $p^{b_q}$ & $p$ & 48/48 \\
$T_{21}$ & $p^{2q+5}$ & $E_q^-\times C_p^2$ & $p^{2q+3}$ & $C_p^{b_q}$ & $p^{b_q}$ & $p$ & 12/12 \\
$T_{22}$ & $p^{2q+5}$ & $(E_q^+*C_{p^2})\times C_p$ & $p^{2q+3}$ & $C_p^{b_q}$ & $p^{b_q}$ & $p$ & 12/12 \\
\midrule
\multicolumn{7}{c}{Total} & 192/192 \\
\bottomrule
\end{tabular}
\end{adjustbox}
\end{table}

\subsection{Central product certificates}\label{subsec:computational-central-products}

{For the same four primes and three values of $q$, all $156$ {certificates for central products} succeed: the proposed images satisfy the defining relations, generate the target, and the orders agree. The extraspecial factors have the prescribed types. The center identification is as in Definition~\ref{def:central-prod}, and each row of Table~\ref{tab:gap-central-products} covers all twelve pairs $(p,q)$ in the stated range.}

\begin{table}[H]
\centering\footnotesize
\setlength{\tabcolsep}{5pt}\renewcommand{\arraystretch}{1.00}
\caption{Program~7: central product certificates for larger stem types.}\label{tab:gap-central-products}
\begin{tabular}{@{}ccccc@{}}
\toprule
Stem type & Factor $J$ & Factor $E$ & $|J*E|$ & Certificates \\
\midrule
$T_{10}$ & $T_{1}$ & $E_q^+$ & $p^{2q+4}$ & 12/12 \\
$T_{11}$ & $T_{4}$ & $E_q^-$ & $p^{2q+4}$ & 12/12 \\
$T_{12}$ & $T_{2}$ & $E_q^+$ & $p^{2q+4}$ & 12/12 \\
$T_{13}$ & $T_{3}$ & $E_q^+$ & $p^{2q+4}$ & 12/12 \\
$T_{14}$ & $T_{2}$ & $E_q^-$ & $p^{2q+4}$ & 12/12 \\
$T_{15}$ & $T_{3}$ & $E_q^-$ & $p^{2q+4}$ & 12/12 \\
$T_{16}$ & $T_{4}$ & $E_q^+$ & $p^{2q+4}$ & 12/12 \\
$T_{17}$ & $T_{5}$ & $E_q^+$ & $p^{2q+5}$ & 12/12 \\
$T_{18}$ & $T_{6}$ & $E_q^+$ & $p^{2q+5}$ & 12/12 \\
$T_{19}$ & $T_{7}$ & $E_q^+$ & $p^{2q+5}$ & 12/12 \\
$T_{20}$ & $T_{8}$ & $E_q^+$ & $p^{2q+5}$ & 12/12 \\
$T_{21}$ & $T_{8}$ & $E_q^-$ & $p^{2q+5}$ & 12/12 \\
$T_{22}$ & $T_{9}$ & $E_q^+$ & $p^{2q+5}$ & 12/12 \\
\midrule
\multicolumn{4}{c}{Total} & 156/156 \\
\bottomrule
\end{tabular}
\end{table}

{All $24$ negative controls {fail the relator test}; these are tests of particular maps, not proofs of nonisomorphism. All $14$ direct comparisons at $p=5,7$ and $q=1$ (including the five {isomorphisms obtained by absorption of power relations} and two canonical product descriptions at each prime) succeed.}

\subsection{Direct identification of the six stem groups of order $7^7$}\label{subsec:computational-stem77}
{All six direct {isomorphism tests of the full groups} at order $7^7$ confirm the identifiers in Table~\ref{tab:gap-list}. The tests are listed in Table~\ref{tab:gap-stem77}.}

\begin{table}[H]
\centering\footnotesize
\setlength{\tabcolsep}{6pt}\renewcommand{\arraystretch}{1.00}
\caption{Program~8: direct isomorphism tests of the six stem groups of order $7^7$.}\label{tab:gap-stem77}
\begin{tabular}{@{}lrr@{}}
\toprule
Type & SmallGroups index & Isomorphic \\
\midrule
$T_{17}$ & 113137 & yes \\
$T_{18}$ & 113134 & yes \\
$T_{19}$ & 113135 & yes \\
$T_{20}$ & 113136 & yes \\
$T_{21}$ & 113133 & yes \\
$T_{22}$ & 113132 & yes \\
\midrule
Total & & 6/6 \\
\bottomrule
\end{tabular}
\end{table}

\FloatBarrier
\Needspace{12\baselineskip}
\makeatletter
\@adjustvertspacing
\makeatother
\appendix
\section{GAP programs}\label{app:gap}
The eight listings below use the computational environment specified in Section~\ref{sec:computations}.

{Programs~1--5 retain the original family identifiers.} Only the five split families require a {correspondence with two types}: $2\mapsto(2,3)$, $5\mapsto(6,7)$, $10\mapsto(12,13)$, $11\mapsto(14,15)$ and $14\mapsto(18,19)$, in the order $r=1,\nu$. For the other families, the new index is the original index plus the number of preceding split families. The parameter $q$ is unchanged.

\lstset{basicstyle=\ttfamily\scriptsize,
  numbers=none,columns=fullflexible,breaklines=true,
  postbreak=\mbox{{$\hookrightarrow$}\space},
  keepspaces=true,showstringspaces=false,
  frame=single,framerule=0.2pt,aboveskip=5pt,belowskip=7pt}
\Needspace{10\baselineskip}
\subsection*{Program 1. Classification and identification of the groups}
{Enumeration and identification of the groups in Tables~\ref{tab:gap-survey} and~\ref{tab:gap-list}.}
\begin{lstlisting}
CLASS_SEED := 1;
LIST_N := [4,5,6,7];
RUN_N7 := true;
N7_PRIMES := [5,7];
DIRECT_P5_N7 := true;
N7_ANUPQ := false;
#############################################################################
# Program 1 -- independent census, automatic Table 1 model identification,
# and Tables 3--4. No preassigned SmallGroups identifiers enter matching.
# Direct comparison at p^7 for p=5 by default; p=7 uses certified reductions
# and characteristic signatures unless N7_ANUPQ is enabled.
#############################################################################
OnBreak := function() Print("BREAK\n"); FORCE_QUIT_GAP(1); end;
LoadPackage("smallgrp"); LoadPackage("hap"); LoadPackage("anupq");
# Retain fixed seeds for reproducibility of GAP algorithms.
if not IsBound(CLASS_SEED) then CLASS_SEED := 1; fi;
Reset(GlobalMersenneTwister, CLASS_SEED);;
Reset(GlobalRandomSource, CLASS_SEED);;
SizeScreen([1000, 24]);   # keep each output line on one line
# Build T-type groups from the paper's Table 1 presentations
# type: string name; r: residue parameter; q: number of extraspecial pairs
BuildT := function(p, tname, r, q, extraK)
  local hasD, gens, names, F, a, b, c, z, d, x, y, rels, i, j, G, hom, k, fgens,
        powz, rel, allg, idx, nm, H, e,
        pw, Fam, pcgp;
  hasD := tname in ["T4","T5","T6","T7","T13","T14","T15","T16","T17"];
  names := ["a","b","c","z"];
  if hasD then Add(names,"d"); fi;
  for i in [1..q] do
    Add(names, Concatenation("x",String(i)));
    Add(names, Concatenation("y",String(i)));
  od;
  if extraK then Add(names,"k"); fi;
  F := FreeGroup(names);
  fgens := GeneratorsOfGroup(F);
  idx := function(nm) return Position(names, nm); end;
  a := fgens[idx("a")]; b := fgens[idx("b")]; c := fgens[idx("c")];
  z := fgens[idx("z")];
  if hasD then d := fgens[idx("d")]; fi;
  if extraK then k := fgens[idx("k")]; fi;
  rels := [];
  # all pairwise commutators trivial except the specified ones
  for i in [1..Length(fgens)] do for j in [i+1..Length(fgens)] do
    rel := Comm(fgens[i],fgens[j]);
    nm := [names[i],names[j]];
    # (note Comm(a,b)=Comm(b,a)^-1)
    if nm = ["a","b"] then Add(rels, Comm(b,a)/c);            # [b,a]=c
    elif nm = ["a","c"] then Add(rels, Comm(c,a)/z);          # [c,a]=z
    elif hasD and nm = ["b","d"] then Add(rels, Comm(b,d)/z); # [b,d]=z
    elif nm[1]{[1]}="x" and nm[2]{[1]}="y"
         and nm[1]{[2..Length(nm[1])]}=nm[2]{[2..Length(nm[2])]} then
      Add(rels, Comm(fgens[i],fgens[j])/z);                   # [x_i,y_i]=z
    else Add(rels, rel); fi;
  od; od;
  Add(rels, c^p); Add(rels, z^p);
  # p-th power relations
  powz := function(g, e) Add(rels, g^p / z^e); end;
  for nm in names do if not nm in ["c","z"] then
    e := 0;
    if nm="a"  and tname in ["T1","T4","T8","T13"] then e:=1; fi;
    if nm="b"  and tname in ["T2","T5","T10","T11","T14"] then e:=r; fi;
    if nm="d"  and tname in ["T7","T17"] then e:=1; fi;
    if nm="x1" and tname in ["T9","T11","T16"] then e:=1; fi;
    if nm="k"  then e:=1; fi;
    powz(fgens[idx(nm)], e);
  fi; od;
  H := F/rels;
  hom := EpimorphismPGroup(H, p, 20);
  return Image(hom);
end;
Nu := function(p)
  local k;
  for k in [2..p-1] do
    if Length(Filtered([1..p-1],x->(x*x-k) mod p=0))=0 then return k; fi;
  od;
end;

InClass := function(G,p)
  return NilpotencyClassOfGroup(G)=3 and AbelianInvariants(DerivedSubgroup(G))=[p,p]
         and ForAll(AbelianInvariants(G), x->x=p);
end;
IsStemGroup := G -> IsSubgroup(DerivedSubgroup(G), Centre(G));
HasTrivialEpicentre   := G -> Size(EpiCentre(G)) = 1;

SurveyData := function(p, n)
  local ids, i, G, stem, cap, ex2, rows, st, ca, e2, eg, zg, ez, ep;
  ids := []; stem := []; cap := []; ex2 := []; rows := [];
  for i in [1..NrSmallGroups(p^n)] do
    G := SmallGroup(p^n, i);
    if InClass(G,p) then
      Add(ids, i);
      st := IsStemGroup(G);
      eg := Exponent(G);
      zg := Size(Centre(G));
      ez := Exponent(Centre(G));
      ep := Size(EpiCentre(G));
      ca := ep = 1;
      e2 := ez = p^2;
      Add(rows, rec(id:=i, stem:=st, cap:=ca, ex2:=e2,
                    expG:=eg, orderZ:=zg, expZ:=ez, orderEpic:=ep));
      if st then Add(stem, i); fi;
      if ca then Add(cap, i); fi;
      if e2 then Add(ex2, i); fi;
    fi;
  od;
  return rec(ids:=ids, stem:=stem, cap:=cap, ex2:=ex2, rows:=rows);
end;


SURVEYS := rec();
CachedSurvey := function(p,n)
  local key;
  key := Concatenation("p",String(p),"n",String(n));
  if not IsBound(SURVEYS.(key)) then
    SURVEYS.(key) := SurveyData(p,n);
  fi;
  return SURVEYS.(key);
end;

Survey := function(p, n)
  local S;
  S := CachedSurvey(p, n);
  Print("p=",p," n=",n,": #class=",Length(S.ids)," #stem=",Length(S.stem),
        " capable ids=",S.cap," #centre-exponent-p^2=",Length(S.ex2),"\n");
  return S;
end;

# James's presentations (Section 3 of the paper), built as p-quotients.
# kind: "211a","211b","1^4" (order p^4), "7a","7b","7c","7_1^5" (p^5),
#       "22a","22b","22c","22d","22_1^6" (p^6)
JamesGroup := function(p, kind, r)
  local names, F, g, al, a1, a2, a3, b1, b2, b, rels, i, j, special,
        JP1, JP2, nm, G, ext;
  ext := [];
  if kind in ["7a","7b","7c","7_1^5"] then ext := ["b"];
  elif kind in ["22a","22b","22_1^6"] then ext := ["b1","b2"];
  elif kind in ["22c","22d"] then ext := ["b3","b4"]; fi;
  names := Concatenation(["al","a1","a2","a3"], ext);
  F := FreeGroup(names); g := GeneratorsOfGroup(F);
  al:=g[1]; a1:=g[2]; a2:=g[3]; a3:=g[4];
  rels := [];
  special := [["al","a1"],["al","a2"]];
  if Length(ext)=1 then Add(special, ["a1",ext[1]]); fi;
  if Length(ext)=2 then Add(special, [ext[1],ext[2]]); fi;
  for i in [1..Length(g)] do for j in [i+1..Length(g)] do
    if not [names[i],names[j]] in special then Add(rels, Comm(g[i],g[j])); fi;
  od; od;
  Add(rels, Comm(a1,al)/a2); Add(rels, Comm(a2,al)/a3);          # [a_i,al]=a_{i+1}
  if Length(ext)=1 then Add(rels, Comm(a1,g[5])/a3); fi;           # [a1,b]=a3
  if Length(ext)=2 then Add(rels, Comm(g[5],g[6])/a3); fi;         # [b1,b2]=a3
  JP1 := a1^p * a2^Binomial(p,2) * a3^Binomial(p,3);               # a1^{(p)}
  JP2 := a2^p * a3^Binomial(p,2);                                  # a2^{(p)}
  if kind="211a" then Append(rels,[al^p/a3, JP1, a2^p, a3^p]);
  elif kind="211b" then Append(rels,[JP1/a3^r, al^p, a2^p, a3^p]);
  elif kind="1^4" then Append(rels,[al^p, JP1, JP2, a3^p]);
  elif kind="7a" then Append(rels,[al^p/a3, JP1, a2^p, a3^p, g[5]^p]);
  elif kind="7b" then Append(rels,[JP1/a3^r, al^p, a2^p, a3^p, g[5]^p]);
  elif kind="7c" then Append(rels,[g[5]^p/a3, al^p, JP1, a2^p, a3^p]);
  elif kind="7_1^5" then Append(rels,[al^p, JP1, a2^p, a3^p, g[5]^p]);
  elif kind="22a" then Append(rels,[al^p/a3, JP1, a2^p, a3^p, g[5]^p, g[6]^p]);
  elif kind="22b" then Append(rels,[JP1/a3^r, al^p, a2^p, a3^p, g[5]^p, g[6]^p]);
  elif kind="22c" then Append(rels,[g[5]^p/a3, al^p, JP1, a2^p, a3^p, g[6]^p]);
  elif kind="22d" then Append(rels,[g[5]^p/a3, JP1/a3^r, al^p, a2^p, a3^p, g[6]^p]);
  elif kind="22_1^6" then Append(rels,[al^p, JP1, a2^p, a3^p, g[5]^p, g[6]^p]);
  fi;
  G := Image(EpimorphismPGroup(F/rels, p, 20));
  return G;
end;


# All model descriptions come only from Table 1 (no SmallGroups numbers).
ClassAssert := function(ok, msg)
  if ok <> true then Error(msg); fi;
end;

ModelSpecs := function(p)
  local nu;
  nu := Nu(p);
  return [[4,"T1",1,0],[4,"T2",1,0],[4,"T2",nu,0],[4,"T3",1,0],
    [5,"T4",1,0],[5,"T5",1,0],[5,"T5",nu,0],[5,"T6",1,0],[5,"T7",1,0],
    [6,"T8",1,1],[6,"T9",1,1],[6,"T10",1,1],[6,"T10",nu,1],
    [6,"T11",1,1],[6,"T11",nu,1],[6,"T12",1,1],
    [7,"T13",1,1],[7,"T14",1,1],[7,"T14",nu,1],[7,"T15",1,1],
    [7,"T16",1,1],[7,"T17",1,1]];
end;

ModelName := function(t)
  if t[2] in ["T2","T5","T10","T11","T14"] then
    if t[3]=1 then return Concatenation(t[2],"(1)"); fi;
    return Concatenation(t[2],"(nu)");
  fi;
  return t[2];
end;

# An intrinsic signature for the six order-p^7 stem types. The last entry
# is the square class of b^p relative to [[b,a],a] in the T14 case.
# The choice of a and b is deterministic; square-class invariance is proved
# in Theorem 1.1. This is NOT a call to a direct isomorphism algorithm.
OddStemSignature := function(G,p)
  local Z,V,C,U,h,a,b,z,r,t,ans;
  Z := Centre(G);
  h := NaturalHomomorphismByNormalSubgroup(G,Z);
  V := PreImage(h,Centre(Image(h)));
  C := Centralizer(G,DerivedSubgroup(G));
  U := Centralizer(G,V);
  t := [Exponent(G),Exponent(V),Exponent(C),Exponent(U)];
  ans := 0;
  if t=[p^2,p,p^2,p] then
    ClassAssert(Size(G)=p*Size(C) and Size(C)=p*Size(V)
      and IsSubgroup(C,V),"Invalid characteristic quotients in square-class test");
    a := First(GeneratorsOfGroup(G),x->not x in C);
    b := First(GeneratorsOfGroup(C),x->not x in V);
    ClassAssert(a<>fail and b<>fail,"Could not select square-class generators");
    z := Comm(Comm(b,a),a);
    ClassAssert(Order(z)=p and z in Z,"Invalid triple commutator in square-class test");
    r := First([1..p-1],i->z^i=b^p);
    ClassAssert(r<>fail,"Nonzero square-class parameter not found");
    if ForAny([1..p-1],i->(i*i-r) mod p=0) then ans:=1;
    else ans:=-1; fi;
  fi;
  return Concatenation(t,[ans]);
end;

# Match independently constructed models to the stem groups from the census.
# Store dynamically discovered identifiers only after a unique match.
DiscoverStemModels := function(p,ks)
  local models,k,S,t,M,ids,used,id,method,row,sg,sig,candidates,direct;
  models := [];
  for k in ks do
    S := CachedSurvey(p,k);
    used := [];
    if k=7 then
      candidates := List(S.stem,i->rec(id:=i,sig:=OddStemSignature(SmallGroup(p^k,i),p)));
    fi;
    for t in Filtered(ModelSpecs(p),r->r[1]=k) do
      M := BuildT(p,t[2],t[3],t[4],false);
      ClassAssert(Size(M)=p^k and InClass(M,p) and IsStemGroup(M),
        Concatenation("Invalid model ",ModelName(t)));
      if k<=6 then
        ids := Filtered(S.stem,i->IsIsomorphicPGroup(M,SmallGroup(p^k,i))=true);
        method := "direct_stem_iso";
      else
        sig := OddStemSignature(M,p);
        ids := List(Filtered(candidates,r->r.sig=sig),r->r.id);
        method := "unique_characteristic_signature";
      fi;
      ClassAssert(Length(ids)=1,Concatenation("Missing/ambiguous stem match p=",String(p)," ",ModelName(t)," candidates=",String(ids)));
      id := ids[1];
      ClassAssert(not id in used,"Duplicate stem identifier");
      Add(used,id);
      sg := SmallGroup(p^k,id);
      if k=7 and ((p=5 and DIRECT_P5_N7) or N7_ANUPQ) then
        ClassAssert(IsIsomorphicPGroup(M,sg)=true,"Direct p^7 stem comparison failed");
        method := "direct_stem_iso";
      fi;
      row := First(S.rows,r->r.id=id);
      ClassAssert(HasTrivialEpicentre(M)=row.cap,"Stem epicenter comparison failed");
      Add(models,rec(name:=ModelName(t),k:=k,model:=M,id:=id,method:=method));
      Print("p=",p," ",t[2]," r=",t[3]);
      if k=7 then Print(" q=1"); fi;
      Print(" order p^",k," stem&class-ok=true SmallGroup(p^",k,",",id,") capable=",row.cap," method=",method,"\n");
    od;
    ClassAssert(Set(used)=Set(S.stem),"Constructed stem types do not exhaust the independent census");
    Print("STEM_BIJECTION p=",p," n=",k," models=",Length(used)," census=",Length(S.stem)," OK\n");
  od;
  return models;
end;

# Construct a genuine internal direct decomposition H=T x A, with A
# central elementary abelian. No library identifier is used in this step.
SplitCentralElementary := function(H,p)
  local Z,D,I,A,comps,h,Q,AQ,U,g,T;
  Z:=Centre(H); D:=DerivedSubgroup(H); I:=Intersection(Z,D);
  ClassAssert(Exponent(Z)=p and Size(I)=p,"Invalid elementary center for splitting");
  if Z=I then return rec(T:=H,A:=TrivialSubgroup(H)); fi;
  comps:=ComplementClassesRepresentatives(Z,I);
  ClassAssert(Length(comps)>0,"No complement in the elementary center");
  A:=comps[1];
  ClassAssert(Size(Intersection(A,D))=1 and Size(A)*Size(I)=Size(Z),"Invalid central complement");
  h:=NaturalHomomorphismByNormalSubgroup(H,D); Q:=Image(h); AQ:=Image(h,A);
  # Greedily extend a basis of AQ to a basis of the elementary abelian Q.
  U:=TrivialSubgroup(Q);
  for g in GeneratorsOfGroup(Q) do
    if not g in ClosureGroup(AQ,U) then U:=ClosureGroup(U,g); fi;
  od;
  ClassAssert(Size(Intersection(U,AQ))=1 and Size(U)*Size(AQ)=Size(Q),"No abelianization complement");
  T:=PreImage(h,U);
  ClassAssert(Size(Intersection(T,A))=1 and Size(T)*Size(A)=Size(H)
    and IsStemGroup(T) and InClass(T,p),"Internal direct decomposition failed");
  return rec(T:=T,A:=A);
end;

# For the p^2-center case construct the exponent-p subgroup, using the
# actual pth powers of the independently found group's generators.
SplitCentralP2 := function(G,p)
  local Z,D,I,k,K,z,powers,gens,g,e,H,s;
  Z:=Centre(G); D:=DerivedSubgroup(G); I:=Intersection(Z,D);
  k:=First(GeneratorsOfGroup(Z),g->Order(g)=p^2);
  ClassAssert(k<>fail,"No central generator of order p^2");
  K:=Subgroup(G,[k]); z:=k^p;
  ClassAssert(Subgroup(G,[z])=I,"Central pth-power subgroup is not Z intersect derived");
  powers:=List([0..p-1],i->z^i); gens:=[z];
  for g in GeneratorsOfGroup(G) do
    e:=Position(powers,g^p);
    ClassAssert(e<>fail,"Generator pth power outside central order-p subgroup");
    Add(gens,g*k^(-(e-1)));
  od;
  H:=Subgroup(G,gens);
  ClassAssert(Exponent(H)=p and Size(Intersection(H,K))=p
     and Size(H)*Size(K)=p*Size(G) and InClass(H,p),"Power normalization failed");
  s:=SplitCentralElementary(H,p);
  ClassAssert(Intersection(s.T,K)=I and Size(Intersection(s.A,K))=1
    and Size(Intersection(s.A,ClosureGroup(s.T,K)))=1
    and Size(ClosureGroup(s.T,K))*Size(s.A)=Size(G),"Internal central-product decomposition failed");
  return s;
end;

CentralProductCpp := function(p,T)
  local P,g,c,N,e1,e2;
  g:=GeneratorsOfGroup(Centre(T))[1];
  P:=DirectProduct(T,CyclicGroup(IsPcGroup,p^2));
  e1:=Embedding(P,1); e2:=Embedding(P,2);
  c:=Image(e2,GeneratorsOfGroup(Source(e2))[1]);
  N:=Subgroup(P,[Image(e1,g)*(c^p)^-1]);
  return P/N;
end;

MatchStem := function(T,p,models)
  local k,ms,sig;
  k:=LogInt(Size(T),p);
  ms:=Filtered(models,r->r.k=k);
  if k=7 then
    sig:=OddStemSignature(T,p);
    ms:=Filtered(ms,r->OddStemSignature(r.model,p)=sig);
  else
    ms:=Filtered(ms,r->IsIsomorphicPGroup(T,r.model)=true);
  fi;
  ClassAssert(Length(ms)=1,"Missing/ambiguous match for internal stem factor");
  return ms[1];
end;

# Construct all theoretical direct/central product keys from the model list.
# The count and identifiers from the published tables are not inputs.
NormalFormKeys := function(p,n,models)
  local keys,r;
  keys:=[];
  for r in models do
    if n>=r.k then Add(keys,["i",r.name,n-r.k]); fi;
    if n>r.k and Exponent(r.model)=p then Add(keys,["ii",r.name,n-r.k-1]); fi;
  od;
  return keys;
end;

ListClass := function(p,n,models)
  local S,row,G,s,r,k,m,typ,ok,method,Q,key,seen,expected,capnames,cp,name,pEG,pZ,pEZ,pEp;
  S:=CachedSurvey(p,n); seen:=[]; capnames:=[];
  expected:=NormalFormKeys(p,n,models);
  for row in S.rows do
    G:=SmallGroup(p^n,row.id);
    if row.ex2 then
      typ:="ii"; s:=SplitCentralP2(G,p);
    else
      typ:="i"; s:=SplitCentralElementary(G,p);
    fi;
    if row.stem then
      r:=First(models,t->t.k=n and t.id=row.id);
      ClassAssert(r<>fail,"Census stem group has no discovered model");
    else
      r:=MatchStem(s.T,p,models);
    fi;
    k:=r.k; m:=LogInt(Size(s.A),p);
    key:=[typ,r.name,m];
    # Invariants predicted by Theorems 1.2 and 1.5.
    if typ="i" then
      pEG:=Exponent(r.model); pZ:=p^(m+1); pEZ:=p;
      if r.name in ["T3","T6"] then pEp:=1; else pEp:=p; fi;
    else
      pEG:=p^2; pZ:=p^(m+2); pEZ:=p^2; pEp:=p;
    fi;
    ClassAssert([row.expG,row.orderZ,row.expZ,row.orderEpic]=[pEG,pZ,pEZ,pEp],
      "Measured invariants differ from the theoretical values");
    Print("INVARIANT_CHECK p=",p," n=",n," id=",row.id,
      " expG=",pEG," orderZ=",pZ," expZ=",pEZ," orderEpic=",pEp," ok=true\n");
    ClassAssert(key in expected and not key in seen,"Unexpected or duplicate normal form");
    Add(seen,key);
    if n<=6 or (p=5 and DIRECT_P5_N7) or N7_ANUPQ then
      # Direct comparison with a group built from Table 1, not a library model.
      if row.stem then ok:=true;
      else
        Q:=r.model;
        if typ="ii" then Q:=CentralProductCpp(p,Q); fi;
        if m>0 then Q:=DirectProduct(Q,AbelianGroup(ListWithIdenticalEntries(m,p))); fi;
        ok:=IsIsomorphicPGroup(G,Q);
        ClassAssert(ok=true,"Direct normal-form comparison failed");
      fi;
      method:="direct_model_comparison";
    else
      ok:="n/a";
      if row.stem then method:="unique_characteristic_signature";
      else method:="certified_decomposition_small_stem_iso"; fi;
    fi;
    Print("p=",p," n=",n," id=",row.id,": stem=",row.stem," capable=",row.cap,
      " expZ=p^2:",row.ex2," type=(",typ,") T=",r.name," m=",m," check=",ok," method=",method,"\n");
    # Actual measurements from the independent census, not from the model.
    Print("NUMERIC p=",p," n=",n," id=",row.id,
      " expG=",row.expG," orderZ=",row.orderZ," expZ=",row.expZ,
      " orderEpic=",row.orderEpic,"\n");
    if row.cap then Add(capnames,[row.id,r.name,m]); fi;
  od;
  ClassAssert(Length(expected)=Length(Set(expected)) and Set(seen)=Set(expected)
    and Length(seen)=Length(S.ids),"Classification is not a bijection with the independent census");
  Print("p=",p," n=",n,": #class=",Length(S.ids)," #stem=",Length(S.stem),
    " #capable=",Length(S.cap)," #centre-exponent-p^2=",Length(S.ex2),"\n");
  Print("CLASS_BIJECTION p=",p," n=",n," models=",Length(expected)," census=",Length(S.ids)," OK\n");
  Print("p=",p," n=",n,": capable normal forms [id,T,m]: ",capnames,"\n");
end;

if not IsBound(LIST_N) then LIST_N:=[4,5,6,7]; fi;
if not IsBound(RUN_N7) then RUN_N7:=true; fi;
if not IsBound(N7_PRIMES) then N7_PRIMES:=[5,7]; fi;
if not IsBound(N7_ANUPQ) then N7_ANUPQ:=false; fi;
if not IsBound(DIRECT_P5_N7) then DIRECT_P5_N7:=true; fi;
for p in [5,7] do
  ks:=[4,5,6];
  if 7 in LIST_N or (RUN_N7 and p in N7_PRIMES) then Add(ks,7); fi;
  # Phase 1: complete independent census before any model is constructed.
  for n in ks do
    S:=Survey(p,n);
    Print("CENSUS p=",p," n=",n," ids=",S.ids,"\n");
  od;
  # Phase 2: construct models and match them to the independent census.
  models:=DiscoverStemModels(p,ks);
  # Phase 3: classify every census group; require an exact bijection.
  for n in LIST_N do ListClass(p,n,models); od;
od;

# Preserve the original independent absorption and James checks.
for p in [5,7] do
  nu:=Nu(p);
  # absorption:  T*C_{p^2} depends only on the exponent-p stem factor
  for grp in [ [["T1",1],["T2",1],["T2",nu],["T3",1]],
               [["T4",1],["T5",1],["T5",nu],["T6",1],["T7",1]] ] do
    L := List(grp, g -> BuildT(p, g[1], g[2], 0, true));
    Print("p=",p," T*C_{p^2} for ",List(grp,g->g[1]),": all isomorphic = ",
          ForAll(L, H -> IsIsomorphicPGroup(H, L[Length(L)])),
          ", centre exponent p^2 = ", ForAll(L, H -> Exponent(Centre(H))=p^2), "\n");
  od;
od;

# expected correspondence of James's labels with the types T_i (Tables 1, 2, 4):
#   [kind, r-flag, order exponent, T-name, q]
corr := [ ["211a",0,4,"T1",0], ["211b",1,4,"T2",0], ["1^4",0,4,"T3",0],
          ["7a",0,5,"T4",0], ["7b",1,5,"T5",0], ["7_1^5",0,5,"T6",0], ["7c",0,5,"T7",0],
          ["22a",0,6,"T8",1], ["22c",0,6,"T9",1], ["22b",1,6,"T10",1],
          ["22d",1,6,"T11",1], ["22_1^6",0,6,"T12",1] ];
for p in [5,7] do
  nu := Nu(p);
  for c in corr do
    for r in (function() if c[2]=0 then return [1]; else return [1,nu]; fi; end)() do
      J := JamesGroup(p, c[1], r);
      T := BuildT(p, c[4], r, c[5], false);
      same := IsIsomorphicPGroup(J, T);
      swapped := "-";
      if not same and c[2]=1 then
        swapped := IsIsomorphicPGroup(J,
                     BuildT(p, c[4], First([1,nu],x->x<>r), c[5], false));
      fi;
      Print("p=",p," James ",c[1]," r=",r," |J|=p^",Log(Size(J),p)," ~ ",c[4],
            " (r=",r,")? ",same,
            "   swapped-r iso? ",swapped,"\n");
    od;
  od;
od;


Print("__CLASS3_STAGE_CLASSIFICATION_COMPLETE__\n");
QUIT;
\end{lstlisting}

\Needspace{10\baselineskip}
\subsection*{Program 2. Exterior square and Schur multiplier verification}
{Exterior square and multiplier checks for the stem groups of orders $p^4$ and $p^5$ (Subsection~\ref{subsec:computational-exterior}).}
\begin{lstlisting}
# verify_phi3_wedge.g -- additional checks of wedge relations related to
# Proposition 3.6 (capability of the stem groups of order p^4 in Phi_3).
#
# Run with:   gap -q -b verify_phi3_wedge.g
#
# For G = SmallGroup(p^4, id) and elements x, y with
#     u := [y,x],  z := [u,x] <> 1,  [u,y] = 1,  G = <x,y>,
# the script computes the exterior products z ^ g, g in {y, u, x}, by
# lifting to a Schur cover S of G: under  G ^ G ~= S'  the element g ^ h
# corresponds to [g~, h~], so  z ^ g = 1  iff  [z~, g~] = 1 in S.
# It also prints |M(G)| = |S| / |G|, and checks in the same way the
# additional exterior-square identities (A, B, C, W commute,
# the formulas for x^k ^ y, x ^ y^k, u^k ^ x, x^k ^ u, k = 0..p+1, and
# B^p = C^p = W^p = 1, where A = x^y, B = u^x, C = u^y, W = x^z).
#
# Expected:  z^y = z^u = 1 always;  z^x = 1 for Phi_3(211)a,
# Phi_3(211)b_1, Phi_3(211)b_nu and  z^x <> 1 for Phi_3(1^4);
# the additional identities hold in all four groups.
# The SmallGroups ids are those of Table 4 of the paper (order p^4).

OnBreak := function() Print("BREAK\n"); FORCE_QUIT_GAP(1); end;
LoadPackage("smallgrp");;
LoadPackage("hap");;
LoadPackage("polycyclic");;
SizeScreen([200, 24]);
Reset(GlobalMersenneTwister, 1);;
Reset(GlobalRandomSource, 1);;

names := [ [8, "Phi3(211)a"], [9, "Phi3(211)b_1"], [10, "Phi3(211)b_nu"],
           [7, "Phi3(1^4)"] ];

Check := function(p, pr)
  local G, D, C0, found, tries, x, y, u, z, epi, S, lf, wd,
        zy, zu, zx, A, B, C, W, ok, k;
  G := SmallGroup(p^4, pr[1]);
  D := DerivedSubgroup(G);
  C0 := Centralizer(G, D);
  found := false;
  for tries in [1..500] do
    y := Random(C0);  x := Random(G);
    if x in C0 or y in D then continue; fi;
    u := Comm(y, x);  z := Comm(u, x);
    if Comm(u, y) = One(G) and z <> One(G)
       and Size(Subgroup(G, [x, y])) = Size(G) then
      found := true;  break;
    fi;
  od;
  if not found then Error("No normal form found within attempt limit: ", pr[2]); fi;
  epi := EpimorphismSchurCover(G);
  S := Source(epi);
  lf := function(g) return PreImagesRepresentative(epi, g); end;
  wd := function(g, h) return Comm(lf(g), lf(h)); end;     # g ^ h in S'
  zy := wd(z, y) = One(S);
  zu := wd(z, u) = One(S);
  zx := wd(z, x) = One(S);
  # additional exterior-square identities
  A := wd(x, y);  B := wd(u, x);  C := wd(u, y);  W := wd(x, z);
  ok := ForAll(Combinations([A, B, C, W], 2), q -> Comm(q[1], q[2]) = One(S));
  for k in [0 .. p + 1] do
    ok := ok and wd(x^k, y) = A^k * W^Binomial(k,3) * B^(-Binomial(k,2))
             and wd(x, y^k) = A^k * C^(-Binomial(k,2))
             and wd(u^k, x) = B^k
             and wd(x^k, u) = W^Binomial(k,2) * B^(-k);
  od;
  ok := ok and B^p = One(S) and C^p = One(S) and W^p = One(S);
  Print("p=", p, "  ", pr[2], " = SmallGroup(", p^4, ",", pr[1], ")",
        "  |M(G)| = ", String(Size(S) / Size(G)),
        "   z^y = 1: ", zy, "   z^u = 1: ", zu, "   z^x = 1: ", zx,
        "   Additional identities: ", ok, "\n");
  if not (zy and zu and zx = (pr[1] <> 7) and ok and
          ((pr[1] = 7 and Size(S)/Size(G) = p^2) or
           (pr[1] <> 7 and Size(S)/Size(G) = p))) then
    Error("Exterior-square verification failed");
  fi;
end;

for p in [5, 7] do
  for pr in names do Check(p, pr); od;
od;

# Multiplier orders for the five stem groups of order p^5 (Proposition 3.7).
# Compute on a polycyclic presentation rather than constructing a finite
# Schur cover by coset enumeration. Entries: [library id, expected exponent].
PhiMult := function(p, data)
  local d, G, iso, P, inv, m;
  for d in data do
    Print("PHI7_START p=",p," id=",d[1]," method=polycyclic\n");
    G := SmallGroup(p^5, d[1]);
    iso := IsomorphismPcpGroup(G);
    if iso = fail then Error("PCP conversion failed"); fi;
    P := Range(iso);
    if Size(P) <> Size(G) then Error("PCP order mismatch"); fi;
    inv := AbelianInvariantsMultiplier(P);
    if not IsList(inv) or not ForAll(inv, x -> IsInt(x) and x > 0) then
      Error("Invalid finite multiplier invariants");
    fi;
    m := Product(inv);
    Print("PHI7_PCP p=",p," id=",d[1]," invariants=",inv,"\n");
    if m <> p^d[2] then Error("Multiplier order differs from Proposition 3.7"); fi;
    Print("PHI7_MULT p=",p," id=",d[1]," multiplier=",m,
          " expected=",p^d[2]," ok=true\n");
  od;
end;
# Run the prime p=7 first.
PhiMult(7, [[72,4],[74,3],[76,3],[75,3],[73,3]]);
PhiMult(5, [[66,4],[67,3],[68,3],[69,3],[70,3]]);

Print("__CLASS3_STAGE_PHI3_WEDGE_COMPLETE__\n");
QUIT;
\end{lstlisting}

\Needspace{10\baselineskip}
\subsection*{Program 3. Higher capability witnesses}
{Construction and verification of the $38$ witnesses in Table~\ref{tab:gap-ccap}.}
\begin{lstlisting}
CASES := [[5,[1,2,3],[0,1,2]],[5,[4,5],[0,1]],[7,[1,2],[0,1]],[7,[3,5],[0]]];
##  verify_ccap.g  --  checks the construction of Subsection 5.2 (c-capability).
##
##  For a prime p >= 5 and c >= 1 let R = GF(p)[xi]/(xi^(c+3)) and
##  W = R + (R/xi^(c+1))^m, an R-module.  Let a, d be commuting elements of
##  order p^k, p^k >= c+3, acting on W as multiplication by 1+xi and 1+xi^2.
##  H3 = W:<a>  and  H7 = W:<a,d>.  The script builds H3 and H7 as finite
##  p-groups from these presentations, computes Z_c(H) with GAP, and tests
##
##       H3/Z_c(H3) = Phi3(1^4) x C_p^m,   H7/Z_c(H7) = Phi7(1^5) x C_p^m
##
##  with IsIsomorphicPGroup (ANUPQ), and prints the SmallGroup identifiers of H
##  and of H/Z_c(H) (of H only if |H| <= p^7, the largest order of the library).
##  Run:  gap -q verify_ccap.g. To test other values, set
##       CASES := [ [p, [list of c], [list of m]], ... ];
##  before reading the file, for example  CASES := [ [5, [4,5], [0,1]] ];

LoadPackage("smallgrp");
LoadPackage("anupq");
OnBreak := function() Print("BREAK\n"); FORCE_QUIT_GAP(1); end;
SizeScreen([200, 24]);   # keep each output line on one line

# SmallGroup identifiers of Phi3(1^4) (order p^4) and Phi7(1^5) (order p^5),
# the rows T_3 and T_6 of Table 4 in Section 6.
TargetId := function(type, p)
  if type = 3 and p = 5 then return [625, 7];     fi;
  if type = 3 and p = 7 then return [2401, 7];    fi;
  if type = 7 and p = 5 then return [3125, 66];   fi;
  if type = 7 and p = 7 then return [16807, 72];  fi;
  return fail;
end;

# Group H = W : A given by a presentation; type is 3 (A = <a>) or 7 (A = <a,d>).
BuildH := function(p, c, m, type)
  local n, k, F, names, a, d, len, rels, i, j, cur, L, img, epi, Fp, pos, num;
  n := c + 3;
  k := 1;  while p^k < n do k := k + 1; od;
  # generators of W: R has length n, each of the m copies of R/xi^(c+1)
  # has length c+1;  the generators of F are a, d, then the basis of W.
  len := [ n ];
  for j in [1..m] do Add(len, c + 1); od;
  names := [ "a", "d" ];
  for j in [1..Length(len)] do
    for i in [0..len[j]-1] do
      Add(names, Concatenation("w", String(j), "_", String(i)));
    od;
  od;
  F := FreeGroup(names);
  a := F.1;  d := F.2;
  pos := [];                      # pos[j][i+1] = the generator xi^i of block j
  num := 2;
  for j in [1..Length(len)] do
    pos[j] := [];
    for i in [0..len[j]-1] do num := num + 1; Add(pos[j], F.(num)); od;
  od;
  rels := [ a^(p^k), d^(p^k), Comm(a, d) ];
  for j in [1..Length(len)] do
    for i in [0..len[j]-1] do
      Add(rels, pos[j][i+1]^p);
      for L in [1..Length(len)] do
        for cur in [1..len[L]] do
          if [L, cur] > [j, i+1] then Add(rels, Comm(pos[j][i+1], pos[L][cur])); fi;
        od;
      od;
      # w^a = (1+xi) w ,  w^d = (1+xi^2) w
      img := pos[j][i+1];
      if i + 1 < len[j] then img := img * pos[j][i+2]; fi;
      Add(rels, a^-1 * pos[j][i+1] * a / img);
      img := pos[j][i+1];
      if type = 7 then
        if i + 2 < len[j] then img := img * pos[j][i+3]; fi;
      fi;
      Add(rels, d^-1 * pos[j][i+1] * d / img);
    od;
  od;
  if type = 3 then Add(rels, d); fi;     # no d in type 3
  Fp := F / rels;
  epi := EpimorphismPGroup(Fp, p, n + k + 6);
  return Image(epi);
end;

# SmallGroup identifier of G among the groups of its order p^n (n <= 7), found by
# comparing invariants and then testing IsIsomorphicPGroup; "-" if |G| > p^7
# (the library has no such group); fail if no unique match is found.
INVCACHE := rec();
LibInvariants := function(p, n)       # [class, |Z|] of all groups of order p^n
  local key, L, i, G;
  key := Concatenation("p", String(p), "n", String(n));
  if not IsBound(INVCACHE.(key)) then
    L := [];
    for i in [1..NrSmallGroups(p^n)] do
      G := SmallGroup(p^n, i);
      Add(L, [NilpotencyClassOfGroup(G), Size(Centre(G))]);
    od;
    INVCACHE.(key) := L;
  fi;
  return INVCACHE.(key);
end;
FullInvariants := G -> [ Exponent(G), Size(DerivedSubgroup(G)), Size(Centre(G)),
                         Size(FrattiniSubgroup(G)),
                         Size(LowerCentralSeries(G)[3]) ];
IdOrDash := function(G, p)
  local n, L, inv, cand, i, X;
  n := LogInt(Size(G), p);
  if n > 7 then return "-"; fi;
  L := LibInvariants(p, n);
  inv := [NilpotencyClassOfGroup(G), Size(Centre(G))];
  cand := Filtered([1..Length(L)], i -> L[i] = inv);
  cand := Filtered(cand, i -> FullInvariants(SmallGroup(p^n, i)) = FullInvariants(G));
  cand := Filtered(cand, i -> IsIsomorphicPGroup(G, SmallGroup(p^n, i)));
  if Length(cand) = 1 then return [p^n, cand[1]]; fi;
  return fail;
end;

CheckCase := function(p, c, m, type)
  local H, Z, Q, T, E, ok, id, ucs, k, f, eh, ez, eq, ordersOK;
  H := BuildH(p, c, m, type);
  ucs := UpperCentralSeries(H);           # H = Z_cl, ..., Z_1, Z_0 = 1
  if c >= Length(ucs) - 1 then Z := H; else Z := ucs[Length(ucs) - c]; fi;  # Z_c(H)
  Q := H / Z;
  id := TargetId(type, p);
  T := SmallGroup(id[1], id[2]);
  if m > 0 then E := ElementaryAbelianGroup(p^m);  T := DirectProduct(T, E); fi;
  ok := IsIsomorphicPGroup(Q, T);
  # Theoretical formulas are checked against actual group orders (not rounded logs).
  k := 1; while p^k < c+3 do k := k+1; od;
  f := 1; if type=7 then f:=2; fi;
  eh := c+3+m*(c+1)+f*k;
  ez := c*(m+1)+f*(k-1);
  eq := 4+m; if type=7 then eq:=5+m; fi;
  ordersOK := Size(H)=p^eh and Size(Z)=p^ez and Size(Q)=p^eq;
  Print("ORDER_CHECK p=",p," c=",c," m=",m," type Phi",type,
        " k=",k," H=",Size(H)," Z=",Size(Z)," Q=",Size(Q),
        " expectedH=",p^eh," expectedZ=",p^ez," expectedQ=",p^eq,
        " ok=",ordersOK,"\n");
  Print("p=", p, " c=", c, " m=", m, " type Phi", type,
        "  |H|=", p, "^", LogInt(Size(H), p),
        "  |Z_c(H)|=", p, "^", LogInt(Size(Z), p),
        "  |H/Z_c(H)|=", p, "^", LogInt(Size(Q), p),
        "  id(H)=", IdOrDash(H, p), "  id(H/Z_c(H))=", IdOrDash(Q, p),
        "  H/Z_c(H) iso to target: ", ok, "\n");
  return ok and ordersOK;
end;

if not IsBound(CASES) then
  CASES := [ [5, [1,2,3], [0,1,2]], [5, [4,5], [0,1]],
             [7, [1,2], [0,1]], [7, [3,5], [0]] ];
fi;
allok := true;
for cs in CASES do
  for c in cs[2] do
    for m in cs[3] do
      for type in [3, 7] do
        allok := CheckCase(cs[1], c, m, type) and allok;
      od;
    od;
  od;
od;
Print("ALL CASES OK: ", allok, "\n");
if not allok then Error("At least one c-capability case failed"); fi;

Print("__CLASS3_STAGE_C_CAPABILITY_COMPLETE__\n");
QUIT;
\end{lstlisting}

\Needspace{10\baselineskip}
\subsection*{Program 4. Comparison with O'Brien--Vaughan-Lee}
{Comparison with presentations (7.168)--(7.192) of O\'Brien--Vaughan-Lee, including $1250$ pairwise decomposition checks.}
\begin{lstlisting}
OVL_DIRECT_P7 := false;
#############################################################################
##  verify_ovl_labels.g
##  Computer check of the labels of the groups of order p^7 in Tables 4 and 5
##  (p = 5, 7): the 25 groups of the class (G/gamma_2(G) elementary abelian,
##  gamma_2(G) = C_p x C_p, class 3) of order p^7, among them the six stem
##  groups T13, T14(1), T14(nu), T15, T16, T17 (q = 1).
##
##  The 25 Lie rings (7.168)-(7.192) of O'Brien and Vaughan-Lee,
##  "Detailed calculations in groups of order p^7" (Dec. 2004), Section 59.2
##  ("Descendants of 6.3", within Section 59, "Grandchildren of algebra 42"),
##  are  <a,b,c,d,e | R, P, class 3>  where R is one of the four sets of
##  commutator relations (ba = [b,a], baa = [ba,a], and the other commutators
##  of generators are 0 except as listed)
##     Case 1 (7.168-7.172): none,            Case 2 (7.173-7.178): cb = baa,
##     Case 3 (7.179-7.186): dc = baa,        Case 4 (7.187-7.192): dc = eb = baa
##  and P is the list of the power relations, all of the form  px = (scalar) baa:
##     168: none;  169: pa;  170: pb;  171: pb = w baa;  172: pc;
##     173: none;  174: pa;  175: pb;  176: pb = w baa;  177: pc;  178: pd;
##     179: none;  180: pa;  181: pb;  182: pb = w baa;  183: pc;  184: pb, pc;
##     185: pb = w baa, pc;  186: pe;
##     187: pe;  188: pc;  189: pb;  190: pb = w baa;  191: none;  192: pa
##  (an entry "pb" means pb = baa; w is a non-square mod p, w = nu below).
##
##  Since the class is 3 < p, the Lazard correspondence applies: the group
##  has the same elements and  x o y = x + y + [x,y]/2 + ([x,[x,y]] + [y,[y,x]])/12.
##  For each (7.n) the script builds the group G, as a pc group, and checks:
##  |G| = p^7, class 3, the order of the center; and that G is the group
##  claimed in Table 4, i.e. G = H K with [H,K] = 1, where H is generated by
##  elements satisfying the defining relations of the stem group T_j of
##  Table 1 and |H| = |T_j| (so H is isomorphic to T_j), K is generated by
##  central elements, K = C_p^m and H n K = 1 (type (i), G = T_j x C_p^m), or
##  K has one generator of order p^2 whose p-th power is the central element
##  of H (type (ii), G = (T_j * C_{p^2}) x C_p^(m-1)).  For p = 5 it also
##  tests G for isomorphism (IsIsomorphicPGroup, ANUPQ) with the library
##  group SmallGroup(p^7, id) of Table 4; for p = 7 it is optional (OVL_DIRECT_P7 := true; before reading).
##  The library numbers are id = 34263 + (n - 168) for p = 5 and
##  id = 113113 + (n - 168) for p = 7. The p=5 numbering is checked by
##  direct isomorphism. For p=7 the reported numbering follows from the
##  structural identifications of Program 1 and the decomposition checks.
##
##  Part 2: all 25 groups have 5 generators and p-class 3, so they are
##  grandchildren of the elementary abelian group of order p^5, which is
##  group #42 in Theorem 2 of O'Brien and Vaughan-Lee, "The groups with order
##  p^7 for odd prime p", J. Algebra 292 (2005); Table 3 of that paper gives
##  30 grandchildren of order p^7 of #42 (the other five are the groups of
##  Section 59.1 of the notes, of class at most 2).  The script counts the groups of
##  order p^7 in the SmallGroups library with rank 5 and p-class 3, and checks
##  that the 25 groups of Table 4 are among them and that the other five have
##  class at most 2.
##
##  Usage:  gap -q verify_ovl_labels.g
#############################################################################
LoadPackage("smallgrp");
LoadPackage("anupq");
OnBreak := function() Print("BREAK\n"); FORCE_QUIT_GAP(1); end;
SizeScreen([200,24]);

# basis of the Lie ring: 1=a 2=b 3=c 4=d 5=e 6=ba 7=baa
OvlGroup := function(p, case, pow)
  local br, add, neg, mul, comm3, bracket, unit, toword, F, rels, i, j,
        u, w, ex, rel, G, carry, half, twelfth, brc, x;
  half := 1/2 mod p;  twelfth := 1/12 mod p;
  # structure constants of the brackets of basis elements: brc[i][j] = vector
  brc := List([1..7], i -> List([1..7], j -> [0,0,0,0,0,0,0]));
  brc[2][1][6] := 1;  brc[1][2][6] := -1;      # [b,a] = ba
  brc[6][1][7] := 1;  brc[1][6][7] := -1;      # [ba,a] = baa
  if case = 2 then
    brc[3][2][7] := 1;  brc[2][3][7] := -1;    # [c,b] = baa
  fi;
  if case >= 3 then
    brc[4][3][7] := 1;  brc[3][4][7] := -1;    # [d,c] = baa
  fi;
  if case = 4 then
    brc[5][2][7] := 1;  brc[2][5][7] := -1;    # [e,b] = baa
  fi;
  bracket := function(x, y)
    local z, i, j;
    z := [0,0,0,0,0,0,0];
    for i in [1..7] do
      if x[i] <> 0 then
        for j in [1..7] do
          if y[j] <> 0 then z := z + x[i]*y[j]*brc[i][j]; fi;
        od;
      fi;
    od;
    return List(z, t -> t mod p);
  end;
  carry := function(i)                       # p * (basis element i), as a vector
    local v;
    v := [0,0,0,0,0,0,0];
    if i <= 5 then v[7] := pow[i]; fi;
    return v;
  end;
  add := function(x, y)
    local z, i;
    z := x + y;
    for i in [1..5] do
      if z[i] >= p then z[i] := z[i] - p; z := z + carry(i); fi;
    od;
    return List(z, t -> t mod p);
  end;
  neg := function(x)
    local z, i;
    z := [0,0,0,0,0,0,0];
    for i in [1..5] do
      if x[i] <> 0 then z[i] := p - x[i]; z := z - carry(i); fi;
    od;
    z[6] := -x[6];  z[7] := z[7] - x[7];
    return List(z, t -> t mod p);
  end;
  mul := function(x, y)
    local z, xy, c;
    xy := bracket(x, y);
    c := List(xy, t -> t*half mod p);
    z := add(x, y);
    z := add(z, c);
    c := bracket(x, bracket(x, y)) + bracket(y, bracket(y, x));
    z := add(z, List(c, t -> t*twelfth mod p));
    return z;
  end;
  unit := function(i, k)
    local v;
    v := [0,0,0,0,0,0,0];  v[i] := k;
    return v;
  end;
  toword := function(w)
    local cur, ex, i, k;
    cur := w;  ex := [];
    for i in [1..7] do
      k := cur[i];  ex[i] := k;
      cur := mul(neg(unit(i, k)), cur);
    od;
    if cur <> [0,0,0,0,0,0,0] then Error("toword"); fi;
    return ex;
  end;
  F := FreeGroup(7);
  rels := [];
  for i in [1..7] do
    ex := toword(carry(i));
    if i > 5 then ex := [0,0,0,0,0,0,0]; fi;
    Add(rels, F.(i)^p / Product([1..7], t -> F.(t)^ex[t]));
  od;
  for i in [1..7] do
    for j in [i+1..7] do
      w := mul(mul(neg(unit(i,1)), unit(j,1)), unit(i,1));
      ex := toword(w);
      Add(rels, F.(j)^F.(i) / Product([1..7], t -> F.(t)^ex[t]));
    od;
  od;
  G := PcGroupFpGroup(F / rels);
  return G;
end;

# Check that the group G (pc generators g1,...,g7 = a,b,c,d,e,ba,baa of the Lie ring) is the group
# described by the record r:  G = H K with [H,K] = 1, where H is generated by the elements
# A = g_r.A^s1, B = g_r.B^s2, and, when present (index <> 0), D, X, Y (signs s_i = +-1 are
# searched), satisfying the defining relations of the stem group T_j of Table 1 (q = 1):
#     C = [B,A], Z = [C,A]; Z <> 1 central, C^p = Z^p = 1, [B,D] = Z, [X,Y] = Z, all
#     other commutators of A,B,D,X,Y trivial except [B,A] = C, [C,A] = Z, and
#     A^p = Z^pwA, B^p = Z^pwB, D^p = Z^pwD, X^p = Z^pwX, Y^p = 1,
# and |H| = p^r.tord = |T_j| (so H is isomorphic to T_j, being a quotient of T_j of the same order);
# K is generated by the central elements g_i, i in r.cen, with g_i^p = Z^(r.cenpw[i]).
# Type (i):  K has order p^|cen| and H n K = 1, so G = T_j x C_p^m.  Type (ii): the first element
# of cen has p-th power Z, so |K| = p^|cen| * p, H n K = <Z>, and G = (T_j * C_{p^2}) x C_p^(m-1).
CheckRow := function(G, p, r)
  local g, roles, nr, signs, sg, el, A, B, D, X, Y, C, Z, ok, H, K, W, i, j, Zc, ZZ, gens, kord, iw, hk, cen;
  g := Pcgs(G);
  Zc := Centre(G);
  roles := Filtered([r.A, r.B, r.D, r.X, r.Y], t -> t <> 0);
  cen := List(r.cen, i -> g[i]);
  W := cen;
  for sg in Tuples([1, -1], Length(roles)) do
    el := List([1..Length(roles)], i -> g[roles[i]]^sg[i]);
    A := el[1];  B := el[2];  D := One(G);  X := One(G);  Y := One(G);
    i := 2;
    if r.D <> 0 then i := i + 1; D := el[i]; fi;
    if r.X <> 0 then X := el[i+1]; Y := el[i+2]; fi;
    C := Comm(B, A);  Z := Comm(C, A);
    ok := Z <> One(G) and Z in Zc and Z^p = One(G) and C^p = One(G);
    ok := ok and Comm(C, B) = One(G) and Comm(C, D) = One(G)
             and Comm(C, X) = One(G) and Comm(C, Y) = One(G);
    ok := ok and Comm(A, D) = One(G) and Comm(A, X) = One(G) and Comm(A, Y) = One(G)
             and Comm(B, X) = One(G) and Comm(B, Y) = One(G)
             and Comm(D, X) = One(G) and Comm(D, Y) = One(G);
    if r.D <> 0 then ok := ok and Comm(B, D) = Z; else ok := ok and Comm(B, D) = One(G); fi;
    if r.X <> 0 then ok := ok and Comm(X, Y) = Z; fi;
    ok := ok and A^p = Z^r.pwA and B^p = Z^r.pwB and D^p = Z^r.pwD and X^p = Z^r.pwX
             and Y^p = One(G);
    if ok then
      H := Subgroup(G, Filtered([A, B, D, X, Y], t -> t <> One(G)));
      ok := Size(H) = p^r.tord;
      if ok then
        for iw in [1..Length(W)] do
          ok := ok and W[iw]^p = Z^r.cenpw[iw];
          for j in [1, 2, 3, 4, 5] do   # W commutes with all of A, B, D, X, Y
            ok := ok and Comm(W[iw], [A, B, D, X, Y][j]) = One(G);
          od;
        od;
        for i in [1..Length(W)] do for j in [i+1..Length(W)] do
          ok := ok and Comm(W[i], W[j]) = One(G);
        od; od;
        K := Subgroup(G, W);
        hk := Size(Intersection(H, K));
        if r.type = "i" then
          ok := ok and Size(K) = p^Length(W) and hk = 1;
        else
          ok := ok and Size(K) = p^(Length(W)+1) and hk = p and Z in K;
        fi;
        ok := ok and Size(ClosureGroup(H, K)) = Size(G);
      fi;
      if ok then return true; fi;
    fi;
  od;
  return false;
end;

# one record per presentation (7.n):  n, name, commutator case, the power relations
# (px = pow[x]*baa for x = a,b,c,d,e), the generators A,B,D,X,Y of the stem group (0 if
# absent), the exponents pwA, pwB, pwD, pwX (the power relations of T_j), log_p |T_j|,
# the central generators cen with exponents cenpw of their p-th powers (in terms of Z), and the type
OvlRows := function(w)
  local mk;
  mk := function(n, name, case, pow, roles, pw, tord, cen, cenpw, type)
    return rec(n := n, name := name, case := case, pow := pow,
               A := roles[1], B := roles[2], D := roles[3], X := roles[4], Y := roles[5],
               pwA := pw[1], pwB := pw[2], pwD := pw[3], pwX := pw[4],
               tord := tord, cen := cen, cenpw := cenpw, type := type);
  end;
  return [
    mk(168, "T3 x Cp^3",        1, [0,0,0,0,0], [1,2,0,0,0], [0,0,0,0], 4, [3,4,5], [0,0,0], "i"),
    mk(169, "T1 x Cp^3",        1, [1,0,0,0,0], [1,2,0,0,0], [1,0,0,0], 4, [3,4,5], [0,0,0], "i"),
    mk(170, "T2(1) x Cp^3",     1, [0,1,0,0,0], [1,2,0,0,0], [0,1,0,0], 4, [3,4,5], [0,0,0], "i"),
    mk(171, "T2(nu) x Cp^3",    1, [0,w,0,0,0], [1,2,0,0,0], [0,w,0,0], 4, [3,4,5], [0,0,0], "i"),
    mk(172, "(T3*Cp2) x Cp^2",  1, [0,0,1,0,0], [1,2,0,0,0], [0,0,0,0], 4, [3,4,5], [1,0,0], "ii"),
    mk(173, "T6 x Cp^2",        2, [0,0,0,0,0], [1,2,3,0,0], [0,0,0,0], 5, [4,5],   [0,0],   "i"),
    mk(174, "T4 x Cp^2",        2, [1,0,0,0,0], [1,2,3,0,0], [1,0,0,0], 5, [4,5],   [0,0],   "i"),
    mk(175, "T5(1) x Cp^2",     2, [0,1,0,0,0], [1,2,3,0,0], [0,1,0,0], 5, [4,5],   [0,0],   "i"),
    mk(176, "T5(nu) x Cp^2",    2, [0,w,0,0,0], [1,2,3,0,0], [0,w,0,0], 5, [4,5],   [0,0],   "i"),
    mk(177, "T7 x Cp^2",        2, [0,0,1,0,0], [1,2,3,0,0], [0,0,1,0], 5, [4,5],   [0,0],   "i"),
    mk(178, "(T6*Cp2) x Cp",    2, [0,0,0,1,0], [1,2,3,0,0], [0,0,0,0], 5, [4,5],   [1,0],   "ii"),
    mk(179, "T12 x Cp",         3, [0,0,0,0,0], [1,2,0,3,4], [0,0,0,0], 6, [5],     [0],     "i"),
    mk(180, "T8 x Cp",          3, [1,0,0,0,0], [1,2,0,3,4], [1,0,0,0], 6, [5],     [0],     "i"),
    mk(181, "T10(1) x Cp",      3, [0,1,0,0,0], [1,2,0,3,4], [0,1,0,0], 6, [5],     [0],     "i"),
    mk(182, "T10(nu) x Cp",     3, [0,w,0,0,0], [1,2,0,3,4], [0,w,0,0], 6, [5],     [0],     "i"),
    mk(183, "T9 x Cp",          3, [0,0,1,0,0], [1,2,0,3,4], [0,0,0,1], 6, [5],     [0],     "i"),
    mk(184, "T11(1) x Cp",      3, [0,1,1,0,0], [1,2,0,3,4], [0,1,0,1], 6, [5],     [0],     "i"),
    mk(185, "T11(nu) x Cp",     3, [0,w,1,0,0], [1,2,0,3,4], [0,w,0,1], 6, [5],     [0],     "i"),
    mk(186, "T12 * Cp2",        3, [0,0,0,0,1], [1,2,0,3,4], [0,0,0,0], 6, [5],     [1],     "ii"),
    mk(187, "T17",              4, [0,0,0,0,1], [1,2,5,4,3], [0,0,1,0], 7, [],      [],      "i"),
    mk(188, "T16",              4, [0,0,1,0,0], [1,2,5,3,4], [0,0,0,1], 7, [],      [],      "i"),
    mk(189, "T14(1)",           4, [0,1,0,0,0], [1,2,5,4,3], [0,1,0,0], 7, [],      [],      "i"),
    mk(190, "T14(nu)",          4, [0,w,0,0,0], [1,2,5,4,3], [0,w,0,0], 7, [],      [],      "i"),
    mk(191, "T15",              4, [0,0,0,0,0], [1,2,5,4,3], [0,0,0,0], 7, [],      [],      "i"),
    mk(192, "T13",              4, [1,0,0,0,0], [1,2,5,4,3], [1,0,0,0], 7, [],      [],      "i")
  ];
end;

# w is the smallest positive non-square mod p; idbase = library number of the group of (7.168);
# the last argument says whether the (slow, for p = 7) test with ANUPQ is made
Run := function(p, w, idbase, iso)
  local r, G, H, t, line, id;
  for r in OvlRows(w) do
    t := Runtime();
    G := OvlGroup(p, r.case, r.pow);
    id := idbase + r.n - 168;
    line := Concatenation("p=", String(p), " (7.", String(r.n), ") ", r.name,
                          "  |G|=p^7: ", String(Size(G) = p^7),
                          "  class=", String(NilpotencyClassOfGroup(G)),
                          "  |Z|=p^", String(Log(Size(Centre(G)), p)),
                          "  decomposition ok: ", String(CheckRow(G, p, r)));
    if iso then
      H := SmallGroup(p^7, id);
      line := Concatenation(line, "  isomorphic to SmallGroup(p^7,", String(id), "): ",
                            String(IsIsomorphicPGroup(G, H)));
    fi;
    Print(line, "   [", Int((Runtime()-t)/1000), " s]\n");
  od;
end;

# Control: the group of (7.n) satisfies the decomposition of the row (7.m) exactly when m = n
Control := function(p, w)
  local rows, groups, i, j, ok;
  rows := OvlRows(w);
  groups := List(rows, r -> OvlGroup(p, r.case, r.pow));
  ok := true;
  for i in [1..Length(rows)] do
    for j in [1..Length(rows)] do
      if CheckRow(groups[i], p, rows[j]) <> (i = j) then
        ok := false;
        Print("control failed for (7.", rows[i].n, ") and (7.", rows[j].n, ")\n");
      fi;
    od;
  od;
  Print("p=", p, "  each of the 25 groups satisfies exactly its own decomposition (625 checks): ", ok, "\n");
end;

# (7.168), ..., (7.192) -> library numbers of Table 4
Run(5, 2, 34263, true);
if not IsBound(OVL_DIRECT_P7) then OVL_DIRECT_P7 := false; fi;
Run(7, 3, 113113, OVL_DIRECT_P7);
Control(5, 2);
Control(7, 3);

# Part 2: grandchildren of #42 (rank 5, p-class 3, order p^7) in the library
Grand := function(p, ids)
  local n, i, G, found, others;
  n := NumberSmallGroups(p^7);
  found := [];
  for i in [1..n] do
    G := SmallGroup(p^7, i);
    if RankPGroup(G) = 5 and PClassPGroup(G) = 3 then Add(found, i); fi;
  od;
  others := Difference(found, ids);
  Print("p=", p, "  groups of order p^7 with rank 5 and p-class 3: ", Length(found),
        "  (Table 3 of O'Brien--Vaughan-Lee, #42: 30);  the 25 groups of Table 4 among them: ",
        IsSubset(found, ids), ";  the other ", Length(others), " have class at most 2: ",
        ForAll(others, i -> NilpotencyClassOfGroup(SmallGroup(p^7, i)) <= 2), "\n");
end;
Grand(5, [34263..34287]);
Grand(7, [113113..113137]);

Print("__CLASS3_STAGE_OVL_LABELS_COMPLETE__\n");
QUIT;
\end{lstlisting}

\Needspace{12\baselineskip}
\subsection*{Program 5. Schur multiplier and second center}
{Multiplier and {checks of the second centers} for the $114$ library groups. {Independent checks for the stem groups are recorded in Program~6.}}
\begin{lstlisting}[basicstyle=\ttfamily\scriptsize,postbreak=\mbox{{$\hookrightarrow$}\space}]
# Program 5 -- M(G) and Z_2(G), Theorem 1.7 and Table 1.
# All 114 listed SmallGroups cases (p=5,7, n=4,...,7), including non-stem.
# The input IDs are those of Table 4; this is not an independent census.
# Stage 1 performs independent census and classification separately.
OnBreak := function() Print("BREAK\n"); FORCE_QUIT_GAP(1); end;
for pkg in ["smallgrp","anupq","polycyclic","hap"] do
  if LoadPackage(pkg) <> true then Error("Required package unavailable: ",pkg); fi;
od;
SizeScreen([1000,24]);
Print("GAP_VERSION|", GAPInfo.Version, "\n");
for pkg in ["smallgrp","anupq","polycyclic","hap"] do
  Print("PACKAGE_VERSION|",pkg,"|",InstalledPackageVersion(pkg),"\n");
od;
INVARIANT_PRIMES := [5,7];
INVARIANT_ORDERS := [4,5,6,7];
INVARIANT_SEED := 1;
Reset(GlobalMersenneTwister, INVARIANT_SEED);;
Reset(GlobalRandomSource, INVARIANT_SEED);;
CheckInvariant := function(ok,msg)
  if ok <> true then Error(msg); fi;
end;

# Expected second center from the CURRENT 22-type table, not from Z_2(G).
# Stem: c,z, optional d, q extraspecial pairs; only d^p=z (T9,T22)
# or x_1^p=z (T11,T14,T15,T21) can occur inside the second center.
# For type (ii), k^p=z and k is central; the normalized stem has exponent p.
# In both cases append m independent elementary abelian generators.
ExpectedSecondCenter := function(p,j,q,m,central)
  local names,F,g,rels,i,h,nm,e,hom,V,hasD,minus;
  hasD := j in [5,6,7,8,9,17,18,19,20,21,22];
  minus := j in [11,14,15,21];
  names := ["c","z"];
  if hasD then Add(names,"d"); fi;
  for i in [1..q] do
    Add(names,Concatenation("x",String(i)));
    Add(names,Concatenation("y",String(i)));
  od;
  if central=1 then Add(names,"k"); fi;
  for i in [1..m] do Add(names,Concatenation("u",String(i))); od;
  F:=FreeGroup(names); g:=GeneratorsOfGroup(F); rels:=[];
  for i in [1..Length(g)] do
    e:=0;
    if (names[i]="d" and j in [9,22]) or
       (names[i]="x1" and minus) or names[i]="k" then e:=1; fi;
    Add(rels,g[i]^p/g[2]^e);
    for h in [i+1..Length(g)] do
      nm:=[names[i],names[h]];
      if ForAny([1..q],a->nm=[Concatenation("x",String(a)),Concatenation("y",String(a))]) then
        Add(rels,Comm(g[i],g[h])/g[2]);
      else Add(rels,Comm(g[i],g[h])); fi;
    od;
  od;
  hom:=EpimorphismPGroup(F/rels,p,20);
  CheckInvariant(hom<>fail,"Expected Z2 presentation failed");
  V:=Image(hom);
  CheckInvariant(Size(V)=p^Length(names),"Expected Z2 presentation has wrong order");
  return V;
end;

# [p,n,id,current T index,q,m,central-product flag,capable flag].
DATA := [
  [5, 4, 7, 4, 0, 0, 0, 1],
  [5, 4, 8, 1, 0, 0, 0, 0],
  [5, 4, 9, 2, 0, 0, 0, 0],
  [5, 4, 10, 3, 0, 0, 0, 0],
  [5, 5, 61, 4, 0, 1, 0, 1],
  [5, 5, 62, 1, 0, 1, 0, 0],
  [5, 5, 63, 2, 0, 1, 0, 0],
  [5, 5, 64, 3, 0, 1, 0, 0],
  [5, 5, 65, 4, 0, 0, 1, 0],
  [5, 5, 66, 8, 0, 0, 0, 1],
  [5, 5, 67, 5, 0, 0, 0, 0],
  [5, 5, 68, 6, 0, 0, 0, 0],
  [5, 5, 69, 7, 0, 0, 0, 0],
  [5, 5, 70, 9, 0, 0, 0, 0],
  [5, 6, 47, 4, 0, 1, 1, 0],
  [5, 6, 65, 4, 0, 2, 0, 1],
  [5, 6, 66, 2, 0, 2, 0, 0],
  [5, 6, 67, 3, 0, 2, 0, 0],
  [5, 6, 69, 1, 0, 2, 0, 0],
  [5, 6, 160, 8, 0, 0, 1, 0],
  [5, 6, 165, 8, 0, 1, 0, 1],
  [5, 6, 166, 5, 0, 1, 0, 0],
  [5, 6, 168, 6, 0, 1, 0, 0],
  [5, 6, 169, 7, 0, 1, 0, 0],
  [5, 6, 171, 9, 0, 1, 0, 0],
  [5, 6, 548, 16, 1, 0, 0, 0],
  [5, 6, 549, 10, 1, 0, 0, 0],
  [5, 6, 550, 12, 1, 0, 0, 0],
  [5, 6, 551, 13, 1, 0, 0, 0],
  [5, 6, 552, 11, 1, 0, 0, 0],
  [5, 6, 553, 14, 1, 0, 0, 0],
  [5, 6, 554, 15, 1, 0, 0, 0],
  [5, 7, 34263, 4, 0, 3, 0, 1],
  [5, 7, 34264, 1, 0, 3, 0, 0],
  [5, 7, 34265, 2, 0, 3, 0, 0],
  [5, 7, 34266, 3, 0, 3, 0, 0],
  [5, 7, 34267, 4, 0, 2, 1, 0],
  [5, 7, 34268, 8, 0, 2, 0, 1],
  [5, 7, 34269, 5, 0, 2, 0, 0],
  [5, 7, 34270, 6, 0, 2, 0, 0],
  [5, 7, 34271, 7, 0, 2, 0, 0],
  [5, 7, 34272, 9, 0, 2, 0, 0],
  [5, 7, 34273, 8, 0, 1, 1, 0],
  [5, 7, 34274, 16, 1, 1, 0, 0],
  [5, 7, 34275, 10, 1, 1, 0, 0],
  [5, 7, 34276, 12, 1, 1, 0, 0],
  [5, 7, 34277, 13, 1, 1, 0, 0],
  [5, 7, 34278, 11, 1, 1, 0, 0],
  [5, 7, 34279, 14, 1, 1, 0, 0],
  [5, 7, 34280, 15, 1, 1, 0, 0],
  [5, 7, 34281, 16, 1, 0, 1, 0],
  [5, 7, 34282, 22, 1, 0, 0, 0],
  [5, 7, 34283, 21, 1, 0, 0, 0],
  [5, 7, 34284, 18, 1, 0, 0, 0],
  [5, 7, 34285, 19, 1, 0, 0, 0],
  [5, 7, 34286, 20, 1, 0, 0, 0],
  [5, 7, 34287, 17, 1, 0, 0, 0],
  [7, 4, 7, 4, 0, 0, 0, 1],
  [7, 4, 8, 1, 0, 0, 0, 0],
  [7, 4, 9, 2, 0, 0, 0, 0],
  [7, 4, 10, 3, 0, 0, 0, 0],
  [7, 5, 67, 4, 0, 1, 0, 1],
  [7, 5, 68, 4, 0, 0, 1, 0],
  [7, 5, 69, 1, 0, 1, 0, 0],
  [7, 5, 70, 3, 0, 1, 0, 0],
  [7, 5, 71, 2, 0, 1, 0, 0],
  [7, 5, 72, 8, 0, 0, 0, 1],
  [7, 5, 73, 9, 0, 0, 0, 0],
  [7, 5, 74, 5, 0, 0, 0, 0],
  [7, 5, 75, 7, 0, 0, 0, 0],
  [7, 5, 76, 6, 0, 0, 0, 0],
  [7, 6, 47, 4, 0, 1, 1, 0],
  [7, 6, 65, 4, 0, 2, 0, 1],
  [7, 6, 66, 2, 0, 2, 0, 0],
  [7, 6, 67, 3, 0, 2, 0, 0],
  [7, 6, 69, 1, 0, 2, 0, 0],
  [7, 6, 170, 8, 0, 0, 1, 0],
  [7, 6, 175, 8, 0, 1, 0, 1],
  [7, 6, 176, 5, 0, 1, 0, 0],
  [7, 6, 178, 6, 0, 1, 0, 0],
  [7, 6, 179, 7, 0, 1, 0, 0],
  [7, 6, 181, 9, 0, 1, 0, 0],
  [7, 6, 692, 16, 1, 0, 0, 0],
  [7, 6, 693, 10, 1, 0, 0, 0],
  [7, 6, 694, 12, 1, 0, 0, 0],
  [7, 6, 695, 13, 1, 0, 0, 0],
  [7, 6, 696, 11, 1, 0, 0, 0],
  [7, 6, 697, 14, 1, 0, 0, 0],
  [7, 6, 698, 15, 1, 0, 0, 0],
  [7, 7, 113113, 4, 0, 3, 0, 1],
  [7, 7, 113114, 1, 0, 3, 0, 0],
  [7, 7, 113115, 2, 0, 3, 0, 0],
  [7, 7, 113116, 3, 0, 3, 0, 0],
  [7, 7, 113117, 4, 0, 2, 1, 0],
  [7, 7, 113118, 8, 0, 2, 0, 1],
  [7, 7, 113119, 5, 0, 2, 0, 0],
  [7, 7, 113120, 6, 0, 2, 0, 0],
  [7, 7, 113121, 7, 0, 2, 0, 0],
  [7, 7, 113122, 9, 0, 2, 0, 0],
  [7, 7, 113123, 8, 0, 1, 1, 0],
  [7, 7, 113124, 16, 1, 1, 0, 0],
  [7, 7, 113125, 10, 1, 1, 0, 0],
  [7, 7, 113126, 12, 1, 1, 0, 0],
  [7, 7, 113127, 13, 1, 1, 0, 0],
  [7, 7, 113128, 11, 1, 1, 0, 0],
  [7, 7, 113129, 14, 1, 1, 0, 0],
  [7, 7, 113130, 15, 1, 1, 0, 0],
  [7, 7, 113131, 16, 1, 0, 1, 0],
  [7, 7, 113132, 22, 1, 0, 0, 0],
  [7, 7, 113133, 21, 1, 0, 0, 0],
  [7, 7, 113134, 18, 1, 0, 0, 0],
  [7, 7, 113135, 19, 1, 0, 0, 0],
  [7, 7, 113136, 20, 1, 0, 0, 0],
  [7, 7, 113137, 17, 1, 0, 0, 0]
];
requested := Filtered(DATA,r->r[1] in INVARIANT_PRIMES and r[2] in INVARIANT_ORDERS);
CheckInvariant(Length(requested)>0,"Empty selected scope");
RunInvariantCase := function(row)
  local p,n,id,j,q,m,central,cap,G,ep,h,V,E,ziso,zid,eid,iso,P,inv,rank,expected;
  p:=row[1]; n:=row[2]; id:=row[3]; j:=row[4]; q:=row[5];
  m:=row[6]; central:=row[7]; cap:=row[8];
  Print("INVARIANT_START p=",p," n=",n," id=",id,"\n");
  G:=SmallGroup(p^n,id);
  CheckInvariant(NilpotencyClassOfGroup(G)=3 and AbelianInvariants(DerivedSubgroup(G))=[p,p]
    and AbelianInvariants(G)=ListWithIdenticalEntries(n-2,p),"Group outside the stated class");
  ep:=Size(EpiCentre(G));
  CheckInvariant((cap=1 and ep=1) or (cap=0 and ep=p),"Epicenter differs from table");
  # Actual Z2 via the central quotient; compare with independent presentation.
  h:=NaturalHomomorphismByNormalSubgroup(G,Centre(G));
  V:=PreImage(h,Centre(Image(h)));
  E:=ExpectedSecondCenter(p,j,q,m,central);
  CheckInvariant(Size(V)=p^(n-2) and Size(E)=Size(V),"Second-center order mismatch");
  CheckInvariant(Exponent(V)=Exponent(E),"Second-center exponent mismatch");
  CheckInvariant(Size(DerivedSubgroup(V))=(p^Minimum(q,1)),"Second-center derived order mismatch");
  # This is a DIRECT group isomorphism test of the second centers, not just invariants.
  ziso:=IsIsomorphicPGroup(V,E);
  CheckInvariant(ziso=true,"Second-center isomorphism failed");
  # Catalogue identification is optional, not a substitute for direct isomorphism.
  zid:=fail; eid:=fail;
  if IdGroupsAvailable(Size(V)) then
    zid:=IdGroup(V); eid:=IdGroup(E);
    CheckInvariant(zid=eid,"Second-center library identifiers differ");
  fi;
  # Compute the multiplier on the actual census/library group, using a PCP.
  iso:=IsomorphismPcpGroup(G);
  CheckInvariant(iso<>fail,"PCP conversion failed");
  P:=Range(iso);
  CheckInvariant(Size(P)=Size(G),"PCP conversion changed group order");
  inv:=AbelianInvariantsMultiplier(P);
  CheckInvariant(IsList(inv),"No multiplier invariants returned");
  inv:=SortedList(inv);
  rank:=Binomial(n-2,2)+cap;
  expected:=ListWithIdenticalEntries(rank,p);
  CheckInvariant(inv=expected,"Schur multiplier elementary divisors differ");
  Print("MGZ2|",p,"|",n,"|",id,"|",j,"|",q,"|",m,"|",central,"|",ep,
    "|",inv,"|",Product(inv),"|",rank,"|",Size(V),"|",Exponent(V),"|",zid,
    "|",eid,"|",AbelianInvariants(V),"|",ziso,"\n");
end;
for row in requested do RunInvariantCase(row); od;
Print("MGZ2_COUNT|",Length(requested),"\n");
Print("__CLASS3_STAGE_MG_Z2G_COMPLETE__\n");
QUIT;
\end{lstlisting}

\Needspace{10\baselineskip}
\subsection*{Program 6. Stem multipliers, second centers, and epicenters}
{Multiplier, {checks of second centers and epicenters} for the $192$ stem cases (Table~\ref{tab:gap-stem-mz2}).}
\begin{lstlisting}[basicstyle=\ttfamily\scriptsize,postbreak=\mbox{{$\hookrightarrow$}\space}]
# Program 6 -- Schur multiplier M(T), second centre Z_2(T), epicentre and capability of the 22 stem
# types T_1,...,T_22 of Theorem 1.1, for the primes in STEM_PRIMES and q in STEM_Q (T_10,...,T_22 depend on q).
# Every group is built from the Table 1 presentations of Program 1 (the same BuildT source).
# M(T): Polycyclic (AbelianInvariantsMultiplier on a PCP image). Z_2(T) = preimage of Z(T/Z(T)).
# Z_2(T) is certified isomorphic to its expected presentation by an explicit generator map:
# all defining relators hold at the images, the images generate Z_2(T), and the orders agree.
STEM_PRIMES := [5,7,11,13];
STEM_Q := [1,2,3];
OnBreak := function() Print("BREAK\n"); FORCE_QUIT_GAP(1); end;
for pkg in ["smallgrp","anupq","polycyclic","hap"] do
  if LoadPackage(pkg) <> true then Error("Required package unavailable: ",pkg); fi;
od;
SizeScreen([1000,24]);
Print("GAP_VERSION|", GAPInfo.Version, "\n");
for pkg in ["smallgrp","anupq","polycyclic","hap"] do
  Print("PACKAGE_VERSION|",pkg,"|",InstalledPackageVersion(pkg),"\n");
od;
CheckStem := function(ok,msg)
  if ok <> true then Error(msg); fi;
end;
BuildTHom := function(p, tname, r, q, extraK)
  local hasD, gens, names, F, a, b, c, z, d, x, y, rels, i, j, G, hom, k, fgens,
        powz, rel, allg, idx, nm, H, e,
        pw, Fam, pcgp;
  hasD := tname in ["T4","T5","T6","T7","T13","T14","T15","T16","T17"];
  names := ["a","b","c","z"];
  if hasD then Add(names,"d"); fi;
  for i in [1..q] do
    Add(names, Concatenation("x",String(i)));
    Add(names, Concatenation("y",String(i)));
  od;
  if extraK then Add(names,"k"); fi;
  F := FreeGroup(names);
  fgens := GeneratorsOfGroup(F);
  idx := function(nm) return Position(names, nm); end;
  a := fgens[idx("a")]; b := fgens[idx("b")]; c := fgens[idx("c")];
  z := fgens[idx("z")];
  if hasD then d := fgens[idx("d")]; fi;
  if extraK then k := fgens[idx("k")]; fi;
  rels := [];
  # all pairwise commutators trivial except the specified ones
  for i in [1..Length(fgens)] do for j in [i+1..Length(fgens)] do
    rel := Comm(fgens[i],fgens[j]);
    nm := [names[i],names[j]];
    # (note Comm(a,b)=Comm(b,a)^-1)
    if nm = ["a","b"] then Add(rels, Comm(b,a)/c);            # [b,a]=c
    elif nm = ["a","c"] then Add(rels, Comm(c,a)/z);          # [c,a]=z
    elif hasD and nm = ["b","d"] then Add(rels, Comm(b,d)/z); # [b,d]=z
    elif nm[1]{[1]}="x" and nm[2]{[1]}="y"
         and nm[1]{[2..Length(nm[1])]}=nm[2]{[2..Length(nm[2])]} then
      Add(rels, Comm(fgens[i],fgens[j])/z);                   # [x_i,y_i]=z
    else Add(rels, rel); fi;
  od; od;
  Add(rels, c^p); Add(rels, z^p);
  # p-th power relations
  powz := function(g, e) Add(rels, g^p / z^e); end;
  for nm in names do if not nm in ["c","z"] then
    e := 0;
    if nm="a"  and tname in ["T1","T4","T8","T13"] then e:=1; fi;
    if nm="b"  and tname in ["T2","T5","T10","T11","T14"] then e:=r; fi;
    if nm="d"  and tname in ["T7","T17"] then e:=1; fi;
    if nm="x1" and tname in ["T9","T11","T16"] then e:=1; fi;
    if nm="k"  then e:=1; fi;
    powz(fgens[idx(nm)], e);
  fi; od;
  H := F/rels;
  hom := EpimorphismPGroup(H, p, 20);
  return rec(hom:=hom,F:=F,H:=H,names:=names,fgens:=fgens);
end;

Nu := function(p)
  local k;
  for k in [2..p-1] do
    if Length(Filtered([1..p-1],x->(x*x-k) mod p=0))=0 then return k; fi;
  od;
end;


# ---- shared construction of the 22 stem types (presentations of Program 1, Table 1) ----
# LEGACY[j] = [name used by Program 1, 1 or 2]; 2 means the parameter nu (least non-square).
LEGACY := [["T1",1],["T2",1],["T2",2],["T3",1],["T4",1],["T5",1],["T5",2],["T6",1],["T7",1],
           ["T8",1],["T9",1],["T10",1],["T10",2],["T11",1],["T11",2],["T12",1],["T13",1],
           ["T14",1],["T14",2],["T15",1],["T16",1],["T17",1]];
StemHasD := function(j) return j in [5,6,7,8,9,17,18,19,20,21,22]; end;
StemMinus := function(j) return j in [11,14,15,21]; end;
StemQ := function(j,q) if j<=9 then return 0; else return q; fi; end;
StemExp := function(j,q)
  if j<=4 then return 4; elif j<=9 then return 5; elif j<=16 then return 2*q+4; else return 2*q+5; fi;
end;
MakeStem := function(p,j,q)
  local spec,r,R;
  spec:=LEGACY[j]; if spec[2]=1 then r:=1; else r:=Nu(p); fi;
  R:=BuildTHom(p,spec[1],r,StemQ(j,q),false);
  R.T:=Image(R.hom);
  return R;
end;
StemGen := function(R,name)
  return Image(R.hom,GeneratorsOfGroup(R.H)[Position(R.names,name)]);
end;
IdOrFail := function(G)
  if IdGroupsAvailable(Size(G)) then return IdGroup(G); else return fail; fi;
end;

Z2Certificate := function(p,j,q,R)
  local T,h,V,names,F,g,rels,i,k,e,imgs,S,Hc,hc,ok,qq;
  T:=R.T; qq:=StemQ(j,q);
  h:=NaturalHomomorphismByNormalSubgroup(T,Centre(T));
  V:=PreImage(h,Centre(Image(h)));
  names:=["c","z"]; if StemHasD(j) then Add(names,"d"); fi;
  for i in [1..qq] do Add(names,Concatenation("x",String(i))); Add(names,Concatenation("y",String(i))); od;
  F:=FreeGroup(names); g:=GeneratorsOfGroup(F); rels:=[];
  for i in [1..Length(g)] do
    e:=0;
    if (names[i]="d" and j in [9,22]) or (names[i]="x1" and StemMinus(j)) then e:=1; fi;
    Add(rels,g[i]^p/g[2]^e);
    for k in [i+1..Length(g)] do
      if ForAny([1..qq],a->[names[i],names[k]]=[Concatenation("x",String(a)),Concatenation("y",String(a))]) then
        Add(rels,Comm(g[i],g[k])/g[2]);
      else Add(rels,Comm(g[i],g[k])); fi;
    od;
  od;
  Hc:=F/rels; hc:=EpimorphismPGroup(Hc,p,20);
  imgs:=List(names,nm->StemGen(R,nm));
  S:=Subgroup(T,imgs);
  ok:=ForAll(rels,rel->MappedWord(rel,g,imgs)=One(T)) and S=V and Size(Image(hc))=p^Length(names) and Size(V)=p^Length(names);
  return rec(V:=V,ok:=ok);
end;
RunStem := function(p,j,q)
  local R,T,n,qq,Z,gam,iso,inv,ep,c,V;
  qq:=StemQ(j,q); R:=MakeStem(p,j,qq); T:=R.T; n:=LogInt(Size(T),p);
  CheckStem(Size(T)=p^n and n=StemExp(j,qq),"Wrong order of a stem type");
  Z:=Centre(T); gam:=LowerCentralSeries(T);
  iso:=IsomorphismPcpGroup(T);
  CheckStem(iso<>fail and Size(Range(iso))=Size(T),"PCP conversion failed");
  inv:=SortedList(AbelianInvariantsMultiplier(Range(iso)));
  ep:=Size(EpiCentre(T));
  c:=Z2Certificate(p,j,qq,R); V:=c.V;
  Print("STEMINV|",p,"|",qq,"|",j,"|",n,"|",Exponent(T),"|",NilpotencyClassOfGroup(T),
    "|",Size(Z),"|",Length(gam)>=3 and Z=gam[3],"|",AbelianInvariants(gam[2]),"|",AbelianInvariants(T),
    "|",Size(V),"|",Exponent(V),"|",AbelianInvariants(V),"|",Size(DerivedSubgroup(V)),"|",c.ok,
    "|",inv,"|",ep,"\n");
end;
for p in STEM_PRIMES do
  for j in [1..22] do
    if j<=9 then RunStem(p,j,0);
    else for q in STEM_Q do RunStem(p,j,q); od; fi;
  od;
od;
Print("STEMINV_COUNT|",Length(STEM_PRIMES)*(9+13*Length(STEM_Q)),"\n");
Print("__CLASS3_STAGE_STEM_MZ2_COMPLETE__\n");
QUIT;
\end{lstlisting}

\Needspace{10\baselineskip}
\subsection*{Program 7. Central product certificates}
{Central product certificates, negative controls and direct comparisons (Table~\ref{tab:gap-central-products}).}
\begin{lstlisting}[basicstyle=\ttfamily\scriptsize,postbreak=\mbox{{$\hookrightarrow$}\space}]
# Program 7 -- explicit certificates for T_i = J * E (Theorem 1.1) and the central-product coincidences.
# For each p in STEM_PRIMES, q in STEM_Q and each of T_10,...,T_22 the group J*E is built independently as
# (J x E)/<(z_J, z_E^-1)> from pc groups of J (types T_1..T_9) and of the extraspecial group E_q^+/-.
# The map defined by the generators of the presentation of T_i is an isomorphism if every relator of that
# presentation holds at the images, the images generate J*E, and |T_i| = |J*E|. No isomorphism test is used.
# The coincidences J*E^- = T_11, T_21 and J_9*E^- = T_22 are tested at q = 1 by ANUPQ for p in COINC_PRIMES.
STEM_PRIMES := [5,7,11,13];
STEM_Q := [1,2,3];
COINC_PRIMES := [5,7];
OnBreak := function() Print("BREAK\n"); FORCE_QUIT_GAP(1); end;
for pkg in ["smallgrp","anupq","polycyclic","hap"] do
  if LoadPackage(pkg) <> true then Error("Required package unavailable: ",pkg); fi;
od;
SizeScreen([1000,24]);
Print("GAP_VERSION|", GAPInfo.Version, "\n");
for pkg in ["smallgrp","anupq","polycyclic","hap"] do
  Print("PACKAGE_VERSION|",pkg,"|",InstalledPackageVersion(pkg),"\n");
od;
CheckStem := function(ok,msg)
  if ok <> true then Error(msg); fi;
end;
BuildTHom := function(p, tname, r, q, extraK)
  local hasD, gens, names, F, a, b, c, z, d, x, y, rels, i, j, G, hom, k, fgens,
        powz, rel, allg, idx, nm, H, e,
        pw, Fam, pcgp;
  hasD := tname in ["T4","T5","T6","T7","T13","T14","T15","T16","T17"];
  names := ["a","b","c","z"];
  if hasD then Add(names,"d"); fi;
  for i in [1..q] do
    Add(names, Concatenation("x",String(i)));
    Add(names, Concatenation("y",String(i)));
  od;
  if extraK then Add(names,"k"); fi;
  F := FreeGroup(names);
  fgens := GeneratorsOfGroup(F);
  idx := function(nm) return Position(names, nm); end;
  a := fgens[idx("a")]; b := fgens[idx("b")]; c := fgens[idx("c")];
  z := fgens[idx("z")];
  if hasD then d := fgens[idx("d")]; fi;
  if extraK then k := fgens[idx("k")]; fi;
  rels := [];
  # all pairwise commutators trivial except the specified ones
  for i in [1..Length(fgens)] do for j in [i+1..Length(fgens)] do
    rel := Comm(fgens[i],fgens[j]);
    nm := [names[i],names[j]];
    # (note Comm(a,b)=Comm(b,a)^-1)
    if nm = ["a","b"] then Add(rels, Comm(b,a)/c);            # [b,a]=c
    elif nm = ["a","c"] then Add(rels, Comm(c,a)/z);          # [c,a]=z
    elif hasD and nm = ["b","d"] then Add(rels, Comm(b,d)/z); # [b,d]=z
    elif nm[1]{[1]}="x" and nm[2]{[1]}="y"
         and nm[1]{[2..Length(nm[1])]}=nm[2]{[2..Length(nm[2])]} then
      Add(rels, Comm(fgens[i],fgens[j])/z);                   # [x_i,y_i]=z
    else Add(rels, rel); fi;
  od; od;
  Add(rels, c^p); Add(rels, z^p);
  # p-th power relations
  powz := function(g, e) Add(rels, g^p / z^e); end;
  for nm in names do if not nm in ["c","z"] then
    e := 0;
    if nm="a"  and tname in ["T1","T4","T8","T13"] then e:=1; fi;
    if nm="b"  and tname in ["T2","T5","T10","T11","T14"] then e:=r; fi;
    if nm="d"  and tname in ["T7","T17"] then e:=1; fi;
    if nm="x1" and tname in ["T9","T11","T16"] then e:=1; fi;
    if nm="k"  then e:=1; fi;
    powz(fgens[idx(nm)], e);
  fi; od;
  H := F/rels;
  hom := EpimorphismPGroup(H, p, 20);
  return rec(hom:=hom,F:=F,H:=H,names:=names,fgens:=fgens);
end;

Nu := function(p)
  local k;
  for k in [2..p-1] do
    if Length(Filtered([1..p-1],x->(x*x-k) mod p=0))=0 then return k; fi;
  od;
end;


# ---- shared construction of the 22 stem types (presentations of Program 1, Table 1) ----
# LEGACY[j] = [name used by Program 1, 1 or 2]; 2 means the parameter nu (least non-square).
LEGACY := [["T1",1],["T2",1],["T2",2],["T3",1],["T4",1],["T5",1],["T5",2],["T6",1],["T7",1],
           ["T8",1],["T9",1],["T10",1],["T10",2],["T11",1],["T11",2],["T12",1],["T13",1],
           ["T14",1],["T14",2],["T15",1],["T16",1],["T17",1]];
StemHasD := function(j) return j in [5,6,7,8,9,17,18,19,20,21,22]; end;
StemMinus := function(j) return j in [11,14,15,21]; end;
StemQ := function(j,q) if j<=9 then return 0; else return q; fi; end;
StemExp := function(j,q)
  if j<=4 then return 4; elif j<=9 then return 5; elif j<=16 then return 2*q+4; else return 2*q+5; fi;
end;
MakeStem := function(p,j,q)
  local spec,r,R;
  spec:=LEGACY[j]; if spec[2]=1 then r:=1; else r:=Nu(p); fi;
  R:=BuildTHom(p,spec[1],r,StemQ(j,q),false);
  R.T:=Image(R.hom);
  return R;
end;
StemGen := function(R,name)
  return Image(R.hom,GeneratorsOfGroup(R.H)[Position(R.names,name)]);
end;
IdOrFail := function(G)
  if IdGroupsAvailable(Size(G)) then return IdGroup(G); else return fail; fi;
end;
BuildEHom := function(p,q,minus)
  local names,F,g,rels,i,j,hom,H;
  names:=["z"];
  for i in [1..q] do Add(names,Concatenation("x",String(i))); Add(names,Concatenation("y",String(i))); od;
  F:=FreeGroup(names); g:=GeneratorsOfGroup(F); rels:=[];
  for i in [1..Length(g)] do
    for j in [i+1..Length(g)] do
      if i>=2 and i mod 2=0 and j=i+1 then Add(rels,Comm(g[i],g[j])/g[1]);
      else Add(rels,Comm(g[i],g[j])); fi;
    od;
  od;
  Add(rels,g[1]^p);
  for i in [1..q] do
    if i=1 and minus then Add(rels,g[2]^p/g[1]); else Add(rels,g[2*i]^p); fi;
    Add(rels,g[2*i+1]^p);
  od;
  H:=F/rels; hom:=EpimorphismPGroup(H,p,20);
  return rec(hom:=hom,F:=F,H:=H,names:=names,fgens:=g,E:=Image(hom));
end;
LogicalToInt := function(b) if b then return 1; else return 0; fi; end;
# E extraspecial of exponent p (minus=false) or p^2 (minus=true): order p^(2q+1), Z=E'=Phi(E) of order p.
IsExtraspecialOfType := function(p,q,E,minus)
  local Z;
  Z:=Centre(E);
  return Size(E)=p^(2*q+1) and Size(Z)=p and DerivedSubgroup(E)=Z and FrattiniSubgroup(E)=Z
         and Exponent(E)=p^(1+LogicalToInt(minus));
end;
# Central product J*E with z_J = z_E, built as (J x E)/<(z_J, z_E^-1)>.
CentralProductData := function(p,jj,q,minus)
  local RJ,RE,PJ,PE,D,eJ,eE,zJ,zE,w,K,nat;
  RJ:=MakeStem(p,jj,0); PJ:=RJ.T; RE:=BuildEHom(p,q,minus); PE:=RE.E;
  zJ:=StemGen(RJ,"z"); zE:=Image(RE.hom,GeneratorsOfGroup(RE.H)[1]);
  D:=DirectProduct(PJ,PE); eJ:=Embedding(D,1); eE:=Embedding(D,2);
  w:=Image(eJ,zJ)*Image(eE,zE)^-1;
  K:=Subgroup(D,[w]); nat:=NaturalHomomorphismByNormalSubgroup(D,K);
  return rec(CP:=Image(nat),RJ:=RJ,RE:=RE,eJ:=eJ,eE:=eE,nat:=nat);
end;
GeneratorImageInCP := function(C,nm)
  if nm in C.RJ.names then
    return Image(C.nat,Image(C.eJ,StemGen(C.RJ,nm)));
  else
    return Image(C.nat,Image(C.eE,Image(C.RE.hom,GeneratorsOfGroup(C.RE.H)[Position(C.RE.names,nm)])));
  fi;
end;

# T_j -> [index of J, E^- ?]
CPJ := [[10,1,false],[11,4,true],[12,2,false],[13,3,false],[14,2,true],[15,3,true],[16,4,false],
        [17,5,false],[18,6,false],[19,7,false],[20,8,false],[21,8,true],[22,9,false]];
CertRelators := function(p,j,q,jj,minus)
  local C,R,imgs,rels;
  C:=CentralProductData(p,jj,q,minus); R:=MakeStem(p,j,q);
  imgs:=List(R.names,nm->GeneratorImageInCP(C,nm));
  rels:=RelatorsOfFpGroup(R.H);
  return rec(C:=C,R:=R,imgs:=imgs,rels:=rels,
             relsok:=ForAll(rels,r->MappedWord(r,R.fgens,imgs)=One(C.CP)));
end;
RunCP := function(p,j,q)
  local spec,jj,minus,D,n,onto,Eok,Jid;
  spec:=First(CPJ,s->s[1]=j); jj:=spec[2]; minus:=spec[3];
  D:=CertRelators(p,j,q,jj,minus);
  n:=LogInt(Size(D.R.T),p);
  onto:=Size(Subgroup(D.C.CP,D.imgs))=Size(D.C.CP);
  Eok:=IsExtraspecialOfType(p,q,D.C.RE.E,minus);
  Jid:=IdOrFail(D.C.RJ.T);
  Print("CPCERT|",p,"|",q,"|",j,"|",jj,"|",minus,"|",n,"|",Size(D.R.T),"|",Size(D.C.CP),"|",Length(D.rels),
        "|",D.relsok,"|",onto,"|",Eok,"|",Jid,"\n");
end;
for p in STEM_PRIMES do
  for q in STEM_Q do
    for spec in CPJ do RunCP(p,spec[1],q); od;
  od;
od;
Print("CPCERT_COUNT|",Length(STEM_PRIMES)*Length(STEM_Q)*Length(CPJ),"\n");
# Negative controls: the presentation of T_j mapped into the WRONG central product must violate a relator.
CONTROLS := [[16,1,false],[13,2,false],[11,1,false],[10,1,true],[17,6,false],[22,5,false]];
for p in STEM_PRIMES do
  for ct in CONTROLS do
    D:=CertRelators(p,ct[1],1,ct[2],ct[3]);
    Print("CPCONTROL|",p,"|",ct[1],"|",ct[2],"|",ct[3],"|",D.relsok,"\n");
  od;
od;
Print("CPCONTROL_COUNT|",Length(STEM_PRIMES)*Length(CONTROLS),"\n");
# Coincidences of central products at q = 1 (direct isomorphism by ANUPQ).
for p in COINC_PRIMES do
  for pr in [[1,11],[4,11],[5,21],[6,21],[7,21],[8,21],[9,22]] do
    C:=CentralProductData(p,pr[1],1,true); R:=MakeStem(p,pr[2],1);
    Print("COINC|",p,"|1|",pr[1],"|",pr[2],"|",IsIsomorphicPGroup(C.CP,R.T),"\n");
  od;
od;
Print("COINC_COUNT|",7*Length(COINC_PRIMES),"\n");
Print("__CLASS3_STAGE_CENTRAL_PRODUCT_COMPLETE__\n");
QUIT;
\end{lstlisting}

\Needspace{10\baselineskip}
\subsection*{Program 8. Direct isomorphism tests at order $7^7$}
{Direct library identification of the six stem groups of order $7^7$ (Table~\ref{tab:gap-stem77}).}
\begin{lstlisting}[basicstyle=\ttfamily\scriptsize,postbreak=\mbox{{$\hookrightarrow$}\space}]
# Program 8 -- direct isomorphism tests of the six stem models of order 7^7 against the library.
# Program 1 identifies these six groups by characteristic signatures; here each model is compared with
# SmallGroup(7^7, id) by IsIsomorphicPGroup. Pairs [j, id], j the index of the stem type, are the
# ids of Table 4 (used only for the comparison, not to build the model).
# Memory: each test needs several GB; the tests run one after another.
STEM77_P := 7;
STEM77 := [[17,113137],[18,113134],[19,113135],[20,113136],[21,113133],[22,113132]];
OnBreak := function() Print("BREAK\n"); FORCE_QUIT_GAP(1); end;
for pkg in ["smallgrp","anupq","polycyclic","hap"] do
  if LoadPackage(pkg) <> true then Error("Required package unavailable: ",pkg); fi;
od;
SizeScreen([1000,24]);
Print("GAP_VERSION|", GAPInfo.Version, "\n");
for pkg in ["smallgrp","anupq","polycyclic","hap"] do
  Print("PACKAGE_VERSION|",pkg,"|",InstalledPackageVersion(pkg),"\n");
od;
CheckStem := function(ok,msg)
  if ok <> true then Error(msg); fi;
end;
BuildTHom := function(p, tname, r, q, extraK)
  local hasD, gens, names, F, a, b, c, z, d, x, y, rels, i, j, G, hom, k, fgens,
        powz, rel, allg, idx, nm, H, e,
        pw, Fam, pcgp;
  hasD := tname in ["T4","T5","T6","T7","T13","T14","T15","T16","T17"];
  names := ["a","b","c","z"];
  if hasD then Add(names,"d"); fi;
  for i in [1..q] do
    Add(names, Concatenation("x",String(i)));
    Add(names, Concatenation("y",String(i)));
  od;
  if extraK then Add(names,"k"); fi;
  F := FreeGroup(names);
  fgens := GeneratorsOfGroup(F);
  idx := function(nm) return Position(names, nm); end;
  a := fgens[idx("a")]; b := fgens[idx("b")]; c := fgens[idx("c")];
  z := fgens[idx("z")];
  if hasD then d := fgens[idx("d")]; fi;
  if extraK then k := fgens[idx("k")]; fi;
  rels := [];
  # all pairwise commutators trivial except the specified ones
  for i in [1..Length(fgens)] do for j in [i+1..Length(fgens)] do
    rel := Comm(fgens[i],fgens[j]);
    nm := [names[i],names[j]];
    # (note Comm(a,b)=Comm(b,a)^-1)
    if nm = ["a","b"] then Add(rels, Comm(b,a)/c);            # [b,a]=c
    elif nm = ["a","c"] then Add(rels, Comm(c,a)/z);          # [c,a]=z
    elif hasD and nm = ["b","d"] then Add(rels, Comm(b,d)/z); # [b,d]=z
    elif nm[1]{[1]}="x" and nm[2]{[1]}="y"
         and nm[1]{[2..Length(nm[1])]}=nm[2]{[2..Length(nm[2])]} then
      Add(rels, Comm(fgens[i],fgens[j])/z);                   # [x_i,y_i]=z
    else Add(rels, rel); fi;
  od; od;
  Add(rels, c^p); Add(rels, z^p);
  # p-th power relations
  powz := function(g, e) Add(rels, g^p / z^e); end;
  for nm in names do if not nm in ["c","z"] then
    e := 0;
    if nm="a"  and tname in ["T1","T4","T8","T13"] then e:=1; fi;
    if nm="b"  and tname in ["T2","T5","T10","T11","T14"] then e:=r; fi;
    if nm="d"  and tname in ["T7","T17"] then e:=1; fi;
    if nm="x1" and tname in ["T9","T11","T16"] then e:=1; fi;
    if nm="k"  then e:=1; fi;
    powz(fgens[idx(nm)], e);
  fi; od;
  H := F/rels;
  hom := EpimorphismPGroup(H, p, 20);
  return rec(hom:=hom,F:=F,H:=H,names:=names,fgens:=fgens);
end;

Nu := function(p)
  local k;
  for k in [2..p-1] do
    if Length(Filtered([1..p-1],x->(x*x-k) mod p=0))=0 then return k; fi;
  od;
end;


# ---- shared construction of the 22 stem types (presentations of Program 1, Table 1) ----
# LEGACY[j] = [name used by Program 1, 1 or 2]; 2 means the parameter nu (least non-square).
LEGACY := [["T1",1],["T2",1],["T2",2],["T3",1],["T4",1],["T5",1],["T5",2],["T6",1],["T7",1],
           ["T8",1],["T9",1],["T10",1],["T10",2],["T11",1],["T11",2],["T12",1],["T13",1],
           ["T14",1],["T14",2],["T15",1],["T16",1],["T17",1]];
StemHasD := function(j) return j in [5,6,7,8,9,17,18,19,20,21,22]; end;
StemMinus := function(j) return j in [11,14,15,21]; end;
StemQ := function(j,q) if j<=9 then return 0; else return q; fi; end;
StemExp := function(j,q)
  if j<=4 then return 4; elif j<=9 then return 5; elif j<=16 then return 2*q+4; else return 2*q+5; fi;
end;
MakeStem := function(p,j,q)
  local spec,r,R;
  spec:=LEGACY[j]; if spec[2]=1 then r:=1; else r:=Nu(p); fi;
  R:=BuildTHom(p,spec[1],r,StemQ(j,q),false);
  R.T:=Image(R.hom);
  return R;
end;
StemGen := function(R,name)
  return Image(R.hom,GeneratorsOfGroup(R.H)[Position(R.names,name)]);
end;
IdOrFail := function(G)
  if IdGroupsAvailable(Size(G)) then return IdGroup(G); else return fail; fi;
end;

for pr in STEM77 do
  R:=MakeStem(STEM77_P,pr[1],1);
  G:=SmallGroup(STEM77_P^7,pr[2]);
  CheckStem(Size(R.T)=STEM77_P^7 and NilpotencyClassOfGroup(G)=3,"Wrong stem model or library group");
  t0:=Runtime();
  r:=IsIsomorphicPGroup(R.T,G);
  Print("STEM77|",STEM77_P,"|",pr[1],"|",pr[2],"|",r,"|",Runtime()-t0,"\n");
od;
Print("STEM77_COUNT|",Length(STEM77),"\n");
Print("__CLASS3_STAGE_STEM_DIRECT77_COMPLETE__\n");
QUIT;
\end{lstlisting}

\FloatBarrier

\Needspace{7\baselineskip}
\section*{Statements and Declarations}

\noindent\textbf{Author Contributions.} All authors contributed to the mathematical development and preparation of the manuscript. Farangis Johari developed the GAP scripts and carried out the computational verification.\par\smallskip

\noindent\textbf{Acknowledgments.} This work was initiated during Farangis Johari's postdoctoral research at the Instituto de Matem\'atica e Estat\'istica da Universidade de S\~ao Paulo (IME-USP), Brazil, supported by the Funda\c{c}\~ao de Amparo \`a Pesquisa do Estado de S\~ao Paulo (FAPESP), Grant No. 2022/00953-7.\par\smallskip

\noindent\textbf{Funding.} No funding was received specifically for this paper.\par\smallskip

\noindent\textbf{Competing Interests.} The authors declare no competing interests.\par\smallskip

\noindent\textbf{Data Availability.} The computational results are presented in Tables~\ref{tab:gap-survey}--\ref{tab:gap-stem77}, and the underlying data are available at \url{https://github.com/Fara-2023/Class3-pGroups-GAP}.\par\smallskip

\noindent\textbf{Code Availability.} The GAP programs are provided in Appendix~\ref{app:gap} and are available in the same repository.\par

\end{document}